\documentclass[10pt,a4paper,twoside,fleqn,UKenglish]{article}
\usepackage[T1]{fontenc}
\usepackage{lmodern}
\usepackage{babel}
\usepackage{microtype}
\usepackage[tbtags]{amsmath}
\usepackage{amssymb,amsthm,booktabs,xcolor}
\usepackage[unicode,hidelinks]{hyperref}
\usepackage[capitalise,noabbrev]{cleveref}

\title{The Asymptotic Domination Number \mbox{of the Square Queens Graph}}
\author{Babichev Dmitry \and Babicheva Tatiana}
\date{}

\definecolor{gold}{RGB}{255,203,5}
\definecolor{ink}{gray}{0.25}
\makeatletter
\renewcommand{\normalsize}{\@setfontsize\normalsize{10pt}{12pt}%
  \abovedisplayskip=7pt plus 2pt minus 3pt
  \abovedisplayshortskip=0pt plus 3pt
  \belowdisplayshortskip=6pt plus 3pt minus 3pt
  \belowdisplayskip=\abovedisplayskip
  \let\@listi\@listI}
\normalsize
\renewcommand{\small}{\@setfontsize\small{9pt}{11.5pt}}
\def\ps@preprint{%
  \def\@oddhead{\sffamily\bfseries D. Babichev and T. Babicheva\hfil
    \rlap{\makebox[13mm][r]{\thepage}}}%
  \def\@evenhead{\sffamily\bfseries\llap{\makebox[13mm][l]{\thepage}}\@title\hfil}%
  \let\@oddfoot\@empty\let\@evenfoot\@empty}
\def\@seccntformat#1{\csname numberstyle@#1\endcsname{\csname the#1\endcsname}\quad}
\def\numberstyle@section#1{\begingroup\setlength{\fboxsep}{1.5pt}%
  \colorbox{gold}{\kern.24em\strut#1\kern.24em}\endgroup}
\renewcommand{\section}{\@startsection{section}{1}{0pt}%
  {-3ex plus -.7ex minus -.2ex}{1.7ex plus .3ex}{\sffamily\bfseries\large}}
\renewcommand{\subsection}{\@startsection{subsection}{2}{0pt}%
  {-2.6ex plus -.5ex minus -.2ex}{1.1ex plus .2ex}{\sffamily\bfseries\large}}
\renewcommand{\paragraph}{\@startsection{paragraph}{4}{0pt}%
  {1.8ex plus .4ex minus .3ex}{-.65em}{\sffamily\bfseries}}
\renewcommand{\maketitle}{%
  \thispagestyle{empty}\vspace*{-9mm}
  {\noindent\sffamily\bfseries\fontsize{19}{23}\selectfont\raggedright\@title\par}%
  \vspace{1.25em}%
  \noindent{\sffamily\bfseries Babichev Dmitry}\par
  \noindent{\small Independent Researcher, France}\par\smallskip
  \noindent{\sffamily\bfseries Babicheva Tatiana}\par
  \noindent{\small Independent Researcher, France}\par\bigskip}
\renewenvironment{abstract}{%
  \par\noindent\textbf{\textsf{Abstract}}\hspace{.7em}%
  {\color{black!30}\leaders\hrule height .35pt\hfill\kern0pt}\par
  \nobreak\smallskip\small\noindent\ignorespaces
}{\par\medskip\noindent{\normalsize\textbf{\textsf{2012 ACM Subject Classification}}}\enspace
  Mathematics of computing $\to$ Extremal graph theory,
  Theory of computation $\to$ Linear programming.\par\smallskip
  \noindent{\normalsize\textbf{\textsf{Keywords}}}\enspace
  Queen domination, square boards, additive combinatorics, linear programming, algebraic numbers.\par\smallskip
  \noindent{\normalsize\textbf{\textsf{Acknowledgements}}}\enspace
  The authors used Astra~6.3 for assistance with this work.\par}
\makeatother

\newtheoremstyle{result}{7pt plus 2pt minus 2pt}{7pt plus 2pt minus 2pt}%
  {\itshape}{}{\sffamily\bfseries}{.}{.45em}%
  {\textcolor{ink}{\ensuremath{\blacktriangleright}}\nobreakspace
   \thmname{#1}\thmnumber{ #2}\thmnote{ \normalfont(#3)}}
\theoremstyle{result}
\newtheorem{theorem}{Theorem}[section]
\newtheorem{corollary}[theorem]{Corollary}
\newtheorem{proposition}[theorem]{Proposition}
\newtheorem{lemma}[theorem]{Lemma}

\renewenvironment{proof}[1][\proofname]{%
  \par\pushQED{\qed}\normalfont\topsep=6pt plus 3pt
  \trivlist\item[\hskip\labelsep{\color{ink}\sffamily\bfseries #1.}]\ignorespaces
}{\popQED\endtrivlist}

\newcommand{\R}{\mathbb R}
\newcommand{\Z}{\mathbb Z}
\newcommand{\Q}{\mathbb Q}

\newcommand{\E}{\mathbb E}

\newcommand{\ind}{\mathbf 1}

\newcommand{\dd}{\,\mathrm d}

\newcommand{\dist}{\operatorname{dist}}
\newcommand{\diam}{\operatorname{diam}}

\newcommand{\sgn}{\operatorname{sgn}}

\newcommand{\ceil}[1]{\left\lceil #1\right\rceil}
\newcommand{\floor}[1]{\left\lfloor #1\right\rfloor}

\numberwithin{equation}{section}
\allowdisplaybreaks[2]

\newcommand{\Aq}{\mathsf{A}}
\newcommand{\Bq}{\mathsf{B}}
\newcommand{\Cq}{\mathsf{C}}
\newcommand{\Dq}{\mathsf{D}}
\newcommand{\Eq}{\mathsf{E}}
\newcommand{\Fq}{\mathsf{F}}
\newcommand{\Gq}{\mathsf{G}}
\newcommand{\hq}[1]{\widehat{#1}}
\newcommand{\vone}{\mathbf{1}}

\newcommand{\BB}{\mathcal B}

\newcommand{\xx}{\xi}

\begin{document}
\hypersetup{pdftitle={The Asymptotic Domination Number of the Square Queens Graph},
pdfsubject={Research manuscript on the domination number of the square queens graph},
pdfauthor={Babichev Dmitry and Babicheva Tatiana}}
\maketitle
\begin{abstract}
Let $\gamma(n)$ be the minimum number of queens needed to dominate an
$n\times n$ chessboard, with mutual attacks allowed. We prove that
$\gamma(n)/n$ converges to an algebraic number
$C\approx 0.500458$ specified by an isolated solution of
six equations. For all sufficiently large $n$, the two bounds are
$\floor{Cn}\le\gamma(n)\le\ceil{Cn}$.
For the upper bound we construct a measure with prescribed line
projections and realise the required lines by a finite placement.
For the lower bound we show that every sufficiently small dominating
placement occupies all rows of one parity and all columns of one parity.
We locate the first missing diagonal labels in eight directions and
assign weights to occupied lines. At equality the limiting positions
of all eight endpoints are determined. To obtain the two integer
bounds we count the contributions of these endpoints and construct
matchings that leave no prescribed line uncovered.
\end{abstract}

\section{Introduction}

A queen dominates its own cell and every cell in its row, column and
two diagonals. The \emph{square queens graph} has the cells of the
$n\times n$ board as vertices and joins distinct cells on a
common line of one of these four kinds. Write $\gamma(n)$ for its
domination number. The boundary of the board matters, and the queens
may attack one another.

\begin{theorem}\label{thm:main}
For square boards,
\begin{equation}\label{eq:main}
  \liminf_{n\to\infty}\frac{\gamma(n)}n
    =\limsup_{n\to\infty}\frac{\gamma(n)}n
    =C=\frac{1+q(\xx_*)}{2}.
\end{equation}
Here $q$ is given by the first moments in \eqref{eq:leading} and
$\xx_*$ is the unique solution of the six equations \eqref{eq:six}
in the box \eqref{eq:box}. The number $C$ is algebraic.
In particular $\gamma(n)=Cn+o(n)$.
\end{theorem}

\begin{corollary}\label{cor:num}
The leading coefficient rounds to $0.500458$ at six decimal places, with
\[
        0<0.500458-C<5\cdot10^{-7}.
\]
\end{corollary}

\begin{theorem}[Two possible values]\label{thm:error}
For all sufficiently large $n$,
\begin{equation}\label{eq:rounded}
               \gamma(n)\in\bigl\{\floor{Cn},\,\ceil{Cn}\bigr\}.
\end{equation}
\end{theorem}

Here $C$ is the exact constant in \eqref{eq:main}. Equivalently,
$|\gamma(n)-Cn|<1$, so $\gamma(n)=Cn+O(1)$. If $Cn$ is an integer,
the two values coincide.

Why is the coefficient so close to one half? Occupying every
other row and every other column would already take about $n/2$
queens. The remaining cells constrain the diagonals those queens must
occupy. \Cref{sec:design} describes the extra lines that suffice.
\Cref{sec:number} derives the equations that determine their cost.
Two first moments, one in each axis direction, give the excess
$q=2C-1$. \Cref{app:number} reduces 26 equations to 17 and then to
six. Both bounds use the same isolated root.

Number the rows and columns consecutively. Changing the origin
can only interchange the two parity classes of a family.

\begin{theorem}[Parity of the occupied lines]\label{thm:parity}
Fix any $c<0.500458$. For all sufficiently large $n$ every
dominating placement of at most $cn$ queens occupies every row
of one parity and every column of one parity. The two parities
need not agree.
\end{theorem}

The threshold $0.500458$ is the upward rounding of $C$ to six
decimal places. We make no claim that this threshold is sharp.
The proof of \cref{thm:main} uses the exact value of $C$.

\subsection{Roadmap of the proof}\label{sec:roadmap}

A queen at $(x,y)$ occupies four lines with labels $x,y,x+y,x-y$.
The placement dominates the board precisely when at least one of the
four lines through each cell is occupied. This separates two questions.
Which sets of lines cover the board? How few queens can occupy all of
them simultaneously?

For the second question we have two complementary ways to count.
A distribution of queens gives an upper bound if it supplies enough
mass on every required line and can be rounded to an actual placement.
For a lower bound, assign nonnegative weights to occupied lines so
that the four weights through any cell sum to at most one. Every
queen then accounts for at most one unit of weight. In finite form,
\[
 \sum_{\text{occupied lines }L} w(L)
 \ \le\ \sum_{p\in Q}\ \sum_{L\ni p}w(L)
 \ \le\ |Q| .
\]
Weights for one particular set of lines would only prove a lower
bound for that choice. The central difficulty is to make the count
work for \emph{every} choice of lines that could improve the construction.

Write $1+q=2C$ and measure the cost of a placement by $2|Q|/n$.
The two arguments have the following common target.
\begin{center}
\begin{tabular}{@{}ll@{}}
\toprule
Construction & A pattern of cost $1+q$ can be realised up to $o(1)$.\\
Lower bound & Any limiting cost $1+q'\le 1+q$ satisfies $q'\ge q$.\\
\bottomrule
\end{tabular}
\end{center}

\noindent\textbf{1. Choose a pattern and determine its parameters.}
\Cref{sec:design} prescribes every other row and column, three narrow
strips of additional lines near the boundary and four intervals of
diagonals. The residues modulo four tell us which diagonal interval
can be short. Identity \eqref{eq:circle} proves coverage.
\Cref{sec:number} gives the original equations in three groups.
Seventeen conditions match the projections of the queens supplying
two prescribed diagonals. Seven describe the queens supplying one.
Two balance the weights at moving endpoints. \Cref{app:number}
eliminates the auxiliary parameters in two stages and proves
algebraicity. The determinant in \eqref{eq:leading} gives $q$
from the same local data for both bounds.

\smallskip\noindent\textbf{2. Realise the lines and round the distribution.}
Moment identities alone do not ensure that a nonnegative distribution
exists. \Cref{sec:realisation} splits the problem according to whether
a queen supplies one or two prescribed diagonals. In the first part,
\cref{app:local} constructs five local distributions together with
weights attaining equality on their supports. In the second,
\cref{app:transport} supplies positive measures on rectangles and enough
room to correct one projection at a time while preserving the other
three. The resulting measure has mass $1+q$.
\Cref{sec:finite} spreads it over cells. The rounding argument in
\cref{app:round} then gives placements at every sufficiently large
order and proves the upper bound in \cref{cor:upper}.

\smallskip\noindent\textbf{3. Force parity before prescribing any geometry.}
Consider any sequence of dominating placements with limiting cost at
most $1+q$. Since $1+q<1.000916$, \cref{thm:parity} applies eventually.
Its proof in \cref{sec:parity} starts with the intersections of empty
rows and columns. \Cref{app:transfer} selects a modulus and counts
coincidences of diagonal labels at many distances.
\Cref{app:fold} controls the sizes of the residue classes.
\Cref{app:corners} bounds a weighted moment for a pair of classes.
Combining these estimates rules out empty lines of both parities
in either family. Only this parity conclusion passes to the next step.

\smallskip\noindent\textbf{4. Recover the intervals from the board.}
After centring, every odd row and column is occupied. At an
intersection of even lines, the two diagonal labels have the same
residue modulo four. In each of the two directions and each of the
two even residues, \cref{sec:rays} looks for the first missing label
on either side of zero. These eight labels determine four initial
intervals. Missing pairs force extra occupied lines. Counting them
gives inequalities for the endpoints and records the losses caused
by irregular sets of labels.

\smallskip\noindent\textbf{5. Compare the cost with the same pattern.}
\Cref{app:rays} turns the finite weight count above into an integral
inequality, keeping the losses from Step~4. Six fixed choices of
weights in \cref{app:localise} confine any competitor to a small
range. Two variables remain decisive, the change in short radius
and the shift of the sum centre. \Cref{app:minimum} varies the
weights with these variables. The endpoint identities of
\cref{app:large} cancel the linear terms, and the quadratic terms
are positive. This proves the three inequalities of
\cref{prop:comparison} in \cref{sec:route}.

\smallskip\noindent\textbf{6. Close the gap.}
Put $\delta=q-q'\ge0$. If a competing placement saves $\delta$
in limiting mass, the comparison allows its total line weight to
fall by at most $0.6\delta$. Indeed, retaining just the first term
on the right of \eqref{eq:allgains} and rearranging gives
\[
             1+q-\delta\ \ge\ 1+q-0.6\delta .
\]
Thus $\delta=0$. Applied along a subsequence attaining the lower
limit, this and Step~2 prove \cref{thm:main}. Keeping the other
terms gives the limiting geometry in \cref{cor:shape}.

\smallskip\noindent\textbf{7. Keep track of a single queen.}
\Cref{sec:integer} explains how to pass from the limit to
\cref{thm:error}. On the lower side, \cref{app:finite} keeps the
boundary terms in Step~5. Integrality forces a definite loss in the
eight counts of Step~4 or in the line weights at some of the queens.
On the upper side we set the number of queens to $\ceil{Cn}$ before
choosing the lines. \Cref{app:boards,app:singles,app:tune} prescribe
the lines and place the queens that use a single prescribed diagonal.
\Cref{app:join} splits the remaining lines into two systems, exchanging
labels near the points where their weights agree.
\Cref{app:exactplane,app:gadgets,app:finish} give the exact matching
argument used for these systems and for the jumps in the local
distributions. The proof of the limit in Steps~1--6 is independent
of this last step.

\subsection{Previous work}

One reason the asymptotic question is delicate is the persistence of
small examples. For every $1\le k\le32$ one has
$\gamma(4k+1)=2k+1$~\cite{OW}. Even a board of order $221$ can be
dominated by $111$ queens~\cite{Neuhaus}. Yet, for all sufficiently
large $n$, the excess over $n/2$ grows at least linearly~\cite{Korsky}.
We describe how two lines of work led to this distinction.

\smallskip\noindent\textbf{Early constructions.}
De Jaenisch treated boards of side at most eight in the 1860s~\cite{Jaenisch}.
The early literature, including von Szily's articles~\cite{Szily1,Szily2}
and Ahrens's collection~\cite{Ahrens}, also considered how to list
placements up to symmetry. The historical corrections appended
to~\cite{OW} distinguish the dates of the constructions from the later
proofs of optimality. Guy listed the question as Problem C18~\cite{Guy}.
For broader accounts of chessboard domination see
Cockayne~\cite{Cockayne}, Watkins~\cite{Watkins} and Weakley~\cite{Wsurvey}.

\smallskip\noindent\textbf{Lower bounds and equality cases.}
Raghavan and Venkatesan~\cite{RV} proved
$\gamma(n)\ge(n-1)/2$. Spencer independently obtained the same bound,
as recorded in~\cite{Cockayne,W95}. One way to see the source of the
factor $1/2$ is to take the rectangle determined by the extreme empty
rows and columns. Each queen covers at most four of the intersections
of empty rows and columns on its perimeter. The count leaves little
freedom at equality.

Weakley~\cite{W95} improved the bound to $(n+1)/2$ for $n\equiv1\bmod4$.
Burger and Mynhardt~\cite{BM00} studied the remaining odd orders.
Weakley~\cite{W02L} confined equality in the original bound to a sparse
recurrence sequence and determined the occupied axes in that case.
Finozhenok and Weakley~\cite{FW} completed the exclusion, leaving
exactly $n=3,11$. The geometry of the perimeter also extends to
rectangles. For $m\le n$, Boz\'oki, G\'al, Marosi and Weakley~\cite{BGMW}
proved the lower bound $\min\{m,\ceil{(m+n-2)/4}\}$.
Karandikar and Dutta~\cite{KD} obtained further bounds by solving a
relaxation in which the choice of lines is separated from some of the
constraints on their intersections. Our argument will also separate
the selection of lines from their simultaneous realisation.

For even $n$, Neuhaus~\cite{Neuhaus} and Weakley~\cite{Weven} studied the
possibility of using exactly $n/2$ queens. Weakley showed, for instance,
that if both square colours occur then their counts differ by at most
two. He also found strong arithmetic restrictions when a single colour
occurs. A recent preprint of Davies~\cite{DaviesHalf} rules out the
two-colour case for $n>4$ and gives the full list of even orders
admitting equality,
\[
                     2,\ 4,\ 6,\ 10,\ 12,\ 18,\ 30,\ 130,\ 238 .
\]
Excluding equality alone would still allow a bounded excess over $n/2$.

\smallskip\noindent\textbf{Finite search and amplification.}
An \emph{independent} dominating placement has no pair of attacking
queens. Grinstead, Hahne and Van Stone~\cite{GHV} gave upper bounds
for both variants. A useful next step was to prescribe the rows, columns
and diagonals that a small placement must occupy. The identity
\[
                       (x+y)^2+(x-y)^2=2(x^2+y^2)
\]
then tests compatibility of the four lists of labels.
\"Osterg{\aa}rd and Weakley~\cite{OW} combined this test with exact
cover search. Neuhaus~\cite{Neuhaus} developed a four-dimensional
matching formulation. More recently Rostami and Bright~\cite{RB}
used Boolean satisfiability with proof certificates. Davies
reports determinations at order $47$ and through order $74$
in~\cite{Davies47,Davies74}. Dubiel~\cite{Dubiel} gives computations
for the even orders from $66$ through $82$.

Putting a small placement on larger boards requires control of the
interfaces between copies. Weakley~\cite{W02U} and Burger and
Mynhardt~\cite{BM02,BM03} developed constructions of this kind.
For a bound $\gamma(n)\le an+O(1)$, \"Osterg{\aa}rd and
Weakley~\cite{OW} obtained $a=69/133$, Burger and Mynhardt~\cite{BM03}
obtained $101/195$, Neuhaus~\cite[Corollary 3.24]{Neuhaus} obtained
$30/59$ and Kong~\cite{Kong} obtained $112/221$.
The last two illustrate why the geometry of the finite placement matters.
Neuhaus used $89$ queens at order $177$. Although he had also determined
$\gamma(221)$, it was a later placement of Kong~\cite{Kong} at order
$221$, independent and avoiding the boundary, that gave the last
coefficient by amplification.

\smallskip\noindent\textbf{A positive asymptotic gap.}
An important family of constructions occupies every row of one parity
and every column of one parity, possibly different. This condition is
called \emph{orthodox} in the literature~\cite{Neuhaus,Kong}. For such
placements Kong~\cite{Kong} proved a lower bound of
$(1/2+1/80000)n-2$ for $n\ge400001$. His proof uses second moments
and weights on lines. Korsky~\cite{Korsky} then proved that for some
absolute $c>0$ one has $\gamma(n)\ge(1/2+c)n$ for all sufficiently
large $n$, without a parity hypothesis. His argument analyses what a
sequence with $\gamma(n)/n\to1/2$ would have to look like.

Our lower bound starts with a placement of arbitrary parity.
We derive \cref{thm:parity} from the intersections of the empty axes.
This allows us to use the geometry of the parity classes without
imposing a restriction on the minimum.

\section{A pattern of occupied lines}\label{sec:design}

We use the four linear forms
\[
 L_1(x,y)=x,\qquad L_2(x,y)=y,\qquad
 L_3(x,y)=s=x+y,\qquad L_4(x,y)=d=x-y .
\]
We call the first two families \emph{axes}. For a board of side $2N+1$,
use positions $-N,\ldots,N$, divide coordinates by $N$ and give each
queen mass $1/N$. The square is now $[-1,1]^2$. One unit of mass in
this normalisation contributes $1/2$ to the leading coefficient.
Residues of line labels always refer to the integer labels before
division.

The identity
\begin{equation}\label{eq:circle}
 |s-h_s|+|d-h_d|=2\max(|x-h_x|,|y-h_y|),
 \qquad h_s=h_x+h_y,\quad h_d=h_x-h_y
\end{equation}
suggests intervals on the two diagonal families. A complication is
that a line label carries its residue as well as its position. For
example, when $x,y$ are even integers, $s$ and $d$ have the same
residue modulo four. This permits a long interval for sums in one
residue and a short interval for sums in the other, with the roles
reversed for differences.

Fix a modulus $r_0$ and use a separate copy of the square for each
pair of residues $(i,j)\in(\Z/r_0\Z)^2$. A line label consists of
$L_k(x,y)$ together with $L_k(i,j)$. A set of labels is \emph{prescribed}
if all its lines are required to be occupied. A nonnegative measure
on the copies of the square \emph{realises} a prescription if its
projection to the labels in each family dominates length divided by
$r_0$ on every prescribed interval in each residue. This convention
counts mass across all copies, without any further factor. We allow
singular measures.

\begin{lemma}[From measures to placements]\label{lem:give}
Suppose finitely many prescribed intervals in each family and residue
cover every cell in the copies of the square, except possibly cells
whose labels include one of finitely many endpoint values. If a
measure of mass $M$ realises the prescription, then
$\limsup_n\gamma(n)/n\le M/2$. Any prescribed parity of axes can be
kept occupied in the resulting placements.
\end{lemma}

The proof in \cref{sec:finite} first spreads the measure over small
squares of cells and then rounds the resulting weights. Two distinct lines meet in at most one cell.
This makes it possible to round with a loss of $o(n)$ queens while
keeping every prescribed line occupied.

\subsection{The choice of intervals}

We describe the pattern with parameters $q,b,S$ before fixing their
values in \cref{sec:number}. Set
\[
  D=2-S,\qquad a_L=2-2q-b,\qquad
  h_x=q,\quad h_y=q(S-1),\quad h_s=qS,\quad h_d=qD.
\]
To indicate the proportions, $q\simeq0.000915$, $b\simeq0.422763$,
$S\simeq1.593416$ and $a_L\simeq1.575407$.
Use modulus four. Prescribe all odd axes, and on the even axes
prescribe
\begin{equation}\label{eq:strips}
  -1\le x\le -1+2q,\qquad
  y\in[-1,-1+qS]\cup[1-qD,1] .
\end{equation}
The two axes are separate prescriptions. For the diagonals prescribe
the following intervals.
\begin{center}
\begin{tabular}{@{}ccc@{}}
\toprule
Residue modulo four & Sum & Difference\\
\midrule
$0$ & $|s-h_s|\le b$ & $|d-h_d|\le a_L$\\
$2$ & $|s-h_s|\le a_L$ & $|d-h_d|\le b$\\
\bottomrule
\end{tabular}
\end{center}
A cell missed by the axes has even residues on both axes. Hence the
two diagonal residues coincide and belong to $\{0,2\}$. By
\eqref{eq:circle}, the sum of the two left sides in the relevant row
is at most $2-2q=a_L+b$. This proves coverage.

\begin{proposition}[Realisation]\label{prop:realise}
The prescription above is realised by a measure of mass $1+q$.
There is no excess in either axis projection. Each prescribed
diagonal receives exactly its prescribed density.
\end{proposition}

Here is the mass accounting behind the construction. Call an interval
of radius $a_L$ long and an interval of radius $b$ short. An odd pair
of axes can supply two long or two short labels. An even pair can
supply one of each. We put the entire even mass $q$ near the corners
specified by \eqref{eq:strips}, where it supplies just one prescribed
short label. Some odd pairs also supply just one short label. In each
short interval we distinguish a subinterval of length $8q$ near zero.
We use the following masses.
\begin{center}
\begin{tabular}{@{}llc@{}}
\toprule
Axis parities & Prescribed diagonal labels supplied & Mass\\
\midrule
odd, odd & two long & $a_L/2$\\
odd, odd & two short, outside the two subintervals & $b/2-2q$\\
odd, odd & a single short label in a subinterval & $3q$\\
even, even & a single short label in a subinterval & $q$\\
\bottomrule
\end{tabular}
\end{center}
The two subintervals require mass $4q$ altogether. Their centres
are determined by matching the weights at their endpoints. Giving
one diagonal per queen in this part allows us to displace the intervals
and still match first moments. In particular it matters that the
even strip on the first axis is all at one end.

To see the constraint on the remaining mass, consider a region where
one wants to prescribe the four marginal distributions of $x,y,s,d$.
Besides the mass and first moment equations there is the identity
\begin{equation}\label{eq:parallelogram}
                    s^2+d^2=2x^2+2y^2 .
\end{equation}
In our construction several such regions share the same line intervals.
The moment equations are then sums over regions. In general they are
only necessary. For the particular intervals here, we first match the
moments on subdivisions using positive linear combinations of uniform
rectangle measures. A reserved rectangle then allows a correction of a
single marginal, preserving the other three. This proves sufficiency
at the required parameters. The construction on the two subintervals,
the moment equations and the transport argument appear in
\cref{sec:number,sec:realisation}. A useful feature of the construction is that
the total demand on each axis already uses the whole mass budget.
For the first axis the odd labels require mass one and the even
interval has density $1/2$ and length $2q$. For the second axis the
two even intervals together have the same length. Each diagonal
family requires only $(a_L+b)/2=1-q$. The deficit of $2q$ in each
family accounts for the mass $4q$ in the
last two rows of the table.

\section{Where the equations come from}\label{sec:number}

How should one choose the three numbers $q,b,S$ in \cref{sec:design}?
Coverage alone gives little guidance. Varying $b$, for example,
merely transfers length from a long interval to a short one. We
need a single placement that occupies all these lines. We look
for a distribution of queens and a choice of line weights for
which both counts in \cref{sec:roadmap} give the same total.

Start with the mass table in \cref{sec:design}. Remove the mass $4q$
that supplies one prescribed diagonal per queen. Each remaining queen
has four prescribed labels. The distribution of any one of these
labels constrains the other three. We first describe the equations
for these distributions. We then explain how to choose the mass
removed at the first step and how the weights determine the ends
of the intervals.

\subsection{Which four labels can occur together?}\label{sec:pattern}

Cut each odd axis into a central interval, a short interval on either
side called \emph{special}, and the rest, called \emph{high}. On each
long diagonal interval mark two \emph{middle} intervals. They leave
an inner part between them and an outer part on either side. Each
short diagonal interval has already lost the subinterval of length
$8q$ used in the first step. We use the following combinations.
\begin{center}
\begin{tabular}{@{}llll@{}}
\toprule
Group & Axes & Diagonals & Combinations\\
\midrule
$\mathcal H$ & high, high & one outer, one inner & four\\
$\mathcal L$ & central, central & both short & one\\
$\mathcal L$ & special, central in either order & both middle & four\\
\bottomrule
\end{tabular}
\end{center}
For example, high coordinates of equal sign give an outer sum and
an inner difference. With a special first coordinate and a central
second coordinate, both middle labels have the sign of the first
coordinate. \Cref{sec:channels} lists the nine combinations with signs.

The cuts are unknown. We locate them by requiring the line weights
on adjacent pieces to agree there. Quadratic weights are natural
because of \eqref{eq:parallelogram}. For instance, subtracting
$r x^2$ and $r y^2$ on the two axes and adding $r s^2/2$ and
$r d^2/2$ on the diagonals preserves the sum at every cell.
Translating the centres preserves the cancellation if the diagonal
centres are the sum and difference of the axis centres.
\Cref{sec:constructionweights} gives the polynomials for the three
rows of the table. The choice of their coefficients determines the
cuts, hence all interval lengths.

\subsection{Seventeen conditions on the four projections}\label{sec:balances}

A label in this calculation means a piece of a line family, with
its side specified when needed. Write $\mu_L$ for its prescribed
distribution after the removal above, and put
\[
  M_k(L)=\int z^k\,\dd\mu_L(z),\qquad
  M_{\rm abs}(L)=\int |z|\,\dd\mu_L(z).
\]
Extend this notation to a collection of labels by addition. A line
in the following calculation has density $1/2$ on an odd axis and
$1/4$ on a prescribed diagonal residue, before the removal.

\paragraph*{Nine mass equations.}
In $\mathcal H$ each outer label occurs in just one combination.
Its mass fixes the mass of that combination. In $\mathcal L$ use the
short sum and the four special axes in the same way. All nine masses
are now known. At every remaining label the prescribed mass must equal
the sum over the combinations that use it.

Write $K=b/2-2q$ and $V=a_L/2$ for the remaining short mass and the
long mass in either direction. Denote the central axis masses by
$X_c,Y_c$. In each group use $X_\pm,Y_\pm$ for its signed axis masses
and $S_\pm,D_\pm$ for its signed sum and difference masses.
Thus in $\mathcal L$ these refer to special axes and middle diagonals,
and in $\mathcal H$ to high axes and outer diagonals. The equations
we retain, with $\varepsilon=\pm1$, are
\begin{equation}\label{eq:rawmass}
\begin{aligned}
 \mathcal L\quad &X_c=K+Y_-+Y_+,& Y_c&=K+X_-+X_+,\\
                 &S_\varepsilon=X_\varepsilon+Y_\varepsilon,&
                       D_\varepsilon&=X_\varepsilon+Y_{-\varepsilon},\\
 \mathcal H\quad &X_\varepsilon=S_\varepsilon+D_\varepsilon,&
                       Y_-&=S_-+D_+ .
\end{aligned}
\end{equation}
For instance, a positive middle difference comes from a positive
special first coordinate or a negative special second coordinate.

There are six more labels than combinations in $\mathcal H$ and
seven more in $\mathcal L$. Four of the thirteen checks follow from
the prescribed totals. The short difference already has mass $K$,
and each axis has mass $1-3q=K+V$.

If the four special masses sum to $M$, then \eqref{eq:rawmass}
allocates $K+M$ to each axis and $M$ to each middle diagonal family
in $\mathcal L$. Thus $\mathcal H$ has $V-M$ on each axis.
The two equations for its first axis give this same total for its
four combinations, so the positive side of the second axis has the
correct mass as well. In either diagonal direction the outer masses
are already correct. Subtraction from $V-M$ gives the two inner
masses. This accounts for the other three automatic checks.

\paragraph*{Six first moments.}
In each group separately, write $x,y,s,d$ for the collections of
labels in the four directions. Integrate $s=x+y$ and $d=x-y$ to get
\begin{equation}\label{eq:rawfirst}
 M_1(s)=M_1(x)+M_1(y),\qquad M_1(d)=M_1(x)-M_1(y).
\end{equation}
These give four equations. The fixed signs give two more equations.
\begin{equation}\label{eq:rawabsolute}
\begin{aligned}
 \mathcal H:\quad M_{\rm abs}(\text{outer diagonals})
     &= M_{\rm abs}(\text{high axes}),\\
 \mathcal L:\quad M_{\rm abs}(\text{middle diagonals})
     &=2M_{\rm abs}(\text{special axes}).
\end{aligned}
\end{equation}
In the first row the magnitude of the outer label is $|x|+|y|$.
In the second, the central coordinate cancels when the two
magnitudes are added. A central pair contributes zero to both sides.

\paragraph*{Two second moments.}
Integrating \eqref{eq:parallelogram} in each group gives
\begin{equation}\label{eq:rawsecond}
       M_2(s)+M_2(d)=2M_2(x)+2M_2(y).
\end{equation}
This completes the $9+6+2$ tests. \Cref{sec:moments} checks that
they account for every identity of degree at most two on these
prescribed distributions. The existence of positive measures with
these projections is a separate step in \cref{sec:realisation}.

\subsection{Seven conditions on the mass that uses one diagonal}\label{sec:seven}

Return to the two subintervals of length $8q$. A queen supplying a
sum near zero can have its two axis coordinates near $-m$ and $m$.
A queen supplying a difference near zero can have both near $-m$.
We also use the even strips near the boundary. The five possible
pairs in our construction are given in \eqref{eq:edges}.

Consider a sum $v=u_1+u_2$ in local coordinates. If the two axis
costs are convex, a split minimises $K_1(u_1)+K_2(u_2)$ when the
two graphs have a common supporting slope. Indeed the supporting
lines bound the cost of any other split from below by the same
amount. We follow the two positions as this slope varies. A jump
leaves a whole interval of positions with the same slope. This
explains why a condition on an entire interval can become a single
equation at its end.

Three contacts with the original quadratic fix how these intervals
end. For an axis piece $Q$ let $X_Q(t)$ be the position at slope $t$
and $Y_Q(t)=\int_0^t X_Q(a')\,\dd a'$. A contact at $u$ means that
the supporting line $tu-Y_Q(t)$ has value $u^2/2$. Equivalently,
\begin{equation}\label{eq:rawcontact}
       t^2/2-Y_Q(t)=(u-t)^2/2 .
\end{equation}
The left side is an area, obtained by adding trapezoids. We impose
\eqref{eq:rawcontact} at the two negative ends on the odd axes near
$-m$ and at the final positive position on the second of these
pieces. Their coordinates are listed in \eqref{eq:threecontacts}.

The other four equations can be written without expanding any costs.
Let $L_s$ be the length of the sum subinterval in board coordinates.
At the jumps let $\mathcal A$ and $\mathcal D$ be the collections
of axis and diagonal intervals in local coordinates, using magnitudes.
Write $L(I)=\int_I z\,\dd z$. Finally, write $E_k^\pm$ for the
difference between the local and the quadratic weight at an end of
the short subinterval in direction $k$. Then
\begin{equation}\label{eq:rawfour}
 L_s=8q,\qquad
 2\sum_{I\in\mathcal A}L(I)=\sum_{I\in\mathcal D}L(I),\qquad
 E_1^-=E_1^+,\qquad E_2^-=E_2^+ .
\end{equation}
The difference subinterval has length $8q$ by construction. At the
jumps the two magnitudes add to the diagonal magnitude, with density
two on the axes and one on the diagonals. This gives the second
equation, expanded in \eqref{eq:jumpmom}. We fix the two heights
by matching at the positive ends. Thus the last two equations give
the matches at the negative ends, calculated in \eqref{eq:capmatch}.

\subsection{Two conditions from varying the intervals}\label{sec:twobalances}

We want the total weight of the prescription to have a minimum at
the chosen lengths and centres. There are two motions to consider
at fixed $q$. Write $b_k^\pm,o_k^\pm$ for the weights at the two
ends of the short and long intervals in direction $k$, respectively.
Increasing $b$ extends the short intervals and shortens the long
ones by the same amount at each end. The first balance is
\begin{equation}\label{eq:rawb}
             \sum_{k,\varepsilon} b_k^\varepsilon
                  =\sum_{k,\varepsilon} o_k^\varepsilon .
\end{equation}

The second motion increases $qS$ and decreases $qD$ by the same
amount. Put $D_k^{\rm end}=(b_k^++o_k^+)-(b_k^-+o_k^-)$.
On the second axis denote the weights at the moving ends of the
left and right strips by $W_L,W_R$. On the short difference
diagonal let $W_{\rm in},W_{\rm out}$ be the two one-sided
weights at the moving cut $-qS$. The inner piece grows there.
The second balance is
\begin{equation}\label{eq:raws}
       D_1^{\rm end}-D_2^{\rm end}
         +2(W_L-W_R)+W_{\rm in}-W_{\rm out}=0 .
\end{equation}
The factor two is the ratio of the axis and diagonal densities.
\Cref{sec:stationary} verifies both equations. The proof in
\cref{app:minimum} also accounts for the variation of the weights
themselves and bounds the quadratic terms.

\subsection{Reading the leading coefficient from two first moments}\label{sec:extract}

We have obtained $17+7+2=26$ equations. Before solving them, one
can already see where $C$ enters. Add \eqref{eq:rawfirst} for the
two groups. For a pair of numbers use the transformations
\[
    \hq v=(v_1+v_2,v_1-v_2),\qquad
    (a,b)^\vee=((a+b)/2,(a-b)/2).
\]
They convert axis moments to diagonal moments and back.

Write $H=(1,S-1)$. The diagonal centres are the entries of
$q\hq H$. Write $q\hq\eta$ for the centres of the two removed
subintervals. Each whole diagonal family has mass $1-q$, of which
$2q$ is removed. Thus the remaining diagonal first moments,
converted back to axis coordinates, are $q(1-q)H-2q^2\eta$.

On odd axis $i$ let $\mu_i^\pm$ be the measures removed near
$\pm m$. Define the scaled difference of their masses and their
total first moment about the two centres by
\[
 A_i=\frac{\mu_i^-(\R)-\mu_i^+(\R)}q,\qquad
 T_i=\frac1{q^2}\sum_{\varepsilon=\pm1}
               \int(z-\varepsilon m)\,\dd\mu_i^\varepsilon(z).
\]
The entire odd axis has first moment zero. Subtracting these
measures therefore leaves $qmA_i-q^2T_i$. Equating the two
expressions and dividing by $q$ gives
\begin{equation}\label{eq:mAB}
               mA+qB=H,\qquad B=H+2\eta-T .
\end{equation}
Taking the determinant with $A$ removes $m$. Hence
\begin{equation}\label{eq:leading}
       q=\frac{\det(A,H)}{\det(A,B)},\qquad C=\frac{1+q}{2}.
\end{equation}
All three vectors in the quotient can be computed from the local
distribution. This explains how the small mass removed at the start
can determine the cost of the entire placement.

\subsection{Which variables remain?}\label{sec:rawparameters}

The 26 scalar parameters before elimination are grouped below.
A pair of coordinates counts twice. We use $\alpha=(a,c)$ and
$\beta=(\beta_1,\beta_2)$, and write $\tau=(\tau_1,\tau_2)$.
\begin{center}
\begin{tabular}{@{}cll@{}}
\toprule
Count & Parameters & Role\\
\midrule
4 & $q,b,S,m$ & Widths and locations on the board\\
3 & $a,c,\delta$ & Local origins and the offset between two sums\\
7 & $\lambda,l_+,y,b_-,x,h,z_0$ & Positions and jumps at a common slope\\
5 & $p,N_0,\beta_1,\beta_2,\omega$ & Curvature, centres and a signed shift\\
7 & $\tau_1,\tau_2,Y_*,d_*,T_*,G_*,k_*$ & Heights of the quadratic pieces\\
\bottomrule
\end{tabular}
\end{center}
In the third row $x,y$ denote lengths. \Cref{sec:unreduced}
specifies how to evaluate the equations from this table.
We use the first moments in $\mathcal L$ and all but one of the
mass equations to choose the cuts.
The twelve entries in the last two rows can then be recovered from
the first fourteen and the three scalars $P,w,\omega$ defined in
\cref{sec:seventeen}. This gives 17 unknowns. The earlier count of 17
concerned equations on moments.

To reduce the number of unknowns from 17 to six, we use the three
contacts, the length and the moment at the jumps to remove five
local parameters. The total first moments give $m,q$. The two
joins on short diagonals give $b,P$. The two endpoint balances
then give $\omega,w$. The remaining equations are
listed here in the order used in \cref{app:number}.

\begin{center}
\begin{tabular}{@{}cl@{}}
\toprule
Equation in \eqref{eq:six} & Remaining condition\\
\midrule
$F_1$ & The middle and special intervals agree in mass.\\
$F_2$ & Absolute first moments agree in $\mathcal H$.\\
$F_3$ & Second moments agree in $\mathcal L$.\\
$F_4$ & Second moments agree in the two groups together.\\
$F_5,F_6$ & The quadratic pieces have consistent heights at the cuts.\\
\bottomrule
\end{tabular}
\end{center}
Only six local lengths or slope differences
$\xx=(\lambda,z,\rho,R,x,y)$ are left. \Cref{lem:root} isolates one
solution in the stated box. We need one such solution giving a
construction and a matching lower bound. We make no uniqueness
claim for all possible ways of choosing the cuts.

\section{Realising the prescription}\label{sec:realisation}

We now prove \cref{prop:realise}. Evaluate all parameters at the
isolated root $\xx_*$ of \cref{lem:root}. We must realise the
proposed projections by nonnegative measures. The proof uses the
same division into one and two prescribed diagonals as the
equations in \cref{sec:number}.

\subsection{Supplying a single diagonal}

The four small intervals on the odd axes are denoted by
$\Aq,\Bq$ near $-m,m$ on the first axis and $\Cq,\Dq$ near
$-m,m$ on the second. Use $\Eq$ for the left strip on the even
first axis and $\Fq,\Gq$ for the left and right strips on the even
second axis. Measure positions $u$ on an axis and $v$ on a diagonal
in units of $q\sigma$ about the origins in \cref{sec:localmain},
reversing the direction on $\Fq$. The resulting sums and differences
are especially simple.
Scale the local measure by $4/(q\sigma)$, so an axis can supply
density two, and a short diagonal needs density one. There are five
ways in which we will supply that density. Call them
\begin{equation}\label{eq:edges}
 \begin{array}{c|ccc|cc}
     &U&V_0&W_0&R_0&J\\ \hline
 \text{family}&s&s&s&d&d\\
 v&u_{\Aq}+u_{\Dq}&u_{\Bq}+u_{\Cq}&u_{\Eq}+u_{\Gq}
   &u_{\Aq}-u_{\Cq}&u_{\Eq}+u_{\Fq}
 \end{array}
\end{equation}
The subscripts distinguish these names from previously defined
constants. In an odd pair the unused label has magnitude close to
$2m>b$, and in an even pair it has magnitude close to $2>a_L$.
More precisely the errors from $2m$ and $2$ are both below $0.01$,
by the endpoints in \cref{sec:positions}. Each pair can be lifted to residues modulo
four. Split the mass equally over the two choices of residues of the
given parity that put the used label in its short residue. Each
coordinate then has half its mass in each of the two allowed residues.

\begin{lemma}\label{lem:local}
There is a nonnegative measure on the five types in \eqref{eq:edges}
supplying both subintervals of length $8q$ at unit local density,
with axis densities as in \cref{tab:arms} on
the four odd axes and density two on the three even axes. Its odd
and even parts have board masses $3q$ and $q$ respectively.

There are convex costs $K_Q(u)$ for the seven axes and functions
$P_s(v),P_d(v)$ such that in each column of \eqref{eq:edges}
\begin{equation}\label{eq:localdual}
 P_{\rm family}(v)\le K_{Q_1}(u_{Q_1})+K_{Q_2}(u_{Q_2})
                         +\delta\ind_{\{V_0\}} .
\end{equation}
This holds on the whole real line for the odd coordinates and on
the specified intervals for the even ones. Equality holds on the
chosen measure. For each odd name $Q$,
$K_Q(u)\ge u^2/2$, with equality wherever its supplied axis density
is strictly less than two, up to endpoints of the density intervals.
\end{lemma}

The proof of \cref{lem:local} is in \cref{app:local}. Its guiding
principle is easiest to see on the first column of \eqref{eq:edges}.
For two convex costs $K_1,K_2$, a lower bound for
$K_1(u_1)+K_2(u_2)$ when $u_1+u_2=v$ is
\[
           tv-K_1^*(t)-K_2^*(t),\qquad
           K^*(t)=\sup_u(tu-K(u)).
\]
Equality holds when $t$ is a common supporting slope. We may
therefore construct a measure on equality pairs by giving the two
positions as functions of $t$. If they move at speeds $r_1,r_2>0$,
unit density on their sum produces axis densities
$(r_1+r_2)/r_1$ and $(r_1+r_2)/r_2$. With several ways of making the
same sum we divide its unit density between them. The requirement
that no axis receive more than two determines where this division
has to change. A jump of either position at a fixed slope leaves
an interval to fill. This explains the two small problems with
three projections in \cref{sec:splitjump}. The costs will be used
a second time in the lower bound.

\subsection{Two four-projection problems}\label{sec:channels}

Write $[c\pm a]$ for $[c-a,c+a]$. The following intervals have
density $1/2$ on the odd axes and $1/4$ on the appropriate diagonal
residues. A long label has residue $2$ for the sum and $0$ for the
difference. A short label has the other even residue. Use $i=1,2$ for
axes and $k=1,2$ for diagonals in the order sum, difference.

\begin{itemize}
\item On axis $i$ take a central interval $[q\ell_i\pm u_i]$
and two further intervals $[\varepsilon V+qt_i\pm v_i]$,
$\varepsilon=\pm1$, called special. The remaining part of $[-1,1]$
on side $\varepsilon$ is called high. Subtract the density used by
\cref{lem:local} on this high part. Thus the subtracted moments of
orders zero to two are those of the corresponding row of
\cref{tab:arms}, measured as in \eqref{eq:armM}, transformed by
$z\mapsto\varepsilon m+qz$ and multiplied by $q/4$.
\item In the long interval $[q\hq H_k\pm 2V]$ take two middle
intervals $[\varepsilon V+q\hq j_k\pm w]$. Call the part between
them inner, and the two remaining parts outer.
\item In the short interval $[q\hq H_k\pm b]$ remove
$[q\hq\eta_k\pm4q]$, already supplied by \cref{lem:local}.
\end{itemize}
Here $\hq H_k$ means the $k$th coordinate of $\hq H$.
For the order and containment assertions use the refined box
$\BB_1$ of \cref{sec:arithmetic}. Here are bounds for the magnitudes of the successive
transition points, valid on both sides and in both families.
\[
\begin{array}{c|ccc}
\text{axis}&(.269,.272)&(.756,.759)&(.817,.820)\\
\text{long diagonal}&(.665,.668)&(.908,.911)&(1.573,1.578)
\end{array}
\]
Also $0.661<m<0.662$, $0.198<P<0.200$, $0.787<V<0.789$,
$0.121<w<0.122$, $0.030<v_i<0.031$ and $0.270<u_i<0.271$.
Every local odd distribution lies within $3q$ of its centre
$\varepsilon m$. All subtractions thus leave nonnegative densities.

Use the following two lists of labels, numbered from zero. A signed
subscript always denotes a side, even for a label consisting of more
than one interval.
\begin{center}\small
\begin{tabular}{@{}c|cccccccccccc@{}}
   &0&1&2&3&4&5&6&7&8&9&10&11\\ \hline
$\mathcal H$&$x_-$&$x_+$&$y_-$&$y_+$&$s_-$&$s_+$&$d_-$&$d_+$&
  $s_I$&$d_I$&&\\
$\mathcal L$&$x$&$y$&$x_-$&$x_+$&$y_-$&$y_+$&$s$&$d$&
  $s_-$&$s_+$&$d_-$&$d_+$
\end{tabular}
\end{center}
For $\mathcal H$ the axes are high, the signed diagonals are outer
and $I$ denotes inner. For $\mathcal L$ the unsigned axes are central,
the signed axes special, the unsigned diagonals short after removal
and the signed ones middle. The symbols $s_\pm,d_\pm$ in this list
are labels, unrelated to the local magnitudes in \eqref{eq:endgaps}.

A measure on a region with a given quadruple $(a,b',c',d')$
contributes its $x,y,x+y,x-y$ projections to these four labels in order.
We use precisely the following quadruples.
\begin{equation}\label{eq:channels}
\begin{aligned}
 \mathcal H:\ & (0,2,4,9),\ (0,3,8,6),\ (1,2,8,7),\ (1,3,5,9),\\
 \mathcal L:\ & (0,1,6,7),\ (2,1,8,10),\ (3,1,9,11),\\
              & (0,4,8,11),\ (0,5,9,10).
\end{aligned}
\end{equation}
The group $\mathcal H$ uses two long labels. In
$\mathcal L$ only the first quadruple uses short labels, and it
uses two. For long pairs take equal odd residues of the axes,
splitting equally between $(1,1)$ and $(3,3)$ modulo four. For short
pairs use $(1,3),(3,1)$, again with equal shares. Thus each axis
density divides equally between its two residues and the two diagonal
residues are correct simultaneously.

\subsection{Why the moment list is complete}\label{sec:moments}

The equations in \cref{sec:balances} account for all linear
relations among moments of degree at most two on the nine
quadruples. For this check we can work with signed measures. To see completeness, for degree $k=0,1,2$
form a matrix with one column per label and $k+1$ rows for each
quadruple. In row $a=0,\ldots,k$ put the four entries
\[
  \ind_{a=0},\quad\ind_{a=k},\quad
  \binom{k}{a},\quad(-1)^a\binom{k}{a}
\]
in its four columns and zeros elsewhere. These are the coefficients of
$x^{k-a}y^a$. Hence the kernel consists precisely of the identities
of degree $k$. The ranks in order are $(4,7,9)$ and $(5,9,11)$.
For a short integer check, scan the columns in order, at each column
moving the first nonzero remaining entry to the top of the remaining
rows, and cancel entries below it by multiplying by the pivot before
subtracting a multiple of the pivot row. Counting pivots gives the
three ranks. Before using the totals, the mass relations are independent by their
six or seven distinguished labels. The three first moment relations
are independent since the two aggregate relations involve the
unsigned diagonal labels separately and the absolute one involves
neither. The second moment relation is nonzero. This gives
$6+3+1=10$ and $7+3+1=11$ independent identities. The four automatic mass checks in \cref{sec:balances}
come from the prescribed totals, so the count for the interval
parameters drops from 21 to 17. \Cref{lem:moments} verifies all
these conditions at the root.

\subsection{From moments to measures}\label{sec:repair}

A moment calculation by itself cannot guarantee a positive solution.
The following local argument explains why we can use a finite
calculation to settle this issue. We first match the moments on
each of finitely many intervals. We reserve rectangles of positive
mass in which to change the remaining errors in density. Each
correction changes just one projection.
Work in a pair of direct coordinates $u,v$. For a quadruple the two
other coordinates are constant nonzero multiples of $u+v,u-v$, up to
permutation. For a triple the other coordinate is $-u-v$.
Take a rectangle $I\times J$ of widths $h,l$ in these coordinates,
with a uniform measure of mass $\lambda$ on it. Put
\begin{equation}\label{eq:capacity}
 R(h,l)=
 \begin{cases}
  1/\big(h(9/4+27h^2/(4l^2))\big)&\text{for four projections},\\
  1/\big(h(2+2h/l)\big)&\text{for three projections}.
 \end{cases}
\end{equation}

\begin{lemma}\label{lem:repair}
Let $f$ be a bounded measurable function on $I$ whose moments of degrees
$0,\ldots,p-1$ vanish, where $p=3$ for four projections and $p=2$
for three. If $\|f\|_\infty\le\lambda R(h,l)$, we may replace the
uniform measure by a nonnegative measure on the rectangle so as to
add $f$ to the first marginal density and preserve all others.
\end{lemma}
The reason that three moments suffice can be seen directly. Take
a third primitive of $f$ that vanishes to the left of $I$. It and
its first two derivatives vanish to the right as well. Multiply it
by a smooth density in the other coordinate. Differentiating once
along each of the other three line directions gives a correction
whose integral on every such line is zero. Integrating out the
second coordinate leaves the third derivative in the first
coordinate, which is $f$. \Cref{sec:repairproof} carries this out
with an explicit bound to preserve positivity. A separate reserve
for each interval makes the corrections independent.

\begin{proof}[Proof of \cref{prop:realise}]
Apply \cref{lem:repair} on each reserved rectangle in the two
systems of \eqref{eq:channels}. More precisely, on each interval
let $f$ be the target density minus that supplied by the initial
rectangles. The finite moment equations of \cref{sec:rectred}
make the first three moments of $f$ zero. The inequalities proved
in \cref{app:transport} ensure $\|f\|_\infty\le\lambda R(h,l)$
for its reserve. Thus \cref{lem:positive} gives both systems
with exact nonnegative marginals. The same argument with two
moments suffices for the three-projection parts of \cref{lem:local}.

The two systems of quadruples have total mass $1-3q$ by summing
their $x$ projections. Add the mass $3q+q$ of \cref{lem:local}.
Split each measure between the two indicated residue pairs as
described after \eqref{eq:edges} and \eqref{eq:channels}. Every
prescribed axis and diagonal then has exactly its specified
density. The total mass is $1+q$.
\end{proof}

\section{From a measure to a finite placement}\label{sec:finite}

We prove \cref{lem:give} without a regularity assumption on the
measure. The first step is to spread the mass of each point over
a square of cells. Provided this square is large enough, the weight
of an individual cell will be small. Provided it is small compared
with the board, the spreading leaves nearly all of each prescribed
line covered. For the second step we use the following rounding
lemma.

We use a hypergraph description. Its vertices are the labels to be
occupied. An available edge is a set of vertices we can cover in one
operation. Multiple copies and subsets of an available edge can be
used in an intermediate problem since covering any one of these
costs at most one operation. Write $a_+=\max(a,0)$.

\begin{lemma}\label{lem:round}
Let $V$ be a finite vertex set, and suppose every vertex belongs to
some available edge. Give edges of size at most four nonnegative
weights $p_e$ with total $P$. Write
\[
 d_v=\sum_{e\ni v}p_e,\qquad d_{vw}=\sum_{e\supset\{v,w\}}p_e.
\]
For $\epsilon>0$ put $a=\min(\epsilon/8,1)$. If
$d_{vw}\le(a^2/64)^{16}$ for distinct vertices, then $V$ can be
covered by at most
\[
             P+\sum_{v\in V}(1-d_v)_++\epsilon |V|
\]
available edges.
\end{lemma}
The estimate is useful because a cell meets at most four lines
and distinct lines meet in at most one cell. The sum of the
deficits can be small even if some individual lines have no
fractional coverage at all. The proof in \cref{app:round} selects
one edge at a time, keeping all vertex selection probabilities
equal and bounding the cost of the resulting fluctuations.

\subsection{Discretisation without a density hypothesis}

\begin{proof}[Proof of \cref{lem:give}]
Fix the modulus $r_0$ and put $m_0=\lfloor N^{2/3}\rfloor$,
$R=N-r_0(m_0+1)$ on a board of side $2N+1$, with $N$ large enough
that $R>0$. Multiply the realising measure by $R$.
For $(x,y)$ in the copy $(i,j)$ round $Rx,Ry$ down to the largest
integers $u,v$ in the respective residues. Add $r_0 I,r_0 J$ to
these integers, where $I,J$ are independent uniform integers in
$[-m_0,m_0]$. The resulting cells are all on the board. Let $p_z$
be the mass assigned to cell $z$, averaged over these additions.
Then
\[
     \sum_z p_z=RM,\qquad \max_z p_z\le\frac{RM}{(2m_0+1)^2}=o(1).
\]

Prescribe the lines whose labels after division by $N$ and reduction
modulo $r_0$ belong to the given intervals and residues. Add also
the possible exceptional lines at the finitely many endpoints.
On each prescribed line other than $O_{r_0}(m_0+1)$ lines per
interval we claim
\begin{equation}\label{eq:deck}
              \sum_{z\text{ on the line}}p_z\ge
                          \frac{2m_0-4}{2m_0+1}.
\end{equation}
In fact let $\ell$ be its integer label and $[a,b]$ the interval.
Require $\ell$ to be at least $2r_0(m_0+1)$ inside both ends of
$[Ra,Rb]$. Moving from $N$ to $R$ and deleting these end portions
excludes only the stated number of lines, as $|a|,|b|\le2$.
In the linear form choose a coordinate having coefficient one and
fix the random addition in the other coordinate. Denote the latter's
contribution by $c$, of absolute value at most $r_0m_0$. Consider all
points in the matching residue of the given linear form with
\[
               |R L_k(x,y)-(\ell-c)|\le r_0(m_0-2).
\]
The corresponding interval is contained in $[a,b]$. By the projection
hypothesis these points have mass at least $2(m_0-2)$ after multiplying
by $R$. Rounding down changes $R L_k$ by less than $2r_0$, and the
residue is correct. Thus precisely one allowed value of the remaining
addition hits the line for each such point. Averaging proves
\eqref{eq:deck}. This argument also applies if the original measure
is concentrated on curves.

There are $O(N)$ lines in all, so their total deficit
$\sum_\ell(1-\sum_{z\in\ell}p_z)_+$ is $o(N)$. Use the prescribed
lines as vertices and the cells with their incident prescribed lines
as available edges. Two distinct vertices have pair degree at most
$\max_z p_z$ since two lines meet in at most one cell.
\Cref{lem:round}, first for fixed $\epsilon$ and then as
$\epsilon\downarrow0$, gives $NM+o(N)$ queens occupying all the
prescribed lines. These queens dominate every cell by the coverage
assumption. The argument keeps every prescribed parity of axes.
An added row and column can be covered by placing one more queen
at their intersection, preserving the parity condition. Division by
the side length proves the lemma.
\end{proof}

\begin{corollary}\label{cor:upper}
For every $\varepsilon>0$ and all sufficiently large $n$, there is
a dominating placement of fewer than $(C+\varepsilon)n$ queens.
\end{corollary}
\begin{proof}
Apply \cref{lem:give} with modulus four to \cref{prop:realise}.
By the coverage argument of \cref{sec:design}, its mass $1+q$
gives upper coefficient $(1+q)/2=C$.
\end{proof}

\section{Why a small placement occupies a parity on each axis}
\label{sec:parity}

We now turn to the lower bound. The first step is the finite assertion
of \cref{thm:parity}. For a board of side $2J$ write $A^0,B^0$ for
the sets of empty columns and rows, and $U^0,V^0$ for the sets of
occupied sum and difference labels. Domination is equivalent to
\begin{equation}\label{eq:finitecover}
 x\in A^0,\ y\in B^0\quad\Longrightarrow\quad
 x+y\in U^0\ \ \text{or}\ \ x-y\in V^0.
\end{equation}
All four sets are sets of integers. In this section and
\cref{app:transfer,app:fold,app:corners} put
$e=0.000916$ and $\tau=10^{-6}$.

\subsection{Looking at distances by reducing the labels modulo a period}

Counting the intersections of the empty axes on the perimeter gives
$\#A^0+\#B^0\le\#U^0+\#V^0+2$ if both axis sets are nonempty.
Indeed if both have at least two elements there are
$2\#A^0+2\#B^0-4$ such intersections and each diagonal covers at most
two. If one set is a singleton, each diagonal covers at most one.
The same small additive loss persists in an odd prime field without
any perimeter.

\begin{lemma}\label{lem:prime}
In the field of odd prime order $p$, suppose $E,F$ are nonempty,
$U,V$ are proper subsets and every $(x,y)\in E\times F$ satisfies
$x+y\in U$ or $x-y\in V$. Then
\[
                     |U|+|V|\ge |E|+|F|-2 .
\]
\end{lemma}
\begin{proof}
Put $u=|U|$, $v=|V|$, $m=u+v$ and
$c_k=[z^k](1+z)^u(1-z)^v$. Differentiation gives
\[
       (k+1)c_{k+1}=(u-v)c_k+(k-1-m)c_{k-1}.
\]
In the range $\max(0,m-p+1)\le k\le\min(m,p-1)$ at least one
coefficient is nonzero. Indeed the change of variables
$(x,y)\mapsto(x+y,x-y)$ induces an automorphism modulo $(x^p,y^p)$
by the Frobenius identity and invertibility. It takes the nonzero
monomial $x^uy^v$ to a form whose surviving coefficients are just
those in this range. Two consecutive coefficients in the range
cannot both vanish, since the recurrence propagates the zeros both
ways. The coefficient $k-1-m$ is invertible when continuing to the
left within the range, and $k+1$ when continuing to the right.

If the claimed bound fails, the subrange
\[
          \max(0,m-|E|+1)\le k\le\min(m,|F|-1)
\]
either contains consecutive indices or includes $0$ or $m$.
Since the two extreme coefficients are nonzero, we can choose
$k$ in it with $c_k\ne0$. But
\[
            \prod_{\alpha\in U}(x+y-\alpha)
            \prod_{\beta\in V}(x-y-\beta)
\]
vanishes on a grid in $E\times F$ of size $(m-k+1)\times(k+1)$.
Its coefficient of $x^{m-k}y^k$ is $c_k$. Applying the leading
coefficient functional of Lagrange interpolation on each axis gives
zero for this coefficient. Indeed every other monomial of total
degree at most $m$ is killed by one of the two functionals.
This is the grid argument of the combinatorial Nullstellensatz
\cite{Alon}, and gives a contradiction.
\end{proof}

Here is how this estimate detects distances. Let $E,F,U,V$ be any
integer sets satisfying \eqref{eq:finitecover} in place of
$A^0,B^0,U^0,V^0$, with $E,F$ nonempty. For a positive integer $t$
write
\[
 f_t(Z)=\#(Z\bmod t),\qquad o_t(Z)=\#(Z\cap(Z+t)).
\]
In each class containing $k>0$ labels, at most $k-1$ pairs are
at distance $t$. Thus $o_t(Z)\le\#Z-f_t(Z)$. For an odd prime $t$
at which the images of both diagonal sets are proper, \cref{lem:prime}
now gives
\begin{equation}\label{eq:overlap}
 o_t(U)+o_t(V)\le
 \#U+\#V-\#E-\#F+(\#E-f_t(E))+(\#F-f_t(F))+2 .
\end{equation}
If both axes have diameter less than $t$, the two bracketed losses
are zero. Large diagonal distances must then be rare when the
perimeter count is nearly tight.

An estimate at primes alone would be insufficient, since we need to
sum over intervals of distances. We prove in \cref{app:transfer} that
after separating the labels by a suitable even modulus, almost all
periods can be used, with a small explicit error. We also choose
actual endpoints of the empty sets so that we can use their
distances as periods. We next describe the resulting sets and the
two estimates on them needed in the proof.

\subsection{The four sets in a pair of residue classes}

There are fixed positive integers $T,H_*$ specified in
\cref{app:transfer}. Take $J\ge H_*$ divisible by $T$ and let $P$
be a dominating placement on $[-J,J)^2\cap\Z^2$ satisfying
\begin{equation}\label{eq:force}
                       \#P+T\le(1+e)J .
\end{equation}
Write $M=\#P/J$. For the even divisor $q_0\mid T$ chosen in
\cref{app:transfer} put $N=J/q_0$ and $\kappa=1/N\le10^{-45}$.
The \emph{layer} of $Z^0$ at $i\bmod q_0$ is
$Z_i=\{x:q_0x+i\in Z^0\}$, using least nonnegative residues.
For $i,j$ fixed take
\[
                       A_i,\quad B_j,\quad U_{i+j},\quad V_{i-j}.
\]
In these layers a cell at $(x,y)$ has integer diagonal labels
\begin{equation}\label{eq:carries}
 u=x+y+\alpha,\qquad v=x-y+\beta,\qquad
 \alpha=\floor{(i+j)/q_0},\quad\beta=\floor{(i-j)/q_0}.
\end{equation}
For an integral over a layer, replace each integer $x$ by its interval
$[\kappa x,\kappa(x+1))$ with midpoint $\widehat x$.
Thus an axis layer lies in $[-1,1]$ and a diagonal layer in $[-2,2]$.
This device evaluates lengths and moments. The cover
\eqref{eq:finitecover} will only be used at integer labels.

Give each queen mass $1/J$ and retain all four labels and residues
in this measure $\nu$. Averages $\E$ over $i,j$ are uniform. Write
$a_i,b_j,s_k,d_k$ for the lengths of the four layers and bars for
averages. Each occupied label represents at least one queen, so
\begin{equation}\label{eq:massfour}
 \bar a,\bar b\ge2-M,\qquad \bar s,\bar d\le M .
\end{equation}
In particular both empty axis sets are nonempty. Say that a set is
mixed if it contains labels of both parities.

\begin{lemma}[Balance]\label{lem:balance}
If either empty axis set is mixed, both are mixed, $M\ge1-\kappa$,
and for all residues
\begin{equation}\label{eq:uniform}
 a_i+b_j\le s_{i+j}+d_{i-j}+2\kappa,\qquad
 a_i,b_j\le1+3e,\qquad s_k,d_k\ge1-5e-\kappa .
\end{equation}
\end{lemma}

The proof in \cref{app:fold} uses the perimeter count at three
moduli, $1,2,q_0$. The difficulty is that this count applies to
a pair of classes only when each contains an empty axis. We control
the missing classes by showing that near equality makes the
supports nearly invariant under many reflections.

From now on suppose both sets are mixed. The choice in
\cref{app:transfer} marks certain layers as regular. The probability
that any of the four layers in a random pair is irregular is at most
$\tau$. Trim each empty axis layer as there, deleting length at most
$\tau$ once per layer. Call the trimmed layers $E,F$ and the unchanged
diagonal layers $U,V$. Write $a_0,b_0,s_0,d_0'$ for their lengths and put
\begin{equation}\label{eq:pz}
        p_0=s_0+d_0'-a_0-b_0,\qquad z_0=2+6e-a_0-b_0 .
\end{equation}
These symbols are local to the parity proof. In particular
$p_0\ge-2\kappa$ and $|a_0-b_0|\le z_0\le p_0+16e+2\kappa$.
Let $\rho_D=2M-\bar s-\bar d\ge0$. By \eqref{eq:massfour},
\begin{equation}\label{eq:avgpz}
 \E z_0\le8e+2\tau,\qquad \E p_0\le4e-\rho_D+2\tau .
\end{equation}

\subsection{A moment that rules out mixed parities}

Let $c_E$ be the midpoint of the hull of the intervals of $E$,
and put $X_E=1-\diam(E)/2$. Use the following correction to the
absolute first moment:
\[
 l_E=\int_E\sgn(x-c_E)\dd x,\qquad
 \mathcal R_E=X_E^2+X_E|l_E|+l_E^2/8 .
\]
For an empty layer put $c_E=l_E=\mathcal R_E=0$. Define the same
quantities for $F$. Our test is
\begin{equation}\label{eq:foldW}
 \begin{aligned}
 Z={}&\mathcal R_E+\mathcal R_F+
       \int_E|x-c_E|\dd x+\int_F|y-c_F|\dd y\\
    &+\int_U|u-c_E-c_F|\dd u+\int_V|v-c_E+c_F|\dd v .
 \end{aligned}
\end{equation}
It favours diagonal labels far from the centres. The corrections
allow comparison with a common centre across all residue classes.

\begin{lemma}[One pair of residues]\label{lem:corner}
Under the preceding assumptions, if $\chi$ is one when any of the
four layers is irregular and zero otherwise, then
\begin{equation}\label{eq:pairbound}
               Z-s_0-d_0'\le .020+26p_0+z_0+40\chi .
\end{equation}
\end{lemma}
The proof in \cref{app:corners} uses \eqref{eq:overlap} with the
integer periods from \cref{app:transfer}. In outline, translate the
empty axes to start at zero. The four extreme empty axes force
coverage on all four sides of a rectangle. Measure the diagonal
labels from its four corners. Pairs close to opposite corners
produce large diagonal distances. The bounds for these distances
control a convolution of the four indicators, which in turn
bounds $Z$.

\begin{proof}[Proof of \cref{thm:parity}]
Averaging \eqref{eq:pairbound} and using \eqref{eq:avgpz} gives
\begin{equation}\label{eq:contr}
 \E Z\le 2+2e-\rho_D+.020+26(4e-\rho_D)+8e+94\tau
                 = 2.124518-27\rho_D .
\end{equation}
We will get an incompatible lower bound by evaluating the same
moment on the queens themselves.

Put $t=\E c_E$. A change of centre gives
\[
 \int_E (|x-t|-|x-c_E|)\dd x
 \le (c_E-t)l_E+(c_E-t)^2 .
\]
The quadratic term bounds the extra contribution on the interval
between the centres by filling it completely. As $|c_E|\le X_E$ for
a nonempty layer and $(4t+l_E)^2\ge0$, we obtain
\[
 \int_E |x-c_E|\dd x+\mathcal R_E+
 \int_{[-1,1]\setminus E}|x-t|\dd x \ \ge\ 1-2t^2+2tc_E .
\]
The empty case follows directly. Average over $i$ and use the queen
projection for the complement. Removing the trimmed portion costs
at most $4\tau$, and replacing the integrals on occupied labels by
midpoint sums costs at most $M\kappa$. Thus
\begin{equation}\label{eq:center}
 1\le\E\left(\int_E |x-c_E|\dd x+\mathcal R_E\right)
         +\int |\widehat x-t|\dd\nu+M\kappa+4\tau .
\end{equation}
Likewise use $t'=\E c_F$ for the second family.

For a queen set $\xi=\widehat x-t$, $\zeta=\widehat y-t'$,
$u_*=\widehat u-t-t'$ and $v_*=\widehat v-t+t'$. By
\eqref{eq:carries}, $u_*,v_*$ differ from $\xi+\zeta,\xi-\zeta$
respectively by at most $\kappa/2$. For $T_*(x)=\max(|x|,1/4)$
we have
\[
 T_*(u_*)+T_*(v_*)\ge|\xi|+|\zeta|+1/4-\kappa/2
\]
since $\max(|\xi+\zeta|,|\xi-\zeta|)=|\xi|+|\zeta|$.

At fixed sum residue each axis residue is uniform. Jensen's inequality
in the centre, then in each interval, bounds the mean sum integral
in \eqref{eq:foldW} below by the mean of
$\sum_{u\in U}\kappa|\widehat u-t-t'|$ over distinct labels.
Replacing absolute value by $T_*$ adds at most $1/16+4\kappa$:
the function $(1/4-|x|)_+$ has integral $1/16$ and is $1$-Lipschitz
on a range of length four. Repeated labels contribute at most
$4(M-\bar s)$ more in the integral of $T_*(u_*)$ against $\nu$.
The difference estimate is identical. Combining both with
\eqref{eq:center} gives
\[
 \E Z\ge 2+M/4-1/8-4\rho_D-(8+5M/2)\kappa-8\tau
                 > 2.12498-4\rho_D .
\]
Here $1-\kappa\le M\le1+e$. This contradicts \eqref{eq:contr}.
Consequently neither empty axis set is mixed, which proves the
parity conclusion under \eqref{eq:force}.

To pass to an arbitrary side $n$, fix $c<0.500458$.
For all sufficiently large $n$ we have $n\ge2H_*$ and
$2cn+6T+4H_*\le1.000916\,n$. Choose $J$ as the first multiple
of $T$ strictly above $\floor{n/2}$, so $n\le2J\le n+2T$.
Embed the board in the lower left of the larger one and place one
queen at $(z,z)$ for every new label $z$. This dominates the
enlarged board, adds at most $2T$ queens and occupies no further
old axis. Thus \eqref{eq:force} holds. Restricting to the old
axes proves the theorem.
\end{proof}

\section{Locating the first missing diagonal labels}\label{sec:rays}

By \cref{cor:upper,thm:parity} a sequence that could improve the
upper bound must occupy all axes of one parity in each family.
This condition is the only information we retain from
\cref{sec:parity}. We now use the geometry of the square to
identify what such a sequence must look like.

\begin{proposition}\label{prop:lowerprice}
For any sequence of dominating placements that occupy all rows of
one parity and all columns of one parity, on squares of side
$n\to\infty$, the lower limit of twice the number of queens
divided by $n$ is at least $1+q$.
\end{proposition}

It suffices to study a subsequence on which the mass tends to
$1+q'$ with $q'\le q$. Centre the two families of coordinates so
that the occupied parities are odd. More precisely, we may embed
each square in $[-N,N]^2$ for the least multiple of four with
$N\ge n/2+1$. The two starting positions can each be chosen
from $-N,-N+1$, so that all old odd axes are occupied.
Use one more queen for each new row or column as necessary.
This changes the cost by $O(1)$. Now $N$ odd labels in each
direction must be occupied, so $q'\ge0$. Use $1/N$ for the mass
of a queen and divide coordinates by $N$.

There are only finitely many normalised counts and endpoints below.
They are bounded, so we may take their limits on a common further
subsequence. We write the resulting inequalities directly in the
limit. A bounded number of boundary labels contributes $o(1)$ to
the number of \emph{distinct} lines in these units. In estimates
involving multiplicities we work with each queen separately.

\subsection{Separation into two lengths}

The mass on even axes of either family is at most $q'$. Use length
units of $2/N$ per even axis and $4/N$ per diagonal label in a
specified residue modulo four. Their contributions to mass are
respectively half and a quarter of these lengths.

For each of $s,d$, split the labels in each of residues 0 and 2 into
the two rays from zero. On a ray $i$, let $l_i$ be the distance to
the first unoccupied label and $t_i$ the total occupied length. Use
the next label beyond the board if the ray is full. We omit zero
when taking these counts. Its omission removes at most one distinct
label from each projection. Thus $l_i\le t_i$ in the limit. Pair a sum ray with a difference ray of
the same residue, with either choice of signs. There are eight pairs,
each ray occurring twice. For every pair
\begin{equation}\label{eq:firsthole}
 l_i+t_j\ge2-8e,\qquad t_i+l_j\ge2-8e .
\end{equation}
Indeed, fix the first missing label on $i$. The labels on $j$ up to
distance $2-l_i$ give cells on two even axes, apart from a bounded
number of possible boundary discrepancies. Each axis coordinate varies
injectively at speed $1/2$. In each family the occupied even axes have
length at most $2e$, so the two families cover length at most $8e$.

Put the rays into two groups of four. One consists of differences
of residue 0 and sums of residue 2, the other of differences of
residue 2 and sums of residue 0. Call the group with larger mean
\emph{initial} length long and the other short, breaking a tie
arbitrarily. Write $\bar L,\bar B$ for the means and
$\mathcal C=\bar L+\bar B$. Within a group let $T_i$ be the mean
of the two initial lengths in the direction opposite to $i$.
For any ray $i$, average the first inequality of \eqref{eq:firsthole}
over its two partners. The mean occupied length of those partners
plus $T_i$ is at most $2+2e$, since they are all in one direction.
This gives $l_i\ge T_i-10e$. In each group the two directional
means therefore differ by at most $10e$. Each $l_i$ lies at least
at the group mean minus $15e$. Applying this last bound to the
other sign in the same direction gives the upper bound below.
Summing \eqref{eq:firsthole} and using
$\sum_i t_i/4\le 2+2e$ yields the bound on $\mathcal C$.
Writing $M_i$ for the group mean, we have proved
\begin{equation}\label{eq:rayrough}
 2-18e\le\mathcal C\le2+2e,\qquad
 M_i-15e\le l_i\le M_i+25e .
\end{equation}

Let $J$ be the sum of the second moments of the two diagonal
projections, counting all queens. The odd axes and
\eqref{eq:parallelogram} give $4/3\le J\le4/3+4e$.
Take one copy of each nonzero label before the first gap on the eight rays. Their total mass
over both projections is $\mathcal C$ and their second moment
is $\sum_i l_i^3/12$. The remaining mass is at most
$2+2e-\mathcal C$, and every squared coordinate is at most four.
Consequently
\begin{equation}\label{eq:raymom}
 \sum_i l_i^3/12 \ \le J\le\
 \sum_i l_i^3/12+4(2+2e-\mathcal C).
\end{equation}
By convexity $\sum_i l_i^3/12\ge(\bar L^3+\bar B^3)/3$.
If $|l_i-M_i|\le D$ for all $i$, expanding about each group
mean cancels the linear terms and gives the reverse estimate
\[
  \sum_i l_i^3/12\le(\bar L^3+\bar B^3)/3+\mathcal C D^2+2D^3/3 .
\]
With $D=25e$ these estimates imply
$1.5<\bar L<1.6$ and $0.392<\bar B<0.502$.
Indeed, the sum of cubes increases with the larger component at fixed
sum. In the lower bound on $J$ use sum $2-18e$ with $\bar L=1.6$
or $\bar B=0.392$. For the upper bound use sum $2+2e$ with
$\bar L=1.5$ or $\bar B=0.502$ and bound the remaining mass by $20e$.

\subsection{Counting the two legs of each triangle}

In a pair $i,j$ write $L_i=l_i$ for the long ray and $B_j=l_j$
for the short one. Set $H_{ij}=2-L_i-B_j$. When $H_{ij}>0$,
the two lines through the first missing labels bound, together with
$|s|+|d|=2$, a right triangle in the plane of the absolute diagonal
coordinates. On each leg one diagonal is missing. One axis runs over
the same end interval $[1-H_{ij}/2,1]$ in absolute value on the two
legs. The other runs over adjacent halves of $[L_i-1,1-B_j]$.
Each axis has a fixed sign there. Use $r$ for the signed axis at the
end and $t$ for the signed axis in the interior. For $H_{ij}\le0$
use empty intervals. The signed axes, in order of signs of the long
and short labels, are as follows.
\begin{center}
\begin{tabular}{@{}clcccc@{}}
\toprule
$k$ & Label & $++$ & $+-$ & $-+$ & $--$\\
\midrule
1 (long $d$) & $r$ & $x+$ & $y-$ & $y+$ & $x-$\\
              & $t$ & $y-$ & $x+$ & $x-$ & $y+$\\
2 (long $s$) & $r$ & $x+$ & $y+$ & $y-$ & $x-$\\
              & $t$ & $y+$ & $x+$ & $x-$ & $y-$\\
\bottomrule
\end{tabular}
\end{center}

Let $L_*,B_*$ be the least of the four long and the four short
initial lengths, respectively. Let $X_{ij}$ be the occupied even-axis
length in the end interval. On each signed axis $r$, let $X_r$ be
the occupied even-axis length at absolute coordinates at least
$(L_*+B_*)/2$. On each signed axis $t$, define $Y_t$ in the same way
on $[L_*-1,1-B_*]$. These two regions contain every corresponding
end or interior interval. They are disjoint by \eqref{eq:rayrough}
and the bounds just proved. On every ray $i$ count the occupied
length beyond its first gap up to $2-B_*$ on long rays or $2-L_*$
on short rays. Denote it by $\gamma_i$. This includes every extra
label occurring on a leg. Put
\[
 X=\sum_r X_r,\quad Y=\sum_t Y_t,\quad \Gamma=\sum_i\gamma_i,\qquad
 R=4q'-X-Y\ge0 .
\]
The bound $X+Y\le4q'$ also holds separately with $2q'$ for each
axis family. On each leg the end interval covers at most $2X_{ij}$
in variable-label length. The two interior parts taken together
cover at most $2Y_t$. Adding the two leg counts and dividing by two
therefore gives
\begin{equation}\label{eq:legs}
 \xi_{ij}:=2X_r+Y_t+(\gamma_i+\gamma_j)/2-H_{ij}
       \ge 2(X_r-X_{ij})\ge0 .
\end{equation}
This holds also when $H_{ij}\le0$, since then $X_{ij}=0$.

Set $\Xi=\sum_{ij}\xi_{ij}$ and $\mathcal T=\Xi+\Gamma$.
Each signed axis occurs twice in each role, so
\begin{align}
 8(2-\mathcal C)&=4X+2Y+\Gamma-\Xi,&
 \mathcal C+\Gamma/4&\le2+2q',\label{eq:raydefect}\\
 \Delta&:=\mathcal C-(2-2q')
     =Y/4+R/2+(\Xi-\Gamma)/8 .\label{eq:deltaC}
\end{align}
The second inequality counts distinct labels.
Consequently
\begin{equation}\label{eq:raycoarse}
 \mathcal T\le32e,\qquad 2-6e\le\mathcal C\le2+2e .
\end{equation}

\subsection{Radii, centres and excess at the ends}

Let $L^{(k)},B^{(k)}$ be the means over signs in row group $k$ of
the table. Write $\ell_k,b_k$ for the half differences, positive
length minus negative length divided by two. Thus $L^{(k)}$ is a
radius and $\ell_k$ its signed centre. Put
\[
 d_L=(L^{(1)}-L^{(2)})/2,\qquad d_B=(B^{(1)}-B^{(2)})/2.
\]
Summing \eqref{eq:legs} within each group and subtracting cancels
$X,Y$ and gives $|d_L+d_B|\le\mathcal T/8$.
Counting the labels in each direction shows
$L^{(1)}+B^{(2)}, L^{(2)}+B^{(1)}\le2+2e$. Hence
\begin{equation}\label{eq:radialdiff}
 |d_L-d_B|\le8e,\qquad
 |d_L|,|d_B|\le4e+\mathcal T/16\le6e .
\end{equation}
The signed sums within each group, divided by four, bound
$|\ell_k|,|b_k|$ by $X/2+Y/4+\mathcal T/4\le10e$.
Thus every initial length differs from its group mean by at most
$D_*=16e$. Repeating the moment comparison with the initial lengths
themselves gives
\[
 \frac{\bar L^3+\bar B^3}{3}\le\frac43+4e,\qquad
 \frac43\le\frac{\bar L^3+\bar B^3}{3}+
 \mathcal C D_*^2+\frac23D_*^3+4(2+2e-\mathcal C).
\]
Here the ordering $\bar L>\bar B$ is already strict by
\eqref{eq:rayrough}. For either component held fixed, the right side
of the second inequality decreases with $\mathcal C$ in the range
under consideration. Substituting $\mathcal C=2-6e$ in both tests
gives
\begin{equation}\label{eq:ranges}
\begin{aligned}
 1.5647<\bar L<1.58,\quad&0.415<\bar B<0.430,\\
 1.55<L_i<1.595,\quad&0.40<B_j<0.445 .
\end{aligned}
\end{equation}
Indeed, the first inequality fails at $\bar L=1.58$ or
$\bar B=0.415$, the second at $\bar L=1.5647$ or $\bar B=0.430$.
The $X$ regions now have absolute coordinate at least $0.975$,
the $Y$ regions between $0.55$ and $0.60$. Extra labels counted
in $\Gamma$ have absolute coordinate at most $1.60$ on long rays
and $0.45$ on short rays.

For $j=x,y$ define
\[
 h_j=(X_{j-}-X_{j+})/2,\qquad Q_j=(Y_{j+}-Y_{j-})/4,\qquad
 h_s=h_x+h_y,\quad h_d=h_x-h_y.
\]
By reflection and interchange of axes take $0\le h_y\le h_x\le q'$.
The table is indexed by the direction of the long label, so it
still applies. In the lower bound the $h$'s refer to the competing
placement. For the construction they take the values of
\cref{sec:design}. Taking the signed sums in \eqref{eq:legs} explicitly
gives
\begin{align*}
 (b_1,b_2)&=(h_s+Q_x+Q_y,h_d+Q_x-Q_y)+\theta,\\
 (\ell_1,\ell_2)&=(h_d-Q_x+Q_y,h_s-Q_x-Q_y)+\theta',
\end{align*}
where each error vector has sum of absolute coordinates at most
$\mathcal T/4$. In particular, with $Z=Y/2+\mathcal T/4$,
\begin{equation}\label{eq:ctr}
 |b_1-h_s|+|b_2-h_d|,\quad
 |\ell_1-h_d|+|\ell_2-h_s|\ \le Z .
\end{equation}
Also $|h_j/2+Q_j|\le e/2$, by the separate axis budgets. Applying
the Euclidean triangle inequality gives
\begin{equation}\label{eq:halfs}
 \frac{(b_1-h_s/2)^2+(b_2-h_d/2)^2}{2}
    \le\frac{(e+\mathcal T/4)^2}{2}.
\end{equation}

Finally take the four end strips of depths $q'-\sigma h_j$, where
$\sigma\in\{+1,-1\}$. Each depth is at least $X_{j\sigma}$.
Let $W$ be the total length of occupied portions of the $X$ regions
outside these strips. Then
\begin{equation}\label{eq:overhang}
 W\le\Xi/4+Y/2+\Gamma/4 .
\end{equation}
For a pair of type $r$, the excess even beyond depth $X_r$ is at
most $X_r-X_{ij}+(H_{ij}/2-X_r)_+$. When $H_{ij}/2\le X_r$ this
is at most $\xi_{ij}/2$. Otherwise it equals
$H_{ij}/2-X_{ij}\le Y_t/2+(\gamma_i+\gamma_j)/4$ by
\eqref{eq:legs}. Add the two upper bounds, average over the two
occurrences of $r$ and sum over $r$ to obtain \eqref{eq:overhang}.
\section{The matching lower bound and equality}\label{sec:route}

We now have a finite list of parameters for a possible competitor.
The list is deliberately incomplete. For example, the positions of
the labels counted by $\Gamma$ are unknown. We show that the
information retained in \cref{sec:rays} suffices to compare every
such competitor with the construction.

\subsection{Which lines receive weight?}

For each of the four families one may give a nonnegative weight to
each occupied line. Suppose that for every cell the sum of its
incident weights is at most one. Sum first over the queens. Since
each occupied line occurs at least once, the sum of the line
weights is a lower bound for the number of queens. Divide by $N$
before passing to the limit. The resulting coefficients are $1/2$
for an axis interval in one parity and $1/4$ for a diagonal interval
in a fixed residue modulo four.

For an illustration of why quadratic weights occur, consider a
region on which both diagonal weights are $a+rt^2/2$ and both axis
weights are $1/2-a-rt^2$. Their total is exactly one, by
\eqref{eq:parallelogram}. Adding linear terms can move the centres
without disturbing equality if the corresponding linear forms
cancel. In \cref{app:large} we do this separately on the nine
regions of \eqref{eq:channels}, matching the weights at their
endpoints. A small central part of each short diagonal needs the
convex functions of \cref{lem:local}. The resulting weights integrate
to $1+q$ on our prescription by \cref{cor:value}.

To see the effect of irregular sets of occupied labels, use a
reference weight $I>0$ on $X$, half as much on $Y$, and
$\nu=I/2+0.01$ on the extras in $\Gamma$. In each occurrence of
$r$ in the table of \cref{sec:rays}, subtract $I/4$ on the part of
$X_r$ outside the corresponding $X_{ij}$. This enables an end axis
to be used with an interior axis and two initial diagonal labels.
By \eqref{eq:legs} the sum of the lengths bearing a deduction, with
multiplicity, is at most $\Xi/2$. Consequently these lines contribute
at least
\begin{equation}\label{eq:Jbudget}
 IX/2+IY/4-I\Xi/16+\nu\Gamma/4
     = I(2-\mathcal C)+I\Xi/16+0.0025\Gamma .
\end{equation}
The equality follows from \eqref{eq:raydefect}. Thus the main term
depends only on the sum of the radii, with a strictly positive
allowance for each of the two kinds of loss. \Cref{app:rays}
proves the corresponding estimate when the end weights vary with
position and when repeated incidences receive positive weight.

\subsection{Reducing to two variables}

A single choice of weights does not give a sharp bound throughout
the possible range of lengths. We first use three pairs of fixed
comparisons. Within each pair, the two choices give opposite
signs for the linear term in the error of the short radius.
One can therefore take the more effective one on each side.
The first pair excludes large errors in the radius, the second
bounds $Y,R,\Xi,\Gamma$, and the third is sensitive to the centres
of the intervals. \Cref{lem:localise} gives, in particular,
\[
  0\le q-q'<10^{-9},\quad
  |u|<7\cdot10^{-6},\quad |v|<27\cdot10^{-6},
 \qquad u=\bar B-b,\quad v=h_s-qS .
\]
Use the dimensionless quantities $Q=q'/q$ and $X_0=h_x/q$,
where $0\le X_0\le Q\le1$. For fixed $u,v$ consider the
following intervals, with the same assignment of long and short
residues as on the competing board.
\begin{itemize}
\item All odd axes are included. The even ends have depths
$q'-\varepsilon h_j$, $j=x,y$, $\varepsilon=\pm1$.
\item Long and short diagonal intervals have respective radii
$2-2q'-\bar B$ and $\bar B$. Both sum intervals are centred at
$h_s=qS+v$, both difference intervals at $h_d=2qX_0-h_s$.
\end{itemize}
All of these endpoints are specified by $u,v,Q,X_0$ since
$h_y=h_s-h_x$. Let $\mathcal I(Q,X_0)$ be the sum of the integrals
of the weights of \cref{sec:adapt} on these intervals, with the
densities $1/2$ and $1/4$ as above. We omit the deductions in
\eqref{eq:Jbudget} and the opposite constant adjustments on the
two long intervals, which have equal length here. The weights
depend on $u,v$ throughout. This comparison does not require the
intervals to be realisable. Put $\mathcal J(u,v)=\mathcal I(1,1)$.

\begin{proposition}[Comparison of costs]\label{prop:comparison}
For the limiting parameters of \cref{sec:rays},
\begin{align}
 1+q'&\ge\mathcal I(Q,X_0)+0.0002\bigl(Y+R+\mathcal T+|d_L|\bigr),
         \label{eq:comp1}\\
 \mathcal I(Q,X_0)&\ge\mathcal J(u,v)-0.6(q-q')+0.01q^2(1-X_0),
         \label{eq:comp2}\\
 \mathcal J(u,v)&\ge1+q+0.5(u^2+v^2).\label{eq:comp3}
\end{align}
\end{proposition}

Here are the three reasons for the comparison.
For \eqref{eq:comp1} moving the diagonal ends to the stated
intervals changes the constant part of their cost by $I\Delta$,
which cancels the opposite change on the even axes. The remaining
changes are bounded by the positive terms in \eqref{eq:Jbudget}
and the gains on $Y,R$ and the longer of the long intervals.
\Cref{lem:Kmask} gives the estimates including their unused margin.

In \eqref{eq:comp2} the sum centre is fixed. The difference centre
moves by $2q(1-X_0)$ and the long radius by $2(q-q')$. The first
change gives a gain of at least $0.035q^2(1-X_0)$ on the diagonals.
Less than $0.025q^2(1-X_0)$ is needed for the corresponding change
on the end strips when $X_0<1$. The other change costs at most
$0.6(q-q')$ in total, as proved in \cref{lem:Kcanonical}.

Finally, $\mathcal J(0,0)=1+q$. Its two linear terms vanish by the
endpoint identities in \cref{lem:stationary}. To retain the quadratic
terms one must account for the moving points at which two formulas
exchange roles. The calculation in \cref{sec:Kvariation} gives
\[
 \mathcal J(u,v)-\mathcal J(0,0)
 \ge 0.89u^2+0.59v^2-0.003|uv|-0.001u^2-0.01(u^2+v^2).
\]
Using $2|uv|\le u^2+v^2$ proves \eqref{eq:comp3}.

\subsection{Equality and the shape of the initial intervals}

\begin{proof}[Proof of \cref{prop:lowerprice}]
Combine \eqref{eq:comp1}--\eqref{eq:comp3} and rearrange to get
\begin{equation}\label{eq:allgains}
 \begin{aligned}
 0\ \ge{}&0.4(q-q')+0.01q(q-h_x)+0.5(u^2+v^2)\\
         &\quad +0.0002\bigl(Y+R+\mathcal T+|d_L|\bigr).
 \end{aligned}
\end{equation}
Every term on the right is nonnegative, since
$0\le h_x\le q'\le q$. Hence $q'=q$. This excludes every
subsequential limit below $1+q$.
\end{proof}

\begin{corollary}[Limiting geometry]\label{cor:shape}
Consider a sequence with mass tending to $1+q$ on centred boards
with every odd axis occupied, oriented as in \cref{sec:rays}.
In each diagonal direction order the two even residues by the
long and short groups. The radii and centres of the intervals up to
the first missing labels have the following limits.
\begin{center}
\begin{tabular}{@{}lcccc@{}}
\toprule
 & Long radius & Short radius & Long centre & Short centre\\
\midrule
Sum & $a_L$ & $b$ & $qS$ & $qS$\\
Difference & $a_L$ & $b$ & $qD$ & $qD$\\
\bottomrule
\end{tabular}
\end{center}
The even axes differ from the three strips in \eqref{eq:strips}
by $o(N)$ labels in total.
\end{corollary}
\begin{proof}
On every convergent subsequence of the recorded data,
\eqref{eq:allgains} forces $h_x=q$, $u=v=0$, and
$Y=R=\Xi=\Gamma=d_L=0$. Hence $h_y=q(S-1)$.
The identity \eqref{eq:deltaC} gives $\bar L=2-2q-b$, and
$|d_L+d_B|\le\mathcal T/8$ gives $d_B=0$. The centres now follow
from \eqref{eq:ctr}. For the axes we have $X=4q$ and $W=0$ by
\eqref{eq:overhang}. Each of the two families has length at
most $2q$, so both have length $2q$. The four signed lengths are
therefore $2q,0,qS,qD$ in order $x-,x+,y-,y+$. The end strips
have these same lengths and there is no positive limiting length
outside them. Since the data are bounded and every convergent
subsequence has the same stated limits, these conclusions hold
along the whole sequence.
\end{proof}

This determines initial intervals and axis sets to the indicated
precision. It leaves open how many different placements can realise
these data. In particular it does not assert uniqueness of a
limiting distribution of queens.

\begin{proof}[Proof of \cref{thm:main} and \cref{cor:num}]
The existence, uniqueness, algebraicity and enclosure follow from
\cref{lem:root}. By \cref{cor:upper} the upper limit of
$\gamma(n)/n$ is at most $C$. Since $2C<1.000916$, the hypothesis
of \cref{thm:parity} holds for every minimum placement once $n$ is
large enough. Apply \cref{prop:lowerprice} to a sequence of such
placements along which the ratio approaches its lower limit. This
gives
\[
 C=\frac{1+q}{2}\le\liminf_n\frac{\gamma(n)}n
       \le\limsup_n\frac{\gamma(n)}n\le\frac{1+q}{2}=C .
\]
The two appearances of $q$ are the same determinant quotient in
\eqref{eq:eliminated}, evaluated at the isolated zero $\xx_*$.
\end{proof}

\section{From the limit to two integers}\label{sec:integer}

We give the argument for \cref{thm:error}. The estimates in this
section use units of one queen. Write $N=n/2$, which need not be an
integer. There are two issues with the passage to the limit. The
first missing diagonal in each direction carries a boundary term
that disappears upon division by $N$. Also, a matching that misses
even a bounded number of lines can exceed the prescribed budget.

\subsection{The cost of eight missing endpoints}

Suppose that $m_0=\gamma(n)\le Cn$. By \cref{thm:main,thm:parity}
we can use the limiting geometry in \cref{cor:shape}.
Apply the weights of \cref{app:minimum} to the actual lines.
Each diagonal interval is open at its two missing endpoints.
Trapezoidal summation therefore subtracts half a weight at each
of eight endpoints. Their total contribution is at most $1.15454$.
With the corrections on the axes and at the jumps, the loss can be
as large as $1.23387+o(1)$. This alone does not give the required
lower bound.

There is a compensating loss. At a corner count both legs, including
the common point twice. After accounting for the possibility of a
single line covering both copies, the excess in this count is a
nonnegative integer. The eight integers have even sum. If their sum
is at least four, the excess already saves $4(0.062)=0.248$.
For smaller sums we count extra diagonals, additional axis
incidences and the difference between one and the total weight at
each queen. \Cref{lem:fixedloss} shows that the saving is still
at least $0.248$, even when all eight counts are tight. Thus \cref{eq:integerbill}
gives
\[
  0.9985(Cn-m_0)\le 1.23387-0.248+o(1)<0.9985
\]
for all sufficiently large $n$. Integrality gives $m_0\ge\floor{Cn}$.

\subsection{Occupying every prescribed line}

Set $M_0=\ceil{Cn}$. In each axis family prescribe $M_0$ positions,
including an entire parity. The unused positions form an arithmetic
progression of length $g=n-M_0$. With its centre as origin, their
magnitudes are at most $g-1$. The sum and difference in half units
therefore have absolute values adding to at most $g-1$.
\Cref{app:boards} uses this identity to choose four diagonal lists
that cover the unused grid. The same choice makes the necessary
second moment congruence hold modulo eight.

We first place the queens for which at most one diagonal is required.
On the linear pieces of \cref{sec:positions} we repeat short patterns
of cells. At a jump, choosing how to supply a sum leaves adjacent
pairs of available sites on one of two axes. These are the sites
needed to supply the differences. \Cref{app:singles} gives the
patterns and checks their cost. We can still move a queen along
its prescribed diagonal. Such moves allow us to correct two sums
of labels and one sum of squares exactly, as shown in \cref{app:tune}.

The remaining lines have equal counts in all four directions and
satisfy the three joint moment identities \eqref{eq:joint}. To split
them between $\mathcal H$ and $\mathcal L$, exchange labels near
the transitions where the two weight formulas agree. \Cref{lem:join}
shows that a fixed positive margin suffices for all the separate
identities. The proof of \cref{prop:ceil} verifies that margin.

The last step is to turn each set of lines into a matching.
For instance, take three shifts parallel to a column and the two
diagonals. In the alternating sum of the eight cells obtained from
the subset sums of the shifts, all labels except rows cancel.
On rows we obtain a third finite difference. This explains why
moments through degree two occur. To use the identities without
repeating occupied lines we prepare a small collection of disjoint
sets with two possible matchings on each. A random matching leaves
few enough lines for these choices to absorb all the remaining
labels. Related uses of random matching and absorption for toroidal
queens appear in Bowtell and Keevash~\cite{BowtellKeevash}.

\begin{proof}[Conclusion of the proof of \cref{thm:error}]
The first argument gives $\gamma(n)>Cn-1$ and the construction of
\cref{prop:ceil} gives $\gamma(n)\le\ceil{Cn}$. The integers in this
range are precisely those in \eqref{eq:rounded}.
\end{proof}

\clearpage
\appendix

\section{Elimination of the parameters and isolation of the root}\label{app:number}

We give the reduction in two stages. First we parametrise the cuts
so as to satisfy several equations at once. Then we solve eleven
conditions on the resulting seventeen variables. A reader who wants
to evaluate $C$ directly can start at \cref{sec:localparam} and
follow the formulas through \eqref{eq:six}. \Cref{prop:reconstruction}
checks that this solution satisfies all the original equations.
We use only the branch with the prescribed ordering of the cuts.

\subsection{The system with 26 parameters}\label{sec:unreduced}

Here are precise evaluation rules for the parameters listed in
\cref{sec:rawparameters}, before any elimination. We use the
order of the cuts in \cref{sec:channels} and the local graph
in \cref{sec:positions}.
We write $|v|^2=v_1^2+v_2^2$ and $\det(v,w)=v_1w_2-v_2w_1$.
For the local graph we use $x,y$ as lengths, and reserve $t$ for
its running slope whenever it is a scalar.

\paragraph*{Local coordinates.}
Put $D=2-S$, $\sigma=1+D/4$, $d_0=D/\sigma$,
$g_0=a+c-(2a+2)/3$ and
\[
  g_-=(D+g_0)/\sigma,\qquad g_+=-g_0/\sigma,\qquad
  g=g_+-g_-,\qquad L_0=d_0/2-(a-c)/\sigma .
\]
The two outer difference intervals have lengths $2-y$ and $2+y$
in the local scale. Their sum is four because the length outside the
inner interval in \eqref{eq:di} is $8q-q(S+2)=4q\sigma$.

Use $t_0=(3g_-+\lambda)/2$ and $v_-=t_0-\lambda/4+\delta/\lambda$.
The latter fixes the first contact in \eqref{eq:active}.
Define $z,\rho$ by the two linear equations
\begin{equation}\label{eq:localchange}
 2v_-=3g_+-\lambda+\rho-8z,\qquad
 l_+=v_-+\lambda/2-2\rho+4z .
\end{equation}
The determinant in the order $(z,\rho)$ is $12$.
Put $R=h-b_--2x$. Compute $r_-,i_-,j_-,c_0$ by \eqref{eq:firstmicro}.
Define $B_-$ by
\[
 h=3B_-/2-2\lambda+\rho/2-3z+3g/4+3d_0/4 .
\]
Compute $B_+$ by its line in \eqref{eq:lags}, which enforces the
second contact in \eqref{eq:active}, and set
$Z=2(h+2-z_0)/3-B_+$. The square root formulas for $B_-$ and $Z$
will follow from the three contacts. Use $W$ from \eqref{eq:geometry}, the remaining
breakpoints in \eqref{eq:breaks}, and the distances $s_\pm,d_\pm$
in \eqref{eq:endgaps}.

The graph in \cref{sec:positions} is now specified. In signed
coordinates the three contacts \eqref{eq:rawcontact} occur at
\begin{equation}\label{eq:threecontacts}
 (Q,t,u)=(\Cq,-h,-c_{\rm end}),\quad
          (\Aq,-h,-a_{\rm end}),\quad
          (\Cq,z_0,z_0+Z) .
\end{equation}
Here $a_{\rm end}=h+i_--B_-$ and $c_{\rm end}=h+j_--B_-$.
Together with $s_-+s_+=8/\sigma$ and \eqref{eq:jumpmom} from
\eqref{eq:rawfour}, these
are five local equations. Once these hold, the endpoint costs
have the values in \eqref{eq:endvalues}, as verified in
\cref{sec:localcost}. The two remaining local equations are the
two equalities in \eqref{eq:capmatch}.

\paragraph*{Weights and cuts.}
Fix $r=0.656608$. In the initial system $p,N_0,\beta,\omega,\tau$
and the five heights $Y_*,d_*,T_*,G_*,k_*$ are inputs. Take
$\Omega=p+r$, $\chi=r/\Omega$, $\lambda'=\beta-\alpha$ and
\[
 \pi=-2rmq\big(\omega+q\delta\sigma^2/(2m),\ \omega\big).
\]
Use the first expression for $h_k^0$ in \eqref{eq:shortconst} and
compute $c_k^0,T_k^0$ there. Matching the two short weights at their
positive ends fixes the two missing constants $U_*,a_*$ by
\begin{equation}\label{eq:fixpositive}
       \tfrac12-Y_*+\epsilon_k a_*=1-2U_*+T_k^0
          \quad(k=1,2),\qquad (\epsilon_1,\epsilon_2)=(1,-1).
\end{equation}
The negative ends give the two remaining equations in
\eqref{eq:rawfour}.

On each side of an axis take the crossing of $L_i,A_i^\varepsilon$
and the two crossings of $B_i^\varepsilon,A_i^\varepsilon$ in
\eqref{eq:axisweight}, in that order outwards. On each long diagonal
take the crossings of $I_k,J_k^\varepsilon$ and then
$J_k^\varepsilon,O_k^\varepsilon$ in \eqref{eq:diagweight}. Use
the roots in the respective ranges of \cref{sec:channels}.
These cuts give all the intervals for the nine combinations.
The odd densities to remove are in \cref{tab:arms}, placed by
\cref{sec:localmain}. Thus \eqref{eq:rawmass}--\eqref{eq:rawsecond}
are explicit equations, using only integrals of polynomials of degree
at most two on intervals. Finally evaluate \eqref{eq:rawb} and \eqref{eq:raws}
with the endpoint weights of \cref{sec:insert,sec:stationary}.
In these rules an identity imposed at one step can be used to
evaluate later equations, since all must hold simultaneously.

\subsection{From 26 parameters to 17}\label{sec:seventeen}

The cuts admit a useful parametrisation. Keep the first fourteen
entries of the table in \cref{sec:rawparameters}. In place of the
last twelve entries keep only
\[
             P=\frac{rm}{p+r},\qquad w,\qquad \omega .
\]
Here $w$ is the common half-length of the four middle intervals.
We seek a solution with the interval pattern of \cref{sec:channels}.
We show how to recover all twelve entries, including the heights.
The proof will verify every crossing for the recovered weights.

\paragraph*{Mass and first moments.}
Compute the local quantities in \cref{sec:unreduced}, the moments
\eqref{eq:armM} and the vectors \eqref{eq:AB}. Set
\[
            K=b/2-2q,\qquad V=1-q-b/2,\qquad e=A-H .
\]
For the central and special half-lengths use $u_i,v_i$ respectively.
A special interval has mass $v_i$ on either side. A central axis
must receive the short mass $K$ and the two special masses of the
other axis. A middle interval has mass $w/2$ and receives one
special mass from each axis. These counts give
\begin{equation}\label{eq:earlywidth}
      u_i=K+2v_{3-i},\qquad
      w=2(v_1+v_2),\qquad \ell-j=e .
\end{equation}
The last identity balances the two sides of the high axes, by the
subtraction in \cref{sec:momentproof}. With the first two identities
the absolute first moments in $\mathcal L$ already agree.

Write $qt_i$ for the displacement of the special intervals on axis
$i$. Completing squares in the differences of adjacent weights gives
the two signed requirements
\begin{equation}\label{eq:signedbefore}
     (u_i-P)(\ell_i-t_i)=(P-w)(t_i-j_i)=P(t_i-\alpha'_i),
\end{equation}
with $\alpha'$ as in \eqref{eq:Ivec}. To see the signs, compare the
squared distances to the two crossings on opposite sides in
\cref{lem:transitions}. The term odd in $\varepsilon$ for the
central crossing is $2\varepsilon q(u_i-P)(\ell_i-t_i)$.
For the inner long crossing the corresponding term is
$-2\varepsilon q(P-w)\hq{(t-j)}_k$. The terms from the polynomials
are obtained by replacing the products by $P(t-\alpha')$ in the
respective coordinates.

Now the first moments for $\mathcal L$ simplify. The displacement
of the central and special masses minus that of the middle mass,
after division by $q$, is
\[
 u_i\ell_i+2v_it_i-wj_i=Kt_i+Pe_i .
\]
Indeed, put $D'=\ell-t$ and $\phi=t-j$. Then $D'+\phi=e$ and
$(u_i-P)D'_i=(P-w)\phi_i$. This gives
$u_iD'_i+w\phi_i=Pe_i$, while $u_i+2v_i-w=K$.
Thus we can impose \eqref{eq:firstlow} by taking
\begin{equation}\label{eq:seventeent}
             t=\frac{bH/2-2q\eta-Pe}{K}.
\end{equation}
Writing $p_0=P-w$ gives the remaining cuts from \eqref{eq:signedbefore}.
\[
 \begin{aligned}
 p_0&=P-w,& \phi&=P(t-\alpha')/p_0,& D'&=e-\phi,\\
 j&=t-\phi,& \ell&=t+D',&
 u_i&=w+p_0e_i/D'_i .
 \end{aligned}
\]
Taking $v_i=(u_{3-i}-K)/2$ leaves just the condition
$u_1+u_2-2K-w=0$ from \eqref{eq:earlywidth}. This is $F_1=0$.

\paragraph*{Heights.}
The centres of the completed squares on the special pieces are
$\varepsilon(\chi m+(1-\chi)N_0)+q(\chi\alpha_i+(1-\chi)\beta_i)$.
Equating these to $\varepsilon V+qt_i$ fixes $N_0,\beta$.
The common half-length on the two signs fixes $\tau$ by cancellation
of the odd term. These are exactly \eqref{eq:curv} and
\eqref{eq:pricesigned}. For the unsigned terms, take the mean and
the difference of the two equations on each pair of axes or
diagonals. Their means determine the common heights, their differences
the offsets. \Cref{sec:constructionweights} performs this calculation
in \eqref{eq:levels}--\eqref{eq:weightsolved}. Two consistency
conditions remain, namely \eqref{eq:leveldiff}. They give
$F_5=F_6=0$ once $F_1=0$.

Here is the complete intermediate system. In evaluating the $F_i$
at this stage use the seventeen parameters and the formulas above,
with $t$ given by \eqref{eq:seventeent}. In particular $m,q,b,P,w$
and $\omega$ are still independent inputs.
\begin{center}
\begin{tabular}{@{}cll@{}}
\toprule
Count & Conditions & Equations\\
\midrule
5 & Three contacts, one length, one moment & \cref{sec:unreduced}\\
2 & Joins on the short diagonals & \eqref{eq:capmatch}\\
2 & Total first moments & \eqref{eq:mAB}\\
2 & Moving ends & \eqref{eq:statb} and \eqref{eq:stats}\\
6 & Mass, remaining moments, heights & $F_1=\cdots=F_6=0$ in \eqref{eq:six}\\
\bottomrule
\end{tabular}
\end{center}
The next elimination leaves the last six equations. The crossing
and moment checks are in \cref{lem:transitions,lem:moments}.

\subsection{From 17 parameters to six}\label{sec:eleven}

\paragraph*{Five local equations.}
The eleven local entries are $S,a,c,\delta$ and the seven entries
in the third row of the parameter table. Use instead
\[
  \underbrace{\lambda,z,\rho,R,x,y}_{\xx},\qquad
  B_-,\delta,Z,d_0,L_0 .
\]
The forward change was given in \cref{sec:unreduced}. The inverse
can be read from \eqref{eq:lags}--\eqref{eq:breaks} as follows.
Take $B_-,\delta,Z,d_0,L_0$ as given for the moment.
Find $B_+$ from its line in \eqref{eq:lags}, then $g,h_0,h$,
$g_\pm,\sigma,S,a,c$ and the breakpoints, skipping the formulas
that would recompute the five given quantities. In particular
$g$ follows from the first contact in \eqref{eq:active}, and
$z_0=h+2-3(B_++Z)/2$ inverts the definition of $Z$.
These substitutions recover the original eleven entries.

There is a useful order in which to solve for the last five entries.
The trapezoid computation in \cref{sec:localcost} turns the three
contacts \eqref{eq:threecontacts} into
\begin{align*}
 \tfrac34 B_-^2+c_0+(R+2x)^2/6 &= (j_--B_-)^2/2,\\
 (j_--B_-)^2/2+\delta-x(R+x) &= (i_--B_-)^2/2,\\
 \tfrac34 Z^2-\rho^2/4+2B_+-4/3 &= Z^2/2 .
\end{align*}
The first line determines $B_-$ by completing the square and using
$B_-+2j_->0$. The second gives $\delta$, hence $B_+$, and the third
gives the positive $Z$. These are exactly \eqref{eq:lags}.
Next, $s_-+s_+=8/\sigma$ is linear in $d_0$ after inserting
$h=h_0+3d_0/4$ and $1/\sigma=1-d_0/4$. Its solution occurs in
\eqref{eq:geometry}. Finally \eqref{eq:jumpmom} is linear in $L_0$
with coefficient $-2y$ on bringing all terms to the left. The
expansion following that equation yields \eqref{eq:L0}.

\paragraph*{Six parameters for the entire board.}
There remain $m,q,b,P,\omega,w$. Solve \eqref{eq:mAB} for $m,q$.
The two short joins give $t=\eta+P\theta/m$ by \eqref{eq:capmatch}.
Combining this with \eqref{eq:seventeent} gives the vector equation
\begin{equation}\label{eq:solveKP}
        P(e+K\theta/m)=(b/2)\Delta,\qquad
             \Delta=H-\eta,\qquad b=2K+4q .
\end{equation}
Take determinants first with $\Delta$ and then with $\theta$.
This determines $K$, hence $b$, and then $P$. The second endpoint
balance \eqref{eq:stats} is linear in $\omega$ with solution
\eqref{eq:Ivec}. The first one, after using $F_1=F_2=0$, becomes
\[
             X^2+T_0 X+q^2|I|^2=0,\qquad X=(P-w)^2 .
\]
The calculation in \cref{sec:stationary} gives the identity before
cancellation, so the use of these two equations loses no condition.
Take the larger root and $w=P-\sqrt X$. The checks below and the
interval order in \cref{sec:channels} verify this choice.

The next subsections collect the resulting expressions in evaluation
order. All square roots are positive. Each letter other than the six
entries of $\xx$ now denotes an explicit function of those entries.

\subsection{Evaluation from the six local coordinates}\label{sec:localparam}

Start with $\xx=(\lambda,z,\rho,R,x,y)$. In the graph of
\cref{sec:positions}, $\lambda,\rho$ are the two lags,
$z=4(n_0-v_-)/13$, $R$ is the half-length of the negative jump on
$\Bq$, $2x$ is the length of the preceding change of slope at
$b_-$, and $2\pm y$ are the lengths on the difference side.

We use a dimensionless scale in which two intervals to be supplied
at a common slope have lengths $2-y$ and $2+y$. The conversion factor
to our local board coordinates will be $\sigma$. First set
\begin{align}
 r_-&=\sqrt{(R+x)^2+x^2},&
 i_-&=\tfrac23 R+r_-+1+\tfrac43 x-\tfrac12 y,\notag\\
 j_-&=\tfrac53 R+1-\tfrac23 x+\tfrac12 y,&
 c_0&=\lambda z+\tfrac34z^2. \label{eq:firstmicro}
\end{align}
Compute the two lags $B_-,B_+$, an offset $\delta$ and a terminal
distance $Z$ by
\begin{align}
 B_-&=\sqrt{6j_-^2-4c_0-\tfrac23(R+2x)^2}-2j_-,\notag\\
 \delta&=(i_--j_-)\big((i_-+j_-)/2-B_-\big)+x(R+x),\notag\\
 B_+&=B_-+\rho-\frac{4\lambda-\rho+6z}{3}
                  -\frac{2(\delta-\lambda^2/4-c_0)}{3\rho},\notag\\
 Z&=\sqrt{\rho^2-8B_++16/3}. \label{eq:lags}
\end{align}
The other lengths and displacements are
\begin{align}
 g&=\tfrac23(\delta/\lambda+3\lambda/4-\rho/2+4z),&
 h_0&=3B_-/2-2\lambda+\rho/2-3z+3g/4,\notag\\
 W&=14R/3+2r_-+4x/3,&
 d_0&=(4+B_-+3B_+-W+2Z-2\delta/Z-4h_0)/5,\notag\\
 h&=h_0+3d_0/4,&
 g_\pm&=(d_0\pm g)/2. \label{eq:geometry}
\end{align}
Put
\begin{align}
 2yL_0={}&-8R(R+r_-+x)+26/3+W-4B_--4B_+
                  +8h-16+4d_0\notag\\
         &\hspace{12mm}-y^2/2+y(R-r_--2x), \label{eq:L0}\\
 \sigma={}&4/(4-d_0),\qquad D=\sigma d_0,\qquad S=2-D,\qquad
 H=(1,S-1),\notag\\
 a={}&\tfrac12+\tfrac34\sigma(g_- -d_0/2-L_0),\qquad
 c=a-\sigma(d_0/2-L_0),\qquad \alpha=(a,c).\label{eq:H}
\end{align}
Here and below an equality defining a quantity multiplied by a known
nonzero factor means division by that factor. Use the breakpoints
\begin{align}
 t_0&=(3g_-+\lambda)/2,& l_-&=t_0-2\lambda,&
 v_-&=(3g_+-\lambda+\rho-8z)/2,\notag\\
 c_-&=v_--3\lambda/2,&l_+&=v_-+\lambda/2-2\rho+4z,&
 n_0&=v_-+13z/4,\notag\\
 v_+&=h+3(\rho-B_+)/2,& c_+&=v_+-\rho,&
 b_-&=h-R-2x,\notag\\
 t_+&=(1+3y/2)/4,& b_+&=h-t_+,& e_+&=h+t_+,\notag\\
 z_0&=h+2-3(B_++Z)/2,& k_0&=\delta/Z,&
 x_+&=y/4. \label{eq:breaks}
\end{align}

\subsection{A table of four one-dimensional distributions}\label{sec:table}

Use the names $\Aq,\Bq,\Cq,\Dq$ in order for the four pairs
$(1,-),(1,+),(2,-),(2,+)$. Each row in \cref{tab:arms} describes a
step function starting at zero. The entry $(u,r)$ gives the constant
height $r$ from the previous endpoint up to $u$. After the last endpoint
the height is zero. The sign in the second column is the direction
from the origin of this step function, independently of the sign in the
name of the row. This distinction will matter at the jumps.
\begin{table}[htbp]
\caption{Local densities. Write $\tau=2/3$, $a_{\rm end}=h+i_--B_-$ and
$c_{\rm end}=h+j_--B_-$ in this table.}\label{tab:arms}
\centering\setlength{\tabcolsep}{3pt}
\begin{tabular}{@{}ccl@{}}
\toprule
Name & Direction & Successive endpoints and heights\\
\midrule
$\Aq$ & $-$ & $(l_-,2\tau),(a_{\rm end},2)$\\
      & $+$ & $(l_+,2\tau),(z_0+Z+k_0,2)$\\
$\Bq$ & $-$ & $(v_-,0),(n_0,6/13),(b_-,\tau),(h-R,0),(h+R,2)$\\
      & $+$ & $(v_+,0),(b_+,\tau),(e_+,2),(z_0,\tau)$\\
$\Cq$ & $-$ & $(l_+,\tau),(c_-,1/2),(c_{\rm end},2)$\\
      & $+$ & $(l_-,\tau),(t_0,1/2),(c_+,0),(z_0+Z,2)$\\
$\Dq$ & $-$ & $(l_-,\tau),(t_0,1/2),(v_-,2),(n_0,14/13),(b_-,\tau),(h+r_-,2)$\\
      & $+$ & $(l_+,\tau),(c_-,1/2),(v_-,0),(n_0,2/13),(v_+,2),(b_+,\tau),$\\
      &     & $(b_++2x_+,0),(e_+-2x_+,2),(e_+,0),(z_0,\tau),(z_0+k_0,2)$\\
\bottomrule
\end{tabular}
\end{table}

For each name $J=(i,\pm)$ and $k=0,1,2$ let $M_{J,k}$ be the sum
of the following contributions over both directions $\varepsilon=\pm1$.
An entry $(u,r)$ preceded by endpoint $u'$ contributes
\begin{equation}\label{eq:armM}
 r\varepsilon\,
 \frac{(\alpha_i+\varepsilon\sigma u)^{k+1}
              -(\alpha_i+\varepsilon\sigma u')^{k+1}}{k+1}.
\end{equation}
For the first entry take $u'=0$. Thus \eqref{eq:armM} just integrates
a monomial over an interval with the indicated density.

\subsection{Recovering the board parameters}\label{sec:elim}

Use coordinates relative to the centres of the short diagonal weights.
The two pairs of endpoint magnitudes and four auxiliary gaps are
\begin{align}
 s_-&=W-B_-+2h,&s_+&=2z_0+Z+2k_0,\notag\\
 d_-&=4/\sigma-L_0-y,& d_+&=4/\sigma+L_0+y,\notag\\
 g_{A-}&=(i_--B_-)^2/2,&g_{C-}&=(j_--B_-)^2/2,\notag\\
 g_{A+}&=(3B_+^2-\rho^2)/4+\delta+t_+^2/6,&
 g_{C+}&=g_{A+}-\delta-y(1+y/2)/16. \label{eq:endgaps}
\end{align}
Define the following endpoint values.
\begin{align}
 p_{s-}&=hs_--h^2+g_{A-}+r_-^2/2,&
 p_{s+}&=(z_0+k_0)s_+-(z_0+k_0)^2+Z^2/2,\notag\\
 p_{d-}&=hd_--h^2+g_{A-}+g_{C+},&
 p_{d+}&=hd_+-h^2+g_{A+}+g_{C-},\notag\\
 G_-&=\sigma^2(t_0g_--(t_0^2-\lambda^2)/3),&
 J_-&=\sigma^2(p_{d-}-h(2-y)). \label{eq:endvalues}
\end{align}
Now use the two-dimensional vectors
\begin{align}
 f&=(\sigma s_+-4,\sigma d_+-4)^\vee,\qquad
 \eta=\alpha+f,\notag\\
 \theta&=\tfrac{\sigma^2}4(p_{s+}-p_{s-},p_{d+}-p_{d-})^\vee-f,\notag\\
 A_i&=(M_{(i,-),0}-6)/2,\qquad
 B_i=H_i+2\eta_i-(M_{(i,-),1}+M_{(i,+),1})/4,\notag\\
 e&=A-H,\qquad \Delta=H-\eta . \label{eq:AB}
\end{align}
The following are explicit functions of the six inputs.
\begin{align}
 m&=\frac{\det(H,B)}{\det(A,B)},&
 q&=\frac{\det(A,H)}{\det(A,B)},&
 K&=m\,\frac{\det(e,\Delta)}{\det(\Delta,\theta)},\notag\\
 b&=2K+4q,&
 P&=\frac{b\det(\Delta,\theta)}{2\det(e,\theta)},&
 V&=1-q-b/2,\qquad t=\eta+\tfrac Pm\theta .
 \label{eq:eliminated}
\end{align}
Set
\begin{align}
 4m\omega={}&-2(V-m)(H_2-c)
  +b\big((m-P)H_2/P-mt_2/P+c\big)-q(3G_--J_-)/2,\notag\\
 \alpha'={}&\alpha+\big(\omega+q\delta\sigma^2/(2m),\omega\big),
 \qquad I=P(t-\alpha'),\notag\\
 L_1'={}&\sum_{i=1}^2(M_{(i,+),1}-M_{(i,-),1}),\qquad
 L_2'=\sum_J M_{J,2}. \label{eq:Ivec}
\end{align}
To remove the last width parameter, compute
\begin{align}
 T_0={}&2-3V^2-12qm-b^2+P\big(6V-4K+(b^2-4V^2)/m\big)-P^2\notag\\
       &\hspace{12mm}-q^2\big(|H|^2+L_1'/2+|H-t|^2+2t\cdot e\big),\notag\\
 p_0={}&\sqrt{\frac{-T_0+\sqrt{T_0^2-4q^2|I|^2}}2},\qquad
 w=P-p_0,\qquad \phi=I/p_0,\qquad D'=e-\phi,\notag\\
 \ell={}&t+D',\qquad j=t-\phi,\qquad
 u_i=w+\frac{p_0 e_i}{D'_i},\qquad v_i=\frac{u_{3-i}-K}{2}
 \quad(i=1,2). \label{eq:widths}
\end{align}
In particular $\ell-j=e$. We use $D'$ for a vector and $D$ for a scalar.

\subsection{The six equations and their isolating box}\label{sec:isolating}

Abbreviate
\begin{align*}
 \mathcal E&=|\ell|^2+|H|^2-|j|^2+L_1'/2,\\
 \mathcal F&=\sum_{i=1}^2\left(\frac{P^2-w^2}{u_i-w}-w-\frac{P^2}{K}\right)e_i^2
                           +\frac{bq}K|\Delta|^2,\\
 \mathcal G&=(2V+b)|H|^2-4q|\eta|^2 .
\end{align*}
The six equations are
\begin{equation}\label{eq:six}
\begin{aligned}
 F_1(\xx)&= u_1+u_2-2K-w=0,\\
 F_2(\xx)&= 2+w^2-3V^2-|u|^2-12qm-q^2\mathcal E=0,\\
 F_3(\xx)&= 2\sum_{i=1}^2(u_i^3+2v_i^3)+(4q)^3+6q^2\mathcal F-b^3-2w^3=0,\\
 F_4(\xx)&=4+(4q)^3-\tfrac32 q(24m^2+2mqL_1'+q^2L_2')
                                  -(2V)^3-b^3-3q^2\mathcal G=0,\\
 F_5(\xx)&=\big(4(P-K)-5w/2\big)(v_1-v_2)+q^2\big((D'_1)^2-(D'_2)^2\big)=0,\\
 F_6(\xx)&=2p_0^2+2q^2|\phi|^2-|u-P\vone|^2-|v|^2-q^2|D'|^2=0 ,
\end{aligned}
\end{equation}
where $\vone=(1,1)$.
For the isolating box, write $[\,\cdot\,]_d$ for rounding each
entry to the nearest multiple of $10^{-d}$. Use the rational
starting point
\[
   v^{(0)}=(0.04659,\,0.02822,\,0.162,\,0.21292,\,0.00892,\,0.01052).
\]
Take eight steps $v^{(j+1)}=[v^{(j)}-DF(v^{(j)})^{-1}F(v^{(j)})]_{65}$.
Define
\begin{equation}\label{eq:box}
 \xi_0=[v^{(8)}]_{26},\qquad
 \BB=\{\xx:\|\xx-\xi_0\|_\infty\le 10^{-24}\}.
\end{equation}
Newton's method only specifies a rational centre. Existence and
uniqueness follow from the next argument on the whole box.

\begin{lemma}\label{lem:root}
All operations defining $F=(F_1,\ldots,F_6)$ are regular on $\BB$.
There is exactly one zero $\xx_*$ there. All its coordinates and the
value $C=(1+q(\xx_*))/2$ are algebraic. The strict bounds in
\cref{cor:num} hold.
\end{lemma}
\begin{proof}
Set $Y=[DF(\xi_0)^{-1}]_{17}$ and $G(v)=v-YF(v)$.
The integer calculation in \cref{sec:arithmetic} proves that the
operations are regular on $\BB$ and that
\begin{equation}\label{eq:contract}
 \sup_{\BB}\|DG\|_\infty<0.000672,\qquad
 \|G(\xi_0)-\xi_0\|_\infty<4.9\cdot10^{-27}.
\end{equation}
The first bound implies that $YDF(v)=\mathrm{Id}-DG(v)$ is invertible
by the geometric series. In particular $Y$ and $DF(v)$ are invertible.
The two bounds give $G(\BB)\subset\BB$, since
$0.000672\cdot10^{-24}+4.9\cdot10^{-27}<10^{-24}$.
The contraction theorem gives a unique fixed point there, necessarily
a zero of $F$. The nonsingular Jacobian gives algebraicity after
adjoining the five square roots. The next two subsections give
the algebraic argument and the strict bounds in \cref{cor:num}.
\end{proof}

\subsection{Algebraicity at a regular zero}

For algebraicity, introduce a variable for each of the five square
roots, append the equations equating their squares to the radicands
in evaluation order, and clear the nonzero denominators. These are
rational polynomial equations. The Jacobian at the resulting point
is nonsingular. Indeed the block with respect to the new variables
in the five new equations is triangular with nonzero diagonal, and
its Schur complement is $DF$ up to the nonzero row factors used to
clear denominators. For completeness, if the field generated by the
coordinates over $\Q$ had positive transcendence degree, differentiate
with respect to one member of a transcendence basis, keeping the other
members constant. This derivation extends to every finite algebraic
extension in characteristic zero by implicit differentiation of the
minimal polynomial of each new generator. Applied to the equations,
it would give a kernel vector of the Jacobian. The vector cannot vanish
since the generators determine the whole field and the chosen basis
element has derivative one. This proves the claim without requiring a
global finiteness assertion for the polynomial system.

\subsection{Checking the bounds by integer arithmetic}\label{sec:arithmetic}
Here and in subsequent interval tests an interval encloses every
permitted value, including its endpoints. Use units $1/N$ with
$N=10^{100}$. Add endpoints for addition and reflect for negation.
For multiplication take the least and greatest of the four products of
integer endpoints, divide by $N$ and round down and up respectively.
For an interval $[l,u]/N$ excluding zero use
$[\floor{N^2/u},\ceil{N^2/l}]/N$ for its reciprocal.
For a positive interval take integer square roots of $Nl,Nu$ and add
one to the upper result. These rules apply to negative numbers using
floor division. Integers and terminating decimals here are exact.

Evaluate \eqref{eq:firstmicro}--\eqref{eq:six} once for each input
index $i$, replacing $v_j$ by the pair $(\BB_j,\ind_{i=j})$ and each
constant $k$ by $(k,0)$. Add the pairs componentwise. Use the rules
\[
 (a,b)(c,d)=(ac,ad+bc),\quad
 \frac{(a,b)}{(c,d)}=(a/c,(b-(a/c)d)/c),\quad
 \sqrt{(a,b)}=(\sqrt a,b/(2\sqrt a)).
\]
Powers can be taken by repeated multiplication. Check each denominator
excludes zero and each radicand has positive lower endpoint. Collect
the second components in column $i$ of an interval matrix $J$.
To check every rounded input above, start at $v^{(0)}$ and evaluate
the Jacobian on each successive point by these same rules. Invert it
by Gauss--Jordan elimination on the augmented matrix, pivoting on the
largest absolute midpoint among the available entries in the column.
Check that each pivot excludes zero and that the endpoints round to
the same value at each prescribed rounding. As checks on the calculation,
the eight step lengths in the maximum norm are less than
\[
  (7\cdot10^{-5},\,2\cdot10^{-5},\,7\cdot10^{-6},\,9\cdot10^{-8},
     \,2\cdot10^{-8},\,8\cdot10^{-15},\,10^{-19},\,4\cdot10^{-37}).
\]
For an interval $[l,u]$ write $\operatorname{mag}=\max(|l|,|u|)$.
The following are upper bounds for the row sums of the magnitudes
of $I_6-YJ$, in units of $10^{-6}$,
\[
                 (205,\ 467,\ 672,\ 348,\ 222,\ 664).
\]
For the displacement evaluate the first components only, at $\xi_0$,
and take the maximum magnitude in $YF(\xi_0)$. In both tests it is
important to form the matrix products before taking magnitudes.

For a sharper enclosure, let $\xi_1$ be $v^{(8)}$ truncated to
60 places and let $\BB_1$ have centre $\xi_1$ and radius $10^{-58}$.
Then $\BB_1\subset\BB$ and $\|YF(\xi_1)\|_\infty<10^{-60}$, so $G$ also
maps $\BB_1$ into itself. Substituting $\BB_1$ into
\eqref{eq:firstmicro}--\eqref{eq:eliminated} gives the bounds in
\cref{cor:num} with interval width less than $10^{-49}$ before rounding.

All strict inequalities in the remaining checks can use $\BB_1$.
Equalities follow from the equations themselves. In particular,
on $\BB_1$ one has
\[
  0.048<\det(A,B)<0.049,\qquad
  0.0015<\det(\Delta,\theta)<0.0016,\qquad
  0.0016<\det(e,\theta)<0.0017 .
\]
This verifies the independence required in \eqref{eq:mAB} and
\eqref{eq:solveKP}.

\subsection{Checking the moment equations after substitution}\label{sec:momentproof}

\begin{lemma}\label{lem:moments}
The distributions of \cref{sec:channels} at $\xx_*$ satisfy
all the moment identities of \cref{sec:balances}.
\end{lemma}
\begin{proof}
First, \eqref{eq:eliminated}, \eqref{eq:widths} and $F_1=0$ give
\begin{equation}\label{eq:basicwidths}
 K=b/2-2q,\quad w=2(v_1+v_2),\quad u_i=K+2v_{3-i},\quad
 u_i+2v_i=K+w,\quad 2V=a_L .
\end{equation}
These give the mass relations for $\mathcal L$ directly. By
\eqref{eq:armmass} the two masses to subtract on axis $i$ are
$q(6-2\varepsilon A_i)/4$. Thus each remaining high mass is
\[
 \frac{1-u_i-\varepsilon q\ell_i}{2}-v_i
             -\frac q4(6-2\varepsilon A_i)
   =\frac{V-w}2+\frac{\varepsilon q}2(H_i-j_i)
\]
since $\ell-j=e=A-H$. The outer masses on side $\varepsilon$ are
$(V-w+\varepsilon q(\hq H_k-\hq j_k))/4$.
These give the required sums. The two inner masses are $(V-w)/2$.

For the aggregate first moments, the actual masses and first
moments in \cref{sec:extract} are obtained by translating the
distributions in \cref{tab:arms} by $\varepsilon m$ after scaling
positions by $q$ and mass by $q/4$. Thus $A_i$ in that subsection
is $(M_{(i,-),0}-6)/2$ by \eqref{eq:armmass}, and
$T_i=(M_{(i,-),1}+M_{(i,+),1})/4$. This gives exactly the vectors
in \eqref{eq:AB}. Consequently \eqref{eq:eliminated} proves both
total first moment equations.

Separately, the aggregate relations for $\mathcal L$ are
\begin{equation}\label{eq:firstlow}
 u_i\ell_i+2v_it_i-wj_i=bH_i/2-2q\eta_i .
\end{equation}
From \eqref{eq:widths},
\begin{equation}\label{eq:seamsigned}
 (u_i-w)D'_i=(P-w)e_i,\qquad
 (u_i-P)D'_i=(P-w)\phi_i=P(t_i-\alpha'_i).
\end{equation}
Thus the left side in \eqref{eq:firstlow} is $Kt_i+Pe_i$.
Equation \eqref{eq:solveKP} follows from the determinants in
\eqref{eq:eliminated} since the two test vectors $\Delta,\theta$
are independent. It gives the required identity using
$t=\eta+P\theta/m$ and $K=b/2-2q$. Subtraction now gives the
aggregate first moments in $\mathcal H$.

The special absolute moment identity is $4V(v_1+v_2)=2Vw$.
In the high problem the absolute first moments on the two sides of
the required identity are
\begin{align*}
 &1-|u|^2/2-q^2|\ell|^2/2-Vw-6qm-q^2 L_1'/4,\\
 &(3V^2-2Vw-w^2)/2+q^2(|H|^2-|j|^2)/2 .
\end{align*}
Equality is $F_2=0$.

For the second moments use
$\int_{[c\pm a]}z^2\dd z=2a^3/3+2ac^2$. For the two problems together
the axes contribute $2/3-q(24m^2+2mqL_1'+q^2L_2')/4$. The diagonals
contribute
\[
       ((2V)^3+b^3-(4q)^3)/3+q^2\mathcal G .
\]
The required identity is $F_4=0$. In the low problem alone the terms
in $V^2$ cancel by \eqref{eq:basicwidths}. Three times the excess of
twice the sum on the axes over the sum on the diagonals is
\[
  2\sum_i(u_i^3+2v_i^3)+(4q)^3-b^3-2w^3+
  6q^2\left(\sum_i(u_i\ell_i^2+2v_it_i^2)
                      -w|j|^2-\tfrac b2|H|^2+2q|\eta|^2\right).
\]
The parenthesis is $\mathcal F$. To verify this expand
$\ell_i=t_i+D'_i$ and $j_i=\ell_i-e_i$. The terms in $D'_i$ not
involving $t_i$ reduce by \eqref{eq:seamsigned} to
$((P^2-w^2)/(u_i-w)-w)e_i^2$. For the other terms use
\[
 Kt_i^2+2Pt_i e_i-\tfrac b2 H_i^2+2q\eta_i^2
   =\tfrac{bq}K(H_i-\eta_i)^2-\tfrac{P^2}K e_i^2 ,
\]
which follows by squaring $Kt_i+Pe_i=bH_i/2-2q\eta_i$.
This proves the last assertion by $F_3=0$.
\end{proof}

\section{The five local couplings}\label{app:local}

We prove \cref{lem:local} for the five pairs in \eqref{eq:edges}.
The two problems with three projections are treated in
\cref{app:transport}. We give the costs also outside the occupied
intervals, since the lower bound must apply to every cell.

\subsection{Coordinates for the seven axis intervals}\label{sec:localmain}

Throughout this appendix the formulas in \cref{sec:localparam,sec:elim} are
evaluated at $\xx_*$. For an axis label in one of seven small intervals
use the local coordinate $u$ in the following table. Here $m,q,a,c$ are
fixed, the axis name specifies the family, and the residue in the second
column is given modulo two. Define
\[
 e_0=(2a+2)/3,\qquad f_0=a-c-e_0,\qquad g_0=a+c-e_0 .
\]
\begin{center}
\begin{tabular}{@{}ccl@{\qquad}ccl@{}}
\toprule
Name&Parity&Board coordinate&Name&Parity&Board coordinate\\
\midrule
$\Aq$&odd&$-m+q(a+\sigma u)$&$\Eq$&even&$-1+q(e_0+\sigma u)$\\
$\Bq$&odd&$ m+q(a+\sigma u)$&$\Fq$&even&$-1-q(f_0+\sigma u)$\\
$\Cq$&odd&$-m+q(c+\sigma u)$&$\Gq$&even&$ 1+q(g_0+\sigma u)$\\
$\Dq$&odd&$ m+q(c+\sigma u)$&&&\\
\bottomrule
\end{tabular}
\end{center}
The first axis has names $\Aq,\Bq,\Eq$, the second
$\Cq,\Dq,\Fq,\Gq$. In particular the direction on $\Fq$ is reversed.
Write $Q$ for any name. The allowed coordinates on the even axes are
$[-E_-,E_+],[-F_-,F_+],[-g_-,g_+]$ respectively, where
\[
 E_-=\frac{e_0}{\sigma},\qquad E_+=\frac{2-e_0}{\sigma},\qquad
 F_-=\frac{S+f_0}{\sigma},\qquad F_+=-\frac{f_0}{\sigma}.
\]
Indeed $\sigma g_-=D+g_0$, $\sigma g_+=-g_0$ and $E_\pm=F_\pm+g_\pm$
by \eqref{eq:geometry}--\eqref{eq:H}. Thus we use exactly the strips
\eqref{eq:strips}. The local coordinate $v$ on a diagonal is given by
\[
               s=q(a+c+\sigma v),\qquad d=q(a-c+\sigma v)
\]
in the respective families. Prescribe unit density on $[-s_-,s_+]$
and $[-d_-,d_+]$ in the local coordinates. Their lengths in board
coordinates are both $8q$. In fact substitution gives
\begin{equation}\label{eq:localwidth}
 s_-+s_+=d_-+d_+=8/\sigma,\qquad
 \sigma s_+-4=\hq f_1,\qquad \sigma d_+-4=\hq f_2 .
\end{equation}
For the first equality on the sum side, substitute $z_0,k_0$ in
$s_-+s_+$ and use the defining equation for $d_0$. Thus the centres in
board coordinates are $q\hq\eta_1,q\hq\eta_2$. For the difference
side distinguish the inner interval $[-d^\circ_-,d^\circ_+]$, where
\begin{equation}\label{eq:di}
 d^\circ_-=(S+a-c)/\sigma=d_--(2-y),\qquad
 d^\circ_+=(2-a+c)/\sigma=d_+-(2+y).
\end{equation}
Its endpoints in board coordinates are $-qS$ and $2q$.
It is exactly the range available from $\Eq,\Fq$.

\subsection{Position as a function of slope}\label{sec:positions}

For $-h\le t\le z_0+k_0$ let $X_Q(t)$ be the position on axis $Q$
at slope $t$. All $X_Q(0)=0$. Write
$X_Q^\varepsilon(t)=\varepsilon X_Q(\varepsilon t)$ for $t\ge0$,
$\varepsilon=\pm1$, and use the same convention for positions of
diagonals. At a jump include both limits and the interval in between.
At the left endpoint $-h$ this convention includes a terminal interval.
Values at individual points do not affect any integral.

The two tables give the successive right endpoints in the slope
variable, together with the derivatives of the five indicated positions.
At $h$ insert the jumps specified below. In each table entries are read
downward from $t=0$.
\begin{center}
\begin{tabular}{@{}c|ccccc@{}}
$t$ on $-$ & $\Aq$&$\Bq$&$\Cq$&$\Dq$&$\Gq$\\ \hline
$l_-$ &1&1&1&1&$2/3$\\
$t_0$ & $1/2$&1&1&1&$1/2$\\
$c_-$ &1&1&1&1&0\\
$v_-$ &1&1&$1/3$&1&0\\
$n_0$ &$7/13$&1&$7/13$&1&0\\
$b_-$ &$1/3$&1&$1/3$&1&0\\
$b_-+2x$ &$1/2$&1&0&$1/2$&0\\
$h$ &0&0&0&0&0\\
\end{tabular}
\hspace{8mm}
\begin{tabular}{@{}c|ccccc@{}}
$t$ on $+$ & $\Aq$&$\Bq$&$\Cq$&$\Dq$&$\Gq$\\ \hline
$l_+$ &1&1&1&1&$2/3$\\
$c_-$ &$1/2$&1&1&1&$1/2$\\
$c_+$ &$1/3$&1&1&1&$2/3$\\
$v_-$ &$1/3$&1&0&1&$2/3$\\
$n_0$ &$5/13$&1&0&1&$8/13$\\
$v_+$ &1&1&0&1&0\\
$b_+$ &$1/3$&1&$1/3$&1&0\\
$b_++2x_+$ &0&$1/2$&$1/2$&1&0\\
$h$ &0&0&0&0&0\\
$e_+-2x_+$ &0&0&0&0&0\\
$e_+$ &0&$1/2$&$1/2$&1&0\\
$z_0$ &$1/3$&1&$1/3$&1&0\\
$z_0+k_0$ &1&1&0&1&0\\
\end{tabular}
\end{center}
Use the following positions for the two remaining axes.
\begin{equation}\label{eq:EF}
 X_{\Eq}^\varepsilon
  =\min(E_\varepsilon,X_{\Aq}^\varepsilon+X_{\Dq}^\varepsilon
                            -X_{\Gq}^\varepsilon),\qquad
 X_{\Fq}^\varepsilon=X_{\Eq}^\varepsilon-X_{\Gq}^\varepsilon .
\end{equation}
The positions on $\Gq$ reach $g_-,g_+$ at $t_0,n_0$.
On $\Eq$ the stopping times $t_E^-,t_E^+$ lie in $(v_-,n_0)$,
$(v_+,b_+)$ respectively. This also proves monotonicity on $\Fq$ by
subtraction of the given derivatives. The positions of the sum and
inner difference are
\[
 X_s=X_{\Aq}+X_{\Dq},\qquad X_d^\circ=X_{\Eq}+X_{\Fq}.
\]
Stop $X_s^-$ at $s_-$ during its terminal jump.

Here are explicit jump intervals in the position variable. Set
\[
 a_m=h-B_--(R+2x)/3,\quad a_p=h-B_+-t_+/3,\quad
 a_e=a_p+3/2+y/4
\]
and use $a_{\rm end},c_{\rm end}$ from \cref{tab:arms}. Denote by
$Q_\varepsilon$ the interval in the corresponding row and column.
\begin{equation}\label{eq:jumps}
\begin{array}{c|cc}
 &-&+\\ \hline
 \Aq &[a_m+x,a_{\rm end}] &[a_p,a_e]\\
 \Bq &[h-R,h+R]&[b_++x_+,e_+-x_+]\\
 \Cq &[a_m,c_{\rm end}] &[a_p+x_+,a_e-x_+]\\
 \Dq &[b_-+x,h+r_-]&[b_++2x_+,e_+-2x_+]\\ \hline
 s &[a_m+b_-+2x,s_-]&[a_p+b_++2x_+,a_e+e_+-2x_+]\\
 d &[d^\circ_-,d_-]&[d^\circ_+,d_+]
\end{array}
\end{equation}
The last row supplies the two outer intervals directly at slopes
$-h,h$. Below we write $I_{s\pm},I_{d\pm}$ for the last two rows.

We record the checks on this description. Integrating the derivatives
to $v_-$ gives $X_{\Aq}^-=X_{\Cq}^-=v_--\lambda$. At $n_0$ the two
$\Aq$ positions are $v_--\lambda+7(n_0-v_-)/13$ and $n_0-\rho$.
Thus $X_{\Aq}^-=X_{\Cq}^-=a_m$ at $b_-$ and
$X_{\Aq}^+=X_{\Cq}^+=a_p$ at $b_+$. These identities follow on
inserting \eqref{eq:geometry}, \eqref{eq:breaks}. They give the left
ends of the jumps in \eqref{eq:jumps}. From the right ends,
$X_{\Aq}^+(e_+)=X_{\Cq}^+(e_+)=a_e$ and
$X_{\Bq}^+(e_+)=X_{\Dq}^+(e_+)=e_+$. The common position of
$\Aq,\Cq$ at $z_0$ is $z_0+Z$. The last segment therefore takes the
sum to $s_+$. On the negative side $s_-$ is strictly below both
$a_{\rm end}+h+r_-$ and $c_{\rm end}+h+R$.

For clarity, the following are values rounded to within $0.001$,
obtained by substitution of $\BB_1$ using the rules of \cref{app:number}.
They give the order checks, with $0.008<x<0.010$ and $0.002<x_+<0.003$.
\[
\begin{array}{c|rrrrrrr}
  &l_-&t_0&l_+&c_-&c_+&v_-&n_0\\ \hline
  &.018&.112&.222&.340&.378&.410&.502\\[1mm]
  &v_+&b_+&b_-&h&e_+&z_0&k_0\\ \hline
  &.540&1.018&1.041&1.272&1.526&1.700&.036
\end{array}
\]
To locate the stopping times solve $X_{\Aq}^\varepsilon(t)+t
=E_\varepsilon+g_\varepsilon$ by linear interpolation on the two
stated intervals. This gives
$0.485<t_E^-<0.486$ and $0.822<t_E^+<0.824$.

\subsection{The cost functions and their contacts}\label{sec:localcost}

Put $\mathcal T=[-h,z_0+k_0]$ and
\[
  Y_Q(t)=\int_0^t X_Q(a')\dd a',\qquad
  K_Q^0(u)=\max_{t\in\mathcal T}\{tu-Y_Q(t)\}.
\]
The graph of a nondecreasing position is the set of slopes of its
convex primitive, with the vertical segment inserted at each jump.
Consequently $K_Q^0(u)=tu-Y_Q(t)$ whenever $u\in X_Q(t)$. To see
this directly, integrate $X_Q-u$ from $t$ to any other point. The
result is nonnegative. This argument also applies at a terminal jump.
For even names put $K_Q=K_Q^0$. For odd names put
\[
                  K_Q(u)=\max\{u^2/2,K_Q^0(u)\}.
\]
We will check explicitly that this last maximum preserves the
contact on each indicated graph.

For $Q$ odd introduce the area
$g_Q(t)=t^2/2-Y_Q(t)$ and put $g_Q^\varepsilon(t)=g_Q(\varepsilon t)$.
A linear piece $[l,r]$ of any oriented position changes the area by
\begin{equation}\label{eq:trap}
 \tfrac12(r-l)\big(l-X_Q^\varepsilon(l)+r-X_Q^\varepsilon(r)\big)
\end{equation}
using the limits on that piece. We first verify
\begin{align}
  Y_{\Aq}(t)+Y_{\Dq}(t)&\ge Y_{\Bq}(t)+Y_{\Cq}(t)-\delta ,
                     &&t\in\mathcal T, \label{eq:Vcomp}\\
  Y_{\Aq}(t)+Y_{\Dq}(t)&\ge Y_{\Eq}(t)+Y_{\Gq}(t),
                     &&t\in\mathcal T, \label{eq:Wcomp}\\
  Y_{\Eq}(t)+Y_{\Fq}(t)&\ge Y_{\Aq}(t)+Y_{\Cq}(-t),
                     &&-t_E^-\le t\le t_E^+. \label{eq:Rcomp}
\end{align}

For \eqref{eq:Vcomp}, the positions on $\Bq,\Dq$ equal $t$ in
oriented coordinates up to $v_\pm$. The lag $t-X_{\Aq}^\pm(t)$
is at least $t-X_{\Cq}^\pm(t)$ up to $v_\pm$, by the derivative
tables and equality at $v_\pm$. Its integrated excess over the latter
lag at $v_\pm$ is precisely $\delta$. To check the two equalities,
write $a_v=l_++(c_--l_+)/2+(v_--c_-)/3$ and
\[
 G_n=\frac{(c_--l_+)^2}{4}
 +\frac{v_--c_-}{2}\left(\frac{c_--l_+}2+v_--a_v\right)
 +\frac{n_0-v_-}{2}(v_--a_v+\rho).
\]
Here $G_n=g_{\Aq}^+(n_0)$. Applying \eqref{eq:trap} gives
\begin{equation}\label{eq:active}
 \lambda(v_--t_0+\lambda/4)=\delta,\qquad
 G_n+\rho(v_+-n_0)-\rho^2/2=\delta .
\end{equation}
Indeed, the first identity reduces to the formula for $g$ in
\eqref{eq:geometry}. For the second, inserting $l_+,c_-,n_0,v_\pm,h$
and collecting the coefficient of $B_+$ gives
\[
  3\rho\big(B_-+\rho-(4\lambda-\rho+6z)/3-B_+\big)
                  =2(\delta-\lambda^2/4-c_0)
\]
as in \eqref{eq:lags}. After $v_\pm$ the two sums of positions
are equal wherever the slope has not yet reached $h$ on the negative
side or $z_0$ on the positive side. This remains true through the
positive jump, as seen by adding the corresponding endpoints.
After $z_0$ the difference of the two sides of \eqref{eq:Vcomp} is
$(t-z_0)^2/2$. This proves \eqref{eq:Vcomp}.

Inequality \eqref{eq:Wcomp} follows by integration of \eqref{eq:EF}
and is an equality until $t_E^\pm$. For \eqref{eq:Rcomp}, in oriented
coordinates the derivatives of the two sides with respect to the
nonnegative parameter are
\[
  2X_{\Eq}^\pm-X_{\Gq}^\pm,\qquad X_{\Aq}^\pm+X_{\Cq}^\mp .
\]
They agree until $X_{\Gq}^\pm$ reaches its endpoint. This follows
by substituting the derivatives in the two tables, splitting at the
breaks of either sign. From then until $t_E^\pm$ the first expression
increases at rate $2((X_{\Aq}^\pm)'+1)$ and the second at rate at
most $(X_{\Aq}^\pm)'+1$. This proves \eqref{eq:Rcomp}.

We next compute the areas at the jumps and at the final points.
On a segment of slope $1/3$ the quantity
$g_Q^\varepsilon-\tfrac34(t-X_Q^\varepsilon)^2$ is constant.
For $\Cq$ its values on $[n_0,b_-]$ and $[v_+,b_+]$ are
$c_0$ and $-\rho^2/4$. For example, on the negative side the lag
at $v_-$ is $\lambda$, the area is $3\lambda^2/4$, and the lag
at $n_0$ is $\lambda+3z/2$. The trapezoid between these points
gives the claimed $c_0$. On the positive side the area at $v_+$
is $\rho^2/2$. The corresponding constants on $\Aq$ are higher by
$\delta$ by \eqref{eq:active}.

Integrating to $h$ now gives the following identities, where the
constants on the right are those of \eqref{eq:endgaps}.
\begin{align*}
 g_{\Cq}^-(h)&=\tfrac34B_-^2+c_0+(R+2x)^2/6=g_{C-},\\
 g_{\Aq}^-(h)&=g_{C-}+\delta-x(R+x)=g_{A-},\\
 g_{\Aq}^+(h)&=\tfrac34B_+^2-\rho^2/4+\delta+t_+^2/6=g_{A+},\\
 g_{\Cq}^+(h)&=g_{A+}-\delta-x_+(t_+-x_+)=g_{C+}.
\end{align*}
For the first two equalities with the prescribed endpoint gaps,
square $B_-+2j_-$ in \eqref{eq:lags} and use the definition of
$\delta$. On $\Bq,\Dq$ the two negative areas are $R^2/2,r_-^2/2$.
On the positive side the graphs on these two axes between $b_+$ and
$e_+$ are symmetric about $(h,h)$ by a half turn. Their areas are
therefore zero at $e_+$ and thereafter.

To check the last contact on $\Cq$, put $a_z=z_0+Z$. The calculation
using \eqref{eq:trap} is
\begin{align*}
 g_{\Cq}^+(z_0)
 &=g_{C+}+t_+\big((e_++h)/2-a_e\big)+x_+(t_+-x_+)\\
 &\quad +(z_0-e_+)(z_0+e_+-a_z-a_e)/2\\
 &=\tfrac34 Z^2-\rho^2/4+2B_+-4/3=Z^2/2 .
\end{align*}
The positive term $x_+(t_+-x_+)$ accounts for the sloping segment
just before $e_+$ and its preceding constant segment. The last equality
is the definition of $Z$. Since $g_{\Aq}^+(z_0)=Z^2/2+\delta$,
the last segment of length $k_0=\delta/Z$ brings this area to $Z^2/2$.

Here is why these area computations suffice. At $u=X_Q(t)$ the
difference between the selected affine function and $u^2/2$ is
\[
                  g_Q(t)-(u-t)^2/2 .
\]
On a smooth piece its oriented derivative is
$(t-X_Q^\varepsilon)(X_Q^\varepsilon)'$. Each odd position lies
at or below $t$ before the jump, and at or above $t$ afterwards.
For $\Aq,\Cq$ this follows on the positive side from the final
lag $-Z$ at $z_0$, since the rates are at most one. For $\Bq,\Dq$
it follows from symmetry. The negative ends in \eqref{eq:jumps}
are all beyond $h$. The displayed difference starts and ends at zero
by the endpoint calculations, using $z_0$ as the last moving slope
on $\Cq$. It is therefore nonnegative on the ordinary pieces and
at both ends of each jump. On the jump it is concave as a function
of $u$, hence nonnegative throughout. Outside the extreme positions
the endpoint affine function stays below the quadratic. This proves
contact with $K_Q$ on the position graphs. On the portions $X_Q=t$
with $g_Q=0$, the cost equals the quadratic. Comparing with
\cref{tab:arms} gives the assertion about slack density.

Define
\begin{align}
 P_s(v)&=\max_{t\in\mathcal T}\{tv-Y_{\Aq}(t)-Y_{\Dq}(t)\},\notag\\
 P_d^\circ(v)&=\max_{-t_E^-\le t\le t_E^+}
                      \{tv-Y_{\Eq}(t)-Y_{\Fq}(t)\},\notag\\
 P_d^\varepsilon(v)&=\varepsilon hv-Y_{\Aq}(\varepsilon h)
                                      -Y_{\Cq}(-\varepsilon h).
 \label{eq:demandcosts}
\end{align}
Use $P_d=P_d^\circ$ on the closed inner interval and $P_d^\varepsilon$
on the corresponding exterior side. Inequalities
\eqref{eq:Vcomp}--\eqref{eq:Rcomp} imply \eqref{eq:localdual} by
taking maxima. In the exterior the pair $\Eq,\Fq$ cannot occur.
At a shared slope all these inequalities are equalities when the
corresponding comparison is tight and the positions give the specified
sum or difference. The difference uses opposite slopes on the two
odd axes.

The values at the four endpoints are just $p_{s\pm},p_{d\pm}$
of \eqref{eq:endvalues}. The exterior values exceed the interior
ones at the two cuts. The differences lie in $(0.611,0.614)$ on
the negative side and $(0.361,0.364)$ on the positive side. To
verify these bounds subtract
$t_E^\varepsilon d^\circ_\varepsilon-Y_{\Eq}(\varepsilon t_E^\varepsilon)
-Y_{\Fq}(\varepsilon t_E^\varepsilon)$ from
$p_{d\varepsilon}-h(2+\varepsilon y)$, integrating each affine piece
by its endpoint average. Two further useful identities are
\begin{equation}\label{eq:evencost}
 K_{\Eq}(-E_-)=K_{\Fq}(-F_-)+K_{\Gq}(-g_-),\quad
 \sigma^2 K_{\Gq}(-g_-)=G_-,\quad
 \sigma^2 P_d^-(-d^\circ_-)=J_- .
\end{equation}
The first uses \eqref{eq:EF} at the common terminal slope. For the
second, integrate the last column of the negative table to get
$Y_{\Gq}(-t_0)=(t_0^2-\lambda^2)/3$. The third is affine evaluation.

\subsection{Flows between jumps}

We give the local measure by its mass per unit of slope on each of
the five types, followed by its mass at the two jumps. On the smooth
pieces use primes to denote derivatives in the oriented variable,
suppressing the sign on $X$. Write $U(t),V_0(t),W_0(t),R_0(t),J(t)$
for the five rates. Set
\begin{equation}\label{eq:rates}
 W_0=2X_{\Gq}',\qquad R_0=X_{\Gq}',\qquad
 J=2X_{\Fq}',\qquad U+V_0=X_{\Aq}'+X_{\Dq}'-W_0 .
\end{equation}
Before $v_\pm$ put $V_0=0$. Thereafter take the following pairs.
\begin{center}\small
\begin{tabular}{@{}cc@{\qquad}cc@{}}
\toprule
Negative interval & $(U,V_0)$ & Positive interval & $(U,V_0)$\\
\midrule
$v_-,n_0$&$(14/13,6/13)$&$v_+,b_+$&$(2/3,2/3)$\\
$n_0,b_-$&$(2/3,2/3)$&$b_+,b_++2x_+$&$(0,1)$\\
$b_-,b_-+2x$&$(1,0)$&$b_++2x_+,e_+-2x_+$&$(0,0)$\\
$b_-+2x,h$&$(0,0)$&$e_+-2x_+,e_+$&$(0,1)$\\
&&$e_+,z_0$&$(2/3,2/3)$\\
&&$z_0,z_0+k_0$&$(2,0)$\\
\bottomrule
\end{tabular}
\end{center}
For each rate push forward its multiple of length measure by the
positions in its column of \eqref{eq:edges}. For $R_0$ take
$X_{\Aq}(t)$ and $X_{\Cq}(-t)$ in signed coordinates. A positive
rate only occurs where the corresponding comparison
\eqref{eq:Vcomp}, \eqref{eq:Wcomp} or \eqref{eq:Rcomp} is an equality
if that comparison is needed. The positions therefore yield equality
in \eqref{eq:localdual}.

The first three rates sum to $X_s'$. The last two sum to
$2X_{\Eq}'-X_{\Gq}'=(X_d^\circ)'$. Thus we supply the required
density one except on the four jump intervals. For the even axes
the rates are $W_0+J,J,W_0$, equal to twice the respective position
derivatives. The rates on the odd axes are
\[
           U+R_0,\qquad V_0,\qquad V_0+R_0^{\rm opp},\qquad U,
\]
where the superscript means use the opposite sign at the same
nonnegative parameter, extending rates by zero. Each is zero on
a piece where its position is constant. Dividing by the nonzero
position derivatives gives \cref{tab:arms} away from the jumps.
For example, on $(v_-,n_0)$ on the negative side the rates on
$\Aq,\Cq$ are respectively $14/13$ and $6/13+8/13$. Both positions
have derivative $7/13$, giving density two. On the positive side
the rate on $\Aq$ there is $2/13+8/13$, divided by $5/13$.
On $\Bq,\Dq$ every smooth piece carrying density less than two
has position equal to the slope. These computations also explain
why the two signs enter the tables for the densities differently.

\subsection{Splitting the jumps}\label{sec:splitjump}

In this subsection all intervals are written in nonnegative
coordinates. For an interval $I$ put $w(I)=|I|$ and
$L(I)=\int_I t\dd t$. We have two tasks at each jump. Fill the
four intervals for axes in \eqref{eq:jumps} at density two, and
supply the intervals for the sums and differences at density one.
For the differences we take \emph{sums of magnitudes} on opposite
sides of $\Aq,\Cq$.

On $I_{s+}$ use constant fractions
$2w(\Dq_+)/w(I_{s+})$ and $2w(\Bq_+)/w(I_{s+})$ for $U,V_0$.
These add to one. In the first fraction send the sum coordinate
affinely and increasingly onto $\Dq_+$, and let the other coordinate
be the sum minus this image. It runs increasingly through $\Aq_+$,
by the endpoints in \eqref{eq:jumps}. Treat the second fraction
identically using $\Bq_+,\Cq_+$. The residual densities on
$\Aq_+,\Cq_+$ are constant and equal to
\begin{equation}\label{eq:jumpres}
       r_A=2\big(1-w(\Dq_+)/w(\Aq_+)\big),\qquad
       r_C=2\big(1-w(\Bq_+)/w(\Cq_+)\big) .
\end{equation}

Write $M=I_{s-}$ for the next calculation. Split $M$ into equal
halves, using fractions $\beta-\omega_0$ and $\beta+\omega_0$ for
$U$ in that order, where
\begin{align*}
 \beta&=2w(\Dq_-)/w(M),\\
 \omega_0&=\frac{4}{w(M)^2}
 \left(2L(\Aq_-)+2L(\Dq_-)+r_C L(\Cq_+)-L(I_{d-})-\beta L(M)\right).
\end{align*}
Use the complementary fractions for $V_0$. Substitution gives
$0.396<\beta-\omega_0<0.397$ and $0.624<\beta+\omega_0<0.625$.
The identity $w(M)=2(w(\Dq_-)+w(\Bq_-))$ follows from
\eqref{eq:jumps}. Send the part assigned to $U$ increasingly to
density two on $\Dq_-$, again taking the first coordinate by
subtraction. The part assigned to $V_0$ goes to density two on
$\Bq_-$, with the other coordinate obtained by subtraction.

Here are the exact residual distributions. Given $I=[l,r]$ and two
fractions $p_1,p_2$, start at $l$ and use successive lengths and
densities
\begin{equation}\label{eq:resid}
 \left(\frac{w(M)}2(1-p_i/2),\ \frac{2(1-p_i)}{1-p_i/2}\right)
                 \quad(i=1,2),
\end{equation}
then density two up to $r$. Denote this measure by $\nu(I,p_1,p_2)$.
Indeed on a half of $M$ the subtracted coordinate has derivative
$p_i/2$, so the other coordinate has derivative $1-p_i/2$ and
uses density $p_i/(1-p_i/2)$. The final lengths left at density two
are positive, since $s_-$ lies below the two full sums of upper
endpoints. Let $\mathcal U(I)$ denote length measure on $I$.
The only remaining problems have the following three marginals
on $u,v,u+v$, respectively.
\begin{equation}\label{eq:twotriples}
\begin{array}{c|ccc}
 &u&v&u+v\\ \hline
 - &\nu(\Aq_-,\beta-\omega_0,\beta+\omega_0)
     & r_C\mathcal U(\Cq_+)& \mathcal U(I_{d-})\\
 + &\nu(\Cq_-,1-\beta+\omega_0,1-\beta-\omega_0)
     & r_A\mathcal U(\Aq_+)& \mathcal U(I_{d+})
\end{array}
\end{equation}

We verify the compatibility conditions for both rows. Their three
masses are $2-y$ and $2+y$ respectively. For instance the first row
gives
\[
 2(w(\Aq_-)+w(\Dq_-))-w(M)
       =2(w(\Cq_+)-w(\Bq_+))=2-y
\]
on substituting the endpoints. The first moment of the part of $M$
used by $U$ is $\beta L(M)+\omega_0 w(M)^2/4$.
Subtracting the moment $2L(\Dq_-)$ gives the moment used on $\Aq_-$.
Consequently the first two moments of degree one in the negative
row sum to the third, by the formula for $\omega_0$.

To check the other row, sum both desired identities before removing
the already matched sums. The required equality is
\begin{equation}\label{eq:jumpmom}
       2\sum_{Q\ {\rm odd},\,\varepsilon}L(Q_\varepsilon)
              =\sum_{\varepsilon}\big(L(I_{s\varepsilon})+
                                         L(I_{d\varepsilon})\big).
\end{equation}
For an explicit expansion put $T=R+2x$. Then
\[
 a_{\rm end}=a_m+1-y/2+r_-+T,\qquad
 c_{\rm end}=a_m+1+y/2+2R,\qquad
 s_-=a_m+b_-+2(r_-+T+2R).
\]
Using $L([l,r])=(r^2-l^2)/2$, the left side minus the right side of
\eqref{eq:jumpmom} becomes
\[
 -8R(R+r_-+x)+26/3+W-4B_--4B_+
 +8h-16+4d_0-y^2/2+y(R-r_--2x)-2yL_0 .
\]
This vanishes by \eqref{eq:L0}. In particular the definition of $L_0$
is the jump moment equation solved for the remaining translation.

\Cref{lem:positive} supplies the nonnegative measures for
\eqref{eq:twotriples}. On each of them the costs in \eqref{eq:localdual}
are affine at the common slope. The jump measures therefore preserve
equality, including the two previously matched sums. The measure now
has total mass $16/\sigma$ in local units, by \eqref{eq:localwidth}.
Its even mass is $4/\sigma$ by the length of the $\Eq$ interval.
Returning to board units proves \cref{lem:local}. In particular
\begin{equation}\label{eq:armmass}
 M_{\Aq,0}+M_{\Bq,0}=M_{\Cq,0}+M_{\Dq,0}=12 .
\end{equation}
This last identity also follows by summing \cref{tab:arms} directly.

\section{Quadratic weights and stationarity}\label{app:large}

\Cref{sec:momentproof} verified the first four equations from the
construction. We now derive the last two by matching the line
weights at the ends of the intervals. We also justify the
elimination of $\omega$ and $p_0$. Here and below we use the
labelling of \cref{sec:channels} and the local coordinates in
\cref{sec:localmain}.

\subsection{Quadratic weights on the nine regions}\label{sec:constructionweights}

A choice of line weights is useful if the sum of the four weights on
each occupied cell of the construction equals one, and their sum on
any other cell is at most one. Here we derive the equalities. The
global inequalities, including those for perturbed weights, are
proved in \cref{app:minimum}.

Choose the positive scale $r=0.656608$. Define
\begin{equation}\label{eq:curv}
 \chi=P/m,\quad p=r(1-\chi)/\chi,\quad \Omega=p+r,\quad
 N_0=\frac{V-P}{1-\chi},\quad
 \beta=\frac{t-\chi\alpha}{1-\chi},\quad \lambda'=\beta-\alpha .
\end{equation}
Thus $\chi=r/\Omega$. We use $N_0$ as a centre, independently of
the side of any finite board. Two vectors of signed constants are
\begin{equation}\label{eq:pricesigned}
 \pi=-2rmq(\alpha'-\alpha),\qquad
 \tau=-\pi/2-q\Omega\chi(1-\chi)(m-N_0)\lambda' .
\end{equation}
In particular $\hq\pi_2=-rq^2\sigma^2\delta$ by \eqref{eq:Ivec}.
Use $(\epsilon_1,\epsilon_2)=(1,-1)$. Write $z$ for a signed line
coordinate and $\varepsilon$ for the sign of a side. We use constants
$U_*,Y_*,T_*,G_*,d_*,k_*,a_*$ specified below. The unmodified axis
weights are as follows.
\begin{equation}\label{eq:axisweight}
\begin{aligned}
 L_i(z)&=Y_*+\epsilon_i d_*+p(z-q\beta_i)^2,\\
 A_i^\varepsilon(z)&=U_*+\varepsilon\pi_i-r(z-\varepsilon m-q\alpha_i)^2,\\
 B_i^\varepsilon(z)&=T_*+\epsilon_i d_*-2\varepsilon\tau_i
                              +p(z-\varepsilon N_0-q\beta_i)^2 .
\end{aligned}
\end{equation}
Use $L,A,B$ on the central, high and special intervals respectively.
The function notation distinguishes these weights from the vectors
in \eqref{eq:AB}. For the diagonals take $H_*=(1-Y_*-T_*)/2$
and use
\begin{equation}\label{eq:diagweight}
\begin{aligned}
 I_k(z)&=G_*+\tfrac r2(z-q\hq\alpha_k)^2,\\
 O_k^\varepsilon(z)&=1-2U_*-G_*-\varepsilon\hq\pi_k
                  +\tfrac r2(z-2\varepsilon m-q\hq\alpha_k)^2,\\
 J_k^\varepsilon(z)&=H_*+\epsilon_k k_*+\varepsilon\hq\tau_k
                  -\tfrac p2(z-\varepsilon N_0-q\hq\beta_k)^2,\\
 B_k^0(z)&=\tfrac12-Y_*+\epsilon_k a_*-\tfrac p2(z-q\hq\beta_k)^2
\end{aligned}
\end{equation}
on the inner, outer, middle and short intervals respectively, before
the local change on the short ones.

These choices make the four polynomials add to one on each
quadruple of \eqref{eq:channels}. Indeed the two diagonal centres
are the sum and difference of the two axis centres. For each of the
three possibilities (two high, two central, one central and one
special) the quadratic terms cancel by \eqref{eq:parallelogram}
after translation. The signed constants cancel because, for example,
on a positive special first axis the diagonal contributions in $\tau$
are $\hq\tau_1+\hq\tau_2=2\tau_1$. For a positive special second
axis they are $\hq\tau_1-\hq\tau_2=2\tau_2$. The remaining constants
sum to one.

To determine the constants write $\nu=\chi(1-\chi)$ and compute
\begin{align}
 A_i^0&=(u_i-P)^2+q^2(D'_i)^2+\nu(m^2+q^2(\lambda'_i)^2),\notag\\
 B_i^*&=v_i^2+\nu((m-N_0)^2+q^2(\lambda'_i)^2),\notag\\
 C_k^0&=p_0^2+q^2\hq\phi_k^2+\nu(N_0^2+q^2(\hq{\lambda'}_k)^2),\notag\\
 C_k^1&=p_0^2+q^2\hq\phi_k^2+
                     \nu((2m-N_0)^2+q^2(\hq{\lambda'}_k)^2).
 \label{eq:levels}
\end{align}
A superscript on an indexed constant in this display denotes its
name. In particular it does not prescribe evaluation at zero.
Here $\hq\phi_k^2=(\hq\phi_k)^2$. Equations $F_5=F_6=0$ are precisely
\begin{equation}\label{eq:leveldiff}
 A_1^0-A_2^0=B_1^*-B_2^*,\qquad
 \sum_i(A_i^0+B_i^*)=\tfrac12\sum_k(C_k^0+C_k^1) .
\end{equation}
In the first identity use $u_1-u_2=-2(v_1-v_2)$ and
$v_1+v_2=w/2$. In the second use $|\hq z|^2=2|z|^2$ for a vector
$z$, and $N_0^2+(2m-N_0)^2=2m^2+2(m-N_0)^2$.
There is also $C_1^0-C_2^0=C_1^1-C_2^1$.

For the short intervals, let $(l_{k-},l_{k+})$ denote $(s_-,s_+)$ or
$(d_-,d_+)$ in the local notation of \eqref{eq:endgaps}. Similarly
write $p_{k\pm}$ for their endpoint values, and $P_1=P_s,P_2=P_d$
for their costs. Define
\begin{align}
 \gamma_0&=p/(2r),\qquad h_k^0=\gamma_0\hq{\lambda'}_k
                    =\tfrac{m}{2P}\hq{(t-\alpha)}_k,\notag\\
 c_k^0&=\sigma^2 p_{k+}-h_k^0\sigma l_{k+}
                                  +\gamma_0(\sigma l_{k+})^2/2,\notag\\
 T_k^0&=\hq\pi_{3-k}+2rq^2c_k^0+\tfrac p2q^2(\hq{\lambda'}_k)^2 .
 \label{eq:shortconst}
\end{align}
The same $c_k^0$ is obtained at the negative endpoint, replacing
$l_{k+}$ by $-l_{k-}$ and $p_{k+}$ by $p_{k-}$. Indeed the condition
for this is
\begin{equation}\label{eq:capmatch}
 \sigma^2(p_{k+}-p_{k-})-8h_k^0+
              \tfrac{\gamma_0}2\sigma^2(l_{k+}^2-l_{k-}^2)=0 .
\end{equation}
By \eqref{eq:localwidth} the final term is
$8\gamma_0\hq f_k$. Solving both equations for $t$ gives exactly
$t=\eta+P\theta/m$ in \eqref{eq:eliminated}.

The levels in \eqref{eq:axisweight}--\eqref{eq:diagweight} are now
fixed by
\begin{align}
 U_*&=\tfrac12+\tfrac12\sum_k T_k^0-\tfrac\Omega2\sum_i A_i^0,&
 Y_*&=U_*-\tfrac\Omega2\sum_i A_i^0,\notag\\
 T_*&=U_*-\tfrac\Omega2\sum_i B_i^*,&
 G_*&=H_*-\tfrac\Omega4\sum_k C_k^0,\notag\\
 d_*&=-\tfrac\Omega2(A_1^0-A_2^0),&
 k_*&=\tfrac\Omega4(C_1^0-C_2^0),\qquad
 a_*=\tfrac12(T_1^0-T_2^0).
 \label{eq:weightsolved}
\end{align}
In particular
$\tfrac12-Y_*+\epsilon_k a_*=1-2U_*+T_k^0$.
These choices can also be recovered by asking that the polynomials
agree at all the indicated transitions. Here are the verifications.

\begin{lemma}\label{lem:transitions}
The polynomials on successive pieces of each axis and each long
diagonal have equal values at their common endpoints.
\end{lemma}
\begin{proof}
Completing squares, using \eqref{eq:seamsigned},
\eqref{eq:pricesigned} and \eqref{eq:leveldiff}, gives
\begin{align*}
 \frac{L_i-A_i^\varepsilon}{\Omega}
    &=(z-\varepsilon P-qt_i)^2-(u_i-P+\varepsilon qD'_i)^2,\\
 \frac{B_i^\varepsilon-A_i^\varepsilon}{\Omega}
    &=(z-\varepsilon V-qt_i)^2-v_i^2,\\
 \frac{2(I_k-J_k^\varepsilon)}{\Omega}
    &=(z-\varepsilon(V-P)-q\hq t_k)^2-(p_0-\varepsilon q\hq\phi_k)^2,\\
 \frac{2(O_k^\varepsilon-J_k^\varepsilon)}{\Omega}
    &=(z-\varepsilon(V+P)-q\hq t_k)^2-(p_0+\varepsilon q\hq\phi_k)^2.
\end{align*}
For example, the constant left after completing the first square is
$\nu(\varepsilon m-q\lambda'_i)^2-A_i^0-\varepsilon\pi_i/\Omega$.
Its signed part is $-2\varepsilon q P(t_i-\alpha'_i)$ and the rest
is $-(u_i-P)^2-q^2(D'_i)^2$. The signed part of the second
constant vanishes by the formula for $\tau$. For the last two it is
$\pm 2\varepsilon q P\hq{(t-\alpha')}_k$, with the plus for
the inner polynomial. The unsigned level identities used there are
\[
 2(G_*-H_*-\epsilon_k k_*)=-\Omega C_k^0,\quad
 2(1-2U_*-G_*-H_*-\epsilon_k k_*)=-\Omega C_k^1,
\]
by \eqref{eq:leveldiff}. This verifies all four differences.
Their roots include the ends specified in \cref{sec:channels},
since $\ell=t+D'$ and $j=t-\phi$.
\end{proof}

\subsection{Inserting the local costs}\label{sec:insert}

On the high pieces replace the quadratic axis weight by
\[
            U_*+\varepsilon\pi_i-2rq^2\sigma^2 K_Q(u)
\]
using the coordinates of \cref{sec:localmain}. The modification is zero
outside the local intervals and wherever their density is below two.
On $\Eq,\Fq,\Gq$ use respectively
\begin{equation}\label{eq:evenweight}
 U_*-2rq^2\sigma^2 K_{\Eq}(u),\qquad
 U_*-\hq\pi_1-2rq^2\sigma^2 K_{\Fq}(u),\qquad
 U_*-\hq\pi_2-2rq^2\sigma^2 K_{\Gq}(u).
\end{equation}
For $z=q(\hq\alpha_k+\sigma v)$ on a short label take the lesser of
$B_k^0(z)$ and
\begin{equation}\label{eq:shortweight}
               1-2U_*+\hq\pi_{3-k}+2rq^2\sigma^2 P_k(v).
\end{equation}
This changes exactly the intended interval, up to endpoints. In fact
subtracting $B_k^0$ from \eqref{eq:shortweight} and dividing by $2rq^2$
gives
\[
         \sigma^2 P_k(v)-c_k^0-h_k^0\sigma v+
                                        \gamma_0\sigma^2v^2/2 .
\]
This vanishes at $-l_{k-},l_{k+}$ by \eqref{eq:capmatch}. For the
sum the expression is strictly convex, hence negative between and
positive outside. For the difference it is strictly convex on each
of its three pieces. On the inner side of each cut use
\eqref{eq:demandcosts}, and on the outer side use the corresponding
affine expression. All four values are less than $-7$ by substitution
of $\BB_1$ and the endpoint calculation after \eqref{eq:demandcosts}.
Thus the same sign conclusion holds. At both ends the derivative
in the outward direction with respect to $\sigma v$ exceeds five
for both families, using the explicit slopes $h,z_0+k_0$.

On the five types of \eqref{eq:edges} the assertion that the weights
sum to at most one now reduces to \eqref{eq:localdual}.
For example, the constant on the pair $\Aq,\Dq$ is $2U_*-\hq\pi_2$,
while on $\Bq,\Cq$ it is $2U_*+\hq\pi_2$.
The difference $2\hq\pi_2=-2rq^2\sigma^2\delta$ gives precisely the
extra $\delta$ in \eqref{eq:localdual}. The unused diagonal has
weight zero. This proves equality on the measure of \cref{lem:local}.
No part of the high measure can be on a label where the local
correction is strict, since that label's whole density was subtracted.
Consequently equality on all nine regions used in \eqref{eq:channels}
also survives the change.

\begin{corollary}\label{cor:value}
For the stated prescription, integrate the weights on the axes at
density $1/2$ and on the diagonals at density $1/4$. The resulting
sum is $1+q$.
\end{corollary}
\begin{proof}
Integrate the sum of the incident weights against the measure of
\cref{prop:realise}, extending all weights by zero off the prescribed
labels. The sum is one almost everywhere for this measure, which
has mass $1+q$. Its projections agree exactly with the requested
densities on the labels used in the integral.
\end{proof}

\subsection{Two endpoint identities}\label{sec:stationary}

It remains to explain the elimination of $\omega$ and $p_0$.
Put
\[
   o_k^\varepsilon=O_k^\varepsilon(2\varepsilon V+q\hq H_k),\qquad
   b_k^\varepsilon=B_k^0(\varepsilon b+q\hq H_k).
\]
Use $\Delta_\varepsilon f_k=f_k^+-f_k^-$ for a signed pair of
values. The first equation below is \eqref{eq:rawb}. For the
second, put $F_*^-=\sigma^2 K_{\Fq}(-F_-)$.
By \eqref{eq:evenweight} and \eqref{eq:evencost},
\[
\begin{aligned}
 W_L-W_R&=\hq\pi_2-\hq\pi_1+2rq^2(G_--F_*^-),\\
 W_{\rm in}-W_{\rm out}&=2rq^2(2F_*^-+G_--J_-).
\end{aligned}
\]
Indeed, at the common terminal slope the two even costs add to
the inner difference cost. The terms in $F_*^-$ cancel in
\eqref{eq:raws}, giving the second equation below. These balances
will cancel the linear terms in \cref{app:minimum}.
\begin{lemma}\label{lem:stationary}
At the root one has
\begin{align}
 \sum_{k,\varepsilon}(b_k^\varepsilon-o_k^\varepsilon)&=0,
                                                  \label{eq:statb}\\
 \Delta_\varepsilon(o_1+b_1)-\Delta_\varepsilon(o_2+b_2)
 +2(\hq\pi_2-\hq\pi_1)+2rq^2(3G_--J_-)&=0. \label{eq:stats}
\end{align}
\end{lemma}
\begin{proof}
For \eqref{eq:statb} substitute the four endpoint polynomials.
The constant contribution is
$\Omega\sum_i(3A_i^0+B_i^*-C_i^0)$.
By \eqref{eq:leveldiff} and
$\nu m(m-N_0)=P(m-V)$ it equals
$2\Omega(\sum_i A_i^0+2P(m-V))$.
The other contribution is
\[
 -2pb^2-8r(V-m)^2-2q^2\big(p|H-\beta|^2+r|H-\alpha|^2\big).
\]
Use $\chi|H-\alpha|^2+(1-\chi)|H-\beta|^2
=|H-t|^2+\nu|\lambda'|^2$. After division by $2\Omega$
the left hand side of \eqref{eq:statb} is
\[
 R_b=|u|^2-b^2+P\left(6V-2(u_1+u_2)+\frac{b^2-4V^2}m\right)
                         +q^2(|D'|^2-|H-t|^2).
\]
Adding $F_2+2PF_1$ and using $\ell=t+D'$, $j=t-\phi$,
$D'+\phi=e$ and $w=P-p_0$ gives
\[
             R_b+F_2+2PF_1=p_0^2+T_0+q^2|\phi|^2 .
\]
By $\phi=I/p_0$ this last expression is zero exactly when
$p_0^4+T_0p_0^2+q^2|I|^2=0$. The choice in \eqref{eq:widths}
is the larger positive value for $p_0^2$, which has the ordering
needed in \cref{sec:channels}. This proves \eqref{eq:statb}.

For \eqref{eq:stats} the endpoint differences are
\[
 \Delta_\varepsilon o_k=-2\hq\pi_k+
                    4rq(V-m)(\hq H_k-\hq\alpha_k),\qquad
 \Delta_\varepsilon b_k=-2pbq(\hq H_k-\hq\beta_k).
\]
Subtract the two directions and insert the remaining two terms of
\eqref{eq:stats}. After division by $4rq$ the result is
\[
 4m\omega+2(V-m)(H_2-c)
       -b\big((m-P)H_2/P-mt_2/P+c\big)+q(3G_--J_-)/2 ,
\]
which vanishes by \eqref{eq:Ivec}. This is the origin of the term
involving the one-sided value $J_-$.
\end{proof}

\begin{proposition}[Reconstruction]\label{prop:reconstruction}
The isolated solution $\xx_*$ of \eqref{eq:six} gives a solution of
all 26 conditions in \cref{sec:number}, with $q$ given by
\eqref{eq:leading}.
\end{proposition}
\begin{proof}
Use \cref{sec:localparam,sec:table,sec:elim} in order. The three
contacts follow from the area calculation in \cref{sec:localcost}.
The two lengths are checked in \eqref{eq:localwidth}, and
\eqref{eq:jumpmom} verifies the moment at the jumps.
The two joins follow from \eqref{eq:capmatch}, since
$t=\eta+P\theta/m$. These are the seven local conditions.

Recover the coefficients by \eqref{eq:curv}, \eqref{eq:pricesigned}
and \eqref{eq:weightsolved}. The positive ends satisfy
\eqref{eq:fixpositive}. By \cref{lem:transitions} the crossings
give the very intervals used in \cref{lem:moments}, so all seventeen
moment conditions hold for the recovered weights. The two remaining
conditions are \cref{lem:stationary}. Finally the masses and first
moments in \cref{sec:extract} give \eqref{eq:leading}.
\end{proof}

\section{Positive measures with the prescribed projections}\label{app:transport}

\begin{lemma}\label{lem:positive}
Both systems in \cref{sec:channels} admit nonnegative measures on
their indicated quadruples with precisely the specified marginals.
Each of the two systems in \eqref{eq:twotriples} also admits a
nonnegative measure.
\end{lemma}

The assertion about the triples completes
the construction of \cref{app:local}. We also need the positivity
of the measures for the integer matching in \cref{app:exactplane}. We prove the lemma in three steps.
First we reduce the infinite family of constraints on the densities
to a finite family of moment equations and endpoint inequalities.
Next we give a stability criterion for these finite conditions.
Finally we give the full arithmetic calculation, including a way to
generate its witnesses from zero. The equations for the true
marginals are enforced exactly in the first two steps.

\subsection{Changing a single projection}\label{sec:repairproof}

\begin{proof}[Proof of \cref{lem:repair}]
Extend $f$ by zero. In the case $p=3$ let $F$ be its second primitive
from $-\infty$. The first two cancellations make $F$ and $F'$ vanish
off $I$. Integrating by parts twice gives $2\int F=\int u^2 f(u)\dd u=0$.
Taking the primitive from the nearer endpoint gives
$\|F\|_\infty\le h^2\|f\|_\infty/8$.
For $J=[c,c+l]$ write $t=(v-c)/l$. Use the probability density
$\psi(v)=140t^3(1-t)^3/l$ on $J$, extended by zero. Then
\[
           \|\psi\|_\infty\le 9/(4l),\qquad
           \|\psi''\|_\infty\le54/l^3,
\]
as $l^3\psi''=840z-4200z^2$ for $z=t(1-t)\in[0,1/4]$.
Add the signed density
\[
       f(u)\psi(v)-F(u)\psi''(v)
            =(\partial_u^2-\partial_v^2)(F(u)\psi(v)).
\]
Integration in each direct coordinate gives the claimed change.
Testing the displayed differential operator against a smooth
function of $u+v$ or $u-v$ gives zero by integration by parts.
Finally the absolute value of the added density is at most
$\|f\|_\infty(9/4+27h^2/(4l^2))/l\le\lambda/(hl)$.

For $p=2$ take the first primitive $F$ and the symmetric triangular
probability density $\psi$ on $J$. Then $\int F=-\int uf(u)\dd u=0$,
$\|F\|_\infty\le h\|f\|_\infty/2$, $\|\psi\|_\infty=2/l$ and
$|\psi'|=4/l^2$ almost everywhere on $J$. Add
$(\partial_u-\partial_v)(F\psi)=f\psi-F\psi'$. This preserves the
sum and the second marginal. The second bound in \eqref{eq:capacity}
ensures positivity. All integrations by parts hold also for bounded
measurable $f$ by absolute continuity of the primitives.
\end{proof}

\subsection{Reduction to finite inequalities}\label{sec:rectred}

We use four instances in the order $\mathcal H,\mathcal L,-,+$.
For the triples take the two rows of \eqref{eq:twotriples}, multiplying
both coordinates and masses by $\sigma$ and reflecting the third
coordinate. Use labels $0,1,2$ in that order. We do not centre them.
The three labels in a triple sum to zero. A \emph{chart} is a
choice of one quadruple or cyclically ordered triple and two direct
coordinates in it. A rectangle in a chart means the image of the
uniform probability measure on the rectangle of direct coordinates.
For the quadruples, charts have type $e=0$ for direct coordinates
$x,y$ and $e=1$ for $s,d$. In both cases the remaining pair in its
listed order is
\[
                 \frac{u+v}{1+e},\qquad \frac{u-v}{1+e}.
\]
For triples take the first two entries of a cyclic rotation as direct
coordinates, and put $e=0$.

\paragraph*{The four short windows in $\mathcal H$.}
In each high axis label remove $[\varepsilon m\pm 3q]$ from further
subdivision. We give its entire remaining density to fixed rectangles.
Take the pieces from \cref{tab:arms} in physical coordinates
$\varepsilon m+q(\alpha_i+\delta'\sigma u)$, where $\delta'$ is the
direction in the table. Continue with height zero to the end of the
window, that is, to $u=(3-\delta'\alpha_i)/\sigma$.
For a resulting interval of length $a$ and height $\rho<2$ of the
local density, use that interval as one direct side and give the
rectangle mass $a(2-\rho)/4$. For labels $0,1,2,3$ use respectively
quadruples $0,3,2,1$ of $\mathcal H$ counted from zero, all of type
zero. Take the other side to be $[.35,.55]$ or its reflection according
to the sign of the other axis in that quadruple.
There are 34 such rectangles. Their projections on the windows
are now accounted for exactly. In what follows include only their
other three projections and subtract those from the targets.

\paragraph*{Bins and columns.}
Split each remaining component of each label at every change in target
height, then partition each piece into intervals called bins. Here the
target height refers to the prescribed density before the three
projections of the fixed rectangles are subtracted.
Use a finite list of free rectangles inside the allowed supports.
Include, for each bin $I$, one separate \emph{reserve} rectangle
having that bin as one direct side. Denote the index of this rectangle
by $r(I)$ and its factor from \eqref{eq:capacity} by $R_I$, with
$h=|I|$ and $l$ the other side length. We specify the list below.

Let $\rho$ denote the target after subtraction, and $g_j$ the vector
of marginal densities of column $j$, with zero entries for labels
not used by $j$. For any function $g$ on a bin $I=[a,b]$ take
\begin{equation}\label{eq:legrows}
 \mathcal A_I g=\frac1{b-a}\int_a^b g(z)
       \left(1,X,\frac{3X^2-1}2\right)\dd z,\qquad
 X=\frac{2z-a-b}{b-a},
\end{equation}
omitting the last entry for triples. Stack these vectors in bin order
to give $\mathcal A$. Write $M_j=\mathcal A g_j$,
$d=\mathcal A\rho$. We need nonnegative weights $x_j$ satisfying
\begin{equation}\label{eq:finite}
 Mx=d,\qquad
 \left|\sum_j x_j g_j-\rho\right|\le R_I x_{r(I)}
                       \quad\text{on each bin }I .
\end{equation}
All density inequalities are understood almost everywhere. Each
direct projection is constant on its segment. Each indirect projection
is a trapezoid, possibly a triangle. Thus the inequalities require
only the two one-sided limits at the ends of each affine piece.

Given \eqref{eq:finite}, use \cref{lem:repair} on each reserve
rectangle with $f$ equal to the missing density in its bin. Its first
$p$ moments vanish by \eqref{eq:legrows}. Interchanging the direct
coordinates is allowed since a sign change on a preserved projection
has no effect. Every correction preserves every other marginal, even
when two reserve rectangles overlap. Adding back the fixed rectangles
proves \cref{lem:positive}.

\paragraph*{Dependencies between the rows.}
Define a matrix $K$ with one row per moment identity. For a quadruple
system use, for each degree, the kernel basis of the matrix in
\cref{sec:moments} obtained by taking the free variables in its
reduced row echelon form to be successive unit vectors, scanning
columns from the left. For triples use $(1,-1,0),(1,0,-1)$ in
degree zero and $(1,1,1)$ in degree one.
For an identity of degree $k$ with coefficient $w_i$ on label $i$,
the entries for a bin of that label, of length $h$ and midpoint $c$,
are $w_i h$ times row $k$ of
\[
 \begin{pmatrix}
 1&0&0\\ c&h/2&0\\ c^2+h^2/12&ch&h^2/6
 \end{pmatrix}
\]
using rows numbered from zero and omitting the last entry for triples.
This converts \eqref{eq:legrows} back to ordinary moments.
Consequently
\begin{equation}\label{eq:compatK}
                        KM=0,\qquad Kd=0 .
\end{equation}
The first identity holds for every rectangle separately. The second
follows from \cref{lem:moments} and the verification following
\eqref{eq:twotriples}. In $\mathcal H$ one must first use the identity
on the full target, then subtract all four projections of every fixed
rectangle. The residual is zero on the four windows, so removing
their rows leaves the identity unchanged.

\subsection{How accurate must the finite calculation be?}\label{sec:accurate}

Use $\|\cdot\|_\infty$ for the maximum absolute row sum of a matrix
and $|\cdot|_{\max}$ for its largest absolute entry. Write $m_1$ for
the number of equations. The following bounds are deliberately loose.
There are at most $606$ rows and fewer than $40000$ free columns.
The density of any free column is at most $2000$ and $R_I<23$.

\begin{lemma}\label{lem:inv}
Let $B,T$ approximate $M,K$ respectively within $10^{-8}$ per entry.
It suffices to find matrices $W,U$ and a vector $x$ such that
\begin{align}
 &\|W\|_\infty\le 10,\qquad \|U\|_\infty\le500,\qquad
 |BW+UT-\mathrm{Id}|_{\max}\le 10^{-5},\label{eq:bw}\\
 &x_j\ge10^{-10},\qquad \|Mx-d\|_\infty\le 8\cdot10^{-14},\notag\\
 &R_I x_{r(I)}-\left|\sum_j x_jg_j-\rho\right|
                       \ge 0.0009\qquad(\forall I).\label{eq:slack}
\end{align}
\end{lemma}
\begin{proof}
Put $E=\mathrm{Id}-MW-UK$. A row of $M-B$ has fewer than
$40000$ entries, whereas a row of $K-T$ has at most $606$. Using
\eqref{eq:bw} and submultiplicativity of the maximum row sum gives
\[
 \|E\|_\infty\le606\cdot10^{-5}
        +(40000\cdot10+606\cdot500)10^{-8}<0.014 .
\]
By \eqref{eq:compatK}, $E$ preserves $\ker K$ and $d-Mx\in\ker K$.
Hence
\[
             x'=x+W\sum_{j\ge0}E^j(d-Mx)
\]
satisfies $Mx'=d$ by telescoping. The change in each entry is less
than $10^{-12}$. The left side of \eqref{eq:slack} changes by less
than $(23+40000\cdot2000)10^{-12}<0.0001$, so $x'$ satisfies
\eqref{eq:finite} and is nonnegative.
\end{proof}

\subsection{Generating the rectangles}\label{sec:generate}

We specify the arithmetic in detail to make the finite calculation
reproducible. Write $[z]_d=10^{-d}\lfloor10^dz+1/2\rfloor$ and
$\lfloor z\rfloor_d=10^{-d}\lfloor10^dz\rfloor$. Use nominal
coordinates obtained by rounding the original endpoints to 30 places
using $\BB_1$ of \cref{app:number}. For the choice of a nominal number
one may take the midpoint of the enclosing interval. Verify that every
endpoint differs from its true value by less than $10^{-30}$.
Use 19 places for each fixed mass and 15 for each original density
height, with the analogous one-unit error tests. The free variables
will be in units of $10^{-19}$.

A component means a maximal interval of a label after removal of the
windows, including both endpoints. For triples use the full support
of each of the three marginals as one component, retaining the two
internal breaks of the first marginal for the partitions.
Use increasing order of labels and of coordinates within a label.
The two meshes and the resulting counts are as follows. The column
headed $m_1$ includes the dependent equations.
\begin{center}\small
\begin{tabular}{@{}lccccrrr@{}}
\toprule
Instance & Grid step $g$ & Bin step $h_0$ & Bins & $m_1$ &
 Grid rectangles & Reserves & Fixed\\
\midrule
$\mathcal H$ & $1/80$ & $1/25$ &202&606&22316&202&34\\
$\mathcal L$ & $1/200$& $1/50$ &198&594&36575&198&0\\
$-$ & $2/25$&$1/5$&27&54&1030&27&0\\
$+$ & $2/25$&$1/5$&27&54&1054&27&0\\
\bottomrule
\end{tabular}
\end{center}
For equal division at step $t$ of a piece of length $a$, take
$\max(1,\lfloor a/t+1/2\rfloor)$ equal parts, rounding the division
points to 30 places. Make bins by equal division at step $h_0$ of
each constant-height piece. Also make a separate grid on each such
piece. For triples use equal division at step $g$. For quadruples
use all multiples of $g$ strictly more than $g/4$ from both ends,
together with the two ends of the piece.

\paragraph*{Grid rectangles.}
For each chart take all pairs $[a,b],[c,d']$ of grid intervals on its
two direct labels. For triples require $[-b-d',-a-c]$ inside the
third component with both clearances greater than $10^{-9}$.
For quadruples put $s_0=1+e$. Require $[a+c,b+d']$ and
$[a-d',b-c]$ each inside a single component of its indirect label
multiplied by $s_0$, with both clearances greater than $10^{-9}$.
Allow equality at a lower end $-s_0$ or upper end $s_0$ if both
contributing endpoints are multiples of $1/80$ and are fixed grid
points or the constant endpoints $\pm1$. The same inclusion test
holds for the indirect intervals of the fixed rectangles.

\paragraph*{Reserves.}
For each bin $[a,b]$ take all charts in which its label is direct.
For triples require it to be first. Choose one component $[v,u]$
for the other direct label and one component for each indirect label.
The latter impose lower and upper bounds $L,R$ on the partner
interval. For a triple with third component $[x,y]$ they are
$-y-a,-x-b$. For the two indirect components $[x,y],[l,r]$ of a
quadruple use
\[
 (L,R)=
 \begin{cases}
  (\max(s_0x-a,b-s_0r),\,\min(s_0y-b,a-s_0l))&
                  \text{if the bin is first},\\
  (\max(s_0x-a,s_0l+b),\,\min(s_0y-b,s_0r+a))&
                  \text{if the bin is second}.
 \end{cases}
\]
Put $p'=\max(v,L)$, $q'=\min(u,R)$ and discard $q'\le p'$.
Choose the lexicographically largest tuple consisting of $q'-p'$,
the index in \eqref{eq:channels} or the cyclic starting index, the
type $e$, and the four endpoints of the rectangle in direct order
using $[p',q']$. Round each real entry in this comparison to 10 places.
In case of a tie take the first in the indicated enumeration, with
component choices in the order partner, first indirect, second indirect.
With $\kappa=10^{-12}$, use the following partner endpoints.
\[
 \begin{aligned}
  c'&=\begin{cases}
    v&v>L+100\kappa,\\
    \lfloor p'+2\kappa\rfloor_{12}&\text{otherwise},
    \end{cases}
 & d''&=\begin{cases}
    u&u<R-100\kappa,\\
    \lfloor q'-\kappa\rfloor_{12}&\text{otherwise}.
    \end{cases}
 \end{aligned}
\]
Check $v\le c'<d''\le u$, $c'-L,R-d''\ge\kappa$, and that any
positive clearance from $v,u$ is at least $\kappa$. Keep these
reserves as separate columns, in bin order, after the grid rectangles.
Use $\lfloor R_I\rfloor_{15}$ for the nominal reserve factors.

\paragraph*{Returning to the true geometry.}
Restore each original endpoint to its true value, including any
partner endpoint taken from its component boundary. Restore each
equal division point to the same fraction of its true piece. Retain
fixed grid points and the rounded interior partner endpoints as
constants. All changes are less than $10^{-28}$, so inclusions with
the specified clearances persist. It is also important to preserve
coincidences of direct jumps. Here are the checks and bounds for
this step. For each label, form a sorted list of all direct endpoints
used in the marginals, together with all bin endpoints. Omit the
fixed projections on the removed windows. Attach to each entry
either a constant or the ordered pair of original endpoints and the
fraction specifying the entry, reducing fractions zero and one to
the appropriate original endpoint. At each repeated value these
descriptions agree. In particular, if a division point of a triple
occurs in both partitions, the fractions agree by cross multiplication.
The minimum separation between distinct entries exceeds $10^{-15}$.
Thus the order of the jumps is unchanged. Coincidences of the
continuous trapezoid vertices require no such test.

For clarity, the following are lower bounds on the widths obtained
by taking the minimum in the loops above.
\[
\begin{array}{c|rrrr}
  &\mathcal H&\mathcal L&-&+\\ \hline
 \text{free direct side}& .00339&.00130&.0768&.0646\\
 \text{bin}& .0362&.0199&.157&.129
\end{array}
\]
Every narrow side of a fixed rectangle has width greater than
$5\cdot10^{-6}$ and its partner has width $.2$. These bounds give a
height bound of $2000$ for every projection used in the test. Direct
substitution in \eqref{eq:capacity} gives $R_I<12,23,3,4$ respectively.

\subsection{Integer tests and their error bounds}\label{sec:rectarith}

For a direct side $[a,b]$ the density is $1/(b-a)$ there. For an
indirect projection let $L$ be the lower endpoint and $u\le v$ the
two widths divided by $1+e$, in increasing order. The density is
\begin{equation}\label{eq:tent}
        \frac{\max(0,\min(z-L,L+u+v-z,u))}{uv}.
\end{equation}
Use its three affine segments, suppressing a middle segment of length
zero. These formulas follow by convolving the two uniform densities.
Negation or reversal of an axis only changes the lower endpoint.

Write $\widetilde M,\widetilde d$ for the following nominal version of
$M,d$. For a bin and a segment of a projection, intersect the two
intervals. On each intersection $[l,r]$ of positive length, for each
component $P(X)$ in \eqref{eq:legrows} compute
\begin{equation}\label{eq:simpson}
  \left\lfloor\frac{r-l}{6h}
    \big(F(l)+4F((l+r)/2)+F(r)\big)\right\rfloor_{15},
  \qquad F(z)=g(z)P(X(z)),
\end{equation}
using the affine extension of this segment at both ends.
This is exact integration of a cubic followed by a single downward
rounding. Sum the entries for all segments of the column. For the
right hand side start with the nominal height in degree zero and
zero in the other degrees. Subtract the entries of the fixed columns
times their nominal masses. Form $\widetilde K$ directly on the
nominal bin endpoints without rounding its entries. Set
$B=[\widetilde M]_8$, $T=[\widetilde K]_8$. Either choice at a tie
is allowed for these two matrices.

For a proposed weight vector $x$, take the maximum absolute entry
of $\widetilde Mx-\widetilde d$. To check the inequality separately,
the following sweep uses only two accumulated numbers on each label.
Use $x_j$ also for the nominal fixed masses in this calculation.
\begin{enumerate}
\item Begin with an empty list of changes. For each affine segment
$g_j(z)=Az+D$ on $[l,r]$ put
$(\lfloor x_jA\rfloor_{22},\lfloor x_jD\rfloor_{22})$ at $l$
and the negative of that same pair at $r$. Insert the bin ends with
zero changes.
\item Sort the distinct positions. Start with $(k,c)=(0,0)$ and add
all changes at $l$ before considering consecutive positions $l<r$.
Off the bins check $(k,c)=(0,0)$. Within bin $I$ of nominal height
$\rho_I$ before subtraction record
\[
  \lfloor R_I\rfloor_{15}\,x_{r(I)}
    -\max_{z\in\{l,r\}}|kz+c-\rho_I|.
\]
Take the minimum over all these records. In particular both limits
at a discontinuity are tested.
\end{enumerate}

Here is why these tests suffice. First match direct endpoints and
bin ends in order, interpolating linearly between them, within each
component. The correspondence moves points by less than $10^{-28}$.
Direct densities on corresponding open pieces differ by less than
$10^{-16}$ since their retained widths are greater than $.001$.
For \eqref{eq:tent} all arguments of the minimum change by less
than $10^{-26}$, $uv>10^{-7}$, and the relative change in $uv$ is
less than $10^{-21}$ by the width bounds. The resulting change of
height is below $10^{-16}$, irrespective of how continuous vertices
are ordered. The same estimates in \eqref{eq:capacity} give an error
below $2\cdot10^{-15}$ including its rounding.

For a moment entry one can instead match equal fractions of a bin,
keeping $X$ unchanged. For trapezoids the preceding estimate still
applies. For direct densities at most two jumps can now be mismatched,
each on relative length below $4\cdot10^{-28}/.019$. Since $|P|\le1$,
including the three possible roundings in \eqref{eq:simpson} gives
an error below $10^{-14}$ per entry. The entries of $\widetilde K$
have errors less than $10^{-16}$ directly from the three polynomial
rows (the identity coefficients have modulus at most four).
This proves the required $10^{-8}$ estimates for $B,T$.

Check that the sum of all weights, fixed ones included, is less than
four. If the nominal moment error is less than $10^{-14}$, the true
one is bounded above by
\[
    10^{-14}+4\cdot10^{-14}+34\cdot2000\cdot10^{-19}
                   +10^{-15}<8\cdot10^{-14}.
\]
The nominal sweep introduces less than $10^{-15}$ error from rounding
the affine coefficients, since $|z|<10$ and fewer than $40000$
columns contribute on any open piece. The errors in heights, fixed
masses and reserve factors are together less than $10^{-12}$, by
the same bounds. Thus a recorded minimum greater than $.001$ suffices
for \eqref{eq:slack}.

\subsection{Generating and checking the witnesses}\label{sec:rectwitness}

We give the iteration so that one need not tabulate thousands of
weights. The search can be performed in floating point. Its output
is rounded, and acceptance uses only the integer tests above and
\eqref{eq:bw}. No property of a minimisation routine, such as a
claim of feasibility or an error estimate, is used.

Make a matrix $L$ of the nominal one-sided density samples of the
free columns and a right hand side $b'$ of the nominal heights less
the fixed contributions, before the rounding of the sweep. Within
each bin include its inside limits at the two ends and all internal
vertices of segments. Use one sample at a continuous vertex, two
samples at a direct jump. Count a point as a direct jump if it is an
endpoint of any retained direct projection. Combine repeated positions
on each side. Let $I(i)$ denote the bin of sample $i$. The four
numbers of rows are $7375,7218,1487,1511$.

Define a diagonal matrix $D$ with $D_{jj}=1/\|\widetilde M_j\|_2$,
multiplying this value by four on reserves. For the variable $y$ put
$X(y)=10^{-8}\vone+Dy$, $e=\widetilde M X(y)-\widetilde d$,
$g=LX(y)-b'$. Put $a_i=\lfloor R_{I(i)}\rfloor_{15}$,
$j_i=r(I(i))$ and
\[
 t_i=\max(0,|g_i|+.00165-a_i X_{j_i}(y)),\qquad
 f(y)=(3e^\top e+t^\top t)/2 .
\]
Use the following vector for the step, with $\sgn(0)=0$ and $e_j'$
the $j$th standard unit vector.
\[
      G(y)=D\left(3\widetilde M^\top e+
             L^\top(t_i\sgn(g_i))_i-\sum_i t_i a_i e'_{j_i}\right).
\]
The initial vectors and all steps are specified below. The maximum
with zero is entrywise.
\begin{quote}\small
$y=z=0$, $k=1$, $\nu=.0001$.\\
Repeat $10500,3800,250,250$ times respectively.\\
\hspace*{1em}$g_0=G(y)$, $\nu=1.1\nu$.\\
\hspace*{1em}Repeat the following trial until accepted.\\
\hspace*{2em}$a=\max(0,y-\nu g_0)$, $v=a-y$.\\
\hspace*{2em}Accept if $f(a)\le f(y)+g_0^\top v+v^\top v/(2\nu)+10^{-25}$.\\
\hspace*{2em}Otherwise halve $\nu$ and retry.\\
\hspace*{1em}If $v^\top(a-z)<0$, set $k=1$.\\
\hspace*{1em}$y=a+((k-1)/(k+2))(a-z)$, $z=a$, $k=k+1$.\\
Take $x=X(z)$.
\end{quote}
Improve the moment residual on $J=\{j:x_j>10^{-7}\}$ by the update
\begin{equation}\label{eq:refine}
 x_J\gets x_J+A^\top(AA^\top+\widetilde K^\top\widetilde K)^{-1}
                  (\widetilde d-\widetilde Mx),
                  \qquad A=\widetilde M_{:,J}.
\end{equation}
Now select $m_1-\#\mathrm{rows}(\widetilde K)$ columns from those
with $x_j>10^{-7}$, successively taking a column of greatest
Euclidean distance from the span already selected. Equivalently use
a column-pivoted QR factorisation. For the selected list $J_0$ let
$D_0=\widetilde M_{:,J_0}$. Take as the rows of $W$ indexed by $J_0$
the first $|J_0|$ rows of
$[D_0\ \widetilde K^\top]^{-1}$, putting zero elsewhere. Take
$U=\widetilde K^\top(\widetilde K\widetilde K^\top)^{-1}$.
Round both matrices to eight decimal places. For $x$ use two further
updates \eqref{eq:refine}, with $J$ now fixed at the indices above
$9\cdot10^{-8}$ after the first update. In these two residuals use
$[x]_{19}$ in place of $x$ and do the subtraction exactly. Finally
take $[x]_{19}$. Approximate choices in pivoting or steps can change
the witnesses. If necessary continue the iteration before refinement.
Only the following checks have to succeed.

For specificity, the complete last test for the inverse uses
$B_0=10^8B$, $W_0=10^8W$, $U_0=10^8U$, $T_0'=10^8T$.
Sum absolute entries of each row of $W_0,U_0$ and bound by
$10^9,5\cdot10^{10}$ respectively. For every $i,k=1,\ldots,m_1$
check
\[
 \left|\sum_{j\in J_0}(B_0)_{ij}(W_0)_{jk}
   +\sum_j(U_0)_{ij}(T_0')_{jk}-10^{16}\ind_{i=k}\right|
                                                   \le10^{11}.
\]
For the moment test include the fixed columns and compare, in each
row, the sum of the integer entries from \eqref{eq:simpson} in units
of $10^{-15}$ times masses in units of $10^{-19}$ with the original
target in units of $10^{-34}$. Require absolute difference less than
$10^{20}$. For the density test use the sweep above. These checks
can all use signed integers by clearing positive denominators.

Here are outward bounds from the tests. In all four columns the least
free weight exceeds $10^{-9}$, and the sum including fixed weights
is less than four. The precision shown in the table is more than
needed for acceptance.
\begin{center}\small
\begin{tabular}{@{}lrrrr@{}}
\toprule
Quantity & $\mathcal H$ & $\mathcal L$ & $-$ & $+$\\
\midrule
$10^{15}\|\widetilde Mx-\widetilde d\|_\infty$ & $<.05$ & $<.08$ & $<.25$ & $<.12$\\
$\|W\|_\infty$ & $<4.3$ & $<1.6$ & $<2.1$ & $<2.4$\\
$\|U\|_\infty$ & $<41$ & $<170$ & $<4$ & $<4$\\
$10^6|BW+UT-\mathrm{Id}|_{\max}$&$<1.3$&$<2.7$&$<.12$&$<.13$\\
$10^3$ times least recorded slack & $>1.26$ & $>1.59$ & $>1.65$ & $>1.65$\\
\bottomrule
\end{tabular}
\end{center}
Applying \cref{lem:inv} now gives the exact equations and the
inequalities \eqref{eq:finite}. The replacements of \cref{lem:repair}
prove \cref{lem:positive}.

\section{Rounding a fractional cover of rank at most four}\label{app:round}

We give a direct proof of \cref{lem:round}. The rounding conclusion
can also be obtained by applying the bounded-rank edge-colouring
theorem of Kahn~\cite{Kahn} to many copies of the cells.
\begin{proof}[Proof of \cref{lem:round}]
First split the mass of each edge among its subsets by retaining
each vertex $v$ independently with probability $1/\max(1,d_v)$.
Ignore empty subsets. This leaves degrees $\min(1,d_v)$ without
increasing the total mass or any pair degree. Hence it suffices to
work with $d_v\le1$.

Let $B=2/a$, and define a potential for one vertex by
\[
       F(t)=1-t+B(t-1+a)_+^2 .
\]
Two facts will be useful. For $0\le t\le1$ one has
$1-t\le F(t)\le 1-t+2a$. For any temporary weights, one can cap all
degrees at one by decreasing weights without increasing the sum of
the potentials. Indeed at a vertex of degree $1+b>1$ remove incident
mass $b$ arbitrarily. Its potential drops by at least $3b$ since
$F'(t)\ge3$ on $[1,\infty)$. The total drop in degrees at the other
vertices is at most $3b$ and $F'\ge-1$. Repeat at all vertices.

Fix $0<h\le1/8$ so small that $h$ times the initial number of
weighted edges plus $h|V|$ is below one. This choice remains valid
as vertices and edges are removed. We claim that if $d_{vw}\le u^{16}$
for $u\ge0$, then for each integer $t\ge0$ one may cover $V$ at cost
at most
\begin{equation}\label{eq:tally}
 P+\sum_{v\in V} F(d_v)+\big(64Bu+(1-h)^t\big)|V|.
\end{equation}
For $t=0$ or $u>1$ this follows by covering each vertex separately.
In the remaining case use induction on $t$.

Select a single edge $e$ with probability $hp_e$, or a singleton
$\{v\}$ with probability $h(1-d_v)$, and otherwise select nothing.
The alternatives are mutually exclusive. Every vertex is selected
with probability $h$. A nonempty selection costs one operation.
Delete the selected vertices and all weighted edges meeting them.
On each surviving edge use the temporary weight
\[
          p'_e=(1-h)p_e/s_e,\qquad
          s_e=\Pr(e\text{ survives}).
\]
Here $1-4h\le s_e\le1-h$ for nonempty edges. Thus every pair degree
is now at most $(u(1+h/2))^{16}$, since
\[
 \frac{1-h}{1-4h}\le1+8h\le(1+h/2)^{16}.
\]
The expected total mass is $(1-h)P$ before capping.

Condition on $v$ surviving and let $Z$ be the change in its degree
before capping. We have $\E Z=0$ under this conditioning since any
edge containing $v$ can survive only if $v$ does. Also
\[
                   -4u^{16}\le Z\le8h.
\]
Indeed at most four other vertices were deleted, each removing at
most $u^{16}$ mass through $v$. Surviving weights did not decrease,
and increased by a factor at most $1+8h$. Taking expectations in
$(Z+4u^{16})(8h-Z)\ge0$ gives $\E Z^2\le32hu^{16}$.
As $F'$ is Lipschitz with constant $2B$, the conditional expectation
of $F(d_v+Z)$ is at most $F(d_v)+32Bhu^{16}$.

Cap the degrees and apply the induction hypothesis to the remaining
vertices with parameters $t-1,u(1+h/2)$. The expected immediate cost
is $h(P+\sum_v(1-d_v))$. Combining it with the mass and vertex
potentials leaves at most $P+\sum_v F(d_v)+32Bhu^{16}|V|$. For the
last term of \eqref{eq:tally} use the expected remaining vertex count
$(1-h)|V|$ and
\[
        32Bhu^{16}+(1-h)64Bu(1+h/2)\le64Bu
\]
since $0\le u\le1$. Thus the expected cost satisfies \eqref{eq:tally}
and some choice attains it. This proves the claim.

Finally take $u=a^2/64$ and $(1-h)^t<a$. The excess per vertex
above $1-d_v$ is at most $2a+2a+a\le\epsilon$. Restoring each
subset to an available edge gives the result.
\end{proof}

\section{Choosing the modulus and the integer periods}
\label{app:transfer}

We prove the assertions used in \cref{sec:parity} about the choice
of layers. The same modulus must work for all four sets. The endpoints
of an axis layer must be chosen without knowing which layer it will
be paired with. This is essential in the averaging argument for
\eqref{eq:center}.

\subsection{Well-distributed layers}\label{sec:selection}

Put $\eta=10^{-45}$ and choose an integer $B_*> \eta^{-3}$. Define
\[
  w=B_*!,\qquad W_0=w^{B_*^2},\qquad
  I_0=\ceil{12288 W_0^2/(\tau\eta^3)},\qquad T=2W_0^{I_0}.
\]
Choose $H_*$ so large that
$H_*/T\ge\max(8W_0/\eta,(B_*w)^2)$.
The sizes of these constants will play no role beyond the
inequalities below. At stage $j$ take $q_0=2W_0^j$ with
$0\le j\le I_0$, $N=J/q_0$ and $\kappa=1/N$.
Thus every modulus divides $J$, and the layers of the four sets
in \cref{sec:parity} lie in $[-2N,2N)$.

Call a layer $Z_i$ regular if for every integer $x$ and residue
$h\bmod W_0$,
\begin{equation}\label{eq:regularprefix}
 \left| W_0\#\{a\in Z_i:a<x,\ a\equiv h\bmod W_0\}
              -\#\{a\in Z_i:a<x\}\right|\le \eta N .
\end{equation}

\begin{lemma}\label{lem:select}
Some stage $j<I_0$ has sum of the four fractions of irregular
layers at most $\tau$. In particular the chance that a random pair
$i,j'$ encounters any irregular layer is at most $\tau$.
\end{lemma}
\begin{proof}
For a fixed $Z^0$ let $F_i(u)$ be the number of its elements below
$u$ in class $i\bmod q_0$ and $F_{ih}(u)$ the number in class
$i+q_0h\bmod q_0W_0$. Form the sum
\[
 {\cal E}_{q_0}(Z^0)=q_0\sum_{-3J\le u<3J}\sum_{i\bmod q_0} F_i(u)^2 .
\]
As $F_i\le4N$, this lies between zero and $96J^3$. Since
$\sum_h F_{ih}=F_i$, its increase at the next stage is
\[
 {\cal E}_{q_0W_0}-{\cal E}_{q_0}
 =\frac{q_0}{W_0}\sum_{u,i,h}\big(W_0 F_{ih}(u)-F_i(u)\big)^2 .
\]
For an irregular $i$ truncate a witnessing cut $x$ to $[-2N,2N]$.
The discrepancy at $u=q_0x$ exceeds $\eta N$. Let
$D=\floor{\eta N/(4W_0)}\ge\eta N/(8W_0)$.
For $q_0x\le u<q_0(x+D)$ each count changes by at most $D$, so
the discrepancy is at least $\eta N/2$. These terms of the sum
of squares alone contribute at least
$q_0D\eta^2N^2/4\ge JN^2\eta^3/(32W_0)$.
Writing $\theta_{q_0}$ for the fraction of failures gives
\[
 J^3\theta_{q_0}(Z^0)\le
 \frac{32W_0^2}{\eta^3}
 \big({\cal E}_{q_0W_0}(Z^0)-{\cal E}_{q_0}(Z^0)\big).
\]
Sum over the four sets and telescope over $I_0$ stages. The choice
of $I_0$ gives the assertion by averaging. Each of $i,j',i+j',i-j'$
is uniform, which proves the last assertion by a union bound.
\end{proof}

For the chosen stage a regular layer $Z$ satisfies, for every
integer interval $D$, every $r\mid W_0$ and every residue $h\bmod r$,
\begin{equation}\label{eq:scattered}
 \left|r\#(Z\cap D\cap (h+r\Z))-\#(Z\cap D)\right|
                  \le2\eta N .
\end{equation}
Average \eqref{eq:regularprefix} over the $W_0/r$ classes above $h$
and subtract two prefixes. The factor $r$ on the first count is
important even when $r$ is large. Translations, reflection and
restriction to intervals preserve \eqref{eq:scattered}.

\subsection{Four sets in a cyclic group}\label{sec:cyclic}

For $m\ge1$ and $z\ge0$ write $\mathcal B(m,z)$ if four nonempty
subsets $A,B,C,D$ of $\Z/m\Z$ with no configuration
\[
                x\in A,\quad y\in B,\quad x+y\in C,\quad x-y\in D
\]
have total cardinality at most $2m+z$. By \cref{lem:prime} applied
to the complements of $C,D$ we have $\mathcal B(p,2)$ for every
odd prime $p$. Also $\mathcal B(1,0)$ holds vacuously.

\begin{lemma}\label{lem:liftprime}
For an odd prime $p$ and a positive integer $v$,
\[
                 \mathcal B(v,z)\quad\Longrightarrow\quad
                 \mathcal B(pv,pz+2v) .
\]
\end{lemma}
\begin{proof}
Reduce each of the four sets modulo $p$. In residue $i$ write an
element as $i+pu$ with $u\bmod v$. Let $a,b,c,d$ be the four lists
of fibre sizes, with entries at most $v$. Whenever the four terms
are positive we have
\begin{equation}\label{eq:highdigits}
                a_i+b_j+c_{i+j}+d_{i-j}\le 2v+z .
\end{equation}
Indeed, for these fixed low digits the high digits of sums and
differences have fixed carries. Translate the last two fibres by
the negatives of these carries and use $\mathcal B(v,z)$.
This particular step works for arbitrary low modulus, even when
it shares a factor with $v$.

Let $w_1,\ldots,w_4$ be the numbers of positive entries and
$s=\sum w_i$. For $s\le2p+2$ the trivial upper bound $sv$ suffices.
Otherwise put $t=\ceil{(s-2p-2)/2}$.
If every $w_i\ge t$, sort each list of positive entries increasingly
and number starting at zero. For $r=0,\ldots,t-1$ put $r'=t-1-r$.
Take in each list all residues whose sizes are at least the entries
of ranks $r,r,r',r'$ respectively. The four nonempty sets have
total cardinality at least $s-2(t-1)>2p+2$. By $\mathcal B(p,2)$
they contain a configuration, so \eqref{eq:highdigits} bounds
the sum of the four selected order statistics by $2v+z$.
Summing over $r$ and using the trivial bound for remaining entries
gives a total at most
\[
                     t(2v+z)+(s-4t)v\le p(2v+z)+2v .
\]

Otherwise some $w_i<t$. Fix a residue of that list attaining its
maximum $m>0$. In the $p$ configurations through this residue
each of the other three coordinates runs bijectively through its
$p$ positions, since any two forms determine the inputs for odd $p$.
At least $\sum_{j\ne i}w_j-2p\ge w_i$ triples have all entries
positive. On them the other three entries sum to at most $2v+z-m$
by \eqref{eq:highdigits}. On each remaining triple the sum is at
most $2v$. Thus the total on the other three lists is at most
$p(2v+z)-w_i m$, as required.
\end{proof}

Define $c(n)=\sum_{d\mid n,\ d>B_*} n/d$. If $n$ is squarefree
with all prime factors greater than $B_*$ then $\mathcal B(n,2c(n))$
holds, including $n=1$. Indeed $c(pv)\ge p c(v)+v$ for a new prime
$p>B_*$, using the divisors of $v$ and the additional divisor $p$.
Apply \cref{lem:liftprime} inductively.

\subsection{Counting coincidences for composite periods}

Suppose nonempty integer sets $E,F$ satisfy the covering by $U,V$
in \eqref{eq:finitecover}, after subtracting the carries when needed.
At period $n$ the images of $E,F$ and the complements of the two
diagonal images contain no configuration. Indeed any two axis
residues can be lifted independently to the given sets.
If $n$ is squarefree with all prime factors above $B_*$, and both
diagonal images are proper, the preceding paragraph gives
\begin{equation}\label{eq:fold}
                  f_n(E)+f_n(F)\le f_n(U)+f_n(V)+2c(n) .
\end{equation}
More generally suppose $n=rv$ with $v$ squarefree and all its
prime factors above $B_*$. Suppose that in \emph{every} class
modulo $r$ both axes have an element and each diagonal set has
fewer than $v$ elements. Each low fibre of the four reduced sets
is then nonempty. Apply \eqref{eq:highdigits} with low modulus $r$
and $z=2c(v)$ at every pair of residues. Sum and divide by $r$.
Each coordinate occurs exactly $r$ times, even for even $r$.
The error is $2rc(v)\le2c(rv)$. We can use $2rc(v)$ itself,
in particular when $r=2$.

Thus in each of these situations \eqref{eq:overlap} holds with
the additive $2$ replaced by the corresponding error. If
$E\subset[0,l]$ consists of integers, we will use either bound
\begin{equation}\label{eq:twoloss}
 \#E-f_n(E)\le (l-n)_++1,\qquad
 \#E-f_n(E)\le o_n(E)+(l-2n)_++1 .
\end{equation}
Count every element except the first of each class. Such elements
are at least $n$, and those without an immediate predecessor at
distance $n$ are at least $2n$.

\subsection{Exceptional periods and actual endpoints}\label{sec:light}

Let $X_0=8N$. For $1\le n\le X_0$ put
\[
 \lambda(n)=\sum_{B_*<d\le X_0}
       \left(\frac{\ind_{d\mid n}}d+\ind_{d^2\mid n}\right).
\]
Call a period \emph{light} if $\lambda(n)<\eta$. Then
$c(n)\le\eta n$ and no square $d^2$ with $d>B_*$ divides $n$.
For $h=1$ or $w$ we have
\begin{equation}\label{eq:lightmean}
 \sum_{\substack{1\le n\le X_0\\ n\equiv1\bmod h}}\lambda(n)
             \le\frac{6X_0}{B_*h}.
\end{equation}
Indeed the number of terms in the progression divisible by $d$
is at most $X_0/(hd)+1$. A solution forces $(d,h)=1$, so distinct
solutions differ by at least $hd$. There is also the bound $X_0/d$
without the progression. For $B_*<d\le B_*h$ use the first bound
for $d,d^2$, giving at most $2X_0/(hd^2)+2$ per $d$.
For $d>B_*h$ the second gives $2X_0/d^2$. Since
$\sum_{d>a}d^{-2}\le1/a$ for integral $a$ and $X_0\ge(B_*h)^2$,
their sum is at most $4X_0/(B_*h)+2B_*h$. In particular at most
$6X_0/(\eta B_*w)\le 10^{-70}N/w$ periods in the progression
$1\bmod w$ fail to be light.

Discard all periods that fail to be light and all divisible by
$d^{B_*^2}$ for some $2\le d\le B_*$. The latter number is at
most $X_0/B_*$ since $d^{B_*^2}\ge B_*^2$. The set of discarded
periods satisfies
\begin{equation}\label{eq:discard}
                  \#\mathcal D\le7X_0/(\eta B_*)\le10^{-70}N .
\end{equation}
For $n\notin\mathcal D$ in this range take $r=\gcd(n,W_0)$ and
$v=n/r$. All prime factors at most $B_*$ are removed in $v$, and
lightness makes $v$ squarefree. If the four integer sets satisfy
\eqref{eq:scattered}, each axis cardinality exceeds $2\eta N$ and
each diagonal cardinality is below $n-2\eta N$, the fibre
hypotheses for \eqref{eq:fold} hold. Its error and that in
\eqref{eq:overlap} are then at most $2\eta n$.
At a light period $n\equiv1\bmod w$ there are no small prime
factors at all, so properness of the diagonal images suffices
when the axes are nonempty. At period $2n$ for such $n$, the
fibre version with $r=2$ has error at most $4\eta n$.

Finally trim each regular axis layer of length greater than $1/2$.
Take its first and last $d=\floor{N/10^7}$ elements. These two
disjoint tails are restrictions to intervals. In the first choose
$x\equiv0\bmod w$, and in the second consider all $y\equiv1\bmod w$.
By \eqref{eq:scattered} each tail has at least
\[
                    (d-2\eta N)/w>10^{-70}N/w
\]
elements of its specified residue. The differences $y-x$ are
distinct positive integers in $1\bmod w$ below $X_0$.
By \eqref{eq:lightmean} at least one is light. Keep the elements
in $[x,y]$, including both endpoints. The lost length is at most
$2d/N\le\tau$ and \eqref{eq:scattered} still holds. Leave smaller
and irregular layers unchanged. Thus every regular trimmed axis of
length greater than $1/2$ has actual endpoints at a light distance
congruent to $1\bmod w$, as needed in \cref{app:corners}.
\section{Balance among residue classes}\label{app:fold}
\label{sec:balance}

We prove \cref{lem:balance}. In this appendix we work with the
untrimmed layers. All mass comparisons use only the residue
projections of the measure $\nu$ of \cref{sec:parity}.

For each projection, normalise the mass in a single residue by
multiplying by $q_0$. Thus the average of these masses is $M$.
Since each occupied label contributes at least $1/J$ before this
multiplication, the mass on each residue in the four projections
is at least $2-a_i,2-b_j,s_k,d_k$, respectively.
For $m\mid q_0$ let a superscript $(m)$ denote the average over the
residues in a given class modulo $m$. Applying the perimeter count
of \cref{sec:parity} to the original sets restricted to a pair of
classes modulo $m$ gives
\[
 a_i^{(m)}+b_j^{(m)}\le s_{i+j}^{(m)}+d_{i-j}^{(m)}
       +2m\kappa/q_0
       \qquad\big(a_i^{(m)}b_j^{(m)}>0\big).
\]
Indeed each average is the corresponding integer count multiplied
by $m\kappa/q_0$. This proof remains valid when some finer classes
are empty.

For the balance calculation increase every diagonal length by
$\kappa$ and add mass $\kappa$ uniformly on the $q_0^2$ residue
pairs. The four projection bounds still hold with the new lengths.
The new mass is $(\#P+q_0)/J\le1+e$ by \eqref{eq:force}.
Until the last paragraph use $s_k,d_k,M,\nu$ for these enlarged
lengths, mass and measure, and write $q_0$ for the modulus as before.
We now have
\begin{equation}\label{eq:coarse}
 a_i^{(m)}+b_j^{(m)}\le s_{i+j}^{(m)}+d_{i-j}^{(m)}
       \qquad\big(a_i^{(m)}b_j^{(m)}>0\big)
\end{equation}
without an error. The bounds in \eqref{eq:massfour} continue to
hold. Only $m=1,2,q_0$ will be used.

For $m=1$ we get $M\ge1$. The sum of the four excesses of the
projected masses above the required lengths is at most $4e$,
by $\bar a+\bar b\le\bar s+\bar d$.
Suppose one axis family has empty labels of both parities
with positive length. If the other has just one parity, taking it
as the first family and adding the two inequalities for $m=2$ gives
$2\bar a+\bar b\le\bar s+\bar d$, contradicting \eqref{eq:massfour}.
We therefore assume henceforth that both families have both parities.
For either parity $i$, averaging over the other index gives
\[
 1-5e\le a_i^{(2)},b_i^{(2)}\le1+3e .
\]
In fact the upper bound follows from
$\bar s+\bar d-\min(\bar a,\bar b)\le1+3e$, and the lower from the
mean. Averaging at fixed sum parity $k$ gives
$s_k^{(2)}+d_k^{(2)}\ge\bar a+\bar b\ge2-2e$.
The sum and difference of each queen have the same parity. The mass
in either diagonal parity, divided by its probability $1/2$, is
therefore at least $1-e$ and at most $1+3e$.

\begin{lemma}\label{lem:support}
In the mixed case the fractions of zero entries among the $a_i$ and
among the $b_j$ are at most $1/200$.
\end{lemma}
\begin{proof}
Let $P,Q$ be their respective positive supports, with fractions
$l,r$. Write $\alpha_k,\beta_k$ for the fractions of
$P\triangle(k-Q)$ and $P\triangle(k+Q)$ respectively. At fixed
sum $k$ the fraction of supported pairs is $(l+r-\alpha_k)/2$,
and similarly at fixed difference. Sum \eqref{eq:coarse} at full
modulus over supported pairs, using the masses of the diagonal
projections as upper bounds for their required lengths. We obtain
\begin{equation}\label{eq:reflection}
 \int(\alpha_{i+j}+\beta_{i-j})\dd\nu
       \le2(l+r)M-2r\bar a-2l\bar b\le8e .
\end{equation}
Reflection about $i$ takes $i+j-Q$ to $i-j+Q$. Hence the symmetric
difference between $P$ and its reflection has fraction at most
$\alpha_{i+j}+\beta_{i-j}$. We bound the complement of $P$.
Swapping axes and reversing differences gives the other conclusion.

Let $r_0$ denote the indicator of the complement of $P$, and write
$h=\E r_0$, $w_i=2-a_i$, $\chi(i)=(-1)^i$. Set
\[
 \delta(i)=\E_x|r_0(x)-r_0(2i-x)|,\qquad
 D(k)=\E_x|r_0(x)-r_0(x-2k)|.
\]
As $w$ is a lower bound for the first projection on residues,
\eqref{eq:reflection} gives $\E w\delta\le8e<1/125$.
The preceding parity bounds imply
\[
 \begin{gathered}
  0\le w\le2,\qquad .99\le\bar w\le1.01,\qquad
                      |\E\chi w|\le.1,\\
  h+|\E\chi r_0|\le.503 .
 \end{gathered}
\]
For the last inequality each parity has positive-support fraction at
least $(1-5e)/2$ within that parity. Doubling a uniform residue gives
a uniform even residue. Thus
\[
  \E D=2h-2\big(h^2+(\E\chi r_0)^2\big)\ge .99h,
                      \qquad 0\le D\le2h ,
\]
where $|\E\chi r_0|\le h$.

Here is an elementary estimate for the weighted translations. Put
$f=w-\bar w$ and
\[
     A(k)=\E_x f(x)f(x-k),\qquad B(k)=\E_x f(x)f(k-x).
\]
We have $\E A=0$ and $\E A^2=\E B^2$, by expanding the sums
over $x-y=x'-y'$ and rearranging to $x+y'=x'+y$.
For independent uniform $x,y$, the pair $(x-y,x+y)$ is uniform
over the pairs of equal parity, since every such pair has exactly
two preimages. Expanding
$\E(f(x)f(y)-A(x-y)-B(x+y))^2\ge0$ therefore gives
\[
       2\E A^2\le(\E f^2)^2+2(\E\chi f)^4\le1.02 .
\]
Indeed $\E \chi A=\E\chi B=(\E\chi f)^2$, both means are zero, and
$\E f^2\le1$ as $w\in[0,2]$. It follows by Cauchy--Schwarz that
$\E AD=\E A(D-h)\ge-\sqrt{.51}\,h$.
A translation by $2(i-j)$ is the composition of the two reflections.
Consequently
\[
 .21h\le\bar w^2\E D+\E AD
   =\E_{i,j}w_iw_jD(i-j)\le2\bar w\,\E w\delta\le2.02/125 .
\]
This gives $h\le.08$. Finally
$\E w\delta\ge2h\bar w-8h^2$, since $w\le2$ and the mean of
$\E_x r_0(x)r_0(2i-x)$ over $i$ is at most $2h^2$.
Using $h\le.08$ in $h(1.98-8h)\le1/125$ gives $h\le.01$
and then $h\le.005$.
\end{proof}

For a fixed $i$ with $a_i>0$, summing over the supported second
indices yields $.995a_i\le\bar s+\bar d-\bar b$. Hence
$a_i,b_j<1.01$ for all residues. Averaging next at fixed $i+j=k$,
the loss on the left from excluding unsupported pairs is at most
$1.01\cdot.01$. The mean of $d_{2i-k}$ over all $i$ is at most
$1+3e$ by the diagonal parity bound, so $s_k>.98$. The same
argument gives $d_k>.98$. Thus \eqref{eq:coarse} at $m=q_0$ holds
even for the previously excluded pairs, since their left side is
at most $1.01$. Averaging again without losses gives
\begin{equation}\label{eq:raiseduniform}
       a_i+b_j\le s_{i+j}+d_{i-j},\qquad
       a_i,b_j\le1+3e,\qquad s_k,d_k\ge1-5e .
\end{equation}

Restoring the original mass and lengths subtracts $\kappa$ from
$M$ and from each $s_k,d_k$. Hence $M\ge1-\kappa$ and
\eqref{eq:raiseduniform} gives exactly \eqref{eq:uniform}.
This completes the proof of \cref{lem:balance}. The upper bounds
on axis lengths and the pairwise inequality remain valid upon
trimming the axis layers.
\section{The estimate for one pair}\label{app:corners}

We prove \cref{lem:corner}. The idea is to express the four diagonal
indicators near the corners in terms of distance from a corner.
Counting coincidences bounds a convolution of their mean with itself.
Weighted integrals of this convolution control the absolute moments
in \eqref{eq:foldW}. We keep the constants in the proof because the
allowance in \eqref{eq:contr} is small.

\subsection{Translation and the choice of cells}

Recall that an axis contributes at most one to $Z$ including its
correction. Indeed for any nonempty layer of length $a$ and hull
length $L\le2$, with $X=1-L/2$, moving its mass to the ends gives
\[
 \int_E |x-c_E|\dd x\le a-a^2/4,\qquad
 |l_E|\le L-a,\qquad
 \mathcal R_E\le(X+|l_E|/2)^2\le(1-a/2)^2 .
\]
Since the diagonal distances are at most four, $Z-s_0-d_0'$ is
at most $2+3(s_0+d_0')$. This suffices if some layer is irregular
since $s_0,d_0'\le4$ and $p_0\ge-2\kappa$. If either trimmed axis
has length at most $1/2$, \eqref{eq:uniform} gives $p_0\ge.4$ and
$s_0+d_0'\le p_0+2+6e$, which again suffices.

Assume now that the four layers are regular and both trimmed axes
have length greater than $1/2$. Suppose their extreme integer
labels are $x,x+l$ and $y,y+k$. By \cref{sec:light}, $l,k$ are
light and congruent to $1\bmod w$. Subtract
$x,y,x+y+\alpha,x-y+\beta$ respectively from the four sets,
using \eqref{eq:carries}, then intersect the diagonal sets with
$[0,l+k]$ and $[-k,l]$ respectively. Denote the four resulting
integer sets by $E^r,F^r,U^r,V^r$. Their cover has no carries.
They all satisfy \eqref{eq:scattered}. Interchange the axes if
necessary and negate the differences, so $l\ge k$.

Set $L=\kappa l$, $K=\kappa k$. Give each label $j$ the symmetric
cell $[\kappa(j-1/2),\kappa(j+1/2))$. Intersect the four cell unions
with $[0,L),[0,K),[0,L+K),[-K,L)$ respectively. Write $E,F,U,V$
for these new sets, $a,b,s,d$ for their lengths and
$s_r=\kappa\#U^r$, $d_r=\kappa\#V^r$. Thus
\[
 0\le a_0-a,\ b_0-b,\ s_r-s,\ d_r-d\le\kappa .
\]
For later use put $\epsilon=\kappa/600$. The fine cell
$[i\epsilon,(i+1)\epsilon)$ belongs to the symmetric cell of the
integer $\sigma(i)$, where
\begin{equation}\label{eq:fineindex}
 \sigma(i)=\floor{(i+300)/600},\quad
 \sigma(i+600b')=\sigma(i)+b',\quad
 \sigma(600b'-1-i)=b'-\sigma(i)
\end{equation}
for integer $b'$. These identities transfer the four side conditions
at the extreme integer labels to the fine cells exactly.

\subsection{Side and corner functions}

Set $\mu_0=(L+K)/2$, $R=K/2$, $\delta=L-K$, $d_0=(L-2K)_+$,
$X=1-L/2$ and $Y=1-K/2$. Use a set name also for its indicator.
The four nonnegative side remainders are
\begin{equation}\label{eq:side}
\begin{aligned}
 B_0(x)&=U(x)+V(x)-E(x),&
 B_K(x)&=U(x+K)+V(x-K)-E(x),\\
 B_l(y)&=U(y)+V(-y)-F(y),&
 B_r(y)&=U(L+y)+V(L-y)-F(y).
\end{aligned}
\end{equation}
Here $0<x<L$ and $0<y<K$ up to endpoints. For example $0,k\in F^r$
give the first row by \eqref{eq:fineindex}. The second follows
from $0,l\in E^r$, using the index $-1-i$ for reflection about zero.
The integral of the sum of all four remainders is $2(s+d-a-b)$.
This proves $s+d\ge a+b$ without assuming that arbitrary real pairs
in the product are covered.

For this appendix put
\[
 p=p_0+10\tau,\qquad z=2+6e-a-b,\qquad o=p-(s+d-a-b),\qquad
 S=1+11e+p-z .
\]
The following bounds will absorb all endpoint and period errors.
\begin{equation}\label{eq:adjust}
\begin{aligned}
 &P=p-o/8.5,\qquad \tau\le P\le p\le17P/15,\qquad 26P+3o\le26p,\\
 &z_0\le z\le z_0+2\kappa,\qquad |a-b|\le z\le p+16e\le1.14P+16e,\\
 &(s_0-s)+(d_0'-d)+8\tau\le o\le p,\qquad s+d-a-b\le P-\tau,\\
 &s_r+d_r-a_0-b_0\le P-3\tau,\qquad s_r,d_r\le S-2\tau .
\end{aligned}
\end{equation}
Indeed $o=(s_0-s)+(d_0'-d)+10\tau-(a_0-a)-(b_0-b)$.
The penultimate bound uses $s_r+d_r-a_0-b_0\le p-o+2\kappa$.
For the last one use $s_0\le1+11e+p_0-z_0+\kappa$ from the lower
bound on $d_0'$ in \eqref{eq:uniform}, and similarly for $d_0'$.

Write $W$ for the four absolute-moment integrals in \eqref{eq:foldW}
on the new sets, using centres $L/2,K/2$ for the axes. Recompute
the two corrections with these centres. It suffices to show
\begin{equation}\label{eq:adjustedgoal}
             W+\mathcal R_E+\mathcal R_F-s-d+3o\le .019+26p+z .
\end{equation}
To verify the reduction, the first axis centre shifts by exactly
$\kappa(x+1/2)$ and the second by $\kappa(y+1/2)$. Clipping changes
each signed imbalance by at most $\kappa$, and the margin $X$ or
$Y$ can only increase. Since the imbalances have magnitude at most
two, each old correction is at most the new one plus $2\kappa$.
The corresponding integral loses at most $4\kappa$, so $10\kappa$
per axis suffices. Each diagonal centre agrees with its translation
up to $\kappa/2$ by \eqref{eq:carries}. Each diagonal integral costs
at most four times its lost length plus $4\kappa$ more than the new
integral. After subtraction of the diagonal lengths these losses
are covered by $3o+8\kappa$. Thus the left side in
\eqref{eq:pairbound} is bounded by the left side in
\eqref{eq:adjustedgoal} plus $28\kappa$. Finally
$26(p-p_0)+(z-z_0)+28\kappa\le260\tau+30\kappa<.001$.

The diagonal integrals after subtraction of their lengths are at
most $2(\mu_0-1)_+^2$ by integrating the positive parts on their
entire ranges. Thus $4+3p$ suffices for $p\ge.175$ and
$2+2(.675)^2+3p$ suffices for $K\le1.35$, $p\ge.13$.
Henceforth exclude these two cases. In particular
$K\ge b\ge1+3e-z>.8$, $2K>S$ and $3K>L$.
On $0<t<K$ define the four functions
\[
  u(t)=U(t),\quad w(t)=U(L+K-t),\quad
  d_*(t)=V(L-t),\quad v(t)=V(t-K),
\]
and extend them by zero elsewhere. Write $C_0$ for the length of
$U$ in $(K,L)$ plus that of $V$ in $(0,\delta)$.
Set
\begin{equation}\label{eq:favg}
 f=(u+w+d_*+v)/4,\qquad
 A_j=\int_0^K(j-t)_+ f(t)\dd t,\qquad
 A=A_R,\qquad m=\int_0^R f(t)\dd t .
\end{equation}

Write $R_E=\int_0^L(B_0+B_K)$,
$R_F=\int_0^K(B_l+B_r)$. Counting the middle parts twice in the
first integral and not at all in the second gives
\begin{equation}\label{eq:remainders}
\begin{aligned}
 R_E&=b-a+p-o+C_0,\qquad R_F=a-b+p-o-C_0,\\
 R_E+R_F&=2(p-o)\le2(P-\tau),\qquad C_0\le P+z .
\end{aligned}
\end{equation}

Bound each axis indicator above by the mean of the corresponding
sums in \eqref{eq:side}. In $W$ each of the four corner functions now
has weight
\[
 \mu_0-t+\tfrac12(|R-t|+|L/2-t|)
             =\mu_0/2+(R-t)_++(L/2-t)_+ .
\]
A middle label at distance $r$ from the centre of its range has
weight $r+\max(r,K/2)\le L/2+d_0/2$, since $r\le\delta/2$.
Subtracting the lengths and using $s+d\ge a+b$ yields
\begin{equation}\label{eq:Wmajor}
 W-s-d+3o\le 3o-\frac{2-\mu_0}2(2+6e-z)
          +(\delta/4+d_0/2)C_0+4(A_R+A_{L/2}) .
\end{equation}

\subsection{Distances between the four indicators}\label{sec:distances}

Use the $L^1$ distances on $[0,K]$
\[
       D_x=\|u-d_*\|_1+\|w-v\|_1,\qquad
       D_y=\|u-v\|_1+\|w-d_*\|_1 ,
\]
and $D_x^-,D_y^-$ for the same sums on $[0,R]$.

Put $O_Z(T)=|Z\cap(Z+T)|$ on the new sets, $O=O_U+O_V$. For the
unscaled integer sets write
\[
 O_Z^r(n)=\kappa o_n(Z^r),\qquad
 \Lambda_Z^r(n)=\kappa(\#Z^r-f_n(Z^r)),\qquad
 O^r=O_U^r+O_V^r .
\]
Whenever $k\le n\le8N$ and the estimate \eqref{eq:fold} is
available with error at most $2\eta n$, \eqref{eq:overlap} with
that error gives
\begin{equation}\label{eq:rawoverlap}
                 O^r(n)\le P-2\tau+\Lambda_E^r(n) .
\end{equation}
Indeed use the third and fourth lines of \eqref{eq:adjust},
$\Lambda_F^r(n)\le\kappa$ and $2\eta n\kappa\le16\eta$.
At $T=n\kappa$ the uncut symmetric cells have overlap exactly
$O_Z^r(n)$. Their image on the circle of circumference $T$ has
length $\kappa f_n(Z^r)$, since the distinct residue cells do
not overlap. Clipping decreases both lengths. In particular
$O(T)\le O^r(n)$ and
$\Lambda_E^r(n)\le a-|E\bmod T|+\kappa$.

Call a side $T=L,K$ admissible when the two integer diagonal
images modulo $T/\kappa$ are both proper. The choice of $l,k$
in \cref{sec:light} and \eqref{eq:rawoverlap} give
\begin{align*}
 O(L)&\le P-\tau &&\text{if $L$ is admissible},\\
 O(K)&\le P-\tau+\ell &&\text{if $K$ is admissible},
                 \qquad \ell=a-|E\bmod K|.
\end{align*}
At a side $T$ where the integer sum image fills its group,
the elementary fibre count gives $O_U(T)\le s+\tau-T$ since
$s_r\le s+\kappa$. Similarly for $V$. In particular $T>S$
guarantees admissibility. Also $2K>S$, so the doubled-period
case at $2k$ applies by \cref{eq:scattered,eq:adjust}.
By \cref{eq:twoloss,eq:rawoverlap} it gives
\begin{equation}\label{eq:doubleoverlap}
                         O(2K)\le P-\tau+d_0 .
\end{equation}

For admissible $L$ we have
\begin{equation}\label{eq:Dx}
            D_x\le2P+R_F-2\tau,\qquad D_x^-\le P+R_F .
\end{equation}
Indeed, for each $y$ put
$(a_1,b_1,a_2,b_2)=(U(y),V(-y),U(L+y),V(L-y))$. If $F(y)=1$,
then both pairs have at least one unit. A discrepancy in $a_1,b_2$
forces $a_1a_2=1$ or $b_1b_2=1$. The same holds for $a_2,b_1$.
If $F(y)=0$, charge both discrepancies to $B_l+B_r$.
Thus the full sum is bounded by the side remainders plus twice
the number of same-family coincidences at distance $L$. These
coincidences have total length at most $O(L)\le P-\tau$.
For the half-interval comparisons, the two discrepancies are used
on disjoint halves of $[0,K]$ and a coincidence is charged at most
once. This proves \eqref{eq:Dx}.

For admissible $K$ we obtain
\begin{equation}\label{eq:Dy}
          D_y\le2(P+\ell)+R_E,\qquad D_y^-\le P+\ell+R_E .
\end{equation}
In this case use
$(U(x),V(x),U(x+K),V(x-K))$ and the first row of \eqref{eq:side}.
At $x=t$ and $x=L-t$ the respective comparisons give $u-v$ and
$w-d_*$. The half-interval comparisons again use disjoint sets.
For the full distances dropping any comparison involving a middle
label only lowers the estimate.

We also need bounds when a circle fills. We claim
\begin{equation}\label{eq:fill}
\begin{aligned}
 D_x&\le16e+4p &&\text{if $L$ is inadmissible},\\
 D_y&\le16e+8p+2z &&\text{if $K$ is inadmissible}.
\end{aligned}
\end{equation}

For one pair of opposite side tests let $A,B,C,D$ be the four
binary diagonal values in the orders just used, $e_*$ the axis
indicator, and $r=A+B+C+D-2e_*$. For $A+B,C+D\ge e_*$ one has
\begin{align*}
 |A-D|+|C-B| &\le4AC+2-2(A+C)+r,\\
 |A-D|+|C-B| &\le4AC+2r+B+D-A-C .
\end{align*}
These follow by inserting $|A-D|=A+D-2AD$, and checking separately
$e_*=0,1$ and $A+C=0,1,2$.
Put $C_U=|U\cap[K,L)|$ and $C_V=|V\cap[0,\delta)|$.
If sums fill modulo $l$, integrate the first comparison on the
side of length $K$. Since $C_U\le L-K$, $s+2\tau\le S$ and
$S-K\le8e+p$, this gives
\[
 D_x\le4(s+\tau-L)+2K-2(s-C_U)+R_F
      \le2(S-L)+R_F\le16e+4p .
\]
If sums fill modulo $k$, integrate the second on the side of length
$L$, dropping the comparisons involving a middle value, to obtain
\[
 D_y\le4(s+\tau-K)+2R_E+(d+C_V-s-C_U)
      \le16e+8p+2z .
\]
For the last inequality use $s+d=a+b+p-o$, $K\ge b$,
$s+2\tau\le S$, $S-b\le8e+p$, $R_E\le2p$, $C_0=C_U+C_V\le p+z$
and $a-b\le z$. The two binary comparisons also hold with the
families interchanged. This proves \eqref{eq:fill} in all cases.

\subsection{All other shifts}\label{sec:shifts}

Let $T\ge K$, $S<T\le L+K$ and write $T=(n+\theta)\kappa$
with $0\le\theta<1$. If neither $n$ nor $n+1$ lies in the discarded
set $\mathcal D$ of \eqref{eq:discard}, \eqref{eq:rawoverlap}
holds at both integers. Indeed $k\le n<n+1\le8N$ and
\[
 \max(s_r,d_r)+2\eta\le S-2\tau+2\eta<T-\kappa\le n\kappa .
\]
Now use \eqref{eq:scattered} as in \cref{sec:light}.
For uncut symmetric cells, overlap at $T$ is the linear interpolation
of the raw overlaps at $n,n+1$ with weights $1-\theta,\theta$.
This follows from the lengths of intersection of a translated
cell with its two neighbours. Clipping changes the overlap of a
single set by at most $2\kappa$. Interpolating the two bounds in
\eqref{eq:twoloss} gives
\begin{equation}\label{eq:realshift}
\begin{aligned}
 O(T)&\le P-\tau+(L-T)_+,\\
 O(T)&\le P-\tau+O_E(T)+(L-2T)_+ .
\end{aligned}
\end{equation}
The error in interpolating a positive part is at most $2\kappa$,
the endpoint term costs $\kappa$ and the axis clipping at most
$2\kappa$, together less than the reserved $\tau$.
For $T>L+K$ both bounds hold trivially.

Let $\mathcal E_0$ consist of the intervals $\kappa[n,n+1)$
with $n$ or $n+1$ discarded and put
$\mathcal E=\mathcal E_0\cup(\mathcal E_0-K)$. Then
$|\mathcal E|\le4\cdot10^{-70}\le\tau^2/10^6$.
For $T\ge K$ outside this set, \eqref{eq:realshift} holds at $T$
if $T>S$, and at $T+K$ since $2K>S$.

For $T=K+h$ with $0\le h\le\delta$, suppose $x,x+T\in E$.
Use the two extreme values of the other coordinate in \eqref{eq:side}.
If $V(x),V(x+h)$ are both absent we need $U(x),U(x+2K+h)$.
If $U(x+K),U(x+K+h)$ are both absent we need $V(x-K),V(x+K+h)$.
In each test the two labels that might prevent a coincidence are
middle labels. Hence
\[
                2O_E(T)\le2C_0+O(T+K).
\]
At $h=0$ only $C_0$ is needed, as the two middle checks in each
family coincide. Equation \eqref{eq:doubleoverlap} and the
continuous counterpart of \eqref{eq:twoloss} now give
\begin{equation}\label{eq:loss}
 \ell\le O_E(K)+d_0\le P+z/2+3d_0/2 .
\end{equation}
For the first inequality count all but the first point on each
fibre. A point without an immediate predecessor must be at least
$2K$ from the origin. Integrating gives the bound.
For $T$ outside $\mathcal E$, use the first inequality of
\eqref{eq:realshift} at $T+K$ to get
\[
 O_E(T)+(L-2T)_+\le C_0+P/2+3(\delta-T)_+/2 .
\]
Consequently for $T\ge K$, $T>S$ outside $\mathcal E$,
\begin{equation}\label{eq:goodshift}
 O(T)\le P-\tau+\ind_{T<L}(C_0+P/2)+\ind_{T<\delta}\,3d_0/2.
\end{equation}
For $T\ge L$ use the first inequality of \eqref{eq:realshift},
and for $T<L$ the second. On exceptional shifts $O(T)\le s+d\le4$.
Finally, integrate the first row of \eqref{eq:side} against
$\sgn(x-L/2)$ and the second against $\sgn(y-R)$. In the first sum
the contributions of $u,d_*$ have opposite signs at the same $t$,
as do those of $w,v$. The two occurrences of a middle label cancel
unless their arguments on the axis lie on the same side of $L/2$.
The total length where this can happen is at most $d_0$ in each
middle interval, as the arguments are $K$ apart.
The second sum has no middle labels. Hence
\begin{equation}\label{eq:imbalance}
 |l_E|\le(D_x+R_E)/2+\min(2d_0,C_0),\qquad
 |l_F|\le(D_y+R_F)/2 .
\end{equation}

\subsection{Convolution and weighted moments}\label{sec:conv}

Let $*$ denote convolution on the line. For $T\ge K$,
$(u*w+d_* *v)(L+K-T)$ is bounded by the sum of the two overlap
lengths $O(T)$. In fact for
$t+t'=L+K-T$ the two pairs are $t,L+K-t'$ and $L-t,t'-K$.
Put
\[
 \alpha=(u+w-d_*-v)/4,\quad
 \beta=(u+d_*-v-w)/4,\quad
 \chi=(u+v-d_*-w)/4 .
\]
Expanding the products gives
\begin{equation}\label{eq:conv}
    f*f=\tfrac12(u*w+d_* *v)-\alpha*\alpha+
                                    \beta*\beta+\chi*\chi .
\end{equation}
The three $L^1$ norms are bounded respectively by
$\min(D_x,D_y)/4,D_y/4,D_x/4$. Thus against a bounded nonnegative
weight $\psi$ the last three terms together contribute at most
$D\sup\psi$, where
\begin{equation}\label{eq:errD}
 D=\big(D_x^2+D_y^2+\tfrac12\min(D_x,D_y)^2\big)/16 .
\end{equation}
For the negative term use
$2\|\alpha_+\|_1\|(-\alpha)_+\|_1\le\|\alpha\|_1^2/2$.

Put $J=L/2$. For a function $a'$ write
$a'_j=\int_0^K(j-t)_+a'(t)\dd t$. For $j=R,J$ the same expansion
as in \eqref{eq:conv} gives
\[
 A_j^2=\tfrac12\big(u_jw_j+(d_*)_jv_j\big)
                       -\alpha_j^2+\beta_j^2+\chi_j^2 .
\]
In the first term put $h=2j-t-t'$ and $T=L+K-2j+h$.
On $0\le t,t'\le j$ the product of the two weights is at most
$h^2/4$. The corresponding unweighted section of
$u(t)w(t')+d_*(t)v(t')$ is bounded by $O(T)$. Also the section of
the weighted product, including its factor $1/2$, is always at most
$h^3/4\le2$, since the section has width at most $h$.
\begin{itemize}
\item On $T>S$, $T\notin\mathcal E$ apply \eqref{eq:goodshift}.
The contribution of the constant term is at most
\[
           \frac{P-\tau}{8}\int_0^{2j} h^2\dd h=(P-\tau)j^3/3 .
\]
When $j=J$, the extra terms contribute at most
$(P/2+C_0)\delta^3/24+d_0^4/16$. They are supported on
$h<\delta$ and $h<d_0$, respectively.
\item On $T\le S$ one has $K\le S$ and $h\le S-K\le8e+p$.
Integrating $h^3/4$ gives at most $(8e+p)^4/16$.
\item Exceptional shifts cost at most $2|\mathcal E|\le
\tau^2/500000\le\tau j^3/3$, using $2j\ge K>.8$.
\end{itemize}
The two positive squared error terms are bounded together by $j^2D$.
We obtain, with $O_0=(8e+p+\tau)^4/16$ if $K\le S$ and zero otherwise,
\begin{equation}\label{eq:Aest}
\begin{aligned}
 A_R^2&\le PR^3/3+R^2D+O_0,\\
 A_J^2&\le PJ^3/3+J^2D+(P/2+C_0)\delta^3/24+d_0^4/16+O_0 .
\end{aligned}
\end{equation}
For $j=J$, using $J\le1$ we may replace $J^2D$ by
$(D_x/4)^2+\beta_J^2$. We use
\begin{equation}\label{eq:beta}
 |\beta_J|\le\min\left(\frac{D_y}4,\
        \max(R,\delta/2)\frac{D_y}4+\frac{R(K-b+p)}2\right).
\end{equation}
Indeed, by \eqref{eq:side} and reflection $t\mapsto K-t$,
\[
 \int_0^K(R-t)\beta(t)\dd t
       =\tfrac14\int_0^K(R-t)(2F(t)+B_l(t)+B_r(t))\dd t .
\]
Replace $F$ by $F-1$ on the right and use $R_F\le2p$.
The remaining weight $(J-t)_+-(R-t)=J-R+(t-J)_+$ lies between zero
and $\max(R,\delta/2)$. This proves \eqref{eq:beta}.

\subsection{Reduction to a small range of parameters}\label{sec:smallrange}

All interval checks below are detailed in \cref{sec:cornerchecks}.
Their inputs involve only rational numbers and square roots.

\paragraph*{Shorter side at most $1.35$.}
Here $p\le.13$, $z\le.145$, $.428\le R\le.675$, the last bounds
following from $2R\ge b\ge1+3e-z$ and the case assumption.
Use upper bounds $B_x=4p$, $B_y=6p+z+3d_0$ for $D_x,D_y$.
When $K\le S$, increase $B_x$ by $16e$ and take the maximum of
$B_y$ with $16e+8p+2z$. These bounds follow from
\eqref{eq:Dx}--\eqref{eq:loss}. Then
\begin{equation}\label{eq:shortb}
 |l_E|\le b_x=B_x/2+p+\min(2d_0,p+z),\qquad
 |l_F|\le b_y=\min(K-1-3e+z,B_y/2+p) .
\end{equation}
This uses \eqref{eq:imbalance} and $|l_F|\le K-b$.

Since $2-\mu_0=X+Y$, the terms involving $X$ in
\eqref{eq:Wmajor} and $\mathcal R_E$, other than $l_E^2/8$, have
sum $X(X+|l_E|-(2+6e-z)/2)\le0$.
To see this when $d_0>0$, use $X\le z-3e$ and
$b_x\le4p+8e+z$. When $d_0=0$ and $X\le1/2$ use $b_x\le3p+8e$.
For $X>1/2$ use $|l_E|\le L-a\le z-3e$ and $X\le1-R$.
Thus it suffices to check
\begin{equation}\label{eq:shorttest}
\begin{aligned}
 4(A_R+A_J)&+(\delta+2d_0)(p+z)/4-Y(2+6e-z)/2+3p\\
 &+Y^2+Yb_y+(b_x^2+b_y^2)/8\le .019+26p+z .
\end{aligned}
\end{equation}
Use \eqref{eq:Aest} with the refinement \eqref{eq:beta}, $J\le1$,
$\delta\le2-2R$, $d_0\le(2-4R)_+$ and $C_0\le p+z$.
This is the first scalar check.

\paragraph*{Shorter side at least $1.35$.}
Now $d_0=0$, $K>S$, and both sides are admissible.
We have
\begin{equation}\label{eq:largeD}
 D_x+2\tau\le2P+R_F,\quad D_y\le6P+z-R_F,\quad
 D+\tau^2/16\le D_*=\big(6P^2+(6P+z)^2\big)/16 .
\end{equation}
The first two inequalities follow from \eqref{eq:Dx}, \eqref{eq:Dy},
\eqref{eq:remainders} and \eqref{eq:loss}. For the third use $16D\le1.5D_x^2+D_y^2$.
Increasing $D_x$ by $2\tau$ gains at least $\tau^2$ on the right.
The smaller of the two upper bounds is $2P+R_F$ throughout
$0\le R_F\le2P$. The resulting convex quadratic attains its maximum
at an endpoint, giving the third inequality. Also
$|l_E|\le2P$, $|l_F|\le3P+z/2$ by \eqref{eq:imbalance}.
Put
\[
 J_*=\big(16P^2+(6P+z)^2\big)/32,\qquad T_* = .019+26P+z .
\]

With $Y=X+\delta/2$, the upper bound for the corrections and the
negative term in \eqref{eq:Wmajor} exceeds its value at $X=0$ by
at most
\[
            X(2Y+5P+1.5z-2-6e)\le0 ,
\]
using $Y\le.325$, $P\le.175$, $z\le.215$. By \eqref{eq:adjust}
it is therefore sufficient to show
\begin{equation}\label{eq:largetest}
 4(A_R+A_J)+\frac{\delta(P+z)}4-\frac{\delta(2+6e-z)}4
              +\frac{\delta(\delta+6P+z)}4+J_*\le T_* .
\end{equation}
For $\delta\ge.4$ or $P\ge.05$ use \eqref{eq:Aest} in its $K>S$
version, with $R\le1-\delta/2$, $J\le1$, $D\le D_*$ and
$C_0\le P+z$. This gives the next two scalar checks.

\paragraph*{The range $P\le.05$, $\delta\le.4$.}
For any bounded nonnegative measurable $\psi$ on an interval
$I\subset[0,2R]$ we have, by \eqref{eq:goodshift} at $T=L+h$,
\begin{equation}\label{eq:tailoverlap}
 \int_I\psi(h)(u*w+d_* *v)(2R-h)\dd h
   \le (P-\tau)\int_I\psi(h)\dd h+
                         \frac{\tau^2}{1000}\sup_I\psi .
\end{equation}
The exceptional shifts cost at most $4|\mathcal E|\sup_I\psi$.
In \eqref{eq:conv} this is multiplied by $1/2$. Apply
\eqref{eq:errD} for the three remaining terms. The margin
$\tau^2/16$ in \eqref{eq:largeD} absorbs the error, giving
\begin{equation}\label{eq:psi}
 \int_0^{2R}\psi(h)(f*f)(2R-h)\dd h
          \le \frac P2\int_0^{2R}\psi(h)\dd h+D_*\sup\psi .
\end{equation}

In particular the constant weight one gives $m^2\le PR+D_*$.
Using $h^2/4$ on $0\le h\le2H$ and zero otherwise gives
\begin{equation}\label{eq:foldtail}
 \left(\int_{R-H}^R(R-t)f(t)\dd t\right)^2
            \le PH^3/3+D_*H^2\qquad (0\le H\le R).
\end{equation}
Also $A_J\le A+\delta m/2+\delta^2/8$ by $f\le1$.
Thus to prove \eqref{eq:largetest} it suffices to show
\begin{equation}\label{eq:bonus}
 8A+J_*+.4\,(2m-.2+1.75P+.75z)_+\le T_* .
\end{equation}
Indeed, after substitution, the additional expression is at most
$\delta(2m+.75\delta-.5+1.75P+.75z)$, and its maximum is at an
endpoint of $[0,.4]$. If $\delta\le P+z$ we can instead use the
endpoints of $[0,P+z]$.

We record one more consequence. For $I=[x,x+r)\subset[0,R)$,
\begin{equation}\label{eq:prodcorner}
                      \left(\int_Iu\right)\left(\int_Iw\right)\le2rP .
\end{equation}
If $r\le2P$ the left side is at most $r^2$. Otherwise apply
\eqref{eq:tailoverlap} with weight one on
$[2R-2x-2r,2R-2x]$. The product on the left integrates over a
subset of this range of shifts. Since $P\ge\tau$, the term
$\tau^2/1000$ is at most $2r\tau$.

\subsection{Integer tests inside a corner}\label{sec:interior}

We give details of the interior tests because the four sides alone
will no longer suffice. In this subsection $[a',b')$ denotes an
interval of fine \emph{indices}, and $Z[a',b']$ denotes $\epsilon$
times the number of these indices whose cells belong to $Z$.
Write $Z_i$ for the indicator at the fine index $i$. Recall that
$\epsilon=\kappa/600$.

Suppose that $d'\notin V^r$ and that a set $I$ of fine indices
satisfies
\[
 \sigma(i)\in E^r,\quad \sigma(i)-d'\in F^r,\qquad
    a'-1200\le600(2\sigma(i)-d')<b'+1200 .
\]
Then
\begin{equation}\label{eq:twoforone}
                  2\epsilon\#I\le U[a',b']+7\kappa+2\eta .
\end{equation}
Indeed $z_i=2\sigma(i)-d'\in U^r$ by the integer cover.
All the $z_i$ have parity $-d'$. At most 600 indices give any one
$z_i$. Apply \eqref{eq:scattered} modulo two to the interval of
integer labels $z$ satisfying the displayed bounds on $600z$.
All their symmetric cells lie in $[a'-1800,b'+1800)$ by
\eqref{eq:fineindex}. Their length exceeds $U[a',b']$ by at
most $6\kappa$ from the two ends and $\kappa$ from clipping.
This proves \eqref{eq:twoforone}. For either diagonal an enlargement
by 1800 indices at each end thus costs at most $7\kappa$.
For missing axis cells the corresponding error is at most $6\kappa$.

The same assertions hold with either axis oriented from its other
end. Reversing the first axis replaces the integer sum and difference
by $l-(x-y)$ and $l-(x+y)$, and reversing the second gives
$k+(x-y)$ and $(x+y)-k$. Transposition negates the difference.
These maps preserve the cover and \eqref{eq:scattered}, and
\eqref{eq:fineindex} gives the corresponding exact maps on fine cells.
They permute $u,w,d_*,v$ when orienting from different corners.
In particular $f$ does not change.

\subsection{Four filled intervals near the corners}\label{sec:fullcorner}

Suppose $P\le.0104$. Set
\[
 c=\max(.11,22P+.75z),\qquad n=\ceil{c/\epsilon},\qquad
 \widehat c=n\epsilon .
\]
Thus $c\le\widehat c\le c+\epsilon$, $\widehat c\le1/4$ and
$2\widehat c\le R$ since $z\le.027$ and $K\ge1.35$.
Orient both axes away from a corner, keeping lengths $L,K$ in
that order. Call the orientation full when $V_i=1$ for every
$i\in[-n,n)$. In each orientation put
\[
 b_x=\int_0^R B_0,\qquad b_y=\int_0^R B_l,\qquad
 b_u=b_x+b_y+\tau/4 .
\]
The four $b_u$ together are at most $R_E+R_F+\tau\le2P$ by
\eqref{eq:remainders}, since the two pieces used on each side
are disjoint up to endpoints.

Suppose all four orientations are full. Then
$\min(\delta,\widehat c)\le C_0\le P+z<c$, giving $\delta\le P+z$.
The fourth scalar check below verifies that the extra term in
the argument after \eqref{eq:bonus} is nonpositive at $\delta=P+z$
even with $m=\sqrt{P+D_*}$. Thus it remains to show
$8A+J_*\le T_*$.

Fix an orientation. The lengths missing from $E,F$ in $[0,n)$
are at most $b_x,b_y$ respectively by \eqref{eq:side}.
Call a fine index $i\in[0,R/\epsilon)$ good if
\[
                    U_i=E_i=F_i=1,\qquad V_i=V_{-1-i}=0 .
\]
Call other indices with $U_i=1$ bad. The two sides give total
bad length at most $b_x+b_y$, and every good index is at least $n$.

Take good indices $t,w'-1$ with $t<w'$, $w'-t\le n$, allowing
the two indices to coincide. Set $d'=w'-t$, $r=d'\epsilon$.
If $w'+d'\le R/\epsilon$, we claim
\begin{equation}\label{eq:twogood}
                   r\le1.5U[w',w'+d']-.5U[t,w']+3P .
\end{equation}
Put $X'=\sigma(w'-1)$ and $\Lambda=600X'$, so
$|\Lambda-w'|\le600$. For each $j\in[0,d')$ in $F$, apply the
integer cover at $X',\sigma(j)$. The index $\Lambda+j$ belongs
to the uncut symmetric sum cells or $\Lambda-1-j$ to the uncut
difference cells. Both maps are injective. The images lie within
the 1800-index enlargements of $[w',w'+d')$ and $[t,w')$,
respectively. Thus for $m_y=r-F[0,d']$,
\[
                 r\le U[w',w'+d']+V[t,w']+m_y+14\kappa .
\]
By the bottom side $V[t,w']\le E[t,w']-U[t,w']+b_x$.
The integer $\sigma(t)$ is missing from $V^r$, since the missing
cell $t$ is inside the clipping range. For $i\in[t,w')$ in $E$
with $i-600\sigma(t)$ in $F$, use \eqref{eq:twoforone} on
$[t,w'+d')$. Its hypothesis follows from
$|600\sigma(i)-i|,|600\sigma(t)-t|\le300$.
The excluded indices map injectively to missing cells of $F$
in the enlargement of $[0,d')$. Hence
\[
                 E[t,w']\le U[t,w'+d']/2+m_y+10\kappa+\eta .
\]
Combining gives \eqref{eq:twogood} with $b_x+2m_y+\tau/8$
in place of $3P$ since $24\kappa+\eta\le\tau/8$.
The transposed test uses $V_{-1-t}=0$ and has error
$b_y+2m_x+\tau/8$, with $m_x=r-E[0,d']$. Their average is at most
$1.5(b_x+b_y)+\tau/8\le3P$, proving the claim.

Select the first good cell $t$ before $R/\epsilon-2n$, if there is
one, and let $w'-1$ be the last good cell in $[t,t+n)$. Put
$Z'=U[w',w'+d']$. The paths from $u$ to $w$ through $d_*$ and $v$
give
\[
 \|u-w\|_{1,[0,R]}\le(D_x^-+D_y^-)/2\le2.5P+z/4
\]
by \cref{eq:Dx,eq:Dy,eq:loss}. Apply \eqref{eq:prodcorner} to the
interval $[w'\epsilon,(w'+d')\epsilon)$ to get
\[
                   Z'(Z'-2.5P-z/4)\le2rP .
\]
By \eqref{eq:twogood}, $Z'\ge2r/3-2P$. Hence $r\le13P+z/2$.
Indeed at $r=13P+z/2$ this lower bound is $20P/3+z/3$.
Substitution gives nonnegative coefficients of $P^2,Pz,z^2$
in the difference of the two sides, and the substituted quadratic
is strictly increasing thereafter. If $2r>\widehat c$, the interval
$[w',t+n)$ contains only bad cells among its sum cells, giving
$Z'\le2P+2r-\widehat c$. Now \eqref{eq:twogood} implies
$\widehat c\le4r/3+4P$, contradicting
$\widehat c\ge22P+.75z$. Thus $2d'\le n$.

For each good $i\in[t,w')$ put $j=\Lambda-1-i$. If $j$ belongs to
$F$, the integer pair $X',\sigma(j)$ has difference $\sigma(i)$,
absent from $V^r$. Its sum is present, so $\Lambda+j$ belongs to
the uncut sum cells. The missing-axis and sum maps are injective.
Their images lie in the 1800-index enlargements of $[0,d')$ and
$[w',w'+d')$. Thus the good length in $[t,t+n)$ is bounded by
$Z'+m_y+\tau/8$, since $6\kappa+7\kappa\le\tau/8$. Average with
the transposed estimate to obtain $Z'+b_u/2$. As $w'+d'\le t+n$,
$Z'$ consists only of bad cells in this group. Its total sum length
is therefore at most twice its bad length plus $b_u/2$.

Continue at $t+n$. The $j$th selected group starts at distance at
least $j\widehat c\ge jc$, so there are at most nine. Gaps contribute
only bad sum cells. Counting a whole group even if it crosses
$R-2\widehat c$ can only increase the bound. The contribution of
$u$ to the integral with weight $R-t$ before that final part is
at most
\[
             2b_u+\tfrac12 b_u\sum_{j=1}^9(1-jc)_+ .
\]
Average over the four orientations and use \eqref{eq:foldtail} for
the last part of width $2\widehat c\le2(c+\tau)$. This gives
\begin{equation}\label{eq:coretest}
 8A\le\left(8+2\sum_{j=1}^9(1-jc)_+\right)P
              +8\sqrt{P[2(c+\tau)]^3/3+D_*[2(c+\tau)]^2}.
\end{equation}
The fourth scalar check verifies that adding $J_*$ to the right
side gives at most $T_*$.
\subsection{The cumulative bound when a label is missing}\label{sec:gapcorner}

For $0\le t\le R$ put $r=R-t$ and
$B(t)=\int_R^{2R-t} f(y)\dd y$. Since
$\int_0^K f=b/2+R_F/4$ by \eqref{eq:remainders}, we always have
\begin{equation}\label{eq:cum0}
       B(t)\ge r-J_0-m,\qquad J_0=(1+z)/2 .
\end{equation}
Indeed the remaining interval has length $t$, and $b\ge1-z$, $R\le1$.

For $P\le.0104$ it remains to consider a nonfull orientation.
Choose a missing fine cell of $V$ in $[-n,n)$ and let
$v_0=t_0\epsilon$ be its endpoint nearer zero. Then $|v_0|\le c$
and one of the indices $t_0,t_0-1$ is absent. If $\delta>P+z$,
choose instead the first missing cell in $[0,\delta/\epsilon)$
and its left endpoint. Such a cell exists since $C_0\le P+z$,
and its left endpoint is at most $P+z$.

For $t=j\epsilon$ with $0\le t\le R$,
\begin{equation}\label{eq:missing}
              E[0,j]+F[0,j]\le t+|v_0|+U[0,2j]/2+\tau/8 .
\end{equation}
For $|t_0|\ge j$ use the trivial bound $2t$. Otherwise the missing
cell $i=t_0$ or $t_0-1$ is inside the clipping range, so
$d'=\sigma(i)\notin V^r$. Intersect the first $j$ cells of $E$
with the first $j$ cells of $F$ translated by $600d'$.
Their union has length at most $t+|v_0|+\kappa$.
On the intersection apply \eqref{eq:twoforone} to $[0,2j)$,
since $x,x-600d'\in[0,j)$ gives the required enlarged bound on
$600(2\sigma(x)-d')$ by \eqref{eq:fineindex}.
The errors sum to less than $\tau/8$.

For the converse bound take $0\le t=j\epsilon\le2R/3$. The
two side equations at the chosen corner give, using
$b_x+b_y\le2P-\tau/4$,
\begin{align*}
 E[0,j]+F[0,j]
 &\ge\int_{K-t}^K (d_*+v)(y)\dd y-\delta-2P+\tau/4\\
 &\ge b-2m-2B(t)-\delta-3P+\tau/4 .
\end{align*}
In the first line $V(x)=d_*(L-x)$ for $x\ge\delta$, accounting for
the shift loss $\delta$. For the second use
$\|d_*+v-2f\|_1\le D_x/2\le P+R_F/2$ and
$2\int_0^K f=b+R_F/2$. We also have
\[
             \|u-f\|_1\le 3(D_x+D_y)/8\le3P+3z/8 .
\]
Pointwise any nonzero deviation from the mean is at most $3/4$
and then the four absolute differences defining the distances sum
to at least two. Since $2t\le K-t$, this gives
$U[0,2j]\le m+B(t)+3P+3z/8$. Substitution in \eqref{eq:missing}
yields
\begin{equation}\label{eq:cum1}
 B(t)\ge .4\big(r-(R-b+\delta+2.5m+|v_0|+4.5P+3z/16)\big).
\end{equation}

If $\delta\le P+z$ use $R\le1-\delta/2$, $b\ge1-z$ and
$|v_0|\le c$. Otherwise we chose $|v_0|\le P+z$ and have
$\delta\le.4$. Set
\[
 H=\max(1/3,\ 5P+27z/16+2.5m+c,\ .2+5.5P+35z/16+2.5m).
\]
Since $t>2R/3$ implies $r<1/3$, we get $B(R-r)\ge g(r)$
at every mesh endpoint $0\le r\le R$, with
\begin{equation}\label{eq:cumg}
 g(r)=
 \begin{cases}
   \max(0,r-J_0-m,.4(r-H)) & P\le.0104\text{ with a missing cell},\\
   \max(0,r-J_0-m) & .0104\le P\le.05 .
 \end{cases}
\end{equation}
Either applicable bound may be used at the common endpoint.
Since $B(R-r)$ is linear between consecutive mesh endpoints and
$g(r)$ is convex, the bound holds on the whole interval $[0,R]$.

\subsection{A weighted convolution test}\label{sec:folddual}

Take $A_*>0$ such that $A\le A_*$ suffices for \eqref{eq:bonus}.
If $m\le A_*$, use $A\le m$. Otherwise choose $\lambda\in\R$,
$a_*,b_*\ge0$ and let $v_*(r)=a_*r+b_*$, $\theta=a_*A_*+b_*m$.
Suppose a nonnegative function $\psi$ on $[0,2]$ satisfies
\begin{equation}\label{eq:psi1}
\begin{aligned}
 \psi(h)&\ge\theta &&(0\le h\le1),\\
 \psi(r+s)&\ge r+s-\lambda-v_*(r)g(s)-v_*(s)g(r)
                                  &&(0\le r,s\le1).
\end{aligned}
\end{equation}
The following two scalar conditions suffice.
\begin{equation}\label{eq:psi2}
 a_*(P/2+D_*)\le2m,\qquad
 \lambda m^2+\frac P2\int_0^2\psi(h)\dd h+D_*\sup\psi<2mA_* .
\end{equation}
To see this suppose $A\ge A_*$ and use in \eqref{eq:psi} the
function $\psi+a_*(A-A_*)\ind_{[0,1]}$. Expand its integral against
the convolution as a double integral in $t,t'$ with $h=2R-t-t'$.
If both variables are in $[0,R]$, change to $r=R-t,s=R-t'$.
The second inequality of \eqref{eq:psi1} gives a contribution at least
\[
     2mA-\lambda m^2-
            2(a_*A+b_*m)\int_0^R g(r) f(R-r)\dd r .
\]
For the part with one variable on either side of $R$ we have
$0\le h\le R$ whenever the integrand is used. By the first
inequality the two orders give at least
\[
          2(a_*A+b_*m)\int_0^R B(R-r)f(R-r)\dd r .
\]
This offsets the subtracted integral by \eqref{eq:cumg}.
But \eqref{eq:psi} bounds the total above by
\[
       \frac P2\int_0^2\psi(h)\dd h+D_*\sup\psi
                         +a_*(A-A_*)(P/2+D_*),
\]
a contradiction to \eqref{eq:psi2}.

\subsection{Reproducing the six finite checks}\label{sec:cornerchecks}

Here are complete instructions using rational arithmetic. For a
nonnegative $x$ use the upper square root
\[
        S(x)=10^{-10}\big(1+\lfloor\sqrt{\lfloor10^{20}x\rfloor}\rfloor\big).
\]
In this subsection only, $S$ denotes this operation. Use the following
initial boxes, splitting weights and units. The last column gives the
number of terminal boxes, including discarded ones.
\begin{center}\small
\begin{tabular}{@{}cclcrr@{}}
\toprule
Test & Variables & Intervals in order & Weights & Unit & Leaves\\
\midrule
1 & $p,z,R$ & $[0,.13],[0,.145],[.428,.675]$ & $26,5,1$ & $10^{-10}$ &2562\\
2 & $P,z,\delta$ & $[0,.175],[0,.215],[.4,.65]$ & $26,4,1$ & $10^{-10}$ &867\\
3 & $P,z,\delta$ & $[.05,.175],[0,.215],[0,.4]$ & $26,4,1$ & $10^{-10}$ &48\\
4 & $P,z$ & $[0,.0104],[0,.027]$ & $26,1$ & $10^{-10}$ &61\\
5 & $P,z,m$ & $[0,.0104],[0,.027],[0,.12]$ & $26,1,6$ & $10^{-8}$ &321\\
6 & $P,z,m$ & $[.0104,.05],[0,.072],[0,.26]$ & $26,1,6$ & $10^{-8}$ &751\\
\bottomrule
\end{tabular}
\end{center}
For the domains use \eqref{eq:adjust}, $\delta\le2-1.35$ in the
long case and $m^2\le P+D_*$. For an interval variable $x$ denote
its endpoints by $x_-,x_+$. At each box do the indicated test.
On failure choose the first coordinate maximising its width times
its splitting weight, and bisect at the midpoint rounded down to the
indicated unit. Check that the cut is strictly internal. Process both
closed halves by the same rule until all leaves have passed or have
been discarded. All arithmetic except the stated rounding is exact.

\paragraph*{Test 1.}
Use $P'=p_+$, $Z=z_+$, $r=R_-$, $s=R_+$. Discard if
$2s<1+3e-Z$ or $z_->P'+16e$. Otherwise compute
\begin{align*}
 d'&=(2-4r)_+,\quad D'=2-2r,\quad
          I=\ind_{2r\le1+11e+P'-z_-},\quad G=2s-1-3e+Z,\\
 x&=4P'+16eI,\qquad
 y=\max(6P'+Z+3d',I(16e+8P'+2Z)),\\
 F&=(x^2+y^2+\min(x,y)^2/2)/16,\quad O=(8e+P'+\tau)^4/16,\\
 B&=\min(y/4,\ \max(2s,D')y/8+s(G+P')/2),\\
 v&=S(P's^3/3+s^2F+O),\\
 w&=S(P'/3+x^2/16+B^2+(3P'+2Z)(D')^3/48+(d')^4/16+O),\\
 l_1&=x/2+P'+\min(2d',P'+Z),\qquad l_2=\min(G,y/2+P').
\end{align*}
Check
\[
\begin{aligned}
 4(v+w)&+(D'+2d')(P'+Z)/4-(1-s)(2+6e-Z)/2+3P'\\
       &+(1-r)^2+(1-r)l_2+(l_1^2+l_2^2)/8\le .019+26p_-+z_- .
\end{aligned}
\]
These are upper bounds for the terms of \eqref{eq:shorttest} with
the specified refinement. In particular $I=1$ whenever the possibility
of a filled circle cannot be excluded.

\paragraph*{Tests 2--6.}
Use $P'=P_+$, $Z=z_+$, and discard if $z_->1.14P'+16e$.
Evaluate $D_*,J_*$ at $P',Z$ to get $D',J'$ and put
$T'=.019+26P_-+z_-$. In Tests 2 and 3 write $d=\delta_-$,
$b=\delta_+$, $R'=1-d/2$, and compute
\[
       v=S(P'(R')^3/3+(R')^2D'),\qquad
       w=S(P'/3+D'+(3P'+2Z)b^3/48).
\]
Check the following upper bound for \eqref{eq:largetest}.
\[
    4(v+w)+b(P'+Z)/4-d(2+6e-Z)/4+b(b+6P'+Z)/4+J'\le T' .
\]
For Test 4 take $c_\pm=\max(.11,22P_\pm+.75z_\pm)$, $H=2(c_++\tau)$.
Check both
\[
\begin{aligned}
     8S(P'+D')+3(P'+Z)+7P'+3Z&\le2,\\
 (8+2\sum_{j=1}^9(1-jc_-)_+)P'+8S(P'H^3/3+D'H^2)+J'&\le T'.
\end{aligned}
\]
These are the endpoint and moment checks used with \eqref{eq:coretest}.

For Tests 5 and 6 discard also if $m_-^2>P'+D'$. Use
\[
     A_*=\big(T'-J'-(8m_+-.8+7P'+3Z)_+/10\big)/8 .
\]
If $A_*\le0$ subdivide. If $m_+\le A_*$ pass. Otherwise test
\eqref{eq:psi1}--\eqref{eq:psi2} as follows. In \eqref{eq:cumg} use
upper endpoints for all parameters $P,z,m$ to obtain a lower
function. Denote the resulting $J_0+m$ by $J'$ temporarily and take
$H$ from the formula preceding \eqref{eq:cumg} in Test 5, $H=1$
in Test 6. With $n_0=300$ take
\[
 h=\min(n_0,\lceil n_0H\rceil),\qquad
 t=\min(n_0,\lceil(5n_0J'-2h)/3\rceil).
\]
If $t\le h$ put $h=t=\min(n_0,\lceil n_0J'\rceil)$.
Use linear interpolation of
\begin{equation}\label{eq:ggrid}
    g_i=\frac{\max(0,2(i-h),5i-2h-3t)}{5n_0},
                         \qquad 0\le i\le n_0 ,
\end{equation}
at $i/n_0$. This only lowers $g$. Indeed the first positive slope
starts no earlier, and the final line has intercept at most $-J'$
unless $t=n_0$, when it never exceeds the preceding piece. If
$h=t$ the function is just the positive part of the final line.

Try the following triples $100(\lambda,a_*,b_*)$ in either test,
stopping at the first success.
\begin{center}\small
$\begin{array}{rrrr}
(40,560,0)&(73,0,205)&(32,900,175)&(-5,2000,220)\\
(50,300,0)&(50,0,375)&(-80,1200,0)&(55,500,0)\\
(-1000,0,6800)&(28,1750,150)&(20,775,0)&(60,325,0)\\
(-80,1600,0)&(30,400,0)&(-60,2600,250)&(65,320,140)\\
(10,750,0)&(-2000,0,14000)&(-70,1900,0)&(-40,860,0)\\
(-5,3600,240)&(0,960,0)&(13,1100,100)&(115,165,0)\\
(-20,1100,0)&(20,500,0)&(30,720,0)&(52,580,80)\\
(60,425,0)&(100,0,140)&(-90,2200,400)&(-50,4000,300)\\
(16,1900,170)&(60,0,300)&(85,175,50)&(100,135,0)\\
\end{array}$
\end{center}
Require $a_*(P'/2+D')\le 2m_-$. Put $G=500n_0^2$ and
$\theta'=\lceil G(a_*A_*+b_*m_+)\rceil/G$. For $0\le k\le2n_0$
initialise $w_k=0$. For each $i\in\{0,h,t,n_0\}$ and
$j=0,\ldots,n_0$ perform
\[
 w_{i+j}\gets\max\left(w_{i+j},\
 \frac{i+j}{n_0}-\lambda-v_*(i/n_0)g_j-v_*(j/n_0)g_i\right).
\]
On $[0,1]$ interpolate the values $\max(\theta',w_k)$ at $k/n_0$,
and on $[1,2]$ interpolate $w_k$ alone. At $1$ use the larger of
the two one-sided limits. This defines an admissible $\psi$.
Indeed for fixed $r+s$ the second right side of \eqref{eq:psi1},
with the lower function from \eqref{eq:ggrid}, is convex on each
piece in $r$ where both arguments lie in affine pieces. Its second
derivative is twice $a_*$ times the sum of the two slopes, hence
nonnegative. Its maximum occurs with one argument at a breakpoint
or endpoint. For any such fixed argument the result is affine in
the sum between consecutive grid points. The chord of the maxima
at the endpoints therefore bounds the entire interval from above.

Use the trapezoid rule separately on the two halves for the exact
integral, and the largest vertex value for the supremum. The last
test for a successful triple is
\[
 \frac{P'}2\int_0^2\psi+D'\sup\psi
    <\min_{x\in\{m_-,m_+\}}(2xA_*-\lambda x^2) .
\]
This suffices since the right side is the minimum over the whole
interval, by concavity if $\lambda\ge0$ and monotonicity otherwise.
If no triple succeeds, subdivide. This completes the checks of
\eqref{eq:bonus} and hence the proof of \cref{lem:corner}.

\section{Passing from weights on cells to an integral bound}\label{app:rays}

Here is a common form of the summation used in
\cref{app:localise,app:minimum}. All the notation for rays, counted
regions and centres is as in \cref{sec:rays}. The estimates apply
along any subsequence with the indicated limits. They require no
limit of the sets of occupied labels.

\subsection{Rules for the weights}

Choose positive numbers $l_0,b_0'$ such that every long initial
length lies strictly between $l_0$ and $2-b_0'$, and every short
one strictly between $b_0'$ and $2-l_0$. Require also
$l_0+b_0'<2-4q'$. These conditions hold with $(1.55,0.40)$ in
\eqref{eq:ranges} and with $(1.572,0.420)$ in \eqref{eq:Jrad}.
Use bounded Riemann integrable functions, one on the odd axes in
each direction, one on the even ends in each direction and one on
each of the four initial diagonal intervals. In particular we may
use functions with finitely many jumps and continuous pieces.
Let $I,P_0,\epsilon$ be nonnegative and fix a constant $\eta$.

Use the odd weights on all odd axes. Start with the even end
functions on $X$. On $Y$ assign $I/2+\eta$ and on the remaining
even axes assign $P_0$. On a diagonal label use the corresponding
function on the initial interval, $\nu=I/2+0.01$ on the extras in
$\Gamma$, zero otherwise. In particular we may ignore zero itself.
The conditions we use on these functions are as follows.
\begin{enumerate}
\item The odd weights and $I/2+\eta$ are at least $P_0$. On
$|z|\ge(l_0+b_0')/2$ each even end function is within $\epsilon$
of $I$ and at least $P_0+I/2$. All diagonal weights are nonnegative.
\item For every possible cell the four weights before deductions sum
to at most one, with one exception. In a cell on an $X$ and a $Y$
axis and two initial diagonals, a sum at most $1+I/4$ is allowed.
\end{enumerate}
The tests are made on the full ranges for the indicated labels,
using the lower and upper bounds on lengths above. In particular
the $X$ axes have $|z|\ge(l_0+b_0')/2$, the $Y$ axes have
$l_0-1\le |z|\le1-b_0'$, and extra long and short labels have
magnitudes in $[l_0,2-b_0']$ and $[b_0',2-l_0]$, respectively.
Strictness places the finite labels in these same ranges for all
sufficiently large members of the sequence.

Subtract $I/4$ on $X_r$ for each of the two pairs in which the
label lies outside the end interval counted by $X_{ij}$. More
precisely use the finite cut $(L_i+B_j)/2$ on the absolute axis
coordinate, deducting below the cut. In the exceptional cell the
two axes are even, so the two diagonal labels have the same residue
and comprise one long and one short label. Since both are initial,
their magnitudes are strictly below the two first gaps. The larger
axis magnitude is half their sum and hence is strictly below this
cut. It is the $X$ axis since the two axis ranges are separated.
The signs select exactly the corresponding row of the table in
\cref{sec:rays}. Thus at least one deduction applies. At most two
deductions can apply to any axis label, so its remaining weight is
at least $P_0$.

\subsection{Summing the weights}

Write $\mathcal O$ for the sum of the two odd integrals on $[-1,1]$
divided by two. Let $\mathcal D$ be the sum of the four integrals
on the initial diagonal intervals divided by four, including any
constant adjustments to their functions. Let $\mathcal A$ be the
sum of the integrals of the even end functions on the four complete
strips of depth $q'-\varepsilon h_j$, divided by two. We can
evaluate these functions on the full strips since each depth is at
most $2q'$ and $l_0+b_0'<2-4q'$.

\begin{lemma}\label{lem:bill}
Under the preceding conditions,
\begin{equation}\label{eq:bill}
\begin{aligned}
 1+q'\ge{}&\mathcal O+\mathcal D+\mathcal A-I\Delta
                + I\Xi/16+0.0025\Gamma\\
          &+\eta Y/2+P_0R/2-\epsilon(Y+R+2W)/2 .
\end{aligned}
\end{equation}
One may replace $W$ by its upper bound in \eqref{eq:overhang}.
\end{lemma}
\begin{proof}
Sum over the finite placement first. Count each odd axis, each
axis in $X,Y$ and each paid diagonal once. For every remaining
axis incidence count $P_0$. There are
$2(1+q')-2-(X+Y)/2=R/2$ such incidences in the limit. They include
repeats even on lines already counted once. All omitted diagonal
incidences have nonnegative weight.

The distinct-label sums for the odd axes and the initial diagonal
intervals converge to $\mathcal O$ and $\mathcal D$. Indeed on
an interval the labels form a progression of mesh $2/N$ or $4/N$.
Riemann sums converge on fixed intervals, and moving an endpoint
by $o(1)$ changes a sum by $o(1)$ since the summands are bounded
before normalisation. The same applies to the complete end strips,
using the finite values $\#P/N-1$ and the finite signed imbalances
in place of $q'$ and $h_j$.

The $X$ labels lie on a subset of the even axes of total length
$4q'-Y-R$. The complete end strips have total length $4q'$,
and the length of $X$ outside the strips is $W$. Their symmetric
difference therefore has length $Y+R+2W$ in the limit. Replacing
the constant $I$ on $X$ by the actual end functions gives at least
$\mathcal A-2Iq'-\epsilon(Y+R+2W)/2$ more. Combining this change
with \eqref{eq:Jbudget}, the extra term on $Y$ and the contribution
from repeated and remaining incidences gives \eqref{eq:bill} since
$2-\mathcal C-2q'=-\Delta$.
\end{proof}
\section{Localising the possible competitors}\label{app:localise}

This appendix uses six rational choices of preliminary weights.
The first four control the radii and the losses in \eqref{eq:legs}.
The last two distinguish how the extra even axes are divided between
the four ends. In particular we need to know that one of the four
end intervals is very short.

\begin{lemma}\label{lem:localise}
Under the assumptions of \cref{sec:rays},
\begin{align}
 0.000915354060<q'&\le q,\qquad |\bar B-b|<0.000007,\label{eq:Jout}\\
 1.583<h_s/q&<1.622,\qquad 0.978<h_x/q\le q'/q,\qquad
 |h_s-qS|<0.000027 .\nonumber
\end{align}
The bounds \eqref{eq:Jdef} and \eqref{eq:Jrad} below also hold.
\end{lemma}

\subsection{Rational comparison functions}

In this appendix only, use the following auxiliary constants, local
to the comparison. The subscript on $b_0$ distinguishes it from $b$
in \cref{sec:number}.
\begin{align*}
 b_0&=0.42276231019353,& e_0&=0.00091546169025,&
 v&=0.03032398180857,\\
 w&=4v,& a&=2-2e_0-b_0,& c&=a/2,\qquad u=(w+b_0)/2-2e_0.
\end{align*}
For each $m$ in the table below put
\begin{align*}
 U&=(1+2Y_0)/4+4(p+r)e_0^2,& F&=U-r(c-m)^2,& L&=-2r(c-m),\\
 T_0&=F-(p+r)v^2,& G&=(1+Lc)/2-F,& I&=(1-Lc)/2-F,\\
 H&=(1-Y_0-T_0)/2 .
\end{align*}
Solve the following three linear equations for $p,r,Y_0$.
\[
 Y_0+pu^2+r(u-m)^2=U,\qquad
 G+r(c-w)^2/2=H+Lw/2-pw^2/2,\qquad I=U-4re_0^2 .
\]
They respectively enforce agreement at an axis transition, agreement
at a long-diagonal transition and cancellation of the first order
cost of changing the total radius. For $t\ge0$ use
\begin{align*}
 f(t)&=\begin{cases}
 Y_0+pt^2 &t\le u,\\
 T_0+L(t-c)+p(t-c)^2 &|t-c|\le v,\\
 U-r(t-m)^2 &\text{elsewhere up to }1.001,
 \end{cases}\\
 g(t)&=\begin{cases}
 G+rt^2/2 &t\le c-w,\\
 H-L(t-c)/2-p(t-c)^2/2 &|t-c|\le w,\\
 I-L(t-a)+r(t-a)^2/2 &c+w\le t\le1.61,
 \end{cases}\\
 h(t)&=\begin{cases}
 1-2U+rt^2/2 &t\le4e_0,\\
 1/2-Y_0-pt^2/2 &4e_0\le t\le0.452 .
 \end{cases}
\end{align*}
Extend $g,h$ by zero beyond the displayed domains.
Write $\tau=0.002$, $\nu=I/2+0.01$ and
\[
 J_0=2\int_0^1 f+\int_0^a g+\int_0^{b_0}h+2e_0I .
\]
\begin{center}
\begin{tabular}{@{}cccc@{}}
\toprule
Pair & $m$ & lower bound on $J_0$ & $h(b_0)-I$\\
\midrule
1 & $0.6587$     & $1.00091542$     & $<-0.0034$\\
1 & $0.6647$     & $1.00091542$     & $> 0.0034$\\
2 & $0.66155$    & $1.000915457$    & $<-0.0001$\\
2 & $0.66178$    & $1.000915457$    & $> 0.0001$\\
3 & $0.661531828$& $1.000915457682$ & $<-0.000148$\\
3 & $0.661791828$& $1.000915457682$ & $> 0.000148$\\
\bottomrule
\end{tabular}
\end{center}
Here and throughout the appendix all decimal inputs are rational.
For clarity we specify how to check the arithmetic. Substitute $U$
through $H$ into the equations and use ordinary elimination. All six
matrices are nonsingular. The solutions satisfy
$1.52<p<1.54$, $0.65<r<0.66$, $0.28<I<0.30$,
$r(1-m)<0.23$ and $-L+r(1.54-a)>0$.
The table uses on $[l,t]$ the integral
\[
 (t-l)\big[A(t^2+tl+l^2)/3+B(t+l)/2+C_1\big]
 \quad\text{for }Az^2+Bz+C_1 .
\]
For extrema on an interval take its two endpoints and $-B/(2A)$
when defined and in the interval, splitting at every transition.
In this way on the displayed domains one obtains
\begin{align*}
 0.02<f<0.295,\quad
 \tau<g,\quad g_*:=\max g+\tau<0.34,\quad
 0<h\le h_*:=\max h<0.44,\\
 \min_{[1.54,1.61]}g>\nu+\tau,\qquad
 \min_{[0.39,0.452]}h>\nu,\qquad 2I+h_*=1 .
\end{align*}

\paragraph*{A quadratic test on polygons.}
We record the exact finite test used for odd axes here and later.
For $0\le y\le x\le1.001$ the following are the maxima, or strict
upper bounds for them, of $f(x)+f(y)+j(x+y)+j(x-y)$.
\begin{center}
\begin{tabular}{@{}cclc@{}}
\toprule
Pair & $j$ & Additional restrictions & Result\\
\midrule
1,2 & $g,h$ & none & $1$\\
3 & $g$ & $y\le0.16,\ x-y\le0.55$ & $<0.985$\\
3 & $g$ & $y\le0.16,\ x+y\ge1.025$ & $<0.985$\\
\bottomrule
\end{tabular}
\end{center}
The following instructions reproduce all entries with at most
$4^4$ choices of pieces per function and parameter.
For each of $x,y,x+y,x-y$ choose a closed piece of the corresponding
function, including for $j$ the zero piece ending at $3$. Intersect
the four strips of validity with the stated restrictions. For each
pair of nonparallel boundary lines, test the intersection if feasible.
For each boundary line with normal $(a_1,a_2)$ and right side $d$,
substitute
\[
 (x,y)=d(a_1,a_2)/(a_1^2+a_2^2)+t(-a_2,a_1).
\]
Test the stationary point of the resulting quadratic if unique and
feasible. Finally set both partial derivatives of the sum equal to
zero and test the solution if unique and feasible. Take the largest
value tested. A nonisolated stationary maximum on a bounded polygon
or segment is also attained on its boundary. This proves sufficiency
even for lower-dimensional pieces. The use of both one-sided values
at a discontinuity only strengthens an upper bound.

\subsection{Putting the weights on occupied lines}

In every row, a long initial interval in group $k$ receives an extra
$\tau_k$ with $\tau_1=-\tau_2$ and $\tau_1d_L=\tau|d_L|$.
A label counted in $\Gamma$ gets $\nu$ instead of the initial-interval
weight. Other diagonal labels outside the initial intervals get zero.
For an $X_r$ axis subtract $I/4$ for each of the two occurrences
of $r$ in which this axis is outside the corresponding $X_{ij}$.
All membership tests are before any change of coordinates.

For pairs 1 and 2, evaluate the weights at $t=|z-h_j/2|$ for each
coordinate $z$ in direction $j=x,y,s,d$. Use $f$ for odd axes,
$g+\tau_k$ for long initial intervals and $h$ for short ones.
Use $I$ on $X$ before the deductions. On $Y$ use $I/2+\eta$,
and on other even axes $P_0$, where
$(\eta,P_0)=(0,0)$ for pair 1 and $(0.0009,0.02)$ for pair 2.

These weights are nonnegative and total at most one on any cell.
For two odd axes, both diagonal labels are long or both short.
The magnitudes of the translated coordinates in decreasing order
give $x,y$ in the polygon test. Their diagonal magnitudes are
$x+y,x-y$. A label in $\Gamma$ can be increased to the full
formula there. For two paid long labels the extras cancel, and
for a single one $2\max f+g_*<1$. For short labels the polygon test
applies also with either omitted. If only one axis is odd the
diagonals are unpaid and the two axis weights suffice.

\paragraph*{Two even axes.}
There is one long and one short diagonal. We give the arithmetic
also for pair 3, for which the new weights will be specified below.
Write $A_*,B_*,P_0$ for upper bounds on the three even-axis weights
before deductions, in the order $X,Y,$ other. Use
$A_*=I$, $B_*=I/2+\eta$ for pairs 1 and 2.
Let $\epsilon$ be the allowed increase in each old diagonal weight
apart from $\tau_k$. Use the following values.
\begin{center}\small
\begin{tabular}{@{}ccccccl@{}}
\toprule
Pair & $\epsilon$ & $[l_1,l_2]$ & $t_1$ & $t_2$ & $P_0$ & $(A_*,B_*)$\\
\midrule
1 & $0$ & $[1.099,1.201]$ & $0.31$ & $0.36$ & $0$ & $(I,I/2)$\\
2 & $0$ & $[1.099,1.201]$ & $0.31$ & $0.36$ & $0.02$ & $(I,I/2+0.0009)$\\
3 & $0.001$ & $[1.14,1.165]$ & $0.38$ & $0.38$ & $0.02$ & $(0.289,I/2+0.002)$\\
\bottomrule
\end{tabular}
\end{center}
For intervals write $g[l,u]=\max_{[l,u]}g+\tau$ and
$h[t]=\max_{[t,0.452]}h$. These are upper bounds for the indicated
cell sums. The last three columns are strict upper bounds on the
expressions for both values of $m$ in the indicated pair, by the
one-variable extremum rule above.
\begin{center}\small
\begin{tabular}{@{}llccc@{}}
\toprule
Axes & Expression & 1 & 2 & 3\\
\midrule
Other, $Y$ or other & $g_*+h_*+2\epsilon+B_*+P_0$ & .901&.919&.922\\
$Y,Y$ & $g[l_1,l_2]+h_*+2\epsilon+2B_*$ & .9996&.9996&.999\\
$X,X$ (long) & $g[0,0.05]+\epsilon+2A_*$ & .737&.737&.740\\
$X$, other & $g_*+h[t_1]+2\epsilon+A_*+P_0$ & .971&.988&.955\\
$X,Y$ (extra) & $\nu+\max(g_*,h[t_2])+\epsilon+A_*+B_*$ & .916&.916&.919\\
$X,Y$ (initial) & $g[1.5,1.61]+h[t_2]+2\epsilon+A_*+B_*-I/4$ & .982&.982&.975\\
\bottomrule
\end{tabular}
\end{center}
For $Y,Y$ the larger diagonal magnitude lies in $[l_1,l_2]$ and
can only be paid as long. For $X,X$ it is unpaid. The smaller
one has magnitude at most $0.05$. If short, use $2I+h_*=1$ for
pairs 1 and 2. For $X$ and an axis outside $X,Y$, when both diagonals
are paid, the larger is long and at most $1.61$. The two magnitudes
sum to at least twice the translated magnitude of the $X$ axis,
so the smaller is at least $t_1$. For $X,Y$ the larger is at least
$1.5$ and the smaller at least $t_2$. With two initial labels the
untranslated $X$ coordinate has magnitude strictly below
$(L_i+B_j)/2$ on the finite board. It is thus outside $X_{ij}$,
justifying the deduction in the last row. One may use the exact
cut at $(L_i+B_j)/2$ for the deduction, with only $O(1/n)$ change
in the lengths in \eqref{eq:legs}. For the last three rows a single
paid diagonal needs only $0.44+0.001+A_*+B_*<1$. The more restrictive
geometric ranges for pair 3 will follow from \eqref{eq:Jrad}.

\subsection{First localisation}

Apply \cref{lem:bill} with $\epsilon=0$ for the end functions.
Equivalently, use \eqref{eq:Jbudget} with the gains
$\eta Y/2+P_0R/2$ and add the odd and initial diagonal integrals.

On the odd axes, integration at density $1/2$ gives
$2\int_0^1 f-r(1-m)(h_x^2+h_y^2)/4$ by integrating the end
quadratics. On the initial intervals the density is $1/4$. The new
endpoints after translation stay in the last pieces, by
\eqref{eq:ranges}. Since $g$ increases there and $g(a)=I$, a tangent
bound for its integral gives at least
$\int_0^a g+I(\bar L-a)+\tau|d_L|$.
For the short ones use $|h'|/2\le0.35$ there. With
$D_0=\bar B-b_0$ and $V_B$ the left side of \eqref{eq:halfs}, the
sum is at least
\[
 \int_0^{b_0}h+h(b_0)D_0-0.35(D_0^2+d_B^2+V_B).
\]
Indeed, the three squares are the mean squared deviation of the
four translated endpoint magnitudes from $b_0$. Adding gives
\begin{align}
 1+q'\ \ge{}&J_0+(h(b_0)-I)D_0-0.35D_0^2-0.23e^2/2
       +\tau|d_L|-0.35d_B^2-0.35 V_B \label{eq:Jfirst}\\
 &+I\Xi/16+0.0025\Gamma+\eta Y/2+P_0R/2 .\nonumber
\end{align}
We used $a+b_0=2-2e_0$. From \eqref{eq:radialdiff} and
\eqref{eq:halfs},
\begin{align*}
 0.35d_B^2&\le0.35(6e)(|d_L|+\mathcal T/8)
        \le\tau|d_L|+0.00025\mathcal T,\\
 0.35V_B&\le0.35e^2/2+0.00041\mathcal T ,
\end{align*}
where the last line uses $\mathcal T\le32e$.

Choose $m$ in each pair with the sign of $h(b_0)-I$ agreeing with
$D_0$. By \eqref{eq:ranges}, $|D_0|\le0.008$.
For $|D_0|\ge0.0002$ use pair 1. The minimum of
$0.0034t-0.35t^2$ on $[0.0002,0.008]$ is at its left endpoint.
Consequently $q'>0.000915355$, a contradiction.
For $|D_0|<0.0002$ use pair 2. The two $D_0$ terms are nonnegative.
We get, with $q_0=0.0009152$, $q_1=0.000915355$,
\begin{align*}
 q'&\ge0.000915457-0.29e^2+
 0.01684\Xi+0.00184\Gamma+0.00045Y+0.01R,\\
 q_0&<0.000915457-0.29e^2\le q'\le q<q_1.
\end{align*}
There is less than $0.000000142$ available for the four positive
terms. Hence
\begin{equation}\label{eq:Jdef}
 \Xi<0.000009,\quad \mathcal T<0.000078,\quad
 Y<0.00032,\quad R<0.000015 .
\end{equation}
Now $0.35|d_B|\le0.35(4e+\mathcal T/16)<0.00129$.
Repeating the estimate retains an additional $0.00071|d_L|$.
Using $|d_B|\le |d_L|+\mathcal T/8$ gives $|d_L|,|d_B|<0.00022$.
Substitution in \eqref{eq:deltaC} gives
$|\mathcal C-(a+b_0)|<0.00009$. Together with
$|\ell_k|,|b_k|\le2e+\mathcal T/4$ this proves
\begin{equation}\label{eq:Jrad}
 \begin{aligned}
 |L^{(k)}-a|&\le C_L=0.00051,&
 |B^{(k)}-b_0|&\le C_B=0.00042,\\
 1.572&<L_i<1.578,&0.420&<B_j<0.426 .
 \end{aligned}
\end{equation}
The $X$ axes now have depth at most $0.004$, the $Y$ axes absolute
coordinate between $0.572$ and $0.580$, and the extra long and short
labels are bounded by $1.580$ and $0.428$ respectively.

\subsection{Weights sensitive to first moments}

Use pair 3, again choosing the larger $m$ for $D_0\ge0$.
Put
\[
 \alpha=0.4243,\quad\beta=0.5607,\quad
 \delta=\beta-\alpha,\quad\theta=0.01129,\quad \rho=1.595,
\]\[
 k=\begin{cases}0&h_s\le\rho q',\\0.00009&h_s>\rho q'.\end{cases}
\]
For direction $j$ and coordinate $z$, let $A_j=\alpha h_j$,
$\Delta_j=\delta h_j$, $t_j=\theta h_j$, $z'=z-A_j$, $t=|z'|$
and $\sigma=\sgn z'$ (take $+1$ at zero). The following arrays list
the candidates for each weight. Take their minimum, omitting a
candidate when its indicated restriction fails.
\begin{align}
 \text{Odd axis}\quad&
 \begin{cases}
 Y_0+p(z'-\Delta_j)^2,\\
 U-r(t-m)^2 &t\ge0.16,\\
 T_0+L(t-c-\sigma\Delta_j)+p(t-c-\sigma\Delta_j)^2-2\sigma t_j .
 \end{cases}\label{eq:Jodd}\\
 \text{Long}\quad&
 \begin{cases}
 G+rt^2/2,\\
 I-L(t-a)+r(t-a)^2/2,\\
 H-L(t-c-\sigma\Delta_j)/2-p(t-c-\sigma\Delta_j)^2/2+\sigma t_j
    &0.55\le t\le1.025 .
 \end{cases}\label{eq:Jlong}\\
 \text{Short}\quad&
 \begin{cases}
 1/2-Y_0-p(z'-\Delta_j)^2/2,\\
 1-2U+r(z')^2/2 .
 \end{cases}\label{eq:Jshort}
\end{align}
Retain the $\tau_k$ extras. In addition make the following changes
only on the odd axes and the initial diagonal intervals.
\begin{equation}\label{eq:Jtilt}
\begin{array}{c|ccccc}
 &\text{odd axis}&\text{long sum}&\text{long difference}
       &\text{short sum}&\text{short difference}\\ \hline
 \text{add}&-k(m+z)&k(m+s)&km&k(2m+s)&0
\end{array}
\end{equation}
Use the third row of the even-axis table for $Y$ and the other
even axes. On $X$ use, with $\sigma=\sgn z$ and $l=1-|z|$,
\begin{equation}\label{eq:Jeven}
 K_j(z)=U-r\big(\sigma(q'/2-l)-A_j\big)^2
            -2mk\ind_{\sigma=+1}-k(z-\sigma)
\end{equation}
before the same deductions as before.

\paragraph*{Where the minimum changes.}
We give details both to justify the uniform bounds on the weights
and to integrate them. For pair 3 one obtains
\[
 0.6564<r<0.6568,\enspace 1.528<p<1.529,\enspace
 0.2877<I<U<0.288,\enspace -0.166<L<-0.165 .
\]
At $\Delta_j=t_j=0$ the minima give the old functions.
The following table gives for \eqref{eq:Jodd} and \eqref{eq:Jlong}
an interval of radius $s_*$ around each old transition, a lower bound
$d_*$ on the absolute derivative of the difference of the two branches
on that interval, and the signed difference at the old transition.
Here $\eta'=h_j$ and $\varepsilon=\pm1$.
\begin{center}\small
\begin{tabular}{@{}cccl@{}}
\toprule
Point & $s_*$ & $d_*$ & Difference up to sign\\
\midrule
$u$ & .00035& .3099&
$-\sigma\,2pu\delta\eta'+p\delta^2(\eta')^2$\\
$c+\varepsilon v$ & .00010& .13165&
$-\sigma((L+2\varepsilon pv)\delta+2\theta)\eta'+p\delta^2(\eta')^2$\\
$c+\varepsilon w$ & .00029& .16835&
$-\sigma((-L/2-\varepsilon pw)\delta-\theta)\eta'-p\delta^2(\eta')^2/2$\\
\bottomrule
\end{tabular}
\end{center}
For verification the three derivative lower bounds before rounding
down are, in row order,
\begin{align*}
 2pu-2r(m-u)-2(p+r)s_*-2p\delta e,\quad
 2(p+r)(v-s_*)-2p\delta e,\\
 r(c-w)+L/2-pw-(p+r)s_*-2p\delta e .
\end{align*}
Substitution of $|\eta'|\le e,e,2e$ respectively in the absolute
term bounds of the last column gives less than $s_*d_*$ in every row.
This gives a unique crossing in each indicated interval.
For \eqref{eq:Jodd}, first minus second is convex and negative at
$0.16$, third minus second is convex with the two indicated roots,
and below $0.16$ the first is below the third.
For \eqref{eq:Jlong}, the first and second exchange order between
the two indicated neighbourhoods, as substitution at
$c-w+0.00029$ and $c+w-0.00029$ shows. Third minus either of these
is concave. At $0.55$ and $1.025$ the unshifted third exceeds the
smaller by more than $0.004$. The crossings with the first and
second have respectively negative and positive derivative. Concavity
therefore puts the third below both between the crossings and above
the smaller outside. These arguments also exclude any other changes
of the minimum.

Each active branch changes by less than $0.0002$ relative to its
old value at the same $t$. Indeed the first odd branch need only
be compared up to $t=0.28$, the third odd branch for
$|t-c|\le0.04$, the third long branch for $|t-c|\le0.24$, and the
first short branch for $t\le0.452$. Substitution of
$|\Delta_j|\le\delta e$ on axes and $2\delta e$ on diagonals gives
the stated bound, including overlapping old and new pieces.
The terms of \eqref{eq:Jtilt} are smaller than $0.0004$ in magnitude.
Thus an error allowance of $0.001$ per weight suffices. The resulting
weights are positive, with upper bounds $0.29,0.34,0.43$ respectively
for the odd, long and short weights including extras.
The full diagonal weights still exceed $\nu$ on the ranges of
$\Gamma$. The odd and paid even axes have weight at least $0.02$,
and \eqref{eq:Jeven} is less than $0.289$.

\paragraph*{Cell inequalities for pair 3.}
For two odd axes, the changes \eqref{eq:Jtilt} cancel whenever both
diagonals are paid at full weight. For two short labels choose the
first candidates in \eqref{eq:Jodd} and \eqref{eq:Jshort}. Their sum is one by
\eqref{eq:parallelogram} after translation by $\beta h_j$.
For two long labels write $X'\ge Y'$ for the ordered magnitudes of
the two translated axis coordinates $x',y'$. If $Y'\ge0.16$, choose
the second candidates on both axes, the second long candidate at
$X'+Y'$ and the first at $X'-Y'$. The sum is one since the second
long candidate equals
\[
 1-2U-G+r(t-2m)^2/2 .
\]
If $Y'\le0.16$ and $[X'-Y',X'+Y']\subset[0.55,1.025]$, use the
third odd candidate at $X'$, the first at $Y'$ and the two third
long candidates. For larger $|x'|$ both diagonal signs are the sign
of $x'$, and for larger $|y'|$ they are the sign of $y'$ and its
opposite, in sum and difference order. Thus the $t_j$ terms cancel
and the shifted squares give one in total. The two remaining regions
are covered by the polygon test with an allowance of $4(0.001)$.

A single paid long label costs at most $0.34$ and the axes at most
$0.58$. For a single short label with $Y'\le0.23$ the smaller axis
costs less than $0.16$, by the first candidate. Otherwise
$X'+Y'>0.46$, so the paid magnitude is $X'-Y'$. The two second
odd candidates and the second short one give
$1-r(X'+Y'-2m)^2/2$ before \eqref{eq:Jtilt}.
For a sum the changes cancel. For a difference the axes have like
signs. The positive sign gives a nonpositive change. With negative
signs the excess above one is at most
$k^2/(2r)-k A_s\le0$, by completing the square and using
$k/(2r)<\alpha\rho q_0$ when $k>0$.

For mixed parities only the two axes are paid. For two even axes
the previous table applies by \eqref{eq:Jrad} and
$|A_j|\le\alpha e$ on axes. The remaining case is $X,X$ with the
smaller diagonal short. Put $V_j=z-\sigma(1-q'/2)-A_j$ on each
axis. The translated label is $V_x-V_y$ for like signs, $V_x+V_y$
for unlike signs. The second short candidate suffices since
$(V_x\pm V_y)^2\le2(V_x^2+V_y^2)$. The terms involving $k$ cancel
for unlike signs. They sum to $-k(x+y+2)$ for two negatives and
at most $k(0.008-4m)$ for two positives. Both are nonpositive.

\subsection{Integrating the translated weights}

Write $N=h_x^2+h_y^2$, so $h_s^2+h_d^2=2N$. First omit
\eqref{eq:Jtilt}. To estimate the cost of moving a transition, suppose
that at the old switching point the new difference has magnitude $z_0$
and that the derivative has magnitude at least $d_*>0$ up to the
new switching point. Integrating with the old switch overestimates
the integral of the minimum by at most $z_0^2/(2d_*)$. Indeed the
difference is bounded by the triangle of height $z_0$ and base
$z_0/d_*$. Write $d_u,d_v,d_w$ for the three values of $d_*$ in
the crossing table.

On the odd axes moving both ends by $-A_j$ changes the integral
by $-r(1-m)A_j^2$ per axis. At the old switches the other changes
sum to $p(u+2v)\Delta_j^2$ per axis, since the linear terms cancel
between signs. Subtract the triangle losses with density $1/2$.
Squaring the last column of the table and summing over signs cancels
the cubic terms, and $h_j^4\le e^2h_j^2$. The total is at least
$2\int_0^1 f+F_*N$, where
\begin{align*}
 F_*={}&-r(1-m)\alpha^2+p(u+2v)\delta^2
       -\frac{(2pu\delta)^2+p^2\delta^4e^2}{2d_u}\\
       &-\sum_{\varepsilon=\pm1}
       \frac{((L+2\varepsilon pv)\delta+2\theta)^2+p^2\delta^4e^2}{2d_v}.
\end{align*}

For the long intervals the two middle pieces in each direction and
density $1/4$ give $-pw\delta^2N$ in total before the triangle losses.
At the outer ends, the effect of replacing centre $A_j$ by $\ell_i$
at radius $L^{(i)}$ is exactly
\[
 \big(-L+r(L^{(i)}-a)\big)(\ell_i-A_j)^2/4
\]
by integrating the last active quadratic. At centre $A_j$ the integral
is convex in the radius in question. Take the tangent at $a$.
Temporarily replacing $\ell_i$ by $h_j$, we get the lower bound
$\int_0^a g+I(\bar L-a)+\tau|d_L|+G_*N$, with
\begin{align*}
 G_*={}&-pw\delta^2+\frac{-L-rC_L}{2}(1-\alpha)^2\\
       &-\sum_{\varepsilon=\pm1}
      \frac{((-L/2-\varepsilon pw)\delta-\theta)^2+p^2\delta^4e^2}{2d_w}.
\end{align*}
Here we used $h_j^4\le4e^2h_j^2$ on the diagonals.

For the short intervals integrate the first candidate everywhere,
subtracting the positive part of its excess over the second. The
excess is
\[
 \frac{p+r}{2}\left(16e_0^2-
    \left(z'-\frac p{p+r}\Delta_j\right)^2\right)
       -\frac{pr}{2(p+r)}\Delta_j^2 .
\]
Thus the subtracted integral is no larger than for zero translation.
The first candidate contributes a centre term
$-pB^{(i)}(b_i-\beta h_j)^2/4$. Temporarily using $h_j$ in place of
$b_i$ yields the lower bound
\[
 \int_0^{b_0}h+h(b_0)D_0-0.35(D_0^2+d_B^2)+H_*N,\qquad
 H_*=-p(b_0+C_B)(1-\beta)^2/2 .
\]
The two replacements cost together at most
\[
 \frac{0.166(4(1-\alpha)e+Z)+0.652(4(1-\beta)e+Z)}4 Z
 \le0.0005 Z
\]
by \eqref{eq:ctr} and \eqref{eq:Jdef}. Direct substitution of the two rational
solutions gives $F_*+G_*+H_*>-0.094544$ for the smaller $m$ and
$>-0.094579$ for the larger $m$. In both cases we may use $-0.09458$.

\paragraph*{The end intervals.}
Start from \eqref{eq:Jbudget}, with the additional gains
$0.001Y+0.01R$. To replace $I$ by \eqref{eq:Jeven}, first leave
out the indicator term. On the four full strips of depths
$q'-\sigma h_j$, the sum of the integrals of the squares in
\eqref{eq:Jeven}, at density $1/2$, is
\[
 \frac12\sum_{j=x,y}
 \left[\frac{(q')^3}6+q'h_j^2\left(\frac12+2(1/2-\alpha)^2\right)\right]
 \le0.68(q')^3 .
\]
The negative part of $-k(z-\sigma)$ costs at most $2k(q')^2$ on
these strips. On the overhang in \eqref{eq:overhang} the squared
argument is at most $0.005^2$ and $|z-\sigma|\le0.004$, giving
total additional loss at most $0.00001 W$. The gain from $U-I$
is $4re_0^2(4q'-Y-R)/2$. Since $e_0>q'$ and
$(8-0.68)r>4.8$, the change is at least
\[
 4.8(q')^3-2k(q')^2-0.00002(Y+R+\mathcal T).
\]

Finally \eqref{eq:Jtilt} and the indicator term together contribute
\[
 k\left[-2m+m(\bar L+B^{(1)})+
  \frac{L^{(2)}\ell_2+B^{(1)}b_1}{2}-m(X_{x+}+X_{y+})\right].
\]
Here $X_{x+}+X_{y+}=2q'-(Y+R)/2-h_s$. By \eqref{eq:ctr} each
of $|\ell_2-h_s|$ and $|b_1-h_s|$ is at most $Z$. Since
$(L^{(2)}+B^{(1)})/2\le(1.58+0.428)/2<1.01$, we have
\[
 (L^{(2)}\ell_2+B^{(1)}b_1)/2
 \ge(1-q')h_s+(\Delta-d_L+d_B)h_s/2-1.01 Z .
\]
Substitute \eqref{eq:deltaC}. The loss from the centre errors is at
most $0.505Y+0.2525\mathcal T$ inside the brackets. The coefficient
of $\Delta$ is $m+h_s/2\in[0,0.666]$, so the negative part of this
term costs at most $0.666\mathcal T/8$. The contribution is at least
\[
 k\big[(1+m-q')h_s-4mq'
       -0.51Y-0.34\mathcal T-0.67|d_B|-0.001|d_L|\big].
\]
All loss terms involving defects are covered by
$0.002|d_L|+0.0025\mathcal T+0.001Y+0.01R$. To verify this, use
$|d_B|\le |d_L|+\mathcal T/8$ and $d_B^2\le0.00022|d_B|$ in
\[
 0.00002(Y+R+\mathcal T)+0.0005Z+0.35d_B^2+
 k(0.51Y+0.34\mathcal T+0.67|d_B|+0.001|d_L|)
\]
and compare coefficients. As before the $\bar L$ terms cancel. Thus
\begin{equation}\label{eq:Jsharp}
\begin{aligned}
 q'\ge{}&0.000915457682+4.8(q')^3-0.09458N
      +0.000148|D_0|-0.35D_0^2\\
       &+k\big[(1+m-q')h_s-4mq'-2(q')^2\big].
\end{aligned}
\end{equation}

\subsection{The resulting small box}

\begin{proof}[Conclusion of the proof of \cref{lem:localise}]
Put $s_0=h_s/q'$ and $x_0=h_x/q'$, so
$0\le s_0-x_0\le x_0\le1$ and
$N=(q')^2(x_0^2+(s_0-x_0)^2)$.
For $s_0\le\rho$ we have $N\le(1+(\rho-1)^2)(q')^2$.
For $s_0\in[\rho,2]$ use $N\le(1+(s_0-1)^2)(q')^2$.
After this substitution the right side of \eqref{eq:Jsharp}
is concave in $s_0$ on $[\rho,2]$ with $k=0.00009$.
The term multiplied by $k$ at $\rho$ is positive, and
\[
 0.00009\big[2(1+m-q_1)-4m-2q_1\big]
  \ge 0.09458(1-(\rho-1)^2)q_1
\]
for both $m$. Therefore in both regimes
\[
 q'\ge0.000915457682+4.8q_0^3-0.09458(1+(\rho-1)^2)q_1^2
       +0.000148|D_0|-0.35D_0^2 .
\]
The first three terms exceed $q_-=0.000915354060$.
The remaining terms are nonnegative and for
$0.0000065\le|D_0|\le0.0002$ exceed $q_+-q_-$, where
$q_+=0.000915354932>q$, by checking both endpoints. Thus
$|D_0|<0.0000065$. From \cref{app:number},
$|b_0-b|<0.0000003$.

To check the bounds on $s_0,x_0$, take $m_+=0.661791828$ and put
\begin{align*}
 \mathcal L(s,x,k)={}&0.000915457682+4.8q_0^3-q_+
       -0.09458q_1^2(x^2+(s-x)^2)\\
       &+kq_-\big[(1+m_+-q_1)s-4m_+-2q_1\big].
\end{align*}
Then $\mathcal L(s_0,x_0,k)\le0$ by \eqref{eq:Jsharp}.
Indeed, when $k>0$ the bracket is positive and decreasing in $m$.
At fixed $s$ the function decreases for $x\ge s/2$.
The following four rows give strict lower bounds for
$10^{10}\mathcal L$ by direct substitution at the two endpoints
in $s$ and concavity between them.
\begin{center}
\begin{tabular}{@{}cccc@{}}
\toprule
$s$ & $x$ & $k$ & Lower bound\\
\midrule
$[1,1.584]$ & $1$ & $0$ & $1.5$\\
$[1.621,2]$ & $1$ & $0.00009$ & $1.8$\\
$[1.584,1.595]$ & $0.979$ & $0$ & $4$\\
$[1.595,1.621]$ & $0.979$ & $0.00009$ & $4$\\
\bottomrule
\end{tabular}
\end{center}
For $s_0\le1$ use $x_0^2+(s_0-x_0)^2\le1$ and the endpoint
$s=1$ of the first row. The first two rows now imply
$1.584<s_0<1.621$, and the last two imply $x_0>0.979$.
Multiply by $q'/q\in[q_-/q_+,1]$ to obtain \eqref{eq:Jout}, using
$1.5934<S<1.5935$ for the last assertion.
\end{proof}
\section{The minimum over the remaining parameters}\label{app:minimum}

We return to the parameters of \cref{sec:number,app:local,app:large}.
In particular $r=0.656608$, $a,c$ are the coordinates of $\alpha$,
and $2V=a_L$. We shall use the geometric notation of
\cref{sec:rays}. The two variables of this appendix are
\[
 u=\bar B-b,\qquad v=h_s-qS .
\]
They denote displacements in board coordinates. Put
\[
 Q=q'/q,\qquad X_0=h_x/q,\qquad S'=S+v/q,\qquad D'=2-S'.
\]
Thus $h_d=q(2X_0-S')$. By \cref{lem:localise} it suffices to work on
\begin{equation}\label{eq:Kbox}
 |u|\le0.000007,\quad |v|\le0.000027,\quad
 1.583\le S'\le1.622,\quad 0.978\le X_0\le Q\le1 .
\end{equation}
All interval bounds below can be checked using $\BB_1$ and the
arithmetic of \cref{app:number}. We include the ranges and the
finite checks used where cancellations affect the bounds.

We first specify weights for the competing placement, including the
choice in the small central intervals. We then compare their integral
to that for an interval prescription with the same $u,v$ and with
$Q=X_0=1$. The last step proves a quadratic lower bound on that
two-variable integral. This order allows the weights to depend on
$u,v$ throughout.

\subsection{Changing the weights}\label{sec:adapt}

\paragraph*{Polynomials.}
Start with \eqref{eq:axisweight} and \eqref{eq:diagweight}. It is useful
to express the two polynomials centred near $N_0$ in terms of a fixed
rational $c_*=0.787703$. Write
\[
 T_c=T_*+p(c_*-N_0)^2,\qquad L_c=2p(c_*-N_0).
\]
Thus on the special axis use the variable
$t=\varepsilon(z-q\beta_i)-c_*$ and the expression
$T_c+\epsilon_i d_*-2\varepsilon\tau_i+L_ct+pt^2$.
On a middle diagonal use $t=\varepsilon(z-q\hq\beta_k)-c_*$
and $(1-Y_*-T_c)/2+\epsilon_k k_*+\varepsilon\hq\tau_k
-(L_ct+pt^2)/2$. Make the following replacements in all the
polynomials, holding every other coefficient fixed.
\begin{equation}\label{eq:Kparams}
\begin{aligned}
 m'&=m+u,&G'&=G_*+1.107u,& Y'&=Y_*-1.51u,\\
 U'&=U_*-0.755u,&T_c'&=T_c-0.593u,&p'&=p+3.302u,\\
 L_c'&=L_c+1.313u .
\end{aligned}
\end{equation}
Primes here indicate replacement values. The coefficients were
chosen to keep the changes in the transition values small. The
identities of the nine quadruples in \eqref{eq:channels} still hold,
since their cancellations use only the shared coefficients.

For each signed axis take the minimum of the central, high and
special polynomials, permitting the high one only at $|z|\ge0.16$.
For each signed long diagonal take the minimum of the inner, middle
and outer polynomials, permitting the middle one only for
$0.55\le |z|\le1.025$. At zero use the positive sign.
For short labels use the short polynomial as a cap.
Add \eqref{eq:Jtilt} to these weights with $m',\xi=v/2$ in
place of $m,k$. This is a linear function of the line coordinate,
the same for all candidates of a given line. For the long labels
retain the extra weights $\tau_k$ of \cref{app:localise}, of
magnitude $0.002$ and opposite signs in the two groups. We will
count this last term separately. It is unrelated to the vector
$\tau$ in \eqref{eq:pricesigned}.

\paragraph*{Local replacements.}
Use the following rescaled costs, defined on the real line by the
maxima in \cref{sec:localcost} and \eqref{eq:demandcosts}.
\[
 K_Q^*(t)=\sigma^2 K_Q(t/\sigma),\qquad
 P_k^*(t)=\sigma^2 P_k(t/\sigma).
\]
Here the index $Q$ of a cost is an axis name, and $k=1,2$ means
sum, difference. For $P_2^*$ use the inner maximum precisely when
$-S'\le z/q\le2$, using the corresponding affine function on each
exterior side. The argument will be $t=z/q-a+c$. The two maxima
for the sum and inner difference, and the even costs, are convex and
$2$-Lipschitz. Indeed their slopes have magnitudes bounded by
$\sigma\max(h,z_0+k_0)<1.92$. The two affine functions have the
same Lipschitz bound.

Set
\begin{align}
 \kappa&=\xi/(2rq),&
 M_i&=U'-m'\xi-q\xi\alpha_i+\xi^2/(4r),&
 \pi_i'&=\pi_i-m'\xi,\notag\\
 U_s&=\hq\pi_1-2m'\xi,&U_d&=\hq\pi_2,&
 H_0&=40rq^2,\label{eq:Kheights}\\
 I_s&=1-M_1-M_2+U_d,& I_d&=1-M_1-M_2+U_s .\notag
\end{align}
In particular $|\kappa|<0.012$, $U_s<-0.00006$ and
$-10^{-8}<U_d<0$. Completing the square in the high axis
candidate, including its linear change, gives
$M_i+\varepsilon\pi_i'-rq^2 t^2$ with
$t=(z-\varepsilon m')/q-\alpha_i+\kappa$.
In this candidate replace $t^2/2$ by $K_Q^*(t)$, with the name
$\Aq,\Bq,\Cq,\Dq$ specified by axis and sign. Thus its new value is
\begin{equation}\label{eq:Khigh}
 M_i+\varepsilon\pi_i'-2rq^2 K_Q^*(t).
\end{equation}
Take the minimum with the other candidates as before.
For a short label take the lesser of the cap including its linear
change and the following weight:
\begin{equation}\label{eq:Kshort}
 \begin{array}{ll}
 I_s+2rq^2P_1^*(z/q-a-c+2\kappa)&\text{for a sum},\\
 I_d+2rq^2P_2^*(z/q-a+c)&\text{for a difference}.
 \end{array}
\end{equation}

On $X$ use depth $w=(1-|z|)/q$ and the following table. Subtract
$2rq^2$ times the last entry from the third entry. For a depth
outside the indicated interval use $20$ instead of the last entry.
This convention also applies to the whole positive end of $x$.
\begin{center}
\begin{tabular}{@{}ccll@{}}
\toprule
End & Depth & Constant & Cost\\
\midrule
$x-$ & $[0,2]$ & $M_1$ & $K_{\Eq}^*(w-e_0)$\\
$y-$ & $[0,S']$ & $M_2-U_s$ & $K_{\Fq}^*(-w-f_0)$\\
$y+$ & $[0,D']$ & $M_2-U_d$ & $K_{\Gq}^*(-w-g_0+2\kappa)$\\
$x+$ & empty & $M_1+U_s-U_d$ & $20$\\
\bottomrule
\end{tabular}
\end{center}
Here $e_0,f_0,g_0$ are the three origins in \cref{sec:localmain}.
Take $I=0.28781$ in the rules for the deductions, $Y$ weights
$I/2+0.002$ and extra-label weights $\nu=I/2+0.01$.
Other even axes receive $0.02$. We give zero to all diagonal
labels outside the initial intervals and $\Gamma$.

\subsection{Verification of the cell inequalities}\label{sec:Kadmissible}

\paragraph*{Bounds on the changes.}
Here are details of the interval comparisons needed below. They also
identify the formula used at each end of an integral.

\begin{enumerate}
\item On a given side use $t=|z|$. In increasing order the odd
pieces are central, high, special, high. The long pieces are inner,
middle, outer. For each of the twelve axis and eight diagonal
transitions $t_0$ from \cref{sec:channels}, subtract the polynomial
on the right from the polynomial on the left, after
\eqref{eq:Kparams}, and denote the result by $D(t,u)$. The common
linear terms need not be included. Substitution gives
\[
 \partial_t D([t_0-10^{-5},t_0+10^{-5}],u)>0.12,\qquad
 |\partial_u D(t_0,u)|<0.002.
\]
For these two tests write each polynomial as $At^2+Bt+C_0$ first.
Use $2At+B$ and $(\partial_u A)t^2+(\partial_u B)t+\partial_u C_0$
with $u$ in \eqref{eq:Kbox}. The respective bounds before rounding
are $>0.132$ and $<0.00083$. By \cref{lem:transitions} each crossing
moves less than $10^{-5}$. As in \cref{app:localise} there are no
other switches. Indeed, central minus high is negative at $0.16$,
and central is below special on $[0,0.16]$. Special minus high is
convex with both its roots accounted for. Middle minus inner and
middle minus outer are concave. The middle candidate exceeds the
inner one at $0.55$ and the outer one at $1.025$ by more than
$0.004$. Inner minus outer is negative at $0.67$ and positive at
$0.90$. These signs follow by substitution in the same polynomials.

\item For comparison use $f,g,h$ of \cref{app:localise} at
$m=0.661531828$ and at the \emph{untranslated} magnitude $t$.
For $h$ in this test use its last polynomial on the full domain.
For each side subtract the corresponding reference polynomial from
the one after \eqref{eq:Kparams}, before linear and local changes.
The following bounds hold on the intervals indicated.
\begin{center}\small
\begin{tabular}{@{}lll@{}}
\toprule
Pieces in order & Intervals in the same order & Absolute error\\
\midrule
Odd & $[0,.28],[.26,.76],[.75,.83],[.81,1.001]$ & $<.00061$\\
Long & $[0,.67],[.66,.91],[.90,1.61]$ & $<.00079$\\
Short & $[0,.452]$ & $<.00079$\\
\bottomrule
\end{tabular}
\end{center}
To reproduce the bounds, expand each difference as $At^2+Bt+C_0$
and evaluate $(At+B)t+C_0$ on ten equal subintervals of the stated
interval. Both the old and new selected pieces lie in the stated
ranges. More precisely, if the active indices differ, the two
indices are adjacent and the point belongs to both ranges.
Comparing the two minima gives the same error bound.
The first piece of the old $h$ differs from its last polynomial
by at most $8(p+r)e_0^2<0.00002$ where used, with $p,r,e_0$ here
from \cref{app:localise}.

\item The local correction in \eqref{eq:Khigh} is supported in
$|t|<2.4$ in its own coordinate, by the endpoints of
\cref{tab:arms}. Throughout this support the high candidate is
strictly below the others even before the correction.
Since $Y_Q\ge0$, the extra cost over $t^2/2$ is at most
$1.92|t|$ there. Thus the weight changes by less than $0.00001$.
The even costs used inside their prescribed intervals lie in $[0,20]$
by the same slope bound and their value zero at zero.

For a short label the cap exceeds its constant $I_s$ or $I_d$
by at most $14(2rq^2)$. In fact, in units of $2rq^2$ the maxima
of cap minus constant are
\begin{align*}
 c_1^0+\frac{p}{4r}w_1^2-\kappa w_1+\kappa^2+r\kappa^2/p',
 \qquad
 c_2^0+\frac{p}{4r}w_2^2-(a+c)\kappa+\kappa^2 ,
\end{align*}
where $w_k=\hq\alpha_k-\hq\beta_k$. These follow by completing
squares and are below $13.45,13.71$ respectively.
The costs in \eqref{eq:Kshort} are nonnegative. For the two maxima
take slope zero, and for the exterior affine pieces use the value
at the inner cut, which exceeds one throughout \eqref{eq:Kbox},
and the outward slope. Hence the local decrease is below $0.00002$.

\item Each linear change is at most $2|v|$ in magnitude.
Consequently the comparisons with $f,g,h$ above hold with an
allowance of $0.001$ per weight, keeping the long extras separate.
For each of the four constants $M$ in the even-axis table,
\begin{equation}\label{eq:Kclose}
 |M-t-I|<0.0002\qquad (0\le t\le H_0).
\end{equation}
This follows by substituting \eqref{eq:Kheights} and
\eqref{eq:Kbox} with $0\le t\le40rq^2$. All paid axes have weight
at least $0.02$ even after the deductions, and all paid diagonal
labels have positive weights. In particular a $\Gamma$ weight can
again be replaced by the corresponding full formula in an upper
bound on a cell.
\end{enumerate}

\paragraph*{Two odd axes.}
Let $X'\ge Y'$ be the ordered absolute coordinates, without
translation. Two paid short labels are bounded by using both central
and both cap polynomials. Two paid long labels with $Y'\ge0.16$ are
bounded by the high polynomials, outer on the larger diagonal and
inner on the smaller. For $Y'\le0.16$ with
$[X'-Y',X'+Y']\subset[0.55,1.025]$ use special, central and both
middle polynomials. In each of these comparisons the two signed
axis choices are exactly those in \eqref{eq:channels}, the sum
before taking minima is one, and the linear changes cancel. In the
last comparison the special side is the sign of the larger coordinate.
For the remaining two-long cases the pair 3 polygon test gives
$0.985+4(0.001)<1$ as an upper bound.

For a single paid long label the bound is $2(0.29)+0.34$.
For a single paid short label with $Y'\le0.23$ use
$0.16+0.29+0.43$. Otherwise the short magnitude must be $X'-Y'$.
With unlike signs the two possibilities are $\Aq,\Dq$ and
$\Bq,\Cq$. Their arguments in \eqref{eq:Khigh} add to the argument
of $P_1^*$ in \eqref{eq:Kshort}. In the first case the constants
sum to one. In the second the total is $1+2U_d$, and
$2U_d=-2rq^2\sigma^2\delta$ absorbs the extra term in
\eqref{eq:localdual}. With two negative signs the arguments for
$\Aq,\Cq$ subtract to give the argument of $P_2^*$. Their constants
and $I_d$ again sum to one. Both the inner and the exterior
inequalities for these odd axes hold everywhere, independently of
the chosen cut, by \eqref{eq:Rcomp} and \eqref{eq:demandcosts}.
With two positive signs the constants and $I_d$ sum to $1+2U_s$.
All the axis costs are nonnegative and
$2U_s+14(2rq^2)<0$, so the cap suffices.

\paragraph*{At least one even axis.}
Mixed parities are immediate. For even pairs use the pair 3 table in
\cref{app:localise} and \eqref{eq:Kclose}. The geometry \eqref{eq:Jrad}
continues to give the indicated ranges with zero translation.
It remains to check $X,X$ with the smaller diagonal short.
With $x-$ and $y-$ it is a difference. On the indicated depth
intervals it lies in $[-qS',2q]$ and the two cost arguments add to
$z/q-a+c$. With $x-$ and $y+$ it is a sum and the arguments add to
$z/q-a-c+2\kappa$. In both cases the three constants sum to one.
The inequalities with $\Eq,\Fq$ and $\Eq,\Gq$ follow directly from
the maxima and \eqref{eq:Wcomp}. They hold for every pair of
arguments when the inner formula is used for the difference.
With $x+$ the three constants sum to one for $y-$, and to
$1+2(U_s-U_d)<1$ for $y+$. In either of the latter cases, or
whenever at least one depth is outside its indicated range,
the cost $20$ covers the possible cap increase of at most $14$.
This proves the required pointwise inequalities.

\subsection{Comparison with an interval prescription}

Hold the weights just constructed fixed, leaving aside the
$\pm0.002$ terms and the deductions. Define $\mathcal I(Q,X_0)$
to be the sum of their integrals on the following prescription:
\begin{itemize}
\item both odd axes in full and the four even end strips of depths
$q'-\varepsilon h_j$, at density $1/2$,
\item long and short initial intervals of radii $2-2q'-\bar B$ and
$\bar B$ at density $1/4$, with centres $h_s,h_d$ for sum and
difference respectively.
\end{itemize}
On the four strips extend the $X$ formulas to all depths, with
the same convention outside the indicated ranges. This expression
does not assume any realisation of the prescription.

\begin{lemma}\label{lem:Kmask}
The competing placement satisfies
\[
 1+q'\ge\mathcal I(Q,X_0)+0.0002(Y+R+\mathcal T+|d_L|).
\]
\end{lemma}
\begin{proof}
Apply \cref{lem:bill} with $\epsilon=0.0002$, using the
signed end weights instead of $I$ on $X$. Since the strips have
total length $4q'$ and the overhang has length $W$, the symmetric
difference between these sets and the actual $X$ axes has length
$Y+R+2W$ in the limit. The comparison for weights within $0.0002$
of $I$ follows by bounding the absolute errors on this difference.
One can equivalently do this comparison with discrete sums, taking
the Riemann sum limit only on the four full strips. Thus the gain
over the axis part of $\mathcal I$, including extra diagonal labels,
is bounded below by
\begin{equation}\label{eq:Kaxisgain}
 -I\Delta+I\Xi/16+0.0025\Gamma+0.001Y+0.01R
                   -0.0001(Y+R+2W) .
\end{equation}
Indeed, the constant part of the four strips is $2Iq'$ and
$I(2-\mathcal C)-2Iq'=-I\Delta$. Repeats contribute at least
$0.02$ per remaining axis incidence as in \cref{app:localise}.

On the diagonal ends through which the interval boundaries move,
the absolute differences from $I$ are at most
\[
           E_L=0.00055,\qquad E_B=0.0011
\]
for the long and short weights, before the long extras. We give
the explicit tests. Set $A=2V-u$, $B=b+u$, and take
$J_1\in[1.583,1.622]$, $J_2\in[0.334,0.417]$, corresponding
to $h_s/q,h_d/q$. For sign $\varepsilon$ let
\begin{align*}
 t_L&=A+2[0,10^{-9}]+[-0.00031,0.00031]
                    +\varepsilon(qJ_k+[-0.000181,0.000181]),\\
 t_B&=B+[-0.00022,0.00022]
                    +\varepsilon(qJ_k+[-0.000181,0.000181]).
\end{align*}
These ranges follow from \eqref{eq:Jout}, \eqref{eq:Jdef},
\eqref{eq:ctr}, $|\Delta|<0.00009$ and $|d_L|,|d_B|<0.00022$.
For $|\Delta|$ use \eqref{eq:deltaC} with separate bounds on
$\Xi,\Gamma$. Evaluate
\begin{align*}
 &1-2U'-G'-\varepsilon\hq\pi_k
       +r(t_L-2m'-\varepsilon q\hq\alpha_k)^2/2
       +\xi(m'+\ind_{k=1}\varepsilon t_L)-I,\\
 &1/2-Y'+\epsilon_k a_*
       -p'(t_B-\varepsilon q\hq\beta_k)^2/2
       +\ind_{k=1}\xi(2m'+\varepsilon t_B)-I .
\end{align*}
The respective absolute upper bounds in order
$(1,-),(1,+),(2,-),(2,+)$ are
\[
 10^{-6}(315,417,130,191)\qquad\text{and}\qquad
 10^{-6}(787,624,390,389).
\]
The cap is the active short
polynomial here, as also follows from the crossing test below.

The long radii differ by $\Delta\pm d_L$ from the comparison
radius, the short ones by $\pm d_B$. Use the bound on each
weight minus $I$ on the intervals swept out by the endpoints.
The centre errors are bounded by \eqref{eq:ctr}. The resulting
diagonal gain, now including the extras, is at least
\[
 I\Delta+0.002|d_L|-E_L(|\Delta|+|d_L|)-E_B|d_B|
                  -(E_L+E_B)Z/2 .
\]
This covers all losses in \eqref{eq:Kaxisgain}. Indeed substitute
\eqref{eq:overhang},
$|\Delta|\le Y/4+R/2+\mathcal T/8$,
$|d_B|\le|d_L|+\mathcal T/8$ and $Z=Y/2+\mathcal T/4$.
The coefficient of $|d_L|$ is positive, and the required
coefficients of $Y,R,\mathcal T$ are bounded respectively by
\[
 E_L/4+(E_L+E_B)/4+0.0002,\qquad
 E_L/2+0.0001,\qquad (E_L+E_B)/4+0.00005 .
\]
These are at most $0.00075$, $0.000375$ and $0.0004625$, respectively.
The available coefficients are $0.001,0.01,0.0025$, since
$I/16>0.0025$. The remaining coefficient of $|d_L|$ is
$0.002-E_L-E_B=0.00035$. Thus each of the four nonnegative
quantities retains a coefficient at least $0.0002$.
\end{proof}

\begin{lemma}\label{lem:Kcanonical}
We have
\[
 \mathcal I(Q,X_0)\ \ge\
 \mathcal I(1,1)-0.6(q-q')+0.01q^2(1-X_0).
\]
\end{lemma}
\begin{proof}
Keep $S'$ fixed. In units $q$ the four strip lengths at $Q=X_0=1$
are $2,0,S',D'$ in order $x-,x+,y-,y+$.
Compared with these, the first and fourth lose $2-Q-X_0$ each,
while the second and third gain $Q-X_0$ each. The two lost strips
have nonnegative costs. On each extra portion the cost is at most
$20$. The constants of each pair sum to $M_1+M_2-U_d<0.6$.
With density $1/2$ the change is thus at least
\[
        (q'-q)(M_1+M_2-U_d)-q(Q-X_0)H_0 .
\]

First enlarge the long radius by $2(q-q')$ at fixed centres,
which has nonnegative cost. The difference centre then moves left
by $2q(1-X_0)$. At centre $qt$ the derivative with respect to the
centre of the sum of the two difference integrals is
\[
 \frac q2\left[-\frac{U_d}q+
      r(A+2(q-q')-2m')(t-\hq\alpha_2)
                      -p'B(t-\hq\beta_2)\right].
\]
This is obtained by subtracting the negative endpoint values from
the positive ones and dividing by four. The expression in brackets
is affine in $t$. Substitution at $0.334$ and $0.417$ yields upper
bounds $-0.0417$ and $-0.0816$. The gain is at least
$0.035q^2(1-X_0)$. Since $H_0/q=40rq<0.025$, this proves the claim.
\end{proof}

\subsection{The remaining two-variable integral}\label{sec:Kvariation}

Write $\mathcal J(u,v)=\mathcal I(1,1)$ for the two-variable
integral, including the dependence of the weights on $u,v$.
We will prove
\begin{equation}\label{eq:Kquad}
             \mathcal J(u,v)\ge1+q+0.5(u^2+v^2).
\end{equation}
At $u=v=0$ we have \cref{cor:value}. To compare integrals we first
give a decomposition, then control its linear terms and the losses
from moving the switches. We write $Z_v=v/q$, so
$\kappa=Z_v/(4r)$.

\paragraph*{Decomposition.}
Keep the polynomial switches at their old coordinates, as in
\cref{sec:channels}. Integrate the polynomials after
\eqref{eq:Kparams} on the full odd axes and diagonal intervals,
using the cap over the whole short interval for now. Denote the
result, before the linear changes, by $P(u,v)$. The diagonal centres
are $qS+v,qD-v$ and radii $2V-u,b+u$. Write
$P_{\rm fix}(u)$ for this same expression with the endpoints fixed
at their values for $u=v=0$. The even constants and the linear
changes in all four families add to $E(u,v)+T(u,v)$, where
\begin{align}
 E(u,v)&=2qU'-\big((qS+v)\hq\pi_1+(qD-v)\hq\pi_2\big)/2,
                                     \label{eq:KET}\\
 T(u,v)&=\frac v2\big[(1-q+m')(qS+v)-4m'q-q^2(a+c)\big]
                       +qv^2/(8r).\nonumber
\end{align}
Indeed the odd axes contribute $-2m'\xi$, and the diagonals
$\xi(1-q)(2m'+qS+v)$. Summing the constants in the even table
with the three lengths $2q,qS+v,qD-v$ at density $1/2$ gives the
remaining terms. Write $E_{\rm fix}(u)=E(u,0)$.

The remaining contributions fall into four groups.
\begin{enumerate}
\item Moving the twelve odd and eight long polynomial switches to
the new crossings costs at most $0.001u^2$. The loss is at most
$20(0.002|u|)^2/(2\cdot0.12)$ even before the density factors,
by the triangle bound of \cref{app:localise}.
\item On the odd axes the integral of the correction from
\eqref{eq:Khigh} is constant. Each departure from the quadratic
is translated inside a single high interval with no change in width
or scale.
\item In units
\begin{equation}\label{eq:Kscale}
                 \Lambda=rq^3/2 ,
\end{equation}
the three even cost contributions are
\begin{equation}\label{eq:Kevenintegral}
 -2\int_{-e_0}^{2-e_0}K_{\Eq}^*
 -2\int_{-S-f_0-Z_v}^{-f_0}K_{\Fq}^*
 -2\int_{-D-g_0+Z_v+2\kappa}^{-g_0+2\kappa}K_{\Gq}^* .
\end{equation}
These limits follow from the direction of each local coordinate.
\item In the same units, each short correction is the integral
of the negative part, with sign, of the second weight minus the
cap after division by $2rq^2$. With $t=z/q-a-c+2\kappa$ for the
sum and $t=z/q-a+c$ for the difference this is
\begin{equation}\label{eq:Kcorrect}
    \int_{\R}\min(0,M_k(t)+\Psi_k(t))\dd t,\qquad
 M_k(t)= P_k^*(t)-c_k^0-h_k^0t+\gamma_0t^2/2,
\end{equation}
where $P_2^*$ uses the moving cut and
\begin{align}
 \Psi_1(t)&=\frac{p'(t+w_1-2\kappa)^2-p(t+w_1)^2}{4r}
                         -\kappa t+\kappa^2,\notag\\
 \Psi_2(t)&=\frac{3.302u}{4r}(t+w_2)^2+(a+c)\kappa-\kappa^2 .
 \label{eq:Kpsi}
\end{align}
These identities follow by subtraction, using $2(U'-U_*)=Y'-Y_*$
and \eqref{eq:shortconst}. The integral can be taken over the
whole line since its integrand vanishes outside $|t|<5$, as shown
next. This range is well inside the prescribed short interval.
\end{enumerate}

\paragraph*{Active short intervals.}
At zero displacement the integrands in \eqref{eq:Kcorrect} use the
nonzero formula precisely between
\[
             L_k=-\sigma l_{k-},\qquad R_k=\sigma l_{k+}
\]
up to endpoints, by \cref{sec:insert}. The lengths are the local
ones of \eqref{eq:shortconst}. The following bounds give the
magnitudes and the outward derivatives at the four endpoints.
\begin{center}\small
\begin{tabular}{@{}lcccc@{}}
\toprule
Endpoint & $L_1$ & $R_1$ & $L_2$ & $R_2$\\
\midrule
Magnitude & $(3.735,3.737)$ & $(4.263,4.265)$ & $(3.957,3.959)$ & $(4.041,4.043)$\\
Derivative & $(6.17,6.18)$ & $(6.45,6.46)$ & $(6.07,6.08)$ & $(6.04,6.05)$\\
\bottomrule
\end{tabular}
\end{center}
For the first two use the terminal slopes $-\sigma h$ and
$\sigma(z_0+k_0)$ of $P_1^*$ and for the last two the affine slopes
$\pm\sigma h$. On the intervals of radius $0.1$ around the endpoints
the sum slopes remain within $0.2$ of the indicated slopes.
Indeed at the negative end the position is in the terminal jump
throughout this neighbourhood, and at the positive end on the last
piece the position has derivative two, with the terminal slope
available beyond the endpoint. If the preceding piece is reached,
its derivative is $4/3$. These claims follow by integrating the
last entries in the tables of \cref{sec:positions}.

On these four neighbourhoods
\begin{equation}\label{eq:Kpsierr}
 |\Psi_k(t)|\le 40|u|+14|\kappa|=:H_1,\qquad
 |\partial_t\Psi_k(t)|<0.5 .
\end{equation}
For instance the coefficients of $u,\kappa$ in the first expression
can be taken as
$3.302(t+w_1-2\kappa)^2/(4r)$ and
$-t-p(t+w_1)/r+(1+p/r)\kappa$ respectively. Substitute the endpoint
ranges enlarged by $0.1$, with $|\kappa|\le0.012$.
The outward derivatives of the perturbed expressions exceed four,
and $H_1<0.4$, so each crossing stays in its neighbourhood.
For the difference both values at either inner cut stay negative.
For a direct check put $t_*=-S-a+c$ or $2-a+c$.
At $t_*$ the exterior value of $M_2$ is below $-10.5$, and the
interior value is smaller. On $[t_*-0.03,t_*+0.03]$ either cost
increases by at most $0.06$ from its own value there. Substituting
that interval into the remaining quadratic terms and \eqref{eq:Kpsi}
gives an upper bound $-10$ for both full expressions.
This covers the moving cut since $|Z_v|<0.03$.
Strict convexity of $M_k+\Psi_k$ on each piece now proves the
claimed sign pattern and absence of any further crossings.

\paragraph*{Errors in the local integrals.}
For a $2$-Lipschitz integrand, moving an endpoint by $d$ changes
the integral by its linear term with error at most $d^2$.
Thus after removing the linear terms, the absolute error from
\eqref{eq:Kevenintegral} is at most
\[
        2\big[Z_v^2+(Z_v+2\kappa)^2+(2\kappa)^2\big].
\]
The left inner cut for the difference moves by $-Z_v$.
Since both formulas are active on either side and $\Psi_2$ is
common, its contribution beyond the linear term is at most $2Z_v^2$.
For the two outer ends of each short interval the triangle bound
and \eqref{eq:Kpsierr} give total error at most $4H_1^2/(2\cdot4)$
from keeping all four ends fixed.

On the fixed intervals $[L_k,R_k]$, the $u$-only changes are exactly
linear. After subtracting the constant and linear terms from the
sum of the integrals of \eqref{eq:Kpsi}, the result is bounded below
by $-8(30|u\kappa|+\kappa^2)$. In fact the two lengths are eight.
In $\Psi_1$ the term $-3.302u(t+w_1)\kappa/r$ has absolute
coefficient below $30$, and the remaining quadratic in $\kappa$
has positive coefficient $1+p'/r$. In $\Psi_2$ the remaining term
is $-\kappa^2$.
In board units all these errors together cost at most
\begin{equation}\label{eq:Kloss}
                         0.01(u^2+v^2).
\end{equation}
For verification put $f_*=1/q$, $g_*=1/(4rq)$ and bound
$|u|,|v|$ by $(u^2+v^2)^{1/2}$. The coefficient above is bounded
by the following number, which is less than $0.0082$:
\[
 \Lambda\left[
  2(f_*^2+(f_*+2g_*)^2+4g_*^2)+2f_*^2+
       \frac{(40+14g_*)^2}2 +8(30g_*+g_*^2)\right].
\]
In particular the remaining terms have a first order expansion at
the origin. The same calculation gives differentiability with
the end strips and the inner cut held fixed.

\subsection{Cancellation of the linear terms}

There are two sources of linear terms, variation of the weights
at fixed intervals and variation of the intervals themselves.
We check the cancellations separately.

First fix all prescribed intervals, including the three even strips,
at the parameters of \cref{sec:design}. Fix the inner cut for the
difference at $-qS$ as well. Vary only the weights, using $u$ in
\eqref{eq:Kparams} and $v$ in $\xi$ and $\kappa$, for either sign of
each sufficiently small variable. Use the original strip lengths in
deciding where to use the even cost formulas. The integral on this
fixed prescription is at most $1+q$. To see this, integrate the
cell inequalities against \cref{prop:realise}, keeping only the
prescribed labels and omitting the long extras. On the odd part
the two-label inequalities and the single-short inequalities above
apply, since neither odd inequality for the difference depends on
the cut. On the even part the $\Eq,\Fq$ pairs are in the original
inner interval and the $\Eq,\Gq$ pairs use the sum inequality, which
holds for all arguments. These are all the pairs of the measure.
Equality holds at zero by \cref{cor:value}. The expansion just proved
for fixed strips and cut is differentiable at zero. A differentiable
function having a maximum at an interior point has zero linear term.
This argument uses only the constructed measure and feasibility of
the weights on its support.

For the motion of the prescribed intervals themselves evaluate the
boundary terms using the original weights. This is valid because the
changes of the weights on the moving ends are continuous in $u,v$,
with separate continuous extensions on both sides at the inner cut.
The coefficient of $u$ is
$\sum_{k,\varepsilon}(b_k^\varepsilon-o_k^\varepsilon)/4=0$
by \eqref{eq:statb}. The diagonal endpoints contribute
\[
  \big(\Delta_\varepsilon(o_1+b_1)-\Delta_\varepsilon(o_2+b_2)\big)/4
\]
to the coefficient of $v$. The two moving even ends contribute
\[
  (\hq\pi_2-\hq\pi_1)/2+rq^2(G_--F_*^-),\qquad
                  F_*^-=\sigma^2 K_{\Fq}(-F_-) .
\]
When $v$ increases the inner formula replaces the exterior one
at the left cut. Its contribution is
\[
 \frac{rq^2}2\big(\sigma^2 P_d^\circ(-d^\circ_-)-J_-\big)
     =\frac{rq^2}2(2F_*^-+G_--J_-).
\]
Here the common terminal slope on $\Eq,\Fq$ gives equality in the
inner difference formula, and we used \eqref{eq:evencost}.
The same signed derivative results for negative displacements.
Adding gives exactly one quarter of \eqref{eq:stats}, hence zero.
This accounts for all linear terms, including the jump.

\subsection{A positive lower bound for the quadratic terms}

It remains to evaluate the terms of degree at least two in
$P(u,v)+E(u,v)+T(u,v)$. The local terms have already been bounded
in \eqref{eq:Kloss}.

For fixed endpoints the part of degree at least two of
$P_{\rm fix}(u)+E_{\rm fix}(u)$ is exactly $-6qru^2$.
Indeed integrate the polynomial weights at the old switches on the
nine regions of \eqref{eq:channels}. Their total is constant for every
$u$ by the polynomial identities. What remains on the odd axes is
precisely the two projections of the odd part of \cref{lem:local},
of mass $3q$ each, all on high pieces. On each, the coefficient
of $u^2$ from $-r(z-\varepsilon m'-q\alpha_i)^2$ is $-r$.
On the two remaining short intervals the cap is affine in $u$, as
are the even constants before the linear change. This proves the
assertion without an expansion of the many internal endpoints.

For the moving endpoints put
\[
 a_k'=q(\hq H_k-\hq\alpha_k),\qquad
 e_k'=q(\hq H_k-\hq\beta_k),\qquad c_1=3.302 .
\]
The following three polynomials record the exact contribution of
the ends in each direction after discarding its linear terms:
\begin{align*}
 A(e',u)&=2.214+10r(V-m)-c_1(b^2+(e')^2)-bp\\
        &\hspace{8mm}-u(c_1b+p/3+19r/3)-c_1u^2/3,\\
 B(u)&=2r(V-m)-bp-u(c_1b+p+3r)-c_1u^2,\\
 C(a',e',u)&=-2c_1be'-6ra'-2pe'-2c_1e'u .
\end{align*}
In detail, for direction $k$ put $v_k=\epsilon_k v$.
The contribution to $4(P-P_{\rm fix})$ beyond first order is
\[
 A(e_k',u)u^2+B(u)v_k^2+C(a_k',e_k',u)uv_k.
\]
To verify, for a quadratic $f$ with coefficient $f_2$ put
$D_f(t,d)=f(t)d+f'(t)d^2/2+f_2d^3/3$. With $t=q\hq H_k$ use
\begin{align*}
  &D_{O_k^+}(t+2V,v_k-u)-D_{O_k^-}(t-2V,v_k+u)\\
  &\quad +D_{B_k^0}(t+b,v_k+u)-D_{B_k^0}(t-b,v_k-u),
\end{align*}
where the polynomials include \eqref{eq:Kparams} and exclude
the linear changes. This is the integral over the four signed
endpoint displacements. Collecting powers gives the stated formulas.

Since $E-E_{\rm fix}$ is linear, adding \eqref{eq:KET} gives the
following coefficients of $u^2,v^2,uv$, retaining their full
dependence on $u$:
\begin{align*}
 A_*&=(A(e_1',u)+A(e_2',u))/4-6qr,\\
 B_*&=B(u)/2+(1-q+m')/2+q/(8r),\\
 C_*&=(C(a_1',e_1',u)-C(a_2',e_2',u))/4+q(S-4)/2 .
\end{align*}
Substituting $\BB_1$ and $[-0.000007,0.000007]$ for $u$ gives
\[
 0.8990<A_*<0.8991,\quad
 0.5902<B_*<0.5903,\quad -0.00245<C_*<-0.00244 .
\]
In particular the sum after subtracting the switch and local losses
is bounded below by
\[
   0.89u^2+0.59v^2-0.003|uv|-0.001u^2-0.01(u^2+v^2)
       \ \ge\ 0.5(u^2+v^2).
\]
The constant term is $1+q$ and the linear terms vanish. This
proves \eqref{eq:Kquad}.

\section{Keeping the boundary terms in the lower bound}\label{app:finite}

We prove the lower estimate of \cref{thm:error}. In this appendix
\[
        N=n/2,\qquad m_0=\gamma(n),\qquad q'=m_0/N-1 .
\]
In particular $N$ may be a half-integer. We only need to treat
$m_0\le Cn$. Since $C<0.500458$, \cref{thm:parity} applies directly
for all sufficiently large $n$. Also $q'\to q$ along such orders
by \cref{thm:main}. We use \emph{odd} for a whole occupied parity
in each axis family and \emph{even} for the other. The names refer
to the arithmetic progressions, irrespective of the origin.

\subsection{Coordinates and stability}

In family $j=x,y$ let the number of odd labels be $N+\delta_j$.
Thus $\delta_j$ is zero for $n$ even, and is $\pm1/2$ otherwise.
In unscaled coordinates put the largest even label at $N-1$.
The two extreme even magnitudes are
\[
 E_{j+}=N-1,\qquad E_{j-}=N-1-2\delta_j .
\]
All coordinates are in $[-N,N]$. Write
$e_{j+}=0$, $e_{j-}=2\delta_j$, so $E_r=N-1-e_r$ for a signed
axis $r$. Every coordinate is divided by $N$ when evaluating a weight.
The even labels lie in $N-1+2\Z$. On two even axes the possible
diagonal progressions are
\[
      s\in n-2+2i+4\Z,\qquad d\in 2i+4\Z,\qquad i=0,1 .
\]
On two odd axes the two indices $i$ are opposite. We use these
indices in place of the residues in \cref{sec:rays}. The signs of
the labels are recorded separately.

We justify using the limiting geometry in these coordinates.
Embed the board in the centred square of \cref{sec:rays}, making
the occupied parities odd. Pair the new rows bijectively with the
new columns and add queens at the paired intersections. Only
$O(1)$ queens are added. Each added diagonal label has magnitude
$O(1)$ or $2N+O(1)$ in unscaled coordinates. Orient the enlarged
board as in \cref{cor:shape}, carrying the orientation back to
the original board. Our choice of origins then changes coordinates
by $O(1)$. The limiting table in \cref{cor:shape} applies to the
enlarged board. In particular every diagonal progression in question
has at least $0.20N$ distinct occupied labels even after removal of
the added queens.

In the original placement every label of bounded magnitude in
these four progressions must be occupied, for all sufficiently large
orders. Indeed fix a missing such label. The opposite diagonal
progression paired with it gives $N-O(1)$ cells on two even axes.
As that label varies, each axis coordinate is injective.
At most $2q'N+O(1)$ cells are covered by even axes. The opposite
projection therefore has at least $(1-2q')N-O(1)$ distinct labels
in this progression, in addition to $0.20N$ in the other one.
This exceeds $m_0$. The argument works for any fixed bound on the
magnitude, including the origin changes and the small added labels.
Hence the two first gaps in each progression agree with those on
the enlarged board up to bounded shifts. In particular the entire
open interval between them is occupied, including zero when present.
All counts of distinct lines in the regions of \cref{sec:rays}
change by $O(1)$, since their endpoints move by $O(1)$ in lattice
units and only $O(1)$ queens were added. Thus the limits of all
the parameters there, including the vanishing defects, apply here.

\subsection{A correction to each signed end}

Retain $L_i,B_j,L_*,B_*,H_{ij}=2-L_i-B_j$ from \cref{sec:rays},
using scaled first gaps. Let $A_r$ be the number of occupied even
labels in the end region on signed axis $r$, $V_t$ the number
in the interior region on signed axis $t$, and $G_i$ the number of
extra labels on ray $i$. Use the exact thresholds from
\cref{sec:rays}, including their endpoints. Define
\begin{equation}\label{eq:finiteXt}
 NX_r=2A_r+e_r,\qquad NY_t=2V_t,\qquad N\gamma_i=4G_i .
\end{equation}
Only the two negative ends have been adjusted. Their limiting
lengths $2q,qS$ are positive, so all $X_r$ are nonnegative for
large $n$. The budgets $X_{j+}+X_{j-}+Y_{j+}+Y_{j-}\le 2q'$
are exact, since at most $q'N-\delta_j$ even axes are occupied.
Define the remaining variables as in \cref{sec:rays}, using these
adjusted lengths. In particular $0\le h_y\le h_x\le q'$, since the
limiting inequalities $0<h_y<h_x$ are strict.

Fix a pair $i,j$ and its signed axes $r,t$ as in the table of
\cref{sec:rays}. The number
\[
      k=\frac{2E_r-NL_i-NB_j}{4}
\]
is an integer. In fact the two first gaps, with their signs, meet
on the extended even grid, and the magnitude of the end coordinate
is $(NL_i+NB_j)/2$. For $k\ge0$ let $a$ be the number of occupied
even labels at the $k+1$ end positions
$E_r,E_r-2,\ldots,E_r-2k$ in magnitude. For $k<0$ set $a=0$.
Put $M_{ij}=A_r-a$. Then
\begin{equation}\label{eq:finiteXi}
 N\xi_{ij}=4A_r+2V_t+2G_i+2G_j-4k-2\ \ge\ 4M_{ij},
\end{equation}
where $\xi_{ij}$ is defined by the equality in \eqref{eq:legs}
with \eqref{eq:finiteXt}.

For $k<0$ this is immediate. Otherwise count the cells on the two
legs, \emph{including the common corner on each leg}. Starting at
the missing pair, increase the magnitude of the variable label by
$4p$ for $0\le p\le k$. The end positions are as stated and the
interior positions are on the even grid in the interior region.
They lie on the board since their scaled magnitudes tend uniformly
into a compact subinterval of $(0,1)$. The two lists of interior
positions have only the common corner in common. Each occupied end
position covers at most two entries. Interior labels cover at most
$V_t+1$ entries. Each diagonal that can be used is counted in
$G_i$ or $G_j$ and covers at most one entry. Thus
\[
       2(k+1)\le 2a+V_t+1+G_i+G_j,
\]
as required. The exact constant $-2$ in \eqref{eq:finiteXi}
uses $NH_{ij}=4k+2+2e_r$.

All subsequent signed sums in \cref{sec:rays} are algebraic.
In particular \eqref{eq:deltaC}, $|d_L+d_B|\le\mathcal T/8$ and
\eqref{eq:ctr} hold exactly. We do not use the asymptotic count of
distinct diagonal labels as an exact count. The other smallness
conditions used in \cref{app:minimum}, including \eqref{eq:Kbox},
the bounds on $\Delta,d_L,d_B,Z$ and the strict windows for the
cell tests, follow from the limits proved above. For instance
$S\in(1.59,1.60)$ and $b\in(0.4227,0.4228)$ by \cref{app:number}.
Hence the limiting long and short endpoints are strictly inside
the respective windows $(1.572,1.580)$ and $(0.420,0.428)$ in
absolute value. All assertions in this paragraph apply uniformly
for sufficiently large $n$ by the subsequence criterion.

\subsection{Comparison of the finite sums and the integrals}

Use the adaptive weights of \cref{sec:adapt} with the deductions in
\cref{app:rays}. The same pointwise tests apply. In particular the
exceptional cell on $X,Y$ and two initial labels requires the
deduction associated with one of the $M_{ij}$. The comparison
uses the actual end coordinate of the intersection of the first
gaps. It is unchanged by the length correction in
\eqref{eq:finiteXt}. A label at zero in an initial interval can be
paid at its full weight, since the cell tests include zero.

In the rest of the proof we keep all summation errors in units of
one queen, before division by $N$. The integrals $\mathcal O$,
$\mathcal D$ and $\mathcal A$ are those of \cref{app:rays}, at the
present finite values of the parameters. We use the following
elementary quadrature fact. For a progression of spacing $p$ in
lattice units, give each sample its centred interval of length
$p/N$ in scaled coordinates and multiply the integrals by $N/p$.
For continuous piecewise quadratics with uniformly bounded
coefficients and a bounded number of pieces the total error is
$O(1/N)$. On a single piece the per-sample error is $O(1/N^2)$
by symmetric integration. A sample interval meeting a breakpoint
has error $O(1/N)$ by the slope bound, and there are only $O(1)$
such intervals. A jump costs at most its absolute size in addition,
as seen by subtracting a step function. The analogous trapezoidal
formula holds on a progression with both endpoints on the grid.

These uniformity conditions hold for \cref{sec:adapt}. The convex
maxima are conjugates of functions whose derivatives have a fixed
finite list of affine pieces and jumps, as described in
\cref{sec:positions}. On each moving piece solve the affine equation
for the slope, and on a jump use the fixed slope. This gives
finitely many quadratic or affine pieces with bounded coefficients.
The subsequent translations stay in a compact interval and minima
of fixed numbers of quadratics have a bounded number of pieces.
The odd and long functions are continuous. In the short difference
function the two possible jumps have size at most $0.00002$ each
by the bound on the decrease from the continuous cap in
\cref{sec:Kadmissible}. The three even functions with a change of
formula have one jump each of size at most
$40rq^2<0.000023$. Thus all such jumps together cost less than
$0.00012$.

\paragraph*{Odd axes.}
Write $f_j$ for the odd weight in family $j$. For either sign,
\[
                 0.210 < f_j(\pm1) < 0.215 .
\]
Indeed use the comparison within $0.001$ in \cref{sec:Kadmissible}
with $U-r(1-0.661531828)^2$ of pair 3 and the bounds
$0.2877<U<0.288$, $0.6564<r<0.6568$ of \cref{app:localise}.
In lattice units the odd sample intervals have union
$[-N-d_{j-},N+d_{j+}]$, where $d_{j\pm}\in\{-1,0,1\}$ and
$d_{j+}+d_{j-}=2\delta_j$. Their contribution relative to
the full integral is $\sum_\pm d_{j\pm}f_j(\pm1)/2+O(1/N)$,
extending each terminal piece over the protruding half cell.
The constant part of the end weights on the other parity has
correction $-I\delta_j$ by \eqref{eq:finiteXt}. Since the two
nonzero $d_{j\pm}$, if both present, have opposite signs,
\[
 \left|\tfrac12\sum_\pm d_{j\pm}(f_j(\pm1)-I)\right|
              \le \tfrac12(I-0.210).
\]
Thus the two families together lose at most $0.07781+O(1/N)$.

\paragraph*{Diagonals.}
The sums over the four open intervals are the trapezoidal sums
less half the weight at each of the eight missing endpoints. Without
the opposite adjustments $\pm0.002$ on the two long intervals,
the endpoint weights are at most $I+0.00055$ on the long intervals
and $I+0.0011$ on the short ones by \cref{lem:Kmask}. The adjustments
cancel in this endpoint sum. Hence the loss against $N\mathcal D$,
apart from the jumps already counted and $O(1/N)$, is at most
\[
           4I+2(0.00055+0.0011)=1.15454 .
\]

\paragraph*{Even ends.}
Work in depth from $N$ in lattice units. Let $U_r$ be the union
of the length-two sample intervals at the $A_r$ occupied ends.
Their possible positions, starting at the outermost one, are
$[e_r+2p,e_r+2p+2]$, $p=0,1,\ldots$. The reference interval
$J_r$ starts at zero and has length $N(q'-\sigma h_j)\ge NX_r$
for $r=j\sigma$. Define $W_*=\Xi/4+Y/2+\Gamma/4$.
We claim that
\begin{equation}\label{eq:finiteW}
      \sum_r|U_r\setminus J_r|\le NW_*+6,\qquad
      \sum_r|U_r\mathbin{\triangle} J_r|\le N(Y+R+2W_*)+14 .
\end{equation}
Here $|\cdot|$ denotes length. For a pair of type $r$, the excess
past the right end of $J_r$ is at most
\[
  2M_{ij}+(2k+2-2A_r)_+
  \ \le\ N\xi_{ij}/2+V_t+G_i+G_j+1 .
\]
Indeed the $a$ intervals end by $e_r+2k+2$ when $k\ge0$, and
the second bound follows from \eqref{eq:finiteXi}. Average over
the two pairs for each $r$ and sum, allowing at most two further
units for the parts below zero. This proves the first inequality.
For the second use
$\sum_r(|J_r|-|U_r|)=N(Y+R)+2(\delta_x+\delta_y)$.

Compare only the end weight minus $I$ on these intervals, extending
it constantly at depth zero towards negative depths. Its absolute
value is at most $0.0002$ throughout by \eqref{eq:Kclose} and the
strict windows. The loss is therefore bounded by
\[
        0.0001\,N(Y+R+2W_*)+0.0014 ,
\]
apart from the quadrature errors already accounted for.

\subsection{The boundary allowance}

The total constant loss in the comparison is bounded, up to $O(1/N)$,
by
\[
 L_n=1.15454+0.00012+0.0014+0.07781=1.23387 .
\]
This bound applies uniformly to both choices of an occupied parity
in either family. We will retain the integer excesses in the
comparison with $\mathcal I(Q,X_0)$. First we record the coefficient
of $q-q'$ in passing from this integral to $\mathcal J(u,v)$.

One refinement of \cref{lem:Kcanonical} is useful here. Its strip
loss uses $M_1+M_2-U_d\le 2(I+0.0002)$, from \eqref{eq:Kclose}
with $t=0$ on $x-$ and $y+$. When both long radii are enlarged by
$2(q-q')$ at fixed centres, their four moving ends each have weight
at least $I-0.00055$ without the opposite adjustments, by the
endpoint bounds of \cref{lem:Kmask}. At density $1/4$ this gives
at least $2(I-0.00055)(q-q')$. The centre comparison is unchanged.
Consequently
\[
 \mathcal I(Q,X_0)\ge\mathcal J(u,v)-0.0015(q-q')
                                  +0.01q(q-h_x).
\]

\subsection{The eight integer excesses}\label{sec:integerdefects}

The eight excesses in the leg counts restrict the possible
integer configurations. As before assume $m_0\le Cn$. For a signed
axis $r$ write $P_r=E_r-2A_r$. For an unsigned family $j=x,y$
put
\[
 V_j=V_{j+}+V_{j-},\qquad
 b_j=m_0-(N+\delta_j)-A_{j+}-A_{j-}-V_j .
\]
Thus $b_j$ counts the remaining axis incidences in that family,
including repetitions. In this subsection put
\[
\begin{gathered}
 b^\flat=b_x+b_y=NR/2,\qquad v^\flat=V_x+V_y=NY/2,\qquad
 g^\flat=\sum_i G_i=N\Gamma/4,\\
 z_{ij}=N\xi_{ij}/2,\qquad z^\flat=\sum_{ij}z_{ij}.
\end{gathered}
\]
All are nonnegative integers. In particular \eqref{eq:finiteXi}
gives
\begin{equation}\label{eq:integerleg}
 z_{ij}=2(A_r-k)+V_t+G_i+G_j-1,\qquad
 M_{ij}\le\floor{z_{ij}/2}.
\end{equation}
The total $z^\flat$ is even since each signed interior axis and
each ray occurs twice.

\paragraph*{Weights for the last comparison.}
Keep the functions of \cref{sec:adapt} and the opposite long
adjustments of magnitude $0.002$ with signs chosen as in
\cref{lem:Kmask}. Make the following changes only in this
subsection:
\[
 \begin{array}{c|c}
 \text{item}&\text{weight or deduction}\\\hline
 \text{interior axis }Y & I/2+0.003=0.146905\\
 \text{other even axis} & 0.074\\
 \text{extra diagonal in }\Gamma &0.272\\
 \text{deduction on an end for a missed cut} &0.018
 \end{array}
\]
After counting a distinct odd, end or interior axis once,
charge each remaining axis incidence $0.074$. This is a lower
bound on every axis weight, including after both deductions.

Here are full checks of the changed comparisons. By the limiting
values of $L_*,B_*$ we may assume
\[
    L_*>1.5739,\quad B_*>0.4212,\quad
    |X|>0.99755,\quad 0.5739<|Y|<0.5788 ,
\]
where $|X|,|Y|$ in this display mean magnitudes of individual
axis coordinates. Long and short paid magnitudes are below
$1.5788$ and $0.4261$ respectively. In the following checks take
the functions $f,g,h$ of \cref{app:localise} for $m=0.661531828$
at the unshifted magnitudes. Use the error bounds of
\cref{sec:Kadmissible}, namely $0.001$ per weight and a further
$0.002$ for the long adjustment.

For reproducibility, the following bounds on the rational
functions of one variable use the three linear equations of
\cref{app:localise}. The last polynomial of $h$ is an upper
bound also on its first piece. Separate pieces at their stated
transitions and test the endpoints and any interior point of
zero derivative.
\[
\begin{array}{c|c|c}
 &\text{interval}&\text{bound}\\\hline
 f &[0,1] & >0.075\\
 g &[0,1.5788] & >0.153\\
 g &[0,0.4261] & <0.218\\
 g &[1.1478,1.1576]& <0.2771\\
 g &[1.5689,1.5788]& <0.2885\\
 g &[1.5739,1.5788]& >0.287\\
 h &[0,0.4261]&<0.4243\\
 h &[0.4163,0.4261]&<0.2921\\
 h &[0.4187,0.4261]&<0.2904\\
 h &[0.4212,0.4261]&>0.285
\end{array}
\]
For example the linear system gives
$1.52827<p<1.52828$, $0.65674<r<0.65675$,
$0.075713<Y_0<0.075714$, $0.287861<I_{\rm ref}<0.287863$,
$-0.165726<L<-0.165725$ and $0.157319<G<0.157320$,
where $I_{\rm ref}$ denotes the auxiliary $I$ in that system.
The table shows that each extra diagonal can be increased to
the full corresponding formula when bounding the sum on a cell.
Thus the two-odd-axis checks still apply. The $X,X$ check is
unchanged since the small diagonal is outside the extra ranges.
With mixed parities no diagonal is paid.

For two even axes with both diagonals paid the larger diagonal
is long if its magnitude exceeds $0.4261$. Two $Y$ axes thus
cost with their diagonals at most
\[
             2(0.146905)+0.2771+0.003+0.4243+0.001<1.
\]
For an $X$ and a $Y$ the two diagonal magnitudes are at least
$1.57145$ and $0.41875$ respectively. The sum before deductions
with two initial labels is at most
\[
       0.28801+0.146905+0.2885+0.003+0.2904+0.001<1.018 .
\]
At least one deduction applies as in \cref{app:rays}. If at
least one diagonal is extra, replacing that upper bound by
$0.272$ already gives a sum below one. For an $X$ and an
other even axis with both diagonals paid, the two magnitudes
sum to at least $1.9951$, so they are at least $1.5690$ and
$0.4163$. The sum is bounded by
$0.28801+0.074+0.2885+0.003+0.2921+0.001<1$.
With only one paid diagonal the bound $0.43$ suffices for
these cases. Two other even axes cost at most
$2(0.074)+0.34+0.43<1$ with their diagonals.

For a $Y$ and a remaining even axis we will need slack of at
least $0.06$. If both diagonals are paid, put $t$ equal to the
larger magnitude. If the magnitude of the $Y$ coordinate is $y_*$
the smaller is $|t-2y_*|$. This is at least
$\dist(t,[1.1478,1.1576])$. Consequently an upper bound on the
two diagonal weights is
\[
        g(t)+1/2-Y_0-\tfrac p2\dist(t,[1.1478,1.1576])^2+0.004 .
\]
On $[0.5739,1.5788]$ the expression without $0.004$ is below
$0.710$. This is the same one-variable test, now splitting the
pieces of $g$ also at $1.1478,1.1576$. For an explicit check,
on the part below $1.1478$ the three piece maxima are below
$0.560,0.706,0.710$ respectively. On the next two intervals
the maxima are below $0.702$ and $0.701$ respectively. Thus
$0.710+0.004+0.146905+0.074<0.94$. The case of at most
one paid diagonal has more slack.

\paragraph*{What the slack counts.}
Let $\mathcal S$ be the sum over queens of one minus their
actual four weights after deductions, plus the surplus over
$0.074$ on repeated odd, end and interior axes, plus the full
weights on repeated paid diagonals. In counting repetitions retain
one copy of each distinct paid label. All these terms are
nonnegative by the checks above. Sum the weights as in
\cref{lem:bill,lem:Kmask}, retaining this slack. The preceding
comparison with $\mathcal J$ and \eqref{eq:Kquad} give
\begin{equation}\label{eq:integerbill}
 \begin{split}
  0.9985(Cn-m_0)+\mathcal S
       &+0.062 z^\flat+0.126 g^\flat
       +0.073 b^\flat+0.0015 v^\flat\\
       &\hspace{20mm}\le L_n+O(1/N).
 \end{split}
\end{equation}
To verify all coefficients, the gain before the end and centre
error terms, in units of one queen, is at least
\[
 \tfrac I4 z^\flat-0.018\sum_{ij}\floor{z_{ij}/2}
       +(0.272-I/2)g^\flat+0.074 b^\flat+0.003v^\flat
       +0.002N|d_L| .
\]
Indeed the term before deductions in \eqref{eq:bill} would
be $I\Xi/8$ by \eqref{eq:deltaC}, and \eqref{eq:integerleg}
bounds the actual deductions. For the errors use
\[
 \begin{aligned}
 N|\Delta|&\le v^\flat/2+b^\flat+z^\flat/4+g^\flat/2,\\
 N|d_B|&\le N|d_L|+z^\flat/4+g^\flat/2,\\
 NZ&=v^\flat+z^\flat/2+g^\flat,\qquad
 N(Y+R+2W_*)=4v^\flat+2b^\flat+z^\flat+2g^\flat .
 \end{aligned}
\]
As in \cref{lem:Kmask} subtract
$N(E_L(|\Delta|+|d_L|)+E_B|d_B|+(E_L+E_B)Z/2)$
and the variable end error $0.0001N(Y+R+2W_*)$.
The total subtractions on $z^\flat,g^\flat,b^\flat,v^\flat$
have coefficients $0.000925$, $0.00185$, $0.00075$ and $0.0015$.
The $|d_L|$ coefficient remains positive. Using
$I/4-0.009-0.000925>0.062$ and dropping the other nonnegative
terms proves \eqref{eq:integerbill}.

\begin{lemma}\label{lem:fixedloss}
For all sufficiently large orders in this comparison,
\[
       \mathcal S+0.062 z^\flat+0.126 g^\flat
                  +0.073 b^\flat+0.0015 v^\flat\ \ge\ 0.248.
\]
\end{lemma}
\begin{proof}
The conclusion holds if $z^\flat\ge4$ or $g^\flat\ge2$ or
both $z^\flat\ge2$ and $g^\flat\ge1$. We dispose of the
other possibilities.

If $z^\flat=0$ and $g^\flat=1$, the single extra affects two
pairs in just one row group of the table in \cref{sec:rays}.
They have different interior axes. In the other row group the
same signed interior axes occur with no extra. This contradicts
the parity of \eqref{eq:integerleg}.

For $g^\flat=0$ the magnitude of the end coordinate at the corner
of any pair is exactly
\begin{equation}\label{eq:integercorner}
       (NL_i+NB_j)/2=P_r+1-V_t+z_{ij}.
\end{equation}
In each row group the sum of these four quantities over the two
pairs with end axis in family $x$ equals the sum over the two
with end axis in family $y$. This follows by adding the long and
short gaps once each. Since
\[
            P_{j+}+P_{j-}=2(n-m_0+V_j+b_j-1),
\]
we have in each group separately
\begin{equation}\label{eq:rowsz}
 3(V_x-V_y)+2(b_x-b_y)
      =\sum_{r\ {\rm in}\ y} z_{ij}-\sum_{r\ {\rm in}\ x} z_{ij}.
\end{equation}

Suppose $z^\flat=2$. A single $z_{ij}=2$ is impossible since
the two right sides of \eqref{eq:rowsz} would differ. Hence two
entries are one. By \eqref{eq:integerleg} these two occur at
the same signed interior axis, one in each group. Thus precisely
one of the four $V_t$ is even, $v^\flat$ is odd, and the right
side of \eqref{eq:rowsz} is $1$ or $-1$. In particular
$b^\flat\ge1$. Also every $M_{ij}=0$. A repeated $Y$ axis
gives surplus $0.146905-0.074>0.06$. If none is repeated, the
odd number of $Y$ incidences forces a $Y$ paired with a non-$Y$
axis. With a remaining even axis the slack is at least $0.06$ as
checked above. With an odd axis the diagonals are unpaid.
With an $X$ axis two initial diagonals would require a deduction,
which is impossible since $M_{ij}=0$. Hence the slack is at
least $1-0.28801-0.146905-0.43>0.13$ in this last case.
We have gained at least $2(0.062)+0.073+0.06>0.248$.

It remains that $g^\flat=z^\flat=0$. Every $V_t$ is odd.
All eight two-leg counts must be tight. More precisely
$k=A_r+(V_t-1)/2\ge0$, $a=A_r$ and
$2(k+1)=2a+V_t+1$. The interior position at the common corner
is occupied and the end position there is unoccupied, as
otherwise the additional one in $V_t+1$ could not be gained.
Every occupied interior position is used. At distance $p>0$
along the legs the end position is common to the two entries,
and the two interior positions are symmetric about the corner
at distance $2p$. If the end position is occupied neither
interior position is occupied, by equality. If it is unoccupied
both are occupied since there are no extras. Thus the set of
all occupied interior magnitudes on the signed axis $t$ is
symmetric about this corner magnitude. The latter is its mean,
say $T_t$, independent of the pair using $t$.

Take signs $\varepsilon,\tau$ for the two axis coordinates.
The same long gap is obtained from the corner with end
$x\varepsilon$ and interior $y\tau$ and from the corner with
end $y\tau$ and interior $x\varepsilon$. It is a sum for
$\varepsilon=\tau$ and a difference otherwise. By
\eqref{eq:integercorner},
\[
 P_{x\varepsilon}+1-V_{y\tau}+T_{y\tau}
                =P_{y\tau}+1-V_{x\varepsilon}+T_{x\varepsilon}.
\]
Thus $P_t+V_t-T_t$ has a common value $H_*$ on all four
signed axes. The short gap at the first corner equals that
at the corner with end $y(-\tau)$ and interior $x(-\varepsilon)$.
Using the difference of the magnitudes now gives
\[
 P_{x\varepsilon}+1-V_{y\tau}-T_{y\tau}
             =P_{y(-\tau)}+1-V_{x(-\varepsilon)}-T_{x(-\varepsilon)} .
\]
Substitution yields
\[
      P_{x+}+P_{x-}+2V_{x(-\varepsilon)}
               =P_{y+}+P_{y-}+2V_{y\tau}.
\]
Consequently $V_{j+}=V_{j-}=s_j$ for $j=x,y$, both $s_j$
odd, and $3s_x+b_x=3s_y+b_y$. The long gaps are
$P_{x\varepsilon}+P_{y\tau}+1-H_*$, so their two radii are
exactly equal. In particular the numbers of distinct long
initial labels in the two directions agree. Indeed each is
the distance between its two gaps in lattice units divided
by four, minus one.

If $b^\flat\ge4$ we are done. Otherwise the relation for
$s_x,s_y$ forces $s_x=s_y=s$ and $b_x=b_y$, so $b^\flat$
is zero or two. There are $4s$ distinct $Y$ axes. At least
two repeated $Y$ incidences suffice, since each gives more
than $0.072$ surplus and then $b^\flat=2$. With just one
repetition there are an odd number of $Y$ incidences, giving
another $0.06$ of cell slack as above, also sufficient.
Suppose there is no repetition. If any $Y$ is paired outside
$Y$, at least two are. For $b^\flat=2$ these contribute at
least $2(0.06)$ in addition to $2(0.073)$. For $b^\flat=0$
there is no other even axis used, so each such cell contributes
more than $0.13$.

We may thus suppose that all interior axes are paired together.
If one such pair has fewer than two paid diagonals it contributes
at least $1-2(0.146905)-0.43>0.248$. Otherwise each of
the $2s$ pairs supplies one long label and one short label.
The larger magnitude is the long one. The number supplying
a long sum is even. Indeed the numbers of pairs with both
signs positive and both signs negative agree since the two
sign counts in each family are $s,s$. As $s$ is odd, the
numbers of long sums and long differences supplied by these
pairs differ by at least two.

To compensate this difference, each further queen with exactly
one paid long diagonal and each repeated long label can change
the difference by at most one. A queen with two paid long
diagonals adds one of each. Each repeated long label contributes
at least $0.15$ to $\mathcal S$ by the bounds on $g$.
A queen on two odd axes with exactly one paid long label has
its other diagonal in the long progression too. Its magnitude
is at least $1.5739$, since otherwise it is in the initial interval.
The paid magnitude is therefore at most $0.4261$.
Such a queen contributes at least
$1-2(0.29)-0.218-0.003>0.15$ of cell slack. Mixed parities
give no long label. A pair of end axes supplying a long label
has cell slack greater than $0.25$ by the $X,X$ long bound
in \cref{app:localise}. With an end and a remaining even axis
there cannot be two initial labels. Indeed the end magnitude
is at least $(L_*+B_*)/2$, the other magnitude is smaller,
and two initial labels give a magnitude strictly below
$(L_i+B_j)/2$ on the corresponding signed end, contrary to
$M_{ij}=0$. A single long diagonal here gives slack at least
$1-0.28801-0.074-0.34>0.15$.

The only remaining possible contribution to this difference
is a queen on two other even axes. It uses two of the
$b^\flat$ incidences and supplies at most one long label.
For $b^\flat=0$ we therefore obtain at least $2(0.15)$ of
slack, and for $b^\flat=2$ at least $0.15$ in addition to
$2(0.073)$. This proves the lemma.
\end{proof}

By \cref{lem:fixedloss} and \eqref{eq:integerbill} we have
\[
 0.9985(Cn-m_0)\le 1.23387-0.248+O(1/N)<0.9985
\]
for large $n$. Hence $m_0>Cn-1$, as required.

\section{Exact matchings for the prescribed projections}\label{app:exactplane}

We need an integer form of \cref{lem:positive}. A matching is a
set of cells that use each of their prescribed positions at most
once. It is exact if every prescribed position is used.
We first state the two forms of the result, then give a common
proof in \cref{app:exactplane,app:gadgets,app:words,app:finish}.

\subsection{The four projections}
We work in coordinates on the two primary axis progressions.
Write $X,Y$ for integer coordinates with step two on the physical
axes, and put $S'=X+Y$, $D'=X-Y$. Choose the origins so that the
long diagonal labels are even in these coordinates and the short
ones odd. Translations
and changes of scale do not affect a moment identity, provided the
four coordinates still satisfy these two linear relations and
the lower degree identities hold. Use the specified signs of the
parts of an interval, even if an origin has been moved. Thus a
signed moment such as $\sum|X|$ means the sum on the positive part
minus the sum on the negative part, also with a translated origin.

\begin{lemma}[Exact plane conditions]\label{lem:exactplane}
Consider either of the two systems $\mathcal H,\mathcal L$ in
\eqref{eq:channels}, with the following discretisation of their
prescribed projections.
\begin{enumerate}
\item Off the four windows $[\pm m\pm3q]$ on the high axes use
all the indicated positions in the prescribed progressions.
In a window, on each of finitely many fixed subintervals use a
periodic set of positions of the specified density, with the
same proportion on each of the two parities. The periods are
bounded independently of $N$. The phases may vary.
\item Allow a bounded number of deletions, and a bounded number
of additions at distance $O(1)$ in lattice units from the support.
On a high axis additions anywhere in a window are also allowed.
On a short diagonal additions in its removed interval are allowed.
\end{enumerate}
For all sufficiently large $N$ there is an exact matching on the
given positions provided the identities of \cref{sec:moments}
hold for the sums over these positions and
\begin{equation}\label{eq:extrapar}
\begin{array}{ll}
 \mathcal H:&\#\{\text{odd }X\}=\#\{\text{odd }Y\},\\
 \mathcal L:&\#\{\text{odd central positions}\}
       -\#\{\text{odd special positions}\}=k .
\end{array}
\end{equation}
Here $k$ is the common number of remaining short labels in each
diagonal family. Each condition is required only in its own system.
\end{lemma}

The two conditions follow by counting on a single edge.
On two high axes the parities agree. On two central axes they
differ, whereas on a special and a central axis they agree.

\subsection{The triple systems with gaps in two marginals}
\label{sec:tilings}

The next version is used for the jumps in \cref{sec:splitjump}.
On a portion of either input interval, replace uniform density
by a random tiling by units and pairs of consecutive sites.
Retain precisely the sites of the pairs. The proportions of
the two kinds of tiles are bounded away from zero. On other
portions we may keep every site. The desired limiting density
on a tiled portion is the fraction of sites in pairs. Group
the tiles in blocks of between $B$ and $2B$, with
$B=\floor{N^{1/10}}$, using independent uniform permutations of
prescribed tile counts in each block. The numbers of the two
kinds in a block are their target proportions times the number
of tiles, up to $O(1)$. The two inputs of one triple use
independent tilings. The third interval is full in one parity.
Allow changes of endpoints by $O(1)$ sites and bounded deletions.

In integer coordinates for a triple write $Z=X+Y$ with prescribed
parity $\pi$ for $Z$. Here $X,Y$ measure the two magnitudes in
units of the axis spacing, with origins translated accordingly.
The conditions are
\begin{equation}\label{eq:tripletest}
 \#X=\#Y=\#Z,\qquad
 \sum X+\sum Y=\sum Z,\qquad
 \#\{X\text{ odd}\}=\#\{Y\not\equiv\pi\pmod2\}.
\end{equation}
We use the letter of a family also for its set of coordinates.

\begin{lemma}\label{lem:tiled}
For either triple system of \eqref{eq:twotriples} with these
allocations, with probability tending to one an exact matching
exists whenever \eqref{eq:tripletest} holds. This conclusion is simultaneous for
bounded changes of the endpoints of the third interval and
bounded deletions, even if they depend on the tilings.
\end{lemma}

\subsection{Rectangles and integer positions}\label{sec:types}

Treat one of the four systems at a time and let $r$ be the
number of projections, four or three. The linear forms in the
integer coordinates are $X,Y,X+Y$ and, for $r=4$, $X-Y$.
A position includes its family and label. A cell gives one
\emph{edge} of $r$ positions. Any two distinct positions occur
together in at most one edge.

The densities obtained in \cref{app:transport} are bounded above
and bounded away from zero on a finite union of open parallelograms.
Indeed the corrected free weights exceed $10^{-10}-10^{-12}$,
and the spare capacity in \eqref{eq:slack} exceeds $0.0008$.
Thus the correction of \cref{lem:repair} leaves positive density
on every reserve rectangle. It is piecewise polynomial since
the marginal errors there are piecewise affine. Each interval
of positive marginal density has, after subdivision, a rectangle
with that interval as a direct side. This includes the fixed
rectangles on the four windows of \cref{sec:rectred}. In particular
the other three projections of a rectangle meeting a window
are outside all windows.
\paragraph*{Available charts.}
Call the part of $\mathcal H$ outside its four windows, or the
whole of $\mathcal L$, the regular part. We may require any
fixed finite list of additional open rectangles of strictly
positive density interior to its allowed charts.
In fact add a sufficiently small positive mass on each such
rectangle. The perturbation of all entries in \eqref{eq:finite}
tends to zero with the added mass. All the added columns satisfy
the same moment identities. Thus the right inverse on $\ker K$
in \cref{lem:inv} corrects the finitely many moment changes by
a change tending to zero in the old weights. Positivity and the
strict reserve inequalities persist, and \cref{lem:repair}
corrects the projections as before. This reasoning also applies
to the triple systems in \eqref{eq:twotriples}.

Subdivide each positive marginal into finitely many open bins
of fixed positive lengths, at its changes of density and at the
levels on which a line contains a side of the polynomial subdivision.
Take each bin short compared with the transverse side of a direct
rectangle there, as specified in \cref{sec:cubes}. Omit the
finitely many boundary levels for the moment.
A \emph{component} is a bin restricted to one residue modulo four
in the integer coordinates, using only the prescribed parity on
diagonals. In a high window take instead the modulus given by
the least common multiple of four and the period, and only the
retained residues. In the triples, include the whole input
progressions at this stage, before testing which sites are retained.
The integer index $i$ of a site in residue $\rho$ and step $p$
is given by $\ell=pi+\rho$.

A \emph{chamber} specifies a supporting open parallelogram,
one bin for each projection and one coset of the two integer
axis coordinates modulo a common multiple of the component steps.
Use all compatible choices with nonempty open intersection in
the continuous coordinates. Each such intersection is convex
and contains a disc of fixed positive radius. Its component
indices are integral affine functions of the two cell indices
in the coset. A cell in a chamber is a \emph{formal edge} even
if some of its positions are absent. Count a cell in overlapping
rectangles just once, with the sum of their densities. There
are only finitely many choices of all the residues and periods
in the application, so the bounds are uniform.

\subsection{Availability and weights}\label{sec:frac}

We call the retained positions \emph{available}. We need many
choices for each small configuration, as well as a fractional
matching on all available positions. We record the probability
estimate used for both.
We record the concentration estimates with their proofs.
If $Z_i$ are martingale differences with $|Z_i|\le b$ and
$\sum_i \E_{i-1} Z_i^2\le V$ almost surely, where $\E_{i-1}$
conditions on the previous choices, then
\begin{equation}\label{eq:tailmart}
 \Pr\left(\max_k\left|\sum_{i\le k}Z_i\right|>t\right)
 \le 2\exp\left(-\frac{t^2}{4(V+bt)}\right).
\end{equation}
Indeed, for $0\le\lambda b\le1$ the conditional expectation of
$\exp(\lambda Z_i)$ is at most
$\exp(\lambda^2\E_{i-1} Z_i^2)$ by the exponential series.
The exponential of the sum with the corresponding conditional
variance terms subtracted in the exponent is a nonnegative
supermartingale. Stop at the first crossing of $t$, or at the last
step. Its expectation is at most one by conditioning at each step.
Take $\lambda=t/(2(V+bt))$ and repeat for $-Z_i$. In particular,
if a function of $m$ independent variables changes by at most $b$
under changing any one variable, exposing them in succession
gives the estimate with $V=mb^2$. The conditional expectations
obtained by fixing the next variable have range at most $b$.

\begin{lemma}[Available positions]\label{lem:options}
Suppose at most $1000$ positions in the components are given
by nonconstant integer affine functions of $d\le6$ integer
parameters in a box of side lengths $\asymp N$. Use any fixed
finite list of slopes. At least a fixed positive multiple of
$N^d$ tuples give available positions. They can avoid any
$o(N)$ forbidden positions and a fixed number of proper affine
hyperplanes of parameters. In a triple this holds simultaneously
for all these tests with probability tending to one.
\end{lemma}
\begin{proof}
A forbidden value excludes $O(N^{d-1})$ tuples by solving for
one parameter. This proves the assertion in the periodic case,
where the components themselves specify retention. For a triple
we check a lower bound for joint availability.
First, the probability of retaining any fixed set of at most
$1000$ prescribed sites in one input is bounded below by a
positive constant. In one block put a cut in a largest gap between
the requested sites, including the end gaps. That gap has length
at least a fixed positive multiple of $B$ for large $B$.
Read tiles from the left until all requests left of the cut have
been passed, and similarly from the right. Whenever a tile is
about to start at a requested site in this direction require
a pair. A request already passed as the second site of a tile
needs no decision. The unrevealed middle still has $\gg B$
tiles. Except with probability $\exp(-\Omega(B))$ every interval
of this many tiles has a proportion of pairs bounded below.
Indeed the count in each fixed interval of a uniform permutation
has bounded differences on exposure of the entries, by coupling
two conditional permutations by a transposition. Apply
\eqref{eq:tailmart} and a union bound. Up to failure of this
lower bound each of the at most $1000$ requests succeeds with
conditional probability bounded below. Formally declare all
further requests satisfied on the first failure of the lower
bound, then subtract its probability. This proves the assertion.

Thus the expected number of successful tuples is $\gg N^d$.
Changing any one of the $O(N/B)$ independent blocks can change
this count by $O(BN^{d-1})$. By \eqref{eq:tailmart} the probability
of fewer than half the expected number is $\exp(-\Omega(N/B))$.
After translating each parameter box to start at zero there are
only polynomially many intercepts and integer side lengths, since
all coordinates are $O(N)$. This proves simultaneity by a union
bound. The forbidden positions and hyperplanes can now be imposed.
\end{proof}

We first cover the boundedly many available positions on boundary
levels and any added exceptional positions. Use a single cell
through each, with all its other positions fresh.
At a limit point of the regular support, use a direct rectangle
there, taking the other direct coordinate in an open interval
where all the other projections are interior. Such choices exist
also at an endpoint, by varying the transverse coordinate in
the reserve and avoiding finitely many levels. A displacement of
$O(1)$ in lattice units is harmless. For a position in a high
window use the transverse interval of the corresponding fixed
rectangle in \cref{sec:rectred}. For a point in the removed
short interval take the other short diagonal near $0.1$ in
board coordinates. Both axes are then central. The choices in
each case include $\gg N$ possibilities with the required
residues. For the triples, \cref{lem:options} applies to the
other two positions along the transverse progression. Avoiding
all previously used and exceptional positions costs only boundedly
many choices. Removing these edges preserves the stated identities.

Write $T$ for the number of axis steps per unit of the continuous
coordinate. Thus $T=N/2$ in board coordinates and $T=Nq\sigma/2$
in the local jump coordinates. Normalise the density $f$ on the
plane so that the marginal heights on axes are their retention
fractions and the diagonal heights on prescribed intervals are
$1/2$. This multiplies the measure in board units by two, or the
measure in the local coordinates of \eqref{eq:twotriples} by
$1/2$. At each axis site write $p_v$ for the limiting fraction
retained on its interval, and put $p_v=1$ on diagonals. On
every available edge use
\begin{equation}\label{eq:pmass}
           p_e=\frac{2 f}{T\prod_{v\in e}p_v}\asymp N^{-1}.
\end{equation}
Here $f$ is evaluated at the scaled cell, with the translations
in the coordinate definitions. For every remaining vertex we claim
\begin{equation}\label{eq:degree}
             d_v=\sum_{e\ni v}p_e=1+O(N^{-1/100}).
\end{equation}
In a triple all these estimates hold simultaneously with
\cref{lem:options} with probability tending to one.

For an axis position the transverse axis runs in steps of two,
since a channel fixes the parity of the sum. For a given diagonal
position the transverse axis runs in steps of one. In either
case the two forms have absolute determinant one. Thus in
\eqref{eq:pmass}, on replacing retention at the other positions
by the fractions $p_v$, the sum is one up to $O(1/N)$ by
integration along the slice. The error is uniform by the bounded
variation of a fixed number of polynomial pieces. The same
estimate holds for the actual periodic sets since at most one
position is in a window, and on each parity the proportion
retained is the prescribed one. Bounded deletions change the
degree by $O(1/N)$ by the pair property.
We give the marginal estimate needed when both inputs are
restricted. At any site at distance at least $\sqrt B$ from
both block ends, the probability of retention is the prescribed
density up to $O(B^{-1/8})$. To see this, stop just before the
site, at the first tile boundary at least
$\lceil(\log B)^2\rceil$ sites after the point
$2\lceil(\log B)^2\rceil$ sites to its left. The remaining
number of tiles is $\gg\sqrt B$. Except with probability
$\exp(-\Omega(B^{1/6}))$ the remaining fraction of pairs is
within $O(B^{-1/7})$ of its target. This follows by testing
all suffixes of length $l\gg\sqrt B$ as above, exposing the
$l$ entries of the suffix and using a deviation $lB^{-1/7}$.
Couple the next $O((\log B)^2)$ choices to independent tiles
of the target proportions, using the same uniform random
numbers. The probability of a disagreement is $O(B^{-1/8})$.
For independent tiles with pair probability $p$ the probabilities
of starting a new tile at successive sites obey
$a_{i+1}=1-pa_i$, so they approach $1/(1+p)$ geometrically.
The fraction retained is $2p/(1+p)$, as required.

To test a degree ignore the presence of the tested site itself.
When both inputs vary they are independent. The sites within
$\sqrt B$ of the ends of blocks account for $O(N/\sqrt B)$
terms in the slice since each varying coordinate is injective.
Hence the expected degree is $1+O(B^{-1/8})$. Changing one
block affects the degree by $O(B/N)$. Apply \eqref{eq:tailmart}
at deviation $N^{-1/100}$ and take a union bound over the $O(N)$
sites. This proves \eqref{eq:degree}, also under the allowed
bounded changes since we can cover all the exceptional sites first.

\section{Replacing signed identities by matchings}\label{app:gadgets}

A \emph{word} is an integral linear combination of symbols $[v]$
for positions of one group, including the family in the name of
a position. Write $E(e)=\sum_{v\in e}[v]$ for the word of an edge.
A \emph{witness} for a word is an expression of it as a sum of
signed formal edge words, counting repetitions. Its length is the
number of terms. We shall also use real coefficients when changing
fractional weights. A formal position need not be available.
All positions used for actual matchings will be available.

\subsection{Finite differences and their geometric freedom}\label{sec:cubes}

Write $m=r-1$. Use integer shifts in a single component index.
Write $T_j$ for translation
by $j$ and $\Delta_j=T_j-1$. Put
\begin{equation}\label{eq:packet}
 D_{\mathbf h}=\prod_{\nu=1}^m(1-T_{h_\nu}),\qquad
 P_{\mathbf h}=1-D_{\mathbf h}
   =\sum_{\varnothing\ne A\subseteq\{1,\ldots,m\}}
                    (-1)^{|A|+1}T_{\sum_{\nu\in A}h_\nu}.
\end{equation}
We call $P_{\mathbf h}[v]$ a signed packet at $v$.

Fix the target family $i$. Associate the $m$ other families
bijectively with the shifts. For shift $h_\nu$ choose the unique
plane vector $u_\nu$ which changes the target by that shift and
is in the kernel of the associated form. The vectors are integral.
Indeed each coordinate step is divisible by four and the
determinants of pairs of forms have absolute value one or two.
Thus the vectors preserve both axis parities. For a base cell
$e$ through $v$ we have
the identity
\begin{equation}\label{eq:cube}
 D_{\mathbf h}[v]=
  \sum_{A\subseteq\{1,\ldots,m\}}(-1)^{|A|}
                         E\left(e+\sum_{\nu\in A}u_\nu\right).
\end{equation}
In each nontarget family the terms cancel in pairs along the
corresponding direction. Thus the product of $m$ differences
has a witness of length at most $2^m$ whenever the cells are
formal edges.

Here and below the choices of shifts and cells have the following
geometric properties.
\begin{enumerate}
\item If all target positions in \eqref{eq:cube}
are in one component, the transverse coordinate of $e$ can vary
over a progression of length $\gg N$ with all cells formal.
Indeed use the rectangle having the bin in its direct side.
Each $|h_\nu|$ is at most the length of the bin in component units.
On scaling by $N$ the change in the other direct coordinate is
at most a fixed multiple of the bin width for every subset sum.
Choose the subdivision in \cref{sec:types} so this is at most
a quarter of the other side length. Take the base transverse
coordinate in the middle third. For a fixed target value there
is a solution with the prescribed parity of the sum, since each
form has a coefficient $\pm1$. Use a direct rectangle in the
regular part for a regular target. For a target in a window use
the fixed rectangle there. In this case only the target has
restricted periodic residues, and its own step preserves them.
The progression along the
kernel in this residue pair has bounded step. Any other family
varies nontrivially on this progression, so it avoids the finitely
many omitted levels and bin boundaries except at $O(1)$ choices.
This argument applies also to a single edge through a position.

\item Each formal edge $e$ in the region under consideration can
itself be shifted by $m$ independently varying two-dimensional
vectors $v_1,\ldots,v_m$. We can choose the vectors in boxes of
side $\gg N$ so that every \emph{nonempty} subset sum moves the
cell to an allowed edge. Use a common multiple of the
component steps in both coordinates. All moved positions stay in
their components at distance $\gg N$ from the ends. To see this,
fix a disc inside the chamber of $e$. In scaled units take each
vector from a small box about $(p-e)/(2m)$, with $p$ the centre
of the disc and $e$ here written in scaled units. Convexity
provides a uniform interior disc about each nonempty displaced
centre.
\end{enumerate}

Call a vector of scalar shifts \emph{generic} for the family when
its subset sums are all distinct, and in \eqref{eq:cube} the
only coincidences in each other family are the pairs forced by
its own direction. These exceptions to genericity are finitely
many proper linear hyperplanes. Indeed in any other projection
all directions except its own have nonzero coefficient. For
generic shifts the cells of each sign in \eqref{eq:cube} form a
matching, with each nontarget position used once on each side.

By \cref{lem:options}, in part 2 we may require all the projected
positions of all nonempty translates to be available, fresh and
generic. Here fresh means avoiding a given $o(N)$ set and all unforced coincidences. Each
specified position depends nontrivially on at least one of the
two-dimensional shifts. Each genericity test in a projection is
proper because that projection of each shift can vary independently.
In part 1, once the target positions are given, each
nontarget position varies nontrivially with the one transverse
parameter. Thus we can require all the nontarget positions to be
available and fresh, subject only to the forced pairs. This also
proves the corresponding assertions for a single edge.

A signed packet can be chosen at any specified position $v$, with
all its nonempty translates available and fresh. We
choose the scalar shifts independently in a short interval
directed towards the more distant end of the component. Use for
example absolute values between $l/(8m)$ and $l/(4m)$, with $l$
the length of the component in integer units. All nonempty
translates have distance $\gg N$ from the ends. Apply
\cref{lem:options}, imposing genericity.

\subsection{Connections between packets}\label{sec:connect}

Suppose that $P[v]$ and $Q[v]$ are two such packets based at
the same position. Their supports are disjoint and their
positions are available. We claim that $P[v]-Q[v]$ can be
implemented with signed edges using each displayed position
once with its displayed sign, and all other positions once with
each sign. The additional positions may be required to be
available and fresh.

For a third packet operator $U$ use
\begin{equation}\label{eq:connect}
     P-U=P(1-U)-U(1-P),\qquad
     U-Q=U(1-Q)-Q(1-U).
\end{equation}
Choose the shifts of $U$ independently in a much smaller box of
side $\gg N$, directed inwards. Since every nonempty
translate in $P$ and $Q$ is separated from the ends, all mixed
translates in $PU,QU$ stay in the component. Require the positions in
$U[v],PU[v],QU[v]$ to be available, fresh and mutually distinct.
Each is nonconstant in the new variables. Two expressions using
different subsets of the new shifts can coincide only on a proper
affine hyperplane. With the same subset they have distinct old
offsets. The total number of positions tested is at most
$7+2\cdot 7^2=105$, so \cref{lem:options} applies.

Implement each term on the right of \eqref{eq:connect} by taking
one cube \eqref{eq:cube} for each term of its first packet factor,
choosing the transverse coordinates successively. On the target
family $PU[v]$ occurs twice with opposite signs in the first
identity and $QU[v]$ similarly in the second. The positions
in $U[v]$ occur once in each identity with opposite signs.
All nontarget positions are fresh apart from the forced pairs.
This proves the claim. Also $[v]-P[v]$ itself is implemented
by one cube, if $v$ is to be used. The connections between
packets never require $v$.

We use the following two consequences.
\begin{lemma}\label{lem:packetset}
For a formal position $v$ and a sign $\delta=\pm1$ one can
choose a set $U$ of $O(1)$ fresh available positions such that
$\sum_{u\in U}[u]-\delta[v]$ has a witness of length $O(1)$.
\end{lemma}
\begin{proof}
Choose the signed packet $\delta P[v]$. For every negative
term $-[z]$ replace it by the other $r-1$ positions on a
formal edge through $z$, with the other positions available
and fresh. This adds an edge word. Use \eqref{eq:cube} for
the difference between the packet and $\delta[v]$.
\end{proof}
We call this set a packet representing $\delta[v]$. The symbol
$v$ need not be available.

\begin{lemma}[Two matchings]\label{lem:abs}
Let $U$ be a set of distinct available positions whose sum has
a witness of length $l=o(N)$. There is a disjoint set $I$
of $O(l)$ fresh available positions and two matchings, one
covering precisely $I$, the other precisely $I\cup U$.
\end{lemma}
\begin{proof}
Use a separate occurrence for every signed edge of the witness.
For each occurrence $e$ replace its edge word by the signed
sum of the $2^m-1$ nonempty translates in part 2, with the
coefficients of \eqref{eq:packet} times the sign of the occurrence.
On each family this gives a signed packet at the original position.
All newly used positions are distinct in their respective families.
Choose them successively avoiding $U$ and all earlier choices.

At the original positions pair positive and negative occurrences
arbitrarily. Exactly one positive occurrence at each member of
$U$ remains unpaired. At a paired position the translated words
give $P[v]-Q[v]$. Add the negative of its implementation in
\cref{sec:connect}. For an unpaired occurrence add the cube for
$[v]-P[v]$. Use fresh additional positions at each step.
Now each position outside $U$ that occurs is used once with
each sign, and each position of $U$ once positively. The signs
separate the two matchings. The cost is bounded per original
incidence, so all exclusions were of size $o(N)$.
\end{proof}

\subsection{Preparing a choice of identities}\label{sec:switch}

Fix a set $R$ of available positions, called the reserve, and put
\[
           \alpha=1/1000,\qquad K(N)=\ceil{N^{1-\alpha/2}} .
\]
Suppose $|R|=O(N^{1-\alpha})$. We prepare a list of optional
identities, allowing repetitions. Each consists of
\begin{itemize}
\item at most one distinguished \emph{input}, a position in $R$,
with positive sign, and
\item a list of signed formal symbols, called its occurrences.
\end{itemize}
The sum of the input, if any, and the occurrences must have a witness.
Each input occurs as such in just one identity. We allow a position
of $R$ to occur also as a formal symbol, with no demand on that
actual position. Assume that the total number of inputs and
occurrences plus the total witness length is
\begin{equation}\label{eq:costlocal}
             O\big(K(N)(1+\log N)^A\big)
\end{equation}
for a fixed $A$. This is $o(N)$ even with any further fixed power
of the logarithm.

\begin{lemma}[Choice of identities]\label{lem:switch}
One can set aside a set $B$ of available positions outside $R$,
of size bounded by \eqref{eq:costlocal} with $A$ increased
by one, with a matching $M_B$ covering precisely $B$. For any
selection of identities let $A_R$ denote the selected inputs and
$V$ the sum of their selected formal occurrences, including the
occurrences from selected identities without inputs. There is a
perfect matching on $B\cup A_R$ whenever $V=0$.
\end{lemma}
\begin{proof}
For each occurrence $\delta[v]$ make a packet representing it by
\cref{lem:packetset}, and another representing $-\delta[v]$.
Only the first is attached to the identity. Both are sets of
fresh positions outside $R$. For each identity prepare the two
matchings of \cref{lem:abs} for its attached packets together with
its input if present. The required witness follows by adding the
witnesses in \cref{lem:packetset} to that of the identity.
Use the larger matching for selected identities and the smaller
for all others. All internal positions for all applications
of \cref{lem:abs} are disjoint from one another, from $R$ and
from all packets.

For a fixed $v$ initially there were equal numbers of packets
of the two signs. If $V=0$ the packets still to be used also
occur equally often with either sign. The
union of two opposite packets has a witness of bounded length.
We could therefore prepare both matchings for every possible
pair, except that this would have quadratic cost. We give
the linear-times-logarithmic construction explicitly.

For $m'$ packets of each sign pad both lists with fresh packets
to the same power of two $p<2m'$ if necessary, ignoring empty
lists. Build a layered network with $p$ starts and $p$ ends
which routes any permutation by vertex-disjoint paths. For $p=1$
join the two vertices. For $p>1$ use two copies of the network
on $p/2$. Join each consecutive pair of starts to the corresponding
start of both copies, with all four possible links. Do the same at
the ends. To route a permutation, draw a bipartite multigraph on
the pairs of starts and pairs of ends with one edge for each
requested connection. It is 2-regular. Alternate colours around
each even cycle, including cycles of length two. The two colour
classes specify permutations for the two copies. Induction proves
the claim with $O(p(1+\log p))$ vertices and links.
A partial bijection can be routed by completing it to a permutation
and retaining just the required paths.

Use the positive packets as starts and negative packets as ends.
At each internal network vertex make two new packets representing
$-[v]$ and $[v]$, in that order. For each directed link prepare
\cref{lem:abs} for the positive packet at its tail and the negative
packet at its head. Also prepare it for the pair at each internal
vertex. Activate the links of the chosen paths and the pairs at
unused internal vertices, using the smaller matching in all
other cases. At a used internal vertex the incoming and outgoing
links use its two different packets. Thus all internal packets
and all remaining terminal packets are covered.

Perform these preparations before the selection is known.
Let $B$ be the set of all packet positions and all internal
positions of the applications of \cref{lem:abs}. The empty
selection supplies $M_B$. The network sizes, including padding,
give the claimed bound. In all choices only $o(N)$ previously
used positions need to be avoided.
\end{proof}

\section{The list of identities to prepare}\label{app:words}

We specify the identities needed to absorb any subset of the
reserve that satisfies the integer conditions. The list must be
prepared before that subset is known.
\subsection{Binary expansions on an interval}\label{sec:bin}

Consider a consecutive interval of $l\asymp N$ integer positions
in one family, written $0,\ldots,l-1$ after translation.
Use one whole component at a time. By \eqref{eq:cube}, any
$m$-fold difference whose subset sums stay in this interval
has a witness of bounded length.
Let $p_i=2^i$ for $0\le i\le h$, where $2^h$ is the largest
power of two at most $l/4$. Use the following words as generators,
retaining $Q_{ij}$ only when $r=4$:
\[
       B_0=[0],\qquad L_i=\Delta_{p_i}[0],\qquad
                  Q_{ij}=\Delta_{p_i}\Delta_{p_j}[0].
\]
The name $B_0$ here designates a single symbol.

Write $x$ as a sum of powers $a_1,\ldots,a_k$ from this list
using the quotient by $2^h$ and the binary remainder.
Thus $k=O(1+\log N)$ and the top power is used at most seven
times. Define, with the last sum omitted for $r=3$,
\begin{equation}\label{eq:phiword}
 \Phi([x])=[0]+\sum_i\Delta_{a_i}[0]
          +\sum_{j<i}\Delta_{a_j}\Delta_{a_i}[0].
\end{equation}
Extend $\Phi$ linearly. The word $[x]-\Phi([x])$ has a witness
of length $O((1+\log N)^2)$. In fact, for
$s_i=\sum_{j\le i}a_j$ the first telescoping gives
$[x]-[0]=\sum_i\Delta_{a_i}[s_{i-1}]$. In rank three subtract
$\Delta_{a_i}[0]$ to leave a second difference. In rank four
expand
\[
  \Delta_{a_i}[s_{i-1}]-\Delta_{a_i}[0]
     =\sum_{j<i}\Delta_{a_i}\Delta_{a_j}[s_{j-1}]
\]
and subtract the corresponding terms at zero. These are third
differences with all positions between zero and $x$. Repeated
shifts cause no problem in formal witnesses.

\begin{lemma}\label{lem:carry}
Suppose a sum of at most $M$ signed generators has zero moments
of degrees zero through $r-2$ on the interval. It is a sum of
$O(M(1+\log N))$ signed copies of members of a fixed list of
$O((1+\log N)^2)$ words, each with a bounded length witness
and a bounded number of symbols.
\end{lemma}
\begin{proof}
The coefficient of $B_0$ is zero by mass. The first moments of
$L_i,Q_{ij}$ are $2^i,0$, respectively. Carry from low to high
in base two using the identities
\[
        2L_i-L_{i+1}+Q_{ii}=0\qquad(i<h).
\]
In rank three omit $Q_{ii}$, so that the left side has a
second-difference witness. At each step the coefficient to
be carried is even by the vanishing first moment and the
divisibility of all later weights. This works also for negative
coefficients. The last coefficient is zero. Each elementary
carry decreases the sum of absolute coefficients of the
$L_i$ by at least one, producing at most one $Q_{ii}$.

In rank four use the moments of $\binom{x}{2}$.
The word $Q_{ij}$ has moment $2^{i+j}$, and the words
\[
             Q_{i+1,j}-2Q_{ij},\qquad Q_{i,j+1}-2Q_{ij}
\]
are third differences whenever the displayed indices are
allowed. For example the first is
$\Delta_{p_i}^2\Delta_{p_j}[0]$. All positions are in the
interval. By subtracting the two relations one can move one
unit of exponent from one index to the other. Put each term
with $i+j=k$ into the representative
$(\min(k,h),k-\min(k,h))$ using $O(1+\log N)$ relations.
Adjacent representatives are related by one doubling relation.
Carry once more, using the zero moment of $\binom{x}{2}$.
The top coefficient is zero. This proves the claimed cost.
\end{proof}

All generators in this argument stand for their actual signed
lists of symbols. The proof gives an equality of words, with
signed relations that have witnesses, even if a relation is
already identically zero after collecting terms.

\subsection{The lattice of a plane group}\label{sec:putlattice}

In each component use the index $i=(\ell-\rho)/p$ of
\cref{sec:types}. For a word $D$ write
$\mathcal P(D)$ for the concatenation over components of
\[
                   \sum_i D_i\binom{i}{k}\qquad(0\le k\le r-2).
\]
Here $D_i$ is the signed multiplicity in that component. Translating
the origin in a component gives an invertible integer transformation
of its moments by the binomial identity. In particular vanishing
moments have the same meaning as in \cref{lem:carry}.

For each chamber $\theta$ with axis residues $\rho_x,\rho_y$
modulo $p_\theta$, form the vector polynomial $A_\theta(i,j)$
for the moment vector of its edge at integer coordinates
$p_\theta i+\rho_x,p_\theta j+\rho_y$. Use the components
specified by $\theta$ even when evaluating outside the chamber.
The other component coordinates are integral affine forms in $i,j$.
The lattice $\Lambda$ is the additive subgroup generated by all
$A_\theta(i,j)$ at arbitrary integer pairs and all types $\theta$.
Equivalently it is generated by the fixed integer columns
$V_{\theta,uv}$ in
\begin{equation}\label{eq:binomial}
       A_\theta(i,j)=
         \sum_{u+v\le r-2}V_{\theta,uv}\binom{i}{u}\binom jv .
\end{equation}
Indeed, forward differences of orders $u,v$ at $(0,0)$ extract
the coefficients by Pascal's identity, and the binomials take
integer values at all integers. The matrix of these columns
does not depend on $N$. The extension to all pairs is convenient
for defining it. We will use only actual interior positions to
realise the required words.

\begin{lemma}\label{lem:initiallattice}
The word $D$ of the positions remaining after the exceptional
positions have been covered satisfies $\mathcal P(D)\in\Lambda$
under the hypotheses of \cref{lem:exactplane} or \cref{lem:tiled}.
\end{lemma}
\begin{proof}
First identify positions with the same label and residue, then
compute the resulting finite integer lattice.

\paragraph*{Identifying components.}
In the quotient by $\Lambda$ we may
identify the moment coordinates for different bins of the same
regular label and residue. Here are the details. Subdivide finely
enough for the direct rectangles as in \cref{sec:cubes}. At any
new interior cut of a connected component take a point of a
transverse interval at the cut, with all other projections avoiding
bin boundaries. At an old cut, if necessary, add a small rectangle
crossing the cut as described above. Its sides need not become bin
boundaries. On the two sides of the cut there are then chamber
types differing only in the bin of that label. Both occur for
each compatible residue pair modulo four in $X,Y$. Evaluate
their two edge polynomials at the \emph{same} arbitrary integer
indices and subtract. This identifies the binomial vectors of
the two bins at every position of the given residue. They span
the full coordinate group by evaluation at $0,1,2$.

This argument joins the separated components too, once all
bins on each connected component have been identified.
For a high axis use, up to its sign, the three values
$0.6,0.7,0.9$, with the other axis near $0.4$ of the same sign.
The outer and inner labels are in the same components for all
three choices. This joins the parts separated by a window and
by a special interval. For a short diagonal use the two values
$\pm0.01$ with the other diagonal near $0.1$.
Small perturbations avoid any cuts. The added rectangles may
be chosen inside the same components. The same argument for
a triple uses just the connected components of its three
intervals.

Finally any moment vector on a retained class of a window can
be eliminated. Write it as a sum of signed binomial vectors
evaluated at integer positions of this class. For each of these
use a chamber in its fixed rectangle to replace that term by
three regular terms of opposite sign. Indeed one can fix the
residue of the other axis and vary the window coordinate in
its component step in the formal edge polynomial. If a further
subdivision into cosets is needed, use all its lifts. The
evaluation is valid at arbitrary integer arguments as in
\eqref{eq:binomial}. Thus it suffices to decide membership in
the lattice on the regular labels, with their bins identified.

\paragraph*{An integer rank calculation.}
Here is a short check of the resulting lattice, including
saturation over the integers. In each label use the separate
residues $\rho$ modulo four in primary coordinates, retaining
only residues of the prescribed parity on a diagonal.
A position $x$ has entries
\[
             1,\qquad j=\floor{x/4},\qquad \binom j2
\]
on its label and residue and zeros elsewhere. In a triple
omit the last entry. For each quadruple in \eqref{eq:channels}
use all $0\le X,Y<12$ with the prescribed parity of $X+Y$.
Write one row containing the contributions of $X,Y,X+Y,X-Y$.
In a triple with $X+Y=Z$ and $Z$ of a fixed parity use
$0\le X,Y<8$. All these residue pairs occur on open charts,
and the listed evaluations generate every integer evaluation
by the binomial identity. Order the rows by channel, $X$, $Y$
and the columns by label, residue, degree, in increasing order.

Choose the first row containing a unit entry, then its first
unit entry $a_j$. Delete this row $a$, replacing every other
row $b$ by $b-b_j a_j a$. Repeat while possible. The entire
calculation is given by these loops, with the following checks.
\[
\begin{array}{c|rrrrr}
 &\text{rows}&\text{columns}&\text{unit steps}&
        \max |b_j|&\gcd(b_j)\\ \hline
 \mathcal H&288&84&72&280&1\\
 \mathcal L&360&108&95&144&1\\
 \text{either triple parity}&32&20&16&0&0
\end{array}
\]
The remaining rank is at most one for each quadruple problem
by the independent identities of \cref{sec:moments} and
\eqref{eq:extrapar}. The latter parity identity is independent
because a polynomial of degree at most two cannot be two
different constants on the two parities. Rank one and gcd one
give a primitive sublattice, by the integer Euclidean algorithm.
For a triple the four conditions in \eqref{eq:tripletest}
are also independent. This proves that the stated identities
suffice for lattice membership. The elimination of a window
preserves the identities, since an evaluated edge with its
channel signs satisfies them at all arguments.
\end{proof}

\begin{lemma}[Interior representatives]\label{lem:interiorreps}
In a plane group there is a fixed list of $O((1+\log N)^2)$
formal edges such that whenever a set $A$ of at most $K(N)$
positions satisfies $\mathcal P(A)\in\Lambda$, its moment vector
is the moment vector of a signed sum of
$O(K(N)(1+\log N))$ edges from the list, counting repetitions.
\end{lemma}
\begin{proof}
Put $K=K(N)$. We first solve
\[
           \mathcal P(A)=\sum_{\theta,u,v}z_{\theta,uv}V_{\theta,uv}
\]
over the reals with $z_{\theta,uv}=O(K N^{u+v})$.
Change each component's rows to the ordinary moments of its
physical label $\ell=pi+\rho$. This is a fixed invertible
transformation. In those rows the edge polynomial in physical
axis coordinates $X,Y$ has homogeneous entries of degree $k$
in the rows of degree $k$, since the labels are linear forms
in $X,Y$. The coefficient columns of the monomials $X^uY^v$
are thus supported only in degree $u+v$. They span the same
real space as the changed columns in \eqref{eq:binomial},
by invertible polynomial changes of basis. In each degree choose
a fixed basis from these monomial columns and solve in it.
The coefficients are $O(KN^k)$ because the entries of the target
in this degree are of this size. Returning to the binomial
columns preserves the bounds. Explicitly, the coefficient of
$X^uY^v$ in a basis polynomial
\[
             \binom{(X-\rho_x)/p_\theta}{i}\binom{(Y-\rho_y)/p_\theta}{j}
\]
vanishes unless $i\ge u,j\ge v$, and all the entries are fixed.
Thus the monomial coefficient column of degree $k$ is a fixed
combination of binomial columns of indices of total degree at
least $k$.

There is also an integer solution by the lattice hypothesis.
Subtract it from the real solution. The real kernel of the fixed
integer matrix has a basis of integer vectors by rational row
reduction and clearing denominators. Round the coefficients of
the difference in this basis to integers and add back the integer
solution. The resulting integer solution is within $O(1)$ of
the real one in every coordinate.

In each chamber choose an integer anchor $(i_0,j_0)$ in the
component coordinates of the axes with a square of side $\gg N$
about it still in the chamber. This follows by rounding the
centre of an interior disc. Express the column expansion about
this anchor, with variables $i-i_0,j-j_0$. An old column of
degree $k$ is a combination of new columns of degrees $d\ge k$
with coefficients $O(N^{d-k})$ that are integers, by translating
binomials by $-i_0,-j_0$. Thus the same coefficient bounds
apply at the new origin.

Let $h$ be a power of two of order $N$ small enough to allow
increments through $2h$ in either direction of the positive
coordinate axes within the square. Use the anchor edge for
the constant column. Write the coefficient of each linear
column using copies of $h$ and the binary digits of the
remainder, allowing signs. For a power $p\le h$ use the edge
at increment $p$ minus the anchor. This contributes $p$ times
the corresponding linear column and, in rank four, $\binom p2$
times its pure second column. The number of terms is
$O(K+\log N)$ and the adjusted quadratic coefficients are
$O((K+\log N)N^2)$. Each double difference of increments
$p,p'$ at the anchor contributes exactly $pp'$ times its
second column, with the two coordinate directions equal or
distinct as appropriate. All powers of two up to $h^2$ are
such products. Use copies of $h^2$ and the binary remainder.
This gives the required representation with the claimed list
and cost. All ordinary cells used are formal edges in the
original chamber.
\end{proof}

\begin{proposition}\label{prop:planeabs}
For a reserve $R$ as in \cref{sec:switch} in a plane group one
can prepare $B,M_B$ as in \cref{lem:switch} so that $B\cup A$
has a perfect matching for every $A\subseteq R$ with
$\mathcal P(A)\in\Lambda$.
\end{proposition}
\begin{proof}
Prepare the identity with input $v$ and formal occurrences
$-\Phi([v])$ for each $v\in R$, using the component expansion
\eqref{eq:phiword}. Also prepare both signs of $\Phi(E(e))$
for each edge on the list of \cref{lem:interiorreps}, and both
signs of the relations of \cref{lem:carry} on every component.
These latter identities have no inputs. Each has a witness
by \eqref{eq:phiword} and the displayed edge or carry relation.

Select the input identities for $A$. The reserve size is
$O(N^{1-\alpha})\le K(N)$ for large $N$. By
\cref{lem:interiorreps} select expanded edges with signed sum
$\Phi(E_*)$ where $\mathcal P(E_*)=\mathcal P(A)$.
Differences of order $m$ have moments zero through $m-1$
within the component, so expansion preserves these moments.
Consequently $\Phi(A)-\Phi(E_*)$ has zero moments in every
component and is a sum of the signed carry relations.
Select these as well. The resulting formal occurrences
sum to zero.

To make the preparation independent of $A$, for each no-input
identity take as many copies of each sign as the upper bound
on the entire number of uses of that kind. This still satisfies
\eqref{eq:costlocal}. Indeed the edge list and carry lists
have polylogarithmic size, the total number of edge copies is
$O(K(N)(1+\log N))$, each expansion has size and witness
length $O((1+\log N)^2)$, and carrying adds a factor
$O(1+\log N)$. Now apply \cref{lem:switch}.
\end{proof}

\section{Completing the matching}\label{app:finish}

\subsection{The reserve}

Select each available vertex independently for $R$ with probability
$\rho=N^{-\alpha}$, where $\alpha=1/1000$. On edges disjoint
from $R$ put $p'_e=p_e/(1-\rho)^{r-1}$. We can arrange that
$|R|=O(N^{1-\alpha})$, that the new degrees at remaining vertices
are $1+O(N^{-1/100})$, and that every vertex has
$\gg N^{1-(r-1)\alpha}$ incident edges with all its other
positions in $R$.

Indeed every vertex has $\gg N$ incident edges by
\eqref{eq:pmass}--\eqref{eq:degree}. Their sets of other
positions are disjoint by the pair property. Thus the number
with all other positions in $R$ is a sum of independent indicators
of mean in total $\mu\gg N^{1-(r-1)\alpha}$. Apply
\eqref{eq:tailmart} with variance sum at most $\mu$ and
deviation $\mu/2$, and likewise to the reserve size. Conditional
on a vertex being retained outside $R$, its new expected degree
equals its old degree. Changing any other decision changes its
degree by $O(1/N)$. By \eqref{eq:tailmart} with deviation
$N^{-1/100}$ all degree estimates hold simultaneously with
probability tending to one.

Use \cref{prop:planeabs} to set aside $B$ with matching $M_B$.
Here $|B|=o(N)$, but its size could exceed the number of reserve
edges through a vertex. To control the deletion of $B$ we use
its matching.

\subsection{Redistributing fractional weights}\label{sec:diffuse}

\begin{lemma}\label{lem:redistribute}
On deleting $B$ one can adjust the weights of the remaining
edges so that $p''_e\asymp 1/N$ and every remaining vertex has
degree $1+O(N^{-1/100})$.
\end{lemma}
\begin{proof}
Let $\partial$ map a real linear combination of cells to the
corresponding combination of edge words. We seek a small signed
adjustment on the remaining edges. The word to reproduce, up to
a controlled error, is
\begin{equation}\label{eq:removed}
     D_*=\sum_{e\cap B\ne\varnothing}p'_e E(e)
                                      -\sum_{e\in M_B}E(e).
\end{equation}

Its coefficient at $v\in B$ is $d'_v-1$, where $d'_v$ denotes
the degree before deleting $B$. The total absolute weight of its
terms is $O(b_*)$ with $b_*=|B|$, by the degree bound and the
matching.
In the following averaging, use only positions outside $B\cup R$
and outside the bounded initial removals for all new positions.
For each $v\in B$ fix a distribution on signed packets $Q_v[v]$
by choosing scalar shifts uniformly among the permissible tuples
as at the end of \cref{sec:cubes}. Any specified term has
probability $O(1/N)$ of occupying any specified position. This
follows by counting the $O(N^{m-1})$ tuples in a fibre and the
$\gg N^m$ available tuples. Let $\overline Q_v[v]$ denote the
expected word.

For each edge word in \eqref{eq:removed}, with its coefficient
temporarily suppressed, make the following random signed
replacement.
\begin{enumerate}
\item Choose the nonempty cell translates in part 2 of
\cref{sec:cubes}, uniformly over all permitted tuples. Their
signed sum gives one packet $P_v[v]$ over each original position.
\item At a position $v\notin B$ add \eqref{eq:cube} to replace
$P_v[v]$ by $[v]$. Choose the transverse parameter uniformly
among the permitted choices.
\item At $v\in B$ choose $Q_v$ with its fixed law, independently
of the cell translates. Add the connection for $Q_v[v]-P_v[v]$.
Choose the intermediate shifts and the transverse parameters
uniformly at their respective stages. Here we only need a
signed combination of cells. If two old packets overlap, allow
these coincidences and any repeated mixed terms they force.
The same proof of availability works, asking for coinciding
positions just once. The identities hold with multiplicities.
In particular the law of $Q_v$ does not depend on the edge.
\end{enumerate}
Multiply the expected signed combinations by the original
coefficients and add. This gives a combination $J$ on remaining
edges with
\begin{equation}\label{eq:restore}
       \partial J=D_*+\sum_{v\in B}(d'_v-1)
                              \big(\overline Q_v[v]-[v]\big).
\end{equation}

We detail the bound on each coefficient of $J$. A particular
nonempty cell translate in step 1 has probability $O(N^{-2})$
at any given cell by fixing all but one of the vectors contributing
to the translate. The denominator in this count is $\gg N^{2m}$
by \cref{lem:options}. Each individual packet position therefore
has point probabilities $O(1/N)$, also seen by imposing just
one scalar condition. In a connection the target position of
each cube cell is a term from one of the two packets, an
intermediate packet or a mixed translate. In the last two cases
condition on the original shifts and count a fibre of the
intermediate shifts to get the same $O(1/N)$ bound. Conditional
on all shifts, the transverse parameter has point probabilities
$O(1/N)$ and at most one value gives a specified cell of a
specified cube term. Multiplication gives $O(N^{-2})$ for each
cell term. In step 2 this argument applies to all terms other
than the empty translate in the cube. For that term the target
position is fixed, and the bound is $O(1/N)$. But for any fixed
$v\notin B$ the total weight of edges in \eqref{eq:removed}
through $v$ is $O(b_*/N)$, since $v$ lies in at most one edge
with each member of $B$. A specified output cell has at most
$r$ choices for this fixed position. Thus in all,
\[
                     |J_e|=O(b_*/N^2)=o(1/N).
\]
No independence between the terms being added is required.
Set $p''_e=p'_e+J_e$ on the remaining edges. The positive lower
bound on $p'_e$ makes all these weights positive and comparable
to $1/N$.

At any remaining vertex, \eqref{eq:restore} restores the deleted
weight up to $O(b_* N^{-1/100}/N)$ by the point bound for $Q_v$.
This is $O(N^{-1/100})$, proving the lemma.
\end{proof}

\subsection{A cover yields a matching}

\begin{proof}[Conclusion of the proofs of \cref{lem:exactplane,lem:tiled}]
Let $s$ be the number of positions left outside $B\cup R$.
We apply the same cover lemma used for the asymptotic upper bound.
The total mass of the new weights is $s/r+O(N^{99/100})$
and the sum of the degree deficits is $O(N^{99/100})$.
Every pair degree is $O(N^{-1})$. Thus \cref{lem:round} applies
with $\epsilon=N^{-1/100}$, since its allowed pair degree is a
positive constant times $N^{-32/100}$. All vertices have an
incident edge. We obtain a cover of at most
$s/r+O(N^{99/100})$ edges, restoring any subsets to full edges.

The excess of the sum of edge sizes over $s$ is $O(N^{99/100})$.
Whenever two edges meet, discard one. Each deletion reduces
the excess over the size of the \emph{current} union by at
least one, and uncovers at most $r$ vertices. Thus a matching
remains with only $O(N^{99/100})$ uncovered vertices. Cover
these successively by the edges into $R$ chosen above.
Each previously used reserve vertex rules out at most one
candidate. Since $1-(r-1)\alpha\ge 0.997>0.99$, a choice always
exists.

The remaining vertices are $B\cup A$ for some $A\subseteq R$.
By \cref{lem:initiallattice} the initial moment vector was in
$\Lambda$. The edges already used and $M_B$ have vectors in
$\Lambda$, so subtracting them gives $\mathcal P(A)\in\Lambda$.
Apply \cref{prop:planeabs} to match $B\cup A$. Together with
the exceptional edges removed at the start, this is the desired
exact matching.
\end{proof}

\section{Choosing which side of a transition receives a line}
\label{app:join}

Suppose that the primary axes and the two diagonal families
still required after the single-diagonal queens have equal
cardinalities $M$. Use the coordinates of \cref{app:exactplane}.
In each diagonal family let there be $\lambda_0$ long labels and
$k=M-\lambda_0$ short ones. Require the following three
\emph{joint} identities, with sums taken on the entire remaining
families:
\begin{equation}\label{eq:joint}
\begin{gathered}
 \sum S'=\sum X+\sum Y,\qquad
 \sum D'=\sum X-\sum Y,\\
 \sum (S')^2+\sum(D')^2=2\sum X^2+2\sum Y^2 .
\end{gathered}
\end{equation}
These equations do not distinguish the two systems. We show how to
split the lines between them.

Initially assign lines by the intervals of \cref{sec:channels},
including any spare primary lines in the windows in $\mathcal H$
and any spare short lines in $\mathcal L$. Assign a line just past
a boundary by the formula for the nearest interval.
Let $\mathcal W$ be the sum of the \emph{unmodified} polynomials
\eqref{eq:axisweight}, \eqref{eq:diagweight} on the assigned
labels in scaled board coordinates.

\begin{lemma}\label{lem:join}
Suppose \eqref{eq:joint} holds, the two assigned systems have
the discretisation of \cref{lem:exactplane}, and
\begin{equation}\label{eq:room}
                  0.007<M-\mathcal W=O(1).
\end{equation}
For all sufficiently large $N$ there is an exact matching on the
remaining lines.
\end{lemma}

\begin{proof}
A transition at which one system gives way to the other will be
called a cut. There are twelve axis cuts and eight long diagonal
cuts. A fixed number of positions may be moved across any cut.
In the last part of the proof we will also make a fixed number
of exchanges across small fixed neighbourhoods of cuts. Such
exchanges will be dealt with explicitly before applying
\cref{lem:exactplane}.

\paragraph*{Counts.}
All errors in the moment identities in scaled board coordinates
are $O(1)$ by periodicity, the fixed numbers of changes and
\cref{lem:moments}. This includes the parity identities by
balance on each periodic piece. The four outer counts in
$\mathcal H$ and the four special counts in $\mathcal L$
are the eight channel counts for long labels. Round them to
integers within $O(1)$ of their original values, with sum
$\lambda_0$. The remaining channel has count $k$. Give each
label the number prescribed by these nine counts, summing over
its incident channels. This can be done by moving $O(1)$ positions
near the cuts. Indeed in each axis the central part meets
both high parts, and each special part meets its high part.
In each long diagonal the inner part meets both middle parts,
each of which meets its outer part. Along these connected lists
one can transfer any bounded integer changes of sum zero.

The first identity of \eqref{eq:joint} implies that the total
number of odd positions on both axes is congruent to $k$ modulo
two. Bounded exchanges of odd with even positions across cuts
can therefore give the parity counts in \eqref{eq:extrapar}.
More explicitly, equalise the two high odd counts by exchanges
with the central parts. The central total minus the special total
now differs from $k$ by an even number. Change it in steps of
two by transferring odd counts between a special part and a
central part via the adjacent high part, keeping the high odd
count fixed. There are arbitrary fixed supplies of either
parity near each cut.

\paragraph*{The five remaining quantities.}
In scaled board coordinates let $F_1',F_2'$ be the differences
between the left and right sides of the first two equations of
\eqref{eq:joint} in $\mathcal H$ alone. Put
\[
\begin{split}
 F_3'&=\sum_{\rm high}|z|-\sum_{\rm outer}|z|,\qquad
 F_4'=2\sum_{\rm special}|z|-\sum_{\rm middle}|z|,\\
 F_5'&=\sum_{\mathcal L,\rm diag}z^2-2\sum_{\mathcal L,\rm axes}z^2.
\end{split}
\]
Write $F$ for their column vector. We need $F=0$. Expanding
the polynomials and using the count conditions and
\eqref{eq:joint} shows that
\begin{equation}\label{eq:pricegap}
 \mathcal W-M=cF,\qquad
 c=\left(-q(r\hq\alpha+p\hq\beta)^\top,\ 2rm,\ -pN_0,\ -\Omega/2\right).
\end{equation}
For example, the signed linear terms on the high axes and
outer diagonals give $2rmF_3'$, while those on special axes and
middle diagonals give $-pN_0 F_4'$. The two quadratic terms
combine because their unweighted joint identity holds.
The bounded changes already made alter the original $\mathcal W$
by $o(1)$ by \cref{lem:transitions}.

For each cut with scaled location $z_i$ define a column
$P_i(z)=(v_1z,v_2z,v_3z,v_4z,v_5z^2)^\top$ giving the change
in $F$ on moving a position at $z$ from $\mathcal L$ to
$\mathcal H$. In each family use the order $j=1,2$ and within
that $\varepsilon=-1,1$. First take axes with the three cuts
$t=0,-1,1$ in this order on each side, then diagonals with
$t=-1,1$ in that order. Number the resulting columns from zero.
Here are their entries and a sign $\delta_i$ specifying the
direction from the cut into $\mathcal L$.
\[
\begin{array}{c|l|rrrrr|c}
 & z_i &v_1&v_2&v_3&v_4&v_5&\delta_i\\ \hline
 \text{axis},0 & q\ell_j+\varepsilon u_j
   &-1&2j-3&\varepsilon&0&2&-\varepsilon\\
 \text{axis},\pm1 & qt_j+\varepsilon(V+tv_j)
   &-1&2j-3&\varepsilon&-2\varepsilon&2&-\varepsilon t\\
 \text{diagonal} &q\hq j_j+\varepsilon(V+tw)
   &2-j&j-1&-\varepsilon\ind_{t=1}&\varepsilon&-1&-\varepsilon t
\end{array}
\]
In this table $t_j$ and $\hq j_j$ denote the previously defined
components, independently of the local index $t$.
Set $P_i=P_i(z_i)$ and $D_i=\delta_i P_i'(z_i)$, and collect
these columns in $P^{\rm cut},D^{\rm cut}$. In particular an
exchange of two positions on opposite sides, symmetric about
the cut and at distance $d$ from one another, changes $F$ by
exactly $dD_i$.

\paragraph*{Small directions preserving counts.}
The following four integer vectors are displayed as rows of a
matrix $T$, in two consecutive groups of columns.
{\small\setlength{\arraycolsep}{3.5pt}\[
\begin{array}{c|rrrrrrrrrrrr}
 i&0&1&2&3&4&5&6&7&8&9&10&11\\ \hline
 &482&117&-301&246&-639&96&-294&452&-48&-433&69&255\\
 &701&569&-611&165&-1134&311&-616&-98&672&-249&660&-368\\
 &727&-249&-129&527&-983&109&-258&1881&-530&-994&-653&556\\
 &1237&93&-726&488&-1967&878&-687&1573&-295&-1035&299&148
\end{array}
\]}
{\small\setlength{\arraycolsep}{3.5pt}\[
\begin{array}{c|rrrrrrrr}
 i&12&13&14&15&16&17&18&19\\ \hline
 &37&183&5&-224&25&115&-66&-73\\
 &201&331&-246&-285&-78&328&124&-373\\
 &90&883&-414&-557&59&-534&267&210\\
 &-214&859&-309&-333&69&-255&457&-268
\end{array}
\]}
Each row, used as signed transfers into $\mathcal H$, preserves
the count identities. This can be checked by adding its entries
to the incident high or inner or outer counts, subtracting them
from the incident central, special or middle counts, then summing
the changes of the outer and special counts on the channels
of \eqref{eq:channels}. The change of the short count is zero.
Twice any row can also preserve the parity conditions, by using
equal numbers of both axis parities in every transfer.
Set $A=P^{\rm cut}T^\top$. Then $cA=0$ by equality of the
two weights at each cut and \eqref{eq:pricegap}.

Here are all the small numerical tests needed in this step.
Use $J=(0,1,8,11,15)$, $D_J=(D_i)_{i\in J}$.
\begin{align*}
 4.3\cdot10^{-17}
     &<\det A_{\{1,2,3,4\},*}<4.4\cdot10^{-17},&
 \|A\|_\infty&<0.00024,\\
 4.80&<\det D_J<4.82,&
 \|D_J^{-1}\|_\infty&<6,\\
 0.13&<cD_i<0.32\quad(0\le i<20),&
 3.65&<\sum_i cD_i<3.68 .
\end{align*}
Here the rows of $A$ are numbered as the five quantities $F_i'$.
For direct verification use the enclosures of \cref{app:number}
in the table, taking the determinant by its signed permutation
sum and the inverse by cofactors. The norm is the maximum
absolute row sum. Thus the four columns of $A$ span $\ker c$.

Put $d=-cF/\sum_i cD_i$. For large $N$ this exceeds $0.0018$
by \eqref{eq:room}. Since $-F-d\sum_iD_i\in\ker c$ it equals
$2A x$ for a bounded real four-vector $x$. Round $x$ to nearest
integers and do the corresponding twice-row transfers on the
nearest suitable positions at the cuts. The resulting error in
the desired identity is less than $0.00024+o(1)$ in maximum
norm, since only a bounded number of positions have been
transferred. Use $D_J^{-1}$ to correct this error in the five
distances indexed by $J$. Their changes have size less than
$0.0015$. We have now obtained positive bounded distances $d_i$,
bounded away from zero, for which the new vector satisfies
\begin{equation}\label{eq:distancesexact}
                         F+\sum_i d_i D_i=0 .
\end{equation}

\paragraph*{Exchange distances on the lattice.}
Evaluate the five quantities in the primary integer coordinates
and denote them by $G_i$. The first four are in units $2/N$,
by the mass identities. In the signed sums use the original
interval signs. They are all even, using \eqref{eq:extrapar}
for the high axes. Write $Q_H,Q_L$ for the two quadratic
differences in integer coordinates, so $G_5=Q_L$ and
$Q_H+Q_L=0$. We have
\begin{equation}\label{eq:qmod}
      Q_H\equiv2(G_1+G_2),\qquad Q_L\equiv-2G_4\pmod8 .
\end{equation}
Indeed $a^2\equiv2a\bmod 8$ for even $a$, and $a^2\equiv1\bmod8$
for odd $a$. In $\mathcal H$ the number of odd positions on both
axes together is twice that on the first. In $\mathcal L$ it
equals $k$ plus twice the number on special axes. Each of the
$2k$ short positions has odd square, and the signs on the
middle labels are immaterial when multiplied by two modulo
eight. This proves \eqref{eq:qmod}.

The first four entries of the $D_i$ are integral. They span
the integer vectors $w$ with $w_1+w_2+w_4$ even. Indeed each
column satisfies this condition and columns $0,1,12,13$ on
these rows have determinant $2$. By \eqref{eq:qmod},
$(G_1,G_2,G_3,G_4)/2$ satisfies that parity condition.
Round $Nd_i/4$ to integers. The error on the first four rows
in these units is bounded and lies in the same lattice. Correct
it using the four indicated columns, changing the rounded numbers
by $O(1)$. Write $a_i$ for the resulting integers. It suffices
to realise, at cut $i$, exchanges of total distance $2a_i$
in the primary integer coordinates. The length of every exchange
will be even, so that the parity counts are preserved.

Take small fixed disjoint neighbourhoods of the cuts. Within
each, the positions on both sides are full, apart from the
bounded initial changes. First consider the ordinary exchanges.
Split $a_i$ into a bounded number of nearly equal positive
integers so that the individual distances fit well inside the
neighbourhood. Each is still $\Theta(N)$. For each summand $a$
take a pair, one from each side, at distance $2a$ with midpoint
within $O(1)$ of the cut. For a diagonal the two coordinates
are even. A bounded shift always suffices to avoid old changes
and earlier choices. The first four quantities now change as
required. For the fifth the change differs from the term of
\eqref{eq:distancesexact} by $O(1/N)$ because the polynomials
have degree at most two.

\paragraph*{The quadratic adjustment.}
At one long diagonal cut modify the preceding procedure as
follows. Reserve five summands of $a_i$ of sizes
\[
           b,\quad b,\ b+t,\quad b,\ b+1,\qquad
           b=\floor{\epsilon N},\quad t=\floor{\sqrt b},
\]
with $\epsilon>0$ small enough for their total to be below
$a_i/2$ and for all their pairs to fit in the neighbourhood.
Make the ordinary summands at that cut smaller than $b/10$.
In the coordinate of the even labels divided by two the
distances of the five pairs are exactly the five displayed
numbers. Choose the respective midpoints at offsets
$0,b/10,-b/10,b/5,-b/5$ from the cut up to rounding by at
most one. This leaves disjoint intervals about the ten
endpoints, away from the cut. Every pair can be translated
by any integer of magnitude at most $b/100$ in this coordinate.
If there are boundedly many missing positions in these intervals,
we may first cover them in the choice of neighbourhoods by
decreasing $\epsilon$ whenever their limiting position differs
from the cut. Those tending to the cut are away from the ten
intervals for large $N$.

Initially the departures from symmetry in the signed sum of
squares are $O(bt+b)$ in lattice units, since the terms of
order $b^2$ cancel in the two pairs of opposite offsets.
Consequently after the first four quantities have been set to
zero the remaining $G_5$ is $o(N^2)$. Here the change of
origins in $G_5$ no longer contributes any first moments,
so $F_5'=4G_5/N^2$. By \eqref{eq:qmod} this integer $G_5$
is divisible by eight. Translating the first pair and translating
the next two and last two in opposite directions changes
$G_5/8$, up to signs of the translations, by
\[
                      b x+t y+z,\qquad
                 |x|,|y|,|z|\le b/100 .
\]
This follows by subtracting the two squares of even labels for
each pair. Every integer of size $o(b^2)$ is of this form by
division first by $b$ and then by $t$. Hence we can set $G_5=0$
exactly.

Finally the bounded number of positions assigned beyond their
original support in these exchanges can be covered one at a time.
The direct transverse rectangles at the cuts supply choices with
the other three coordinates interior to their respective regular
intervals, also for every sufficiently small fixed displacement
of the target. Choose the cut neighbourhoods initially to have
this property. Take fresh positions in the required residues,
avoiding all other exceptional positions. The identities of the
two systems are preserved separately by this operation. The
remaining sets satisfy \cref{lem:exactplane}, which completes
the proof.
\end{proof}

\section{A prescription for the integer budget}\label{app:boards}

Put
\[
 N=n/2,\qquad M_0=\ceil{Cn},\qquad 0\le r_0=M_0-Cn<1,
\]
\[
 P_0=\ceil N=N+\delta_0,\quad
 g=n-M_0,\quad e=M_0-P_0,\quad \varepsilon_0=1-2\delta_0 .
\]
In each axis family number the lines from $-P_0+1$ to
$n-P_0$. Prescribe the whole parity starting with the first
line. These $P_0$ positions are called primary.
Prescribe also the first $e$ other positions in the first
family and the first $f=e-t$ and last $t$ other positions in
the second. The three groups have names $\Eq,\Fq,\Gq$,
respectively, in agreement with \cref{sec:localmain}.

For an integer $a$ let $[a]_2$ denote its least nonnegative
residue modulo two. Three bits will encode the choices of origins
and the necessary congruences. Put
\[
 \beta=[g]_2,\qquad\iota=[e]_2,\qquad
 \omega_b=(1-\beta)(1-\iota)(1-[P_0]_2).
\]
Choose $t$ nearest to $qDN/2$ with $[t]_2=\omega_b$.
The unused positions in each axis, translated by their centre,
are $1-g,3-g,\ldots,g-1$. The centres in the original coordinates
are
\[
             h_x^0=e+\varepsilon_0,\qquad
             h_y^0=e+\varepsilon_0-2t.
\]
Write $u=x-h_x^0$, $v=y-h_y^0$ in lattice units and let
$s_0=(u+v)/2$, $d_0'=(u-v)/2$.
Use integer primary coordinates
\begin{equation}\label{eq:primaryxy}
 X=(u+g+2e)/2,\qquad Y=(v+g+2f)/2+\iota,\qquad
 S'=s_0+g+e+f+\iota,\qquad D'=d_0'+t-\iota .
\end{equation}
Thus $X,Y$ start at $0,\iota$ and have step one.
Put $\rho=\iota+\omega_b$. In $s_0,d_0'$ prescribe long labels
of parities $g+\rho,\rho$ and short labels of the opposite
parities. Thus $S',D'$ are even on long positions and odd on
short ones.

\subsection{Integer lengths and an arithmetic condition}

The total number of odd positions on the two primary axes is
$P_0-\chi_0$ with $\chi_0=[P_0]_2(1-\iota)$. Choose $\lambda_0$
nearest to $VN$ in the class
\[
           \lambda_0\equiv\chi_0(1+(1-\beta)g)\pmod4.
\]
Define
\[
 a_s=[\lambda_0+1+g+\rho]_2,\qquad
 a_d=[\lambda_0+1+\rho]_2 .
\]
Then $a_s+a_d=\beta$. Indeed their residues differ by $\beta$,
and when $\beta=0$ we have $\chi_0+\rho=1$.
Put $L_s=\lambda_0-a_s$ and $L_d=\lambda_0-a_d$.
Take $B_s=g-1-L_d$, $B_d=g-1-L_s$.
For a list of length $l$ use $1-l,3-l,\ldots,l-1$.
Use lengths $L_s,L_d$ for the long lists and $B_s,B_d$ for
the short ones. They have the prescribed parities.

Let $\zeta$ be the unique member of $\{-1,0,1\}$ congruent to
$-\beta g$ modulo four. Thus $|\zeta|=\beta$. Give the final
long list in direction $j$ length $\lambda_0$ and centre
$a_j\zeta$, for $j=s,d$. This extends the original list by
$a_j$ positions at one end and preserves its parity.
This prescription covers the board. A cell missed by the axes
has one label of long parity and one of short parity.
If both were missed then $|s_0|+|d_0'|\ge g+1$, whereas
$\max(|u|,|v|)\le g-1$.

The choice of centre also gives
\begin{equation}\label{eq:residueQ}
 \sum_{\rm long}S'+\sum_{\rm long}D'
 =\lambda_0(g+2e+\zeta)\equiv\lambda_0-\chi_0\pmod4 .
\end{equation}
Indeed $a_s+a_d=\beta$ and $\beta\zeta=\zeta$.
Put $w_0=(1-\beta)g$, an even integer. We have
$g+\zeta\equiv w_0$, $\lambda_0\equiv\chi_0(1+w_0)$,
$2e\chi_0\equiv0$ and $w_0^2\equiv0$ modulo four.
This proves the congruence by multiplication.

\subsection{The single-diagonal counts}

The nonprimary positions in translated coordinates are
\[
 u_i=1-g-2i,\quad v_j=1-g-2j,\quad v'_l=g-1+2l,
       \qquad 1\le i\le e,\quad 1\le j\le f,\quad 1\le l\le t .
\]
Read the first family in order $i=e,e-1,\ldots,1$.
A letter $\Fq$ pairs it with the next $v_j$ in increasing $j$
and a letter $\Gq$ with the next $v'_l$ in increasing $l$.
The useful label is $d_0'=j-i$ or $s_0=l-i$, respectively,
strictly increasing in each list. Begin with $\beta+\omega_b$
letters $\Fq$ followed by $\omega_b$ letters $\Gq$. Leave the
first $\omega_b$ cells without a listed diagonal. From then on
use like-letter pairs, with one final $\Fq$ if needed. This is
possible since $t-\omega_b$ is even. The order of the pairs is
chosen in \cref{sec:periods}.

For each $\Fq$ the difference $j-i$ is congruent to
$1-e$ plus the number of preceding $\Gq$ letters modulo two.
For $\Gq$ the sum $l-i$ has the analogous formula with the
preceding $\Fq$ letters. Thus the listed differences and sums
have residues $1-\rho$ and $1-g-\rho$ respectively, as required.
Their magnitudes are at most $e<2qN$, well inside the short lists.
Write $a=a_s+a_d$. The nonprimary pairs have used $t$ sums and
$f-\omega_b$ differences.

Among the primary pairs use $l_s$ further single sums and $l_d$
further single differences. Put $l=l_s+l_d$. The requirement
that the remaining four counts agree is exactly
\begin{align}
 l_s&=2(M_0-N)+1-a_s-\omega_b-t,\notag\\
 l_d&=2(M_0-N)+1-a_d-f,\notag\\
 l&=3(M_0-N)+\delta_0+2-a-\omega_b,\qquad
 k=P_0-l-\lambda_0 .\label{eq:targetcounts}
\end{align}
Indeed $B_s-t-l_s=B_d-(f-\omega_b)-l_d=k$. The single
sum pairs will have types $U,V_0$ and the single difference
pairs type $R_0$. Each of these has both primary coordinates
and its \emph{other} diagonal is also odd in the coordinates
$S',D'$.

We record the exact remaining arithmetic. Regard each of the
$l$ other diagonals as a variable to add to the primary diagonal
lists, which already include the single labels but exclude the
ones assigned to nonprimary pairs. The two first moment equations
force the sums of the added $S'$ and of the added $D'$.
Their prescribed values have the required parities. Indeed the
total number of odd primary axis positions is congruent to
$P_0-\lambda_0$ modulo two by \eqref{eq:residueQ}, and this
is the total number of odd labels required in each completed
diagonal family. Moreover the difference between the required
and actual total of squares of the added labels is divisible
by eight for any choices with the prescribed parities. In
fact the diagonal squares sum modulo eight to
\[
         2\left(\sum_{\rm long}S'+\sum_{\rm long}D'\right)
                            +2(P_0-\lambda_0),
\]
and twice the axis squares sum to $2(P_0-\chi_0)$.
This proves the assertion by \eqref{eq:residueQ}.
Once these three moment equations hold, subtracting the primary
single pairs gives exactly \eqref{eq:joint}.

\section{Placing the queens that supply a single diagonal}
\label{app:singles}

Throughout \cref{app:singles,app:tune} use the prescription of
\cref{app:boards}. The letters $a,c$ and the Greek letters in
the formulas for local positions have their original meanings
from \cref{sec:localmain}. In particular $a_s+a_d$ will be written
out. We call the two short intervals of length $8q$ in
\cref{eq:localwidth} the local diagonal intervals. For a quantity
of the continuous construction, its \emph{nominal} count or moment
is the integral with the measure multiplied by $N$.

\subsection{Periods on the smooth pieces}\label{sec:periods}

Use half of a physical lattice unit count as coordinate, so positions
on each axis progress by one, and prescribed short positions by
two. More precisely, for a physical coordinate $x$ use $x/2$.
Put $T=Nq\sigma/2$. In time $Tt'$ for a slope $t'$ of
\cref{sec:positions} the axis speeds are the entries of the
derivative tables, and numbers of pairs per unit of time are
half the rates of \eqref{eq:rates}. Orient positions as there,
increasing with signed slope. In particular use the negative
of the board coordinate on $\Fq$. For $R_0$ use the reflected
position of $\Cq$ at the opposite slope. We give a finite
list of periods. In describing them write
\[
  a_1=\Aq,\quad d_1=\Dq,\quad e_1=\Eq,\quad f_1=\Fq,\quad
  g_1=\Gq,\quad c_1=-\Cq_{\rm opp}.
\]
In the tables abbreviate these as $a,d,e,f,g,c$.
The letters $A,D,B$ refer to the three reflected positions of
$\Aq,\Dq,\Bq$ at the opposite slope, when that slope must be
treated simultaneously. Thus $AD,Bc$ supply a reflected sum.

The first four periods are used when $X_{\Gq}'>0$.
Here are their lengths and axis increments, with a dash for
an unused position.
\[
\begin{array}{c|r|rrrrrrrrr}
 &\text{time}&a&d&e&f&g&c&A&D&B\\ \hline
 1&6 &6&6&8&4&4&6&-&-&-\\
 2&8 &4&8&8&4&4&8&-&-&-\\
 3&6 &2&-&4&0&4&2&-&-&-\\
 4&26&10&26&20&4&16&14&14&26&26
\end{array}
\]
On each pair of letters choose the following pairs of offsets
from the starts in the two coordinates. In each diagonal list
the index is half the sum of the two offsets.
\[
\begin{array}{c|l|l}
 &ad&ac\\\hline
1&(0,0),(3,3)&(2,2),(5,5)\\
2&(1,3),(2,4)&(0,0),(3,7)\\
3&\varnothing&(0,0),(1,1)\\
4&(2,6),(7,19)&(0,0),(1,1),(3,5),(4,6),(5,7),(6,8),(8,12),(9,13)
\end{array}
\]
For $ef$ take the indicated $e$ offsets with $f$ offsets
$0,1,\ldots$ in order. All remaining $e$ offsets are taken
in order with $g$ offsets $0,1,\ldots$.
\[
\begin{array}{c|rrrr}
 \text{period}&1&2&3&4\\ \hline
 e\text{ offsets for }ef &0,1,4,5&2,3,4,5&\varnothing&4,5,14,15
\end{array}
\]
In period 4 take all $A$ offsets in order, and use
\[
\begin{split}
 D &: 0,1,2,5,8,11,12,13,14,15,20,23,24,25 ,\\
 Bc &: (4,2),(7,3),(10,4),(17,9),(18,10),(21,11).
\end{split}
\]
The rule for their occurrence, in order of increasing signed
slope, is
\[
\begin{array}{c|rrrrrr}
 \text{from}&-t_0&-l_-&0&l_+&c_-&v_-\\
 \text{to}&-l_-&0&l_+&c_-&v_-&n_0\\ \hline
 \text{period}&2&1&1&2&3&4
\end{array}
\]
In particular the negative interval of magnitudes $(v_-,n_0)$
is already treated by the last period.

Here are two further periods, using unreflected letters for the
actual axis names. On an interval using both $U,V_0$ at rates
$2/3,2/3$, use time six, increments $2,6,2,6$ on
$\Aq,\Bq,\Cq,\Dq$, offsets $(0,2),(1,5)$ for $\Aq\Dq$
and $(0,0),(3,1)$ for $\Bq\Cq$. On an interval using just
one of them with equal speeds $v$ on its two axes, use time
$2/v$, increments $2,2$ and the offsets $(0,0),(1,1)$.
For reference, the three intervals of the former kind, in
magnitudes, are
\[
      (n_0,b_-)_-,\qquad (v_+,b_+)_+,\qquad(e_+,z_0)_+ .
\]
The six of the latter kind are
\[
\begin{gathered}
 (t_0,v_-)_-,\quad(b_-,b_-+2x)_-,\quad
 (n_0,v_+)_+,\quad(z_0,z_0+k_0)_+,\\
 (b_+,b_++2x_+)_+,\qquad(e_+-2x_+,e_+)_+ .
\end{gathered}
\]
Only the last two use $V_0$. The parts of $J$ with no
$\Gq$ motion simply use consecutive $\Eq,\Fq$ in order.

We include checks on the tables. In the first four periods the
diagonal indices on $ad,eg$ together are consecutive from zero
of lengths $6,6,4,18$. On $ac,ef$ together the corresponding
lengths are $6,6,2,12$. On $AD,Bc$ in the fourth they have
length $20$. These checks use just the half-sums, with no
repetitions. Each axis uses distinct offsets and has equal
numbers of either parity among the used offsets. Division
by the time gives the required rates and velocities, including
the opposite-slope rates when a reflected letter occurs.
The last two periods have the same properties with total sum
counts four and two. Thus unused primary positions have exactly
the periodic profiles required for \cref{lem:exactplane} away
from the bounded end effects.

\paragraph*{Fitting the periods.}
Start with the prescribed initial letters from \cref{app:boards}.
On the six successive intervals of the first table of occurrences
round the cumulative counts of $\Fq,\Gq$ at each boundary to
the nearest integers of the required parities. The nominal
cumulative counts are the increases of their positions from
the extreme lower ends, in the present units. The initial
$\Gq$ count is $\omega_b$, the last is $t$. Both are within
one of the nominal counts, as are all the rounded boundaries.
Keep the same count across a constant piece. All increments
are even. In each interval use as many complete periods as
fit both the nominal time and the two increments. Fill the
remaining even counts in like-letter pairs at the end of the
interval. The purely $\Fq$ portions before and after the
six intervals have positive limiting lengths and fill out
the required count, with the possible final singleton. In
particular each period starts at a boundary of like-letter
pairs. The number of periods falls short of its nominal real
value by at most $1.5$, since every positive $\Fq,\Gq$ increment
per period is at least four.

Here is how to fit origins, including the instances with
simultaneous sums and differences. Use the actual next
$\Eq,\Fq,\Gq$ positions as origins $e_1,f_1,g_1$ in the first
period of each interval. For the zero increment use the next
position formally. At a boundary of pairs the starts $e_1+g_1$
and $e_1+f_1$ have the required short residues. Take $a_1$
nearest its nominal start on the primary progression, then
set $d_1=e_1+g_1-a_1$ when used, and $c_1=e_1+f_1-a_1$.
For period 4 take the reflected short sum start nearest its
nominal value, choose $A$ nearest its nominal start and obtain
$D,B$ by subtraction. On the other nine intervals take the
short sum start nearest its nominal value and choose one axis
of each pair nearest its nominal start, determining its partner
by subtraction. These are all legitimate primary lattice
positions by \eqref{eq:primaryxy}. Repeat by the indicated
increments. Use whole periods only.

The following error bounds include rounding of the board.
In the first six intervals the three origins $e_1,f_1,g_1$
are within $3,4,4$ of their nominal values. In fact their
coordinates given the two preceding counts $j,k'$ are
\[
        -P_0/2+1+j+k',\quad P_0/2-f+j,\quad
                    P_0/2-2\delta_0-t+1+k' .
\]
Use $|e-qN|\le1$, $|t-qDN/2|\le1$ and the boundary errors
of one. Every primary or short start thus differs by at most
$8.5$ from its nominal value. On the other nine intervals
the corresponding error is at most $1.5$.

Discard primary pairs whose used axis or listed diagonal falls
outside the open nominal interval for its piece. This instruction
is applied to the affine pieces just used, so a period continuing
over an irrelevant change in another rate is not split. Each
coordinate progresses inside a translated interval no longer
than the nominal one. Thus at most ten sites per used projection
are lost in the first six intervals and three per projection
in the other nine. For the first six count $5,5,5,5,3,9$
projections respectively, including $9$ for both signs in
period 4. In the others five suffice per interval. Thus this
step costs at most $320+135$ pairs. The incomplete periods
already omitted cost at most
\[
                 1.5(4+4+4+4+2+30)+9\cdot4=108 .
\]
There are no conflicts with the $\Eq$ pairs inside the mixed
periods. The next possible sum $e_1+g_1$ increases by two
per $\Gq$ and by two per pair of $\Fq$, and the analogous
statement holds for $e_1+f_1$. Thus the full lists of indices
of each period are disjoint from all earlier and later uses of
that family by the $\Eq$ pairs. On the remaining pieces the
only possible interference with primary sums is within eight
units of the two extreme mixed sum positions or from the
initial $\Gq$. Discard any such conflicting primary
pairs, at most twelve in all. The jump differences are treated
next.

\subsection{The four jumps}\label{sec:finitejumps}

Here take coordinates pointing outwards on each of the intervals
of \eqref{eq:jumps}, in the same half units. Displacements of
origins in a sum or difference are always included. In local
coordinates $T$ units represent a displacement of one in the
argument of $X_Q$. Put
\[
  a_\pm=\operatorname{round}(T w(\Dq_\pm)),\qquad
  b_\pm=\operatorname{round}(T w(\Bq_\pm)).
\]
Only in this construction $a_\pm,b_\pm$ denote counts.
Take $a_\pm,b_\pm$ consecutive positions on the indicated
axes starting nearest the nominal lower endpoints. Take
$a_\pm+b_\pm$ short sum positions with step two, starting
nearest the nominal lower endpoint plus $40$. These translations
are in half units, independent of $N$. Give $a_\pm$ of the
positions to $U$, the others to $V_0$. In order on the $U$
positions use the consecutive $\Dq$ positions, and do the
same on $V_0$ with $\Bq$. Determine $\Aq,\Cq$ by subtraction.

Relative to the initial sum minus the initial $\Dq$ position,
the used $\Aq$ positions are exactly the single sites of a
tiling. Read the ordered list, writing a single site on $U$,
a pair of free sites on $V_0$. Indeed the site used at index
$i$ starting from zero is $2i$ minus the number of earlier
$U$ choices. For $\Cq$ interchange $U,V_0$. Set the total
lengths of the integer axis intervals to
\[
\begin{array}{c|cc}
     &-&+\\ \hline
 \Aq & a_-+2a_+ & a_++2b_+\\
 \Cq & b_-+2b_+ & b_++2a_+
\end{array}
\]
by adding only free sites at the negative ends, outwards.
This is possible since $a_+>b_-$ and $b_+>a_-$, by
\eqref{eq:jumps}. These lengths differ from their nominal
lengths by at most $1.5$, by the mass identities of
\cref{sec:splitjump}. The free positions on $\Aq_-,\Cq_+$
have equal counts $2a_+$, and those on $\Cq_-,\Aq_+$ have
equal counts $2b_+$. Each has equal numbers of both parities.

Choose the $U$ sites of the sum lists by the random blocks
of \cref{sec:tilings}. At each block cut round the nominal
cumulative count to the nearest integer, using the final
counts already specified. In the negative list use a block
cut nearest the nominal midpoint. The positive proportions
are constant. On the negative list use the two proportions
of \cref{sec:splitjump}. All block proportions are thus the
stated ones up to $O(1/B)$. The free densities on the input
axes are exactly those of \eqref{eq:twotriples} in the limit,
by the same calculation as \eqref{eq:resid}. In each row the
two input assignments come from different independent lists.

\paragraph*{Fitting the differences.}
Take one row of \eqref{eq:twotriples}, and let $r'$ be its
common count. We need $r'$ different short differences whose
sum is prescribed by the two input lists. This sum has the
correct parity since $r'$ is even and both inputs are balanced.
Take $r'$ consecutive positions in the required progression,
translating the whole list by an even integer until the target
sum exceeds or equals its sum by $2j$ with $0\le j<r'$.
Move the last $j$ positions outwards by two. This leaves
at most a single hole and gives the exact first moment.

We give error bounds for this choice. With probability tending
to one, in each list and for either letter, the sum of indices
of its occurrences differs by less than $4T$ from the
corresponding nominal integral in index units. In fact the
expected cumulative count, interpolated linearly across unit
slots, differs by at most two from the nominal function.
At block ends the rounding errors are at most $1/2$, except
that the terminal abscissa may differ by one, and at the
single bend the change from interpolation is at most $1/2$.
Extend the shorter function constantly. The terminal count
error is at most $1/2$. Integrating by parts on a list of
length at most $T+1$ and moving slot midpoints to left
endpoints proves the expectation bound with room to spare.
The fluctuation is $o(T)$ with probability tending to one
since the sum of the variances over the independent blocks
is $O(TB^3)=o(T^2)$.

On an input of length $l'$ with $a'$ single sites the sum
of the free positions relative to its start is
\[
          \binom{l'}2-2\sum_{\rm single}i+\binom{a'}2 .
\]
Compare with the integral, replacing the binomials by half
the squares of nominal lengths. Here $l'<1.52T$, $a'<0.51T$
for large $N$, with respective errors at most $1.5,0.5$.
Thus the first moment error is less than $13T$. Since
$0.99T<r'<1.01T$ with count error at most one, the relative
mean changes by less than $16$. Each input origin has moved
outwards by $40$ up to $1.5$. By the nominal first moment
identity, the two ends of the difference list therefore move
outwards by between $35$ and $125$, allowing also for the
single gap and endpoint rounding. This keeps them clear of
all $J$ labels, whose extreme positions are within eight
units of the nominal extremes or further inside.
The hypotheses of \cref{lem:tiled} now hold simultaneously
for the two rows. We choose a successful realisation. This
gives the $R_0$ pairs on both jumps.

For the sum and primary intervals the outward changes of the
far endpoints are below $46$. There is no following smooth
piece on the negative side. On the positive side discard the
smooth primary pairs conflicting with the five jump intervals,
at most $5\cdot 47$ pairs. The near endpoints of $\Aq,\Cq$
and the sum have moved outwards. For $\Bq,\Dq$ the initial
position nearest the start could also cost one pair each
on either side, which we allow separately. At most four such
additional pairs are lost. There is no intersection of the
jumps with the $\Gq$ sums. When $\omega_b=1$ the first
$\Gq$ sum may be far from the mixed periods, but its limiting
board coordinate $-qD$ is strictly between the two sum jumps.

\subsection{The cost of filling the last single positions}
\label{sec:filllast}

The counts in \eqref{eq:targetcounts} are within four of the
nominal counts in each family. For sums this follows from
$t=qDN/2+O(1)$ with error at most one, and for differences
from $|f-qSN/2|\le2$, using $f=e-t$ in the formula.
The four jump counts on the sums have errors at most $1/2$
each and those on the differences at most one each.
The complete smooth periods never exceed the nominal counts.
Drop at most six smooth pairs in either family if necessary
to stay within the target. Then fewer than $900$ more primary
pairs are needed in all. Indeed the preceding bounds give
\[
  320+135+108+12+235+4+2(4+2)<900 .
\]
An excess in one family which is dropped does not increase
the positive deficit of the other.

Use any free short labels in the respective local intervals,
extending just beyond them if necessary. There are $2qN+O(1)$
sites in each such interval, with error at most two, and
the final counts there including nonprimary pairs are within
three of $2qN$ by \eqref{eq:targetcounts}. Here and below a
final count includes the positions taken just outside.
The only listed sites already beyond the nominal intervals
are within $46$ half units at the sum ends and $125$ at the
difference ends. Thus after filling, fewer than $400$ free
sites in total can remain inside the two local intervals.
Any necessary extension for the filling is bounded as well.

The following rule allows either type $U,V_0$ on a sum
and $R_0$ on a difference. In the local coordinates take the
first argument of the sum (or of the difference) near $-2.22$
if the required local value $v$ is nonnegative, and near
$2.22$ otherwise, and determine the second argument by the
equation. Both arguments then have magnitudes between $2.20$
and $6.2$, since $|v|\le3.88+o(1)$. The largest magnitude
on the original four axis lists is below $2.14$.
There are $\gg N$ choices, all on the high parts, and finitely
many positions already used in this new range can be avoided.

\paragraph*{Weights on the prescribed lines.}
Use the original line weights of \cref{app:large}, including
the local changes there. For an even axis a bounded displacement
past an end of its nominal interval uses the constant continuation
of the endpoint value. The following estimates are useful. In the
table $I=0.28781$ and the endpoints are those of the nominal
intervals. A decrease is measured from the unmodified polynomial.
\[
\begin{array}{c|l}
 \text{quantity}&\text{bound}\\ \hline
 \text{primary axis value at either board end}&(0.212,0.213)\\
 \text{nonprimary axis value}&I\pm0.0002\\
 \text{long and short endpoint values}&I\pm0.0005\\
 \text{primary local decrease}&[0,0.000002]\\
 \text{short local decrease}&[0,0.00002]\\
 2rq^2\sigma^2 &(0.00000133,0.00000134)
\end{array}
\]
For explicit checks use \eqref{eq:curv}--\eqref{eq:weightsolved}.
The four long endpoint values, in order negative sum,
negative difference, positive sum, positive difference,
are within $0.000002$ of
$0.287615,0.287816,0.288088,0.287887$.
For the short ones the corresponding values are
$0.288280,0.287916,0.287504,0.287705$.
The nonprimary and short local bounds also follow from
\cref{sec:Kadmissible} at zero perturbation.
For the primary local bound use
$K_Q(u)-u^2/2\le\max_{t'}g_Q(t')$ from \cref{sec:localcost}.
The four maxima are less than one by \eqref{eq:trap}, testing
each endpoint and each zero of $t'-X_Q(t')$.
All the input bounds here follow by the interval operations of
\cref{app:number}.

Let $\mathcal B_0$ denote the sum of these weights on all
prescribed labels in \cref{app:boards}. We claim
\begin{equation}\label{eq:pricefull}
       M_0-\mathcal B_0\ \ge\
               r_0+(2-a_s-a_d)I-0.013-o(1).
\end{equation}
Use \cref{cor:value} and midpoint summation as in
\cref{app:finite}. The two primary axes add at most
$2\delta_0(0.213)+o(1)$ beyond nominal. The nonprimary axes
add $2I(r_0-\delta_0)$ with error less than $0.003+o(1)$.
Indeed for each of the three intervals the outer end of
the union of the sample intervals differs from its nominal
position by at most two physical units and the count differs
by at most two, so the sum of the two absolute boundary changes
in sample units is at most four. The four diagonal counts
together differ from nominal by $-2r_0-2+a_s+a_d$.
Each individual count differs by at most four, and each
centre differs by at most eight physical units, including a
possible extension. For each interval the sum of absolute
end changes in its sample units is thus at most four.
Consequently replacing its two endpoint weights by $I$ costs
at most $4(0.0005)$ per list. The total additional error from
jumps is below $0.00012$ as in \cref{app:finite}. These bounds
prove \eqref{eq:pricefull}, dropping the favourable term
$2\delta_0(I-0.213)$.

The loss of a chosen pair is one minus the weights of its
two axes and the diagonal listed for it, omitting the latter
if none was listed. When $\omega_b=1$ the first cell
therefore loses less than $0.425$. The initial
$\Gq$ pair loses less than $0.001$ by the nonprimary values
and \eqref{eq:shortweight} at its limiting sum $-qD$.
On all smooth periods the total loss is $o(1)$. Indeed each
point is within $O(1/N)$ of its nominal contact, with
matching derivatives on both axes and the diagonal along
each open piece. The first-order changes cancel because the
listed position is the sum or difference of the other two.
The quadratic error is $O(N^{-2})$ per pair. This applies also
to the consecutive $\Eq,\Fq$ pairs, since each nominal speed
there is constant on finitely many pieces and the discrepancies
at the ends are bounded. The boundedly many sites at changes
of slope, including leftover letters and endpoints, cost $o(1)$
by continuity, or less if a $J$ label moves across the jump
from the inner to the higher exterior cost.

On the jumps the cost equalities are affine in the positions
at the common slope. The arbitrary coupling in
\cref{lem:tiled} therefore loses nothing in the interiors.
A bounded number of sites within $O(1/N)$ of an endpoint can
cost $o(1)$ as above. In particular the difference jumps were
moved outwards so they do not cross to the lower inner cost.
For a filling by the rule with $2.22$ the loss per pair is
less than $0.000031$. Indeed the corresponding upper bound is
\[
  0.00000134\left((2.24^2+6.2^2)/2+\delta\right)+o(1),
\]
using \eqref{eq:shortweight}, the nonnegativity of the diagonal
cost, and $|\delta|<0.02$ for the offset of \eqref{eq:lags}.

To evaluate the remaining labels we return to the
\emph{unmodified} polynomials of \cref{lem:join}.
On the remaining short sites this costs less than
$400(0.00002)$. On the primary axes the corresponding bound
is $6000(0.000002)$. Here is a deliberately generous count
for the latter assertion. Only intervals of full local usage
can have a strict decrease. On a smooth interval before the
discards, a fully used axis is tiled by the periods. At most
$1.5$ periods are missing at its end, each using at most $26$
axis positions, and the initial shift costs at most ten sites.
There are at most $5\cdot6+4\cdot9=66$ such axis occurrences
(counting the six axes in the fourth mixed period and at most
three in each of the other mixed periods). On the eight jump
axes the near and far changes can together cost at most
$2\cdot47$ each. The actual discarded primary pairs cost
at most $2(320+135+12+235+4+12)$ further positions. These
numbers sum to less than $6000$. All other residual primary
profiles are periodic with both parities balanced apart from
bounded changes. Thus the remaining lines have the required
discretisation, up to bounded changes, even before the moment
adjustments below.

\section{Setting the three joint moments exactly}
\label{app:tune}

A primary pair that lists just one diagonal has a \emph{free}
coordinate, namely its other diagonal. Use $X,Y,S',D'$ from
\eqref{eq:primaryxy}. Let $A,B,Q$ be the increases still required
in the sum of the free $S'$, the sum of the free $D'$ and the
sum of all free squares, respectively, in order to obtain
\eqref{eq:joint}. Equivalently, compute the discrepancies in
\eqref{eq:joint} on the remaining lines, taking the axis side
minus the diagonal side. Indeed each primary pair satisfies the
three identities when its free coordinate is included.
By \cref{app:boards}, $A,B$ are even and $8\mid Q$.

We have $A,B=O(N)$ and $Q=O(N^2)$. In fact the remaining
lines agree up to bounded changes with the periodic profiles of
\cref{lem:exactplane}. On each interval the discrepancy in the
count up to any position is bounded. Summation by parts gives
an error $O(N^j)$ in moment $j$ relative to the integral.
The integral identities follow by summing the identities of
$\mathcal H,\mathcal L$. Translations by $O(N)$ do not increase
these orders. This estimate uses only the remaining line sets.
It is independent of the particular matchings obtained on the jumps.
We will correct the three discrepancies without changing any listed
diagonal or the number of queens.

\subsection{Two elementary moves}\label{sec:fourmoves}

A shift of size $h$ adds $h$ to $X$ and changes $Y$ so as to
keep the listed diagonal fixed. The free coordinate increases by
$2h$. On the positive portion of period 1 the original free
coordinates on $R_0$ and $U$ are constant, say $c_R,c_U$.
This follows from the equal oriented offsets on their two axes.
Put
\[
                        E=Q-2c_RA-2c_UB .
\]
On an original pair of either type in this portion, a shift
decreases $E$ by exactly $4h^2$. The linear term from expanding
the square cancels. In general the decrease on a pair with free
coordinate $z$ is $4h(z-c)+4h^2$, with $c=c_R$ or $c_U$
according as its free coordinate is $S'$ or $D'$.

\paragraph*{Shifts in period 1.}
Work in the interior, at slopes between $0.06$ and $0.07$.
The occupied offsets modulo three on $\Aq$ are zero on $U$
and two on $R_0$. On $\Dq$ only zero is used, and on the
reflected $\Cq$ only two. Thus
\[
       h\equiv 1\pmod3\quad(U),\qquad h\equiv -1\pmod3\quad(R_0)
\]
give free sites on both axes, provided the shift stays in the
piece. We also use one coupled move. Shift a $U$ by $-1$ and
the $R_0$ immediately preceding it on $\Aq$ by $-1$ as well.
The latter vacates the site the former needs. Its own new site
has offset one modulo three. On the other two axes the new
sites are free by the same residue check.

\paragraph*{An exchange in period 4.}
Number the complete periods by $k$, and choose three original
pairs in the following copies, using the notation of \cref{sec:periods}.
\[
\begin{array}{c|c|c|c|r}
 &\text{letters}&\text{offsets}&\text{copy}&\text{shift}\\\hline
 R_0&ac&(0,0)&k&h\\
 U&ad&(2,6)&k+(h-2)/10&-h\\
 V_0&Bc&(4,2)&k-(h+2)/14&h
\end{array}
\qquad h\equiv502\pmod{910}.
\]
Indeed $h$ has residues $2,-2,8$ modulo $10,14,26$,
respectively. The $\Aq$ positions of $U,R_0$ differ by $h$,
as do the $\Cq$ positions of $V_0,R_0$ since $c$ is reflected.
The shifts exchange each of these two pairs of positions.
The other two positions, on $\Dq,\Bq$, increase by $h$.
Their new offsets are $14$ on $d$ and $22$ on the reflected $B$,
both free. The decrease in $E$ is
\begin{equation}\label{eq:shiftE}
                 4h(z_R-z_U+z_V-c_R)+12h^2 ,
\end{equation}
where the $z$'s are the three original free coordinates.

Let $k_*$ be a copy nearest slope $0.445$. Evaluate
$z_R-z_U+z_V-c_R$ with all three pairs taken from copy $k_*$,
and call the result $L$. We have $N<L<2N$ for large $N$.
Indeed $z_R-c_R$ is a difference of sums with both coordinates
near $-m$ in scaled board units. In $z_V-z_U$ the two differences
are near $2m$ and $-2m$, respectively. Each axis is within $3q$
of the indicated centre by \cref{sec:channels}, and the scale
factor is $N/2$. For any fixed number of copies about $k_*$,
the actual coefficient of $4h$ in \eqref{eq:shiftE} is
$L+O(|h|+|k-k_*|+1)$ by the period increments.

\subsection{Correcting the three integers}

Fix a small $\delta>0$ and then a large integer $b_0$.
Both are independent of $N$. Choose $h$ nearest to
$(E-\delta N^2)/(4b_0L)$ in the residue class for period 4.
Use $b_0$ exchanges at successive available copies within
$O_{b_0}(1)$ of $k_*$. As $|h|/N=O(1/b_0)+o(1)$ all the
copies lie strictly inside the piece for large $b_0,N$.
Summing \eqref{eq:shiftE} gives
\[
             E=\delta N^2+O(N^2/b_0)+O_{b_0}(N)
\]
for the new discrepancy. The two first discrepancies are still
$O(N)$ with a constant independent of $b_0$ for large $N$.

Use ordinary shifts in period 1 with sums $A/2$ on $R_0$ and
$B/2$ on $U$. For each sum $a$ take a number of shifts in
$[b_0,b_0+2]$ whose residue gives the required total modulo three.
If their number is $b'$, the two neighbouring allowed values
bracketing $a/b'$ suffice, since the total left after using the
smaller one $b'$ times is a multiple of three between $0$ and
$3b'$. Their squared sizes sum to $O(N^2/b_0)+O_{b_0}(1)$.
Now $A=B=0$, so $E=Q$ is divisible by eight and, on taking $b_0$
large enough and then $N$ large enough,
\[
                     \tfrac12\delta N^2<Q<2\delta N^2 .
\]

The remaining moves preserve both first moments. One coupled
move in period 1 together with ordinary shifts $+1$ on $U$
and $-1,+2$ on $R_0$ has total shift zero in each type and
sum of squared shifts eight. It decreases $Q$ by $32$.
Choose $0\le j<9$ such that $Q-32j-96$ is divisible by $72$.
This is possible since $4$ is invertible modulo nine.
Use $j$ such moves and write
\[
                (Q-32j-96)/72=\sum_{i=1}^4 h_i^2 ,
\]
where $Q$ here denotes the value before the $j$ moves.
The left side is nonnegative for large $N$.
For each $i$ take three ordinary $U$ shifts
$1+3h_i,1-3h_i,-2$. Their total is zero and their decrease
of $E$ is $24+72h_i^2$. This gives $Q=0$ exactly.

\paragraph*{Availability and cost.}
Every shift has size at most $O(b_0^{-1}+\sqrt\delta)N+O_{b_0}(1)$.
Choose the two constants so all positions remain in the interiors
of the stated pieces. The copies near $k_*$ have only boundedly many
previously lost sites. Each old or new site is injective in $k$
for fixed $h$, so the finite list can be chosen without conflict.
For the period 1 moves choose original pairs successively. There
are $\gg N$ possible starts for each move, and every previously
used site excludes only boundedly many starts. The residue checks
guarantee that no unchanged pair occupies a new site.

All changed axis sets are on pieces with unused positions in
every period. The sets on the two fully occupied axes of the
period 4 exchange are unchanged. Where the density leaves unused
positions, the original high polynomial applies by \cref{sec:insert}.
The original contact and its two first derivatives agree with the
listed diagonal formula. Consequently the increase in the sum of
losses for a shift $h$ is at most $O((1+h^2)/N^2)$, by the
bounded second derivatives on the chosen pieces. For the exchange
this estimate applies to each of the three contacts. The total is
$O(1/b_0+\delta)+o(1)$, with the constant independent of the two
choices. We may therefore make the extra loss less than $0.001$.
All numbers of changes remain bounded as $N$ tends to infinity.

For completeness, the four-square fact follows by the following
short descent. For an odd prime $p_1$ the two sets of residues
$x^2$ and $-1-y^2$ each have $(p_1+1)/2$ members, hence meet.
Using least absolute representatives gives a positive multiple
of $p_1$ below $p_1^2$ which is a sum of four squares. Let
$u p_1$ be the least such positive multiple, represented by
the squared norm of an integer quaternion $A$. If $u$ is even,
pair the coordinates of like parity and replace each pair by its
half-sum and half-difference. This halves the norm squared.
If $u>1$ is odd, reduce the four coordinates modulo $u$ to
least absolute representatives, giving $B$. Its norm squared
is $uv$ with $0<v<u$: all coordinates cannot be divisible
by $u$ as $1<u<p_1$. Then $A\overline B/u$ has integer
coordinates since $A\overline B\equiv B\overline B\bmod u$,
and squared norm $vp_1$, a contradiction. In this calculation
the product of $(a,x),(b,y)$ with three-vector parts is
$(ab-x\cdot y,ay+bx+x\times y)$, with conjugate $(a,-x)$.
Norm multiplicativity follows by expanding the four squares.
It also gives the result for all positive integers by
factorisation, since $2=1^2+1^2$. Zero is immediate.

\subsection{The complete placement}\label{sec:closefinite}

\begin{proposition}\label{prop:ceil}
For all sufficiently large $n$, there is a dominating placement of $\ceil{Cn}$ queens.
\end{proposition}
\begin{proof}
The remaining sets have common size $M=P_0-l$ and satisfy
\eqref{eq:joint}. Their weight $\mathcal W$ in \cref{lem:join}
satisfies $M-\mathcal W=O(1)$ by periodic summation and the
nominal equality of mass and weight. Since the chosen pairs
have disjoint lists, $M-\mathcal W$ equals $M_0-\mathcal B_0$
less their losses and the increases on returning the remaining
lines to the unmodified polynomials.
By \eqref{eq:pricefull} and \cref{sec:filllast,sec:fourmoves}
the errors and losses apart from $0.425\omega_b$ total at most
\[
 0.013+0.001+900(0.000031)+400(0.00002)+6000(0.000002)
       +0.001+o(1)<0.07 .
\]
Since $r_0\ge0$ and $a_s+a_d+\omega_b\le1$, we obtain
\[
 M-\mathcal W\ge r_0+(2-a_s-a_d)I-0.425\omega_b-0.07
      \ge 2I-0.495>0.007 .
\]
Apply \cref{lem:join}. The $M$ new pairs and the $e+l$ already
placed give $M+e+l=M_0$ queens. By \cref{app:boards} their lines
cover the board.
\end{proof}

\end{document}